\documentclass[11pt]{article}
\usepackage[T1]{fontenc}
\usepackage{lmodern,amsmath,amssymb,amsthm,mathtools,geometry,microtype,enumitem,booktabs,xcolor}
\usepackage[colorlinks=true,linkcolor=blue!45!black,citecolor=blue!45!black,urlcolor=blue!45!black]{hyperref}
\allowdisplaybreaks[2]
\numberwithin{equation}{section}
\newtheorem{theorem}{Theorem}[section]
\newtheorem{lemma}[theorem]{Lemma}
\newtheorem{proposition}[theorem]{Proposition}
\newtheorem{corollary}[theorem]{Corollary}
\theoremstyle{definition}
\newtheorem{example}[theorem]{Example}
\theoremstyle{remark}
\newtheorem{remark}[theorem]{Remark}
\newcommand{\R}{\mathbb R}
\newcommand{\Pone}{\mathcal P_1}
\newcommand{\E}{\mathbb E}
\newcommand{\PP}{\mathbb P}
\newcommand{\dd}{\,\mathrm d}
\newcommand{\supp}{\operatorname{supp}}
\newcommand{\diam}{\operatorname{diam}}
\newcommand{\dist}{\operatorname{dist}}
\newcommand{\Cov}{\operatorname{Cov}}
\newcommand{\one}{\mathbf 1}
\newcommand{\push}{_{\#}}
\title{Propagation of chaos for normalized Gaussian attention:
noncompact laws and joint limits}

\author{Soumya Ganguly\thanks{Department of Mathematics, Rutgers University.
  Email: \href{mailto:soumya.ganguly@rutgers.edu}{\texttt{soumya.ganguly@rutgers.edu}}.}
\and Anirvan M. Sengupta\thanks{Department of Physics and Astronomy,
  Rutgers University, and Center for Computational Quantum Physics and
  Center for Computational Mathematics, Flatiron Institute.
  Email: \href{mailto:anirvans.physics@gmail.com}{\texttt{anirvans.physics@gmail.com}}.}}

\date{}
\begin{document}
\maketitle

\begin{abstract}
We study propagation of chaos for normalized Gaussian attention on
$\R^d$ in discrete and continuous time. For arbitrary initial probability
measures with finite first moment, we establish global well-posedness,
quantitative Wasserstein stability and propagation of chaos at fixed
bandwidth. We also obtain sharp bounds for empirical approximation over
probability measures with bounded first moment in Wasserstein distances
associated with truncated transportation costs.

We establish quantitative propagation of chaos in joint limits in which
the number of particles, inverse temperature and evolution time may
simultaneously tend to infinity. The admissible inverse-temperature
ranges depend on the initial law and improve substantially for
compactly supported laws, Gaussian laws, certain orthogonal products
and Gaussian mixtures. We prove uniform-in-time propagation of chaos
for compactly supported laws at fixed bandwidth and for orthogonal
products of uniform laws on positive-dimensional spheres at logarithmic
inverse temperatures. For Gaussian initial laws, we establish convergence
on polynomially growing time intervals and uniform-in-time convergence
of the maximum coupled trajectory error under explicit inverse-temperature
conditions.

We construct atomic, mixed and singular continuous initial laws
for which propagation of chaos holds on bounded rescaled time intervals
for arbitrary vanishing bandwidths. On bounded rescaled time intervals,
we prove for every initial law with finite first moment that the maximum
particle displacement vanishes in mean and almost surely when the inverse
temperature grows sufficiently rapidly relative to the number of
particles. We establish dimension-dependent conditions for the failure
of propagation of chaos for Gaussian and spherical laws.

As an application to empirical Bayes estimation, we establish
quantitative reconstruction and posterior-mean estimation bounds for
Gaussian priors observed in independent Gaussian noise, allowing
arbitrary covariance matrices. We construct data-dependent stopping
rules and determine the optimal orders of the reconstruction error
and excess squared risk among common scalar stopping rules for
positive-definite anisotropic priors and priors of intermediate
covariance rank, including their dependence on the admissible
stopping horizon.
\end{abstract}

\section{Introduction}\label{sec:intro}

Several lines of recent work connect attention with denoising. These include
in-context denoising with a single attention layer and clean context
\cite{Smart2025Denoising}, attention-only architectures constructed by
unrolling denoising algorithms \cite{Wang2025Unrolled}, attention updates
that implement in-context denoising steps \cite{Rosu2025Score}, and the use
of transformers for density and score estimation \cite{Ilin2026DiScoFormer}.
Smart et al. \cite{base} study the empirical Bayes setting
\cite{Robbins1956} of all-token corruption, where the context is itself
noisy: particle dynamics refine an empirical prior, while attention performs
posterior averaging against that evolving prior. Their Gaussian reconstruction
result uses truncated dynamics and successive limits in sample size,
truncation radius, and inverse temperature.

This denoising setting motivates a direct particle-to-population
comparison for noncompact initial laws: Gaussian corruption gives the
observed law full support, even when the prior is compactly supported.
For normalized Gaussian attention, the query-dependent denominator
$Z_{h,\mu}(x)$ need not be bounded below uniformly in $x$, so the usual pointwise stability estimates do not apply directly. We address this obstacle with an integrated kernel estimate and establish quantitative stability and propagation of chaos for general initial laws with finite first moment, in fixed-bandwidth and joint-limit regimes.

Let $d\ge1$ and denote by $\mathcal P(\R^d)$ the space of
Borel probability measures on $\R^d$. For $h>0$ and
$\mu\in\mathcal P(\R^d)$, define
\begin{equation}\label{eq:kernel}
 K_h(z)=e^{-|z|^2/(2h^2)},\qquad
 Z_{h,\mu}(x)=\int_{\R^d}K_h(x-y)\,\dd\mu(y).
\end{equation}
The parameter $h$ is the spatial scale of the Gaussian kernel,
also called its bandwidth. Following the terminology used in
the literature on attention, we refer to $\beta=h^{-2}$ as
the inverse temperature.

Since $0<K_h\le1$, we have $0<Z_{h,\mu}(x)\le1$ for every
$x\in\R^d$. Thus
\begin{equation}\label{eq:drift}
 P_{h,\mu}(x,\dd y)
 =\frac{K_h(x-y)}{Z_{h,\mu}(x)}\,\dd\mu(y),
 \qquad
 b_{h,\mu}(x)
 =\int_{\R^d}(y-x)\,P_{h,\mu}(x,\dd y)
\end{equation}
define a probability kernel and a vector field, respectively.
In the terminology of attention, $P_{h,\mu}(x,\cdot)$ gives
the normalized Gaussian weights assigned to the points in the
second variable at a fixed point $x$ in the first variable.
These quantities are well defined for every
$\mu\in\mathcal P(\R^d)$, since
\[
 \sup_{z\in\R^d}|z|K_h(z)=he^{-1/2}.
\]
Writing
\[
 M_{h,\mu}(x)
 :=\int_{\R^d}y\,P_{h,\mu}(x,\dd y),
\]
we obtain, by differentiation under the integral sign,
\[
 b_{h,\mu}(x)=M_{h,\mu}(x)-x
            =h^2\nabla\log Z_{h,\mu}(x);
\]
see also \cite[Proposition~E.2]{base} for $\mu\in\Pone(\R^d)$.

Let $X^0$ be an $\R^d$-valued random variable with law
$\rho_0$. The discrete mean-field dynamics are defined by
\begin{equation}\label{eq:disc}
 X_{\mathrm D}^{k+1}=X_{\mathrm D}^k+\eta_k
 b_{h_k,\rho_{\mathrm D,k}}(X_{\mathrm D}^k),\qquad
 \rho_{\mathrm D,k}=\operatorname{Law}(X_{\mathrm D}^k),
\end{equation}
with $X_{\mathrm D}^0=X^0$, kernel parameters $h_k>0$,
and step sizes $0<\eta_k\le1$. The corresponding continuous
mean-field equation is
\begin{equation}\label{eq:cont}
 \dot X_{\mathrm C}(t)
 =b_{h(t),\rho_{\mathrm C,t}}(X_{\mathrm C}(t)),
 \qquad
 \rho_{\mathrm C,t}=\operatorname{Law}(X_{\mathrm C}(t)),
\end{equation}
with $X_{\mathrm C}(0)=X^0$. We assume that $h(t)$ is
measurable, essentially bounded above, and essentially bounded
away from zero on every finite time interval.

We use the index $\mathfrak a\in\{\mathrm D,\mathrm C\}$
to distinguish discrete and continuous time, and write
\[
 I_{\mathrm D}=\{0,\ldots,L\},\qquad I_{\mathrm C}=[0,T].
\]
The probability measures $\rho_{\mathfrak a,r}$,
$r\in I_{\mathfrak a}$, are referred to as the mean-field
laws. In continuous time they satisfy the nonlinear continuity
equation
\[
 \partial_t\rho_{\mathrm C,t}
 +\nabla\cdot\bigl(
 \rho_{\mathrm C,t}b_{h(t),\rho_{\mathrm C,t}}\bigr)=0
\]
in the sense of distributions. The existence and uniqueness
of these dynamics for initial laws with finite first moment
are established in Theorem~\ref{thm:euler}.

Let $(X_i^0)_{i\ge1}$ be independent and identically distributed
random variables with common law $\rho_0$.
For $1\le i\le N$, the corresponding interacting particle
systems are defined by
\begin{equation}\label{eq:particles}
\begin{aligned}
 \mu_{\mathfrak a,r}^N
 &=\frac1N\sum_{i=1}^N
       \delta_{X_{\mathfrak a,i}^N(r)},\\
 X_{\mathrm D,i}^{N,k+1}
 &=X_{\mathrm D,i}^{N,k}
   +\eta_k b_{h_k,\mu_{\mathrm D,k}^N}
                     (X_{\mathrm D,i}^{N,k}),\\
 \dot X_{\mathrm C,i}^N(t)
 &=b_{h(t),\mu_{\mathrm C,t}^N}
                     (X_{\mathrm C,i}^N(t)),
\end{aligned}
\end{equation}
with $X_{\mathfrak a,i}^N(0)=X_i^0$.
Here $\delta_x$ denotes the Dirac probability measure at $x$,
and $\mu_{\mathfrak a,r}^N$ is the empirical measure of the
particle system at index $r$.

The interaction includes the particle itself. Consequently,
at every particle position,
\[
 Z_{h,\mu_{\mathfrak a,r}^N}
       (X_{\mathfrak a,i}^N(r))\ge\frac1N.
\]
For deterministic interaction parameters and step sizes, let
$Y_{\mathfrak a,i}$ denote the characteristic of the mean-field
equation with initial value $X_i^0$. The trajectories
$(Y_{\mathfrak a,i})_{i\ge1}$ are independent and identically
distributed, and
\[
 \operatorname{Law}(Y_{\mathfrak a,i}(r))
 =\rho_{\mathfrak a,r},
 \qquad r\in I_{\mathfrak a}.
\]

When $h_k=h>0$ and $\eta_k=1$ for every $k$,
the discrete particle system \eqref{eq:particles} reduces to
\[
 X_{\mathrm D,i}^{N,k+1}
 =
 \frac{
 \sum_{j=1}^N K_h(X_{\mathrm D,i}^{N,k}
                 -X_{\mathrm D,j}^{N,k})X_{\mathrm D,j}^{N,k}
 }{
 \sum_{j=1}^N K_h(X_{\mathrm D,i}^{N,k}
                 -X_{\mathrm D,j}^{N,k})
 }.
\]
Thus, at each step, every particle is replaced by a
Gaussian-weighted average of the current particle positions.
This iteration is known as Gaussian blurring mean shift
\cite{Cheng1995,Carreira2006,YT}.
Contraction of the diameter of a finite particle configuration is established in
\cite[Theorem~3]{Cheng1995}\cite[Theorem~1]{YT}.
Carreira-Perpi\~n\'an derived the covariance recursion for Gaussian laws
and its cubic convergence when $\eta_k=1$ (the next covariance
eigenvalue is $O(V^3)$ as the current eigenvalue $V$ tends to zero,
with $h$ fixed)
\cite[Section~2, (6)--(8)]{Carreira2006}, and the recursion for
the explicit update with a scalar relaxation parameter
\cite[Appendix~A, (8)--(10)]{Carreira2008}.
Chen uses the Gaussian covariance recursion in the analysis of consistency of blurring mean shift
\cite[Section~4]{Chen}. Yamasaki and Tanaka discuss the mean-field
recursion and give cubic convergence results for finite
configurations under additional assumptions
\cite[Section~3.4 and Theorem~8]{YT}.
At fixed bandwidth, the continuous system is the normalized
first-order model of
\cite[(1.2b), (8.1) and (8.2a)]{MotschTadmor2014}
with Gaussian interaction kernel $K_h$ and unit interaction rate. Classical references for mean-field theory include
\cite{BH,Dobrushin,Sznitman}; a survey is given in \cite{CD}.
Sharp uniform-in-time propagation-of-chaos estimates for
interacting diffusions are established in
\cite[Theorem~2.1]{LackerLeFlem2023}. For deterministic shallow-network
dynamics, Glasgow and Bruna~\cite[Theorem~2]{GlasgowBruna2026} obtain uniform-in-time
estimates of the network output by exploiting the decay
of the mean-field loss.
The particle formulation of attention is discussed in \cite{GLPR}.
For the continuous model \eqref{eq:cont} at fixed inverse
temperature, \cite[Propositions~E.4--E.5 and Theorem~E.6]{base}
establishes well-posedness, Wasserstein stability and
pointwise-in-time propagation of chaos for compactly supported
initial laws. For compactly supported laws, the normalized
squared-distance attention field in
\cite[Section~2.3, arXiv v2]{CACP} equals \(M_{h,\mu}\) for
\(Q=K=I_d/(\sqrt2 h)\) and \(V=I_d\).
For Gaussian laws with positive-definite covariance,
the corresponding evolution is described in Lemma~4.12 and
Proposition~4.13 of \cite{CACP}.
Our velocity is instead \(b_{h,\mu}=M_{h,\mu}-\operatorname{Id}\).
We derive its Gaussian covariance evolution in
Section~\ref{sec:gaussian}, allowing singular covariances.
Appendix~B of \cite{CACP}, equations (B.1)--(B.2), considers the
difference between the normalized unit-bandwidth Gaussian fields of a
fixed target law and the current law.
The contextual-flow stability estimates in
\cite[Theorems~4.1 and A.1]{CLLR}
are established under compact-support and uniform
Lipschitz assumptions; see conditions (A1) and (A3) of Assumption~A
and the localization remark in Section~5 of that work. The spherical model in \cite[Section~2]{BPA} projects the velocity onto
the tangent space, and \cite[Assumption~1 and Sections~3--4]{BCLPR} study normalized attention weights
when the points in the second variable are i.i.d.\ on the sphere with
a density positive and continuous at the fixed point in the first variable.
The attention output expansions in that work use $C^2$ regularity of the
density.

At fixed inverse temperature, \cite[Lemma~E.18]{base}
establishes an integrated drift estimate relative to a
nondegenerate Gaussian reference under a second-moment bound
on the comparison measure.

In contrast to the pairwise-interaction fields in
\cite[(1.1)]{BH} and \cite[(2.3)]{Dobrushin}, the drift
\eqref{eq:drift} contains the measure-dependent denominator
$Z_{h,\mu}(x)$, which need not be bounded away from zero
even on $\supp\mu$. Rather than estimate the reciprocal denominator separately,
we control the normalized kernel
$K_h(x-y)/Z_{h,\mu}(x)$ after integration with respect to
$\mu(\dd x)$, uniformly in $y$.
On cubes of diameter $h$,
the local mass entering the lower bound for $Z_{h,\mu}$
cancels against the mass arising from integration over
the same cube. The resulting estimate in Lemma~\ref{lem:column} yields
the logarithmic modulus of continuity of
Lemma~\ref{lem:capped} and the stability estimates of
Theorem~\ref{thm:basic}, with explicit dependence on
bandwidth and duration. This permits us to establish
well-posedness and quantitative propagation of chaos
for arbitrary initial laws with finite first moment,
without regularizing the denominator or truncating
the dynamics. Proposition~\ref{prop:multiscale} gives matching upper
and lower bounds for the expected truncated transportation cost over
probability measures with first moment at most one, for $0<h\le1$
and sufficiently large $Nh^d$.

We use the Euclidean norm, its induced operator norm,
\(m_q(\rho)=\int|x|^q\,\dd\rho(x)\), and
\(\mathcal P_q=\{\rho\in\mathcal P(\R^d):m_q(\rho)<\infty\}\) for \(q\ge1\), where \(\mathcal P(\R^d)\) is the set of Borel probability measures.
Let \(W_1\) denote the first Wasserstein distance \cite{Villani}.
We distinguish the uniform Wasserstein error and the mean coupled trajectory error
\begin{align}
 E_{\mathfrak a,N}&=\sup_{r\in I_{\mathfrak a}}
           W_1(\mu^N_{\mathfrak a,r},\rho_{\mathfrak a,r}),
 &\mathcal E_{\mathfrak a,N}&=\E E_{\mathfrak a,N},\label{eq:err}\\
 \mathcal D_{\mathfrak a,N}
 &=\E\sup_{r\in I_{\mathfrak a}}
       |X_{\mathfrak a,1}^N(r)-Y_{\mathfrak a,1}(r)|.\label{eq:labelerr}
\end{align}
The total times in the discrete and continuous systems are
$T_{\mathrm D}=\sum_{k<L}\eta_k$ and $T_{\mathrm C}=T$,
respectively. The corresponding rescaled terminal times are
\[
 s_{\mathrm D}=\sum_{k<L}\eta_kh_k^2,
 \qquad
 s_{\mathrm C}=\int_0^T h(t)^2\,\dd t.
\]
In particular, $s_{\mathfrak a}=h^2T_{\mathfrak a}$ when
the kernel parameter is constant in time.
Further conventions concerning the time variables and
interaction parameters are given in Section~\ref{sec:time}.
The path spaces and their metrics are defined in
Section~\ref{sec:couplings}.
The first-moment tail is \(M_\rho(R)=\int_{|x|>R}|x|\,\dd\rho(x)\).
Schedules may depend deterministically on \(N\). In
Section~\ref{sec:scalar-stop} the terminal time may also depend
on the sample.
For almost-sure assertions we use the first \(N\) elements of one
infinite i.i.d.\ sequence, for each fixed deterministic parameter sequence.

\begin{theorem}[Propagation of chaos at fixed bandwidth]\label{thm:fixed}
Fix a constant bandwidth \(h>0\) and \(T>0\). The estimates below hold
for schedules with total time at most \(T\).
For any \(\rho_0\in\Pone(\R^d)\), the discrete and continuous mean-field systems
have unique solutions on finite intervals, in the sense of
Theorem~\ref{thm:euler}. For two initial laws \(\rho_0,\nu_0\in\Pone\), let \(\rho_r,\nu_r\)
be the corresponding mean-field laws under the same schedule.
With
\(D=W_1(\rho_0,\nu_0)\) and \(\gamma=e^{-C_dT}\),
\begin{equation}\label{eq:fixed-stability}
 \sup_{r\in I_{\mathfrak a}}W_1(\rho_r,\nu_r)
 \le D+C_d(1+T)h^{1-\gamma}D^\gamma .
\end{equation}
Consequently, convergence of deterministic initial approximations
in $W_1$ implies uniform convergence in $W_1$ of the corresponding
mean-field laws. For i.i.d.\ initialization, \(E_{\mathfrak a,N}\to0\) in \(L^1\) and almost surely.
For \(0<a<1/(d+1)\),
\begin{equation}\label{eq:fixed-label}
 \mathcal D_{\mathfrak a,N}\le
 C_{d,h,T,m_1(\rho_0),a} N^{-a\gamma}.
\end{equation}
For distinct \(i_1,\ldots,i_m\) with \(m\le N\),
\begin{equation}\label{eq:path-chaos}
 W_{1,d_m}\big(\operatorname{Law}((X^N_{i_j})_{j=1}^m),Q_N^{\otimes m}\big)
 \le m\mathcal D_{\mathfrak a,N},
\end{equation}
where $Q_N=\operatorname{Law}(Y_{\mathfrak a,1})$ and $d_m$ is the
sum of the supremum metrics on the $m$ path coordinates; see
\eqref{eq:path-metrics}.
For \(\rho_0\in\mathcal P_q\), \(q>1\), and
\(0<\alpha<\min\{1/\max(d,2),1-1/q\}\),
\begin{equation}\label{eq:fixed-q}
 \mathcal E_{\mathfrak a,N}\le C_{d,q,\alpha,h,T}
          (1+m_q(\rho_0)^{1/q})N^{-\alpha\gamma}.
\end{equation}
\end{theorem}

At fixed bandwidth, Corollary~\ref{cor:local-drift} also
establishes locally uniform convergence of the empirical
drift fields to the mean-field drift fields, uniformly
over the time interval.

The exponent in \eqref{eq:fixed-stability} decays exponentially
with total time. The discrete comparison inequality in
Theorem~\ref{thm:basic} also yields the sufficient bound on the
number of steps in Theorem~\ref{cor:univ}(ii).

\begin{theorem}[Joint limits for initial laws with finite first moment]
\label{cor:univ}\label{thm:discreteuniv}
Let $p=1/(d+1)$ and let $C_d>0$ be the dimensional
constant in the comparison functions of
Theorem~\ref{thm:basic}.
For each $N$, consider an admissible deterministic
schedule with bandwidths satisfying
\[
 0<h(r)\le g_N\le1,\qquad
 \log(h_{\min,N}^{-1})=o(\log N).
\]
Here $g_N>0$ is deterministic and the bandwidth
minimum is understood as in Section~\ref{sec:time}.

For every fixed $\rho_0\in\mathcal P_1(\R^d)$,
the error $E_{\mathfrak a,N}$ tends to zero in $L^1$
and almost surely in each of the following regimes.

\begin{enumerate}[label=\textup{(\roman*)}]
\item In either time model, suppose that
\[
 T_{\mathfrak a}\le c\log\log N
 \qquad\text{for some }0<c<C_d^{-1}.
\]
For every $M<\infty$ and $0<a<p$, if
$m_1(\rho_0)\le M$, then
\[
 \mathcal D_{\mathfrak a,N}
 \le C_{d,M,a,c}g_N
 \exp\left[-a(\log N)^{1-C_dc}\right].
\]
If the total times are bounded by $T_0<\infty$,
then
\begin{equation}\label{eq:labfixed}
 \mathcal D_{\mathfrak a,N}
 \le C_{d,M,a,T_0}g_N N^{-ae^{-C_dT_0}}.
\end{equation}

\item In discrete time, suppose that, for some
$0<\epsilon<p$, the numbers of steps satisfy
\begin{equation}\label{eq:layerbound}
 L_N\le(p-\epsilon)\frac{\log N}{\log\log N}.
\end{equation}
Then, for every $M<\infty$ and every initial law
satisfying $m_1(\rho_0)\le M$,
\begin{equation}\label{eq:labelD}
 \mathcal D_{\mathrm D,N}
 \le C_{d,M,\epsilon}g_N N^{-\epsilon/4}.
\end{equation}
\end{enumerate}

The trajectory estimates hold for all sufficiently
large $N$, with the threshold allowed to depend on
the bandwidth sequence and the indicated parameters,
but not on the initial law within the class
$m_1(\rho_0)\le M$.

In either regime, convergence in mean is uniform over
every family $\mathcal F\subset\mathcal P_1(\R^d)$
satisfying
\[
 \lim_{R\to\infty}
 \sup_{\rho\in\mathcal F}M_\rho(R)=0.
\]

In particular, fix $\kappa>0$ and consider constant
bandwidths $h_N=\beta_N^{-1/2}$ with
$s_{\mathfrak a}\le\kappa$.
Part \textup{(i)} applies when
\[
 1\le\beta_N\le c_{d,\kappa}\log\log N
\]
for a sufficiently small constant $c_{d,\kappa}>0$.
If, in discrete time, the step sizes satisfy
$\eta_k\ge\eta_0>0$, then part \textup{(ii)} applies when
\[
 1\le\beta_N\le
 \frac{\eta_0}{\kappa}(p-\epsilon)
 \frac{\log N}{\log\log N}.
\]
\end{theorem}

For compactly supported laws, the diameters of the evolving supports
contract. Comparing the centered configurations yields a stability
coefficient whose integral is bounded independently of the terminal time.

\begin{theorem}[Compactly supported initial laws]
\label{thm:compact-intro}\label{thm:compact}
Let the support of \(\rho_0\) have finite diameter \(D_0\).
\textup{(i)} At constant bandwidth, if \(s_{\mathfrak a}\le\kappa\)
and \(1\le\beta_N\le c\sqrt{\log N}\) for sufficiently small
\(c=c(d,D_0,\kappa)\), then \(\mathcal E_{\mathfrak a,N}\le CN^{-b}\)
and \(E_{\mathfrak a,N}=O(N^{-b})\) almost surely for some \(b>0\).
\textup{(ii)} At each fixed \(h>0\) a constant \(C=C(d,D_0,h)\)
gives \(E_{\mathfrak a,N}\le C W_1(\mu_0^N,\rho_0)\) and
\(\mathcal D_{\mathfrak a,N}\le C N^{-1/2}\), uniformly over the
total time and deterministic step sizes.
The mean and almost-sure convergence of \(E_{\mathfrak a,N}\)
also hold for \(D_0>0\) when
\(e^{D_0^2\beta_N/2}=o(\log N)\), with
\(\mathcal D_{\mathfrak a,N}\le N^{-1/2+o(1)}\).
For \(D_0=0\) all errors are zero.
\end{theorem}

The mean-field laws associated with a Gaussian initial law remain
Gaussian, including when the initial covariance is singular.
The decrease of the square roots of the covariance eigenvalues
controls the time integral of the exponential-moment coefficient
$B$ in Lemma~\ref{lem:restricted}; see the estimate
\eqref{eq:telescoping}. This yields the following result.

\begin{theorem}[Gaussian initial laws]\label{thm:gauss}
Let \(\rho_0=\mathcal N(m,\Sigma_0)\) with \(\Sigma_0\succeq0\)
and fix \(\kappa>0\). There are \(b,c,C>0\) depending only on
\(d,\Sigma_0,\kappa\) such that, in either model, if
\[
 s_{\mathfrak a}\le\kappa,\qquad \sup_r h(r)^{-2}\le c\log N,
\]
then \(\mathcal E_{\mathfrak a,N}\le CN^{-b}\) for all sufficiently
large \(N\). For each deterministic sequence of schedules in this
range, \(E_{\mathfrak a,N}=O(N^{-b})\) almost surely.
\end{theorem}

For mutually orthogonal subspaces $E_1,\ldots,E_m$ of $\R^d$,
by an orthogonal product of probability measures on the $E_j$
we mean the law of the sum of independent random vectors
with the respective laws on these subspaces.
Theorems~\ref{thm:heavy} and \ref{thm:parallel} extend the range
$\sup_r h(r)^{-2}\le c\log N$ to certain orthogonal products and to mixtures on separated
parallel subspaces. For orthogonal products of a Gaussian law on a subspace
and a purely atomic law on an orthogonal subspace,
Theorem~\ref{thm:label}, under its stated hypotheses, bounds
the distance between particle and mean-field trajectories with the same initial position.
The following theorem uses the decrease of the covariance
eigenvalues of Gaussian laws and of the radii of uniform spherical
laws to obtain convergence estimates on longer time intervals.

\begin{theorem}[Long-time comparison]\label{thm:long}
\textup{(i)} For fixed Gaussian \(\rho_0\), there are \(c,\xi,C>0\)
depending only on \(d,\Sigma_0\) such that at constant
\(1\le\beta_N\le c\log N\) and \(T_{\mathfrak a}\le N^\xi\),
\[
 \mathcal E_{\mathfrak a,N}+\mathcal D_{\mathfrak a,N}
 \le CN^{-\xi}\sqrt{\log(e+N)}.
\]
\textup{(ii)} For an orthogonal product of finitely many fixed
probability measures, each of which is either a Dirac measure
or the uniform probability measure on a sphere of positive
radius in a Euclidean space of dimension at least two, \(\mathcal E_{\mathfrak a,N}\le CN^{-\xi}\)
uniformly over durations at constant \(1\le\beta_N\le c\log N\).
Here \(c,\xi,C>0\) depend only on the product. Both parts hold
in the discrete and continuous models. For each fixed deterministic
sequence of admissible schedules in the respective ranges, almost
surely, for all sufficiently large $N$,
\[
 E_{\mathfrak a,N}\le CN^{-\xi}\sqrt{\log(e+N)}\quad\text{in (i)},
 \qquad E_{\mathfrak a,N}\le CN^{-\xi}\quad\text{in (ii)}.
\]
\end{theorem}

\begin{theorem}[Uniform approximation of Gaussian trajectories]\label{thm:allgauss}\label{cor:allgaussD}
Let \(\rho_0=\mathcal N(m,\Sigma_0)\) with \(\operatorname{rank}\Sigma_0>0\), and let
\(h=\beta_N^{-1/2}\) be constant in time. Put
\[
 M_{\mathfrak a,N}=\sup_{r\in I_{\mathfrak a}}\max_{i\le N}
          |X_{\mathfrak a,i}^N(r)-Y_{\mathfrak a,i}(r)|.
\]
If \(1\le\beta_N\le c_{\Sigma_0}(\log N)^{1/3}\), with sufficiently
small \(c_{\Sigma_0}>0\), then
\begin{equation}\label{eq:allgauss}
 \E M_{\mathfrak a,N}\to0
\end{equation}
uniformly over durations and deterministic step sizes in both models.
For discrete step sizes \(\eta_k\ge\eta_0>0\) the same assertion
holds for \(1\le\beta_N\le c_{\Sigma_0,\eta_0}
\sqrt{\log N/\log\log N}\), with sufficiently small constant.
For every fixed deterministic parameter sequence in the respective
range the convergence also holds almost surely. More precisely,
Proposition~\ref{prop:allgauss-quantitative} gives constants $b,C>0$
such that
\[
 \E M_{\mathfrak a,N}\le C\exp\left(-\frac{b\log N}{\beta_N\ell_N}\right),
\]
where $\ell_N=1$ in the first range and
$\ell_N=\log(e+\log N)$ in the second. The same bound holds for
$M_{\mathfrak a,N}$ almost surely for all sufficiently large $N$.
In particular, for every $p>0$,
$\E M_{\mathfrak a,N}\le C_p(\log N)^{-p}$ and
$M_{\mathfrak a,N}=O((\log N)^{-p})$ almost surely.
\end{theorem}

For the classes of initial laws considered in
Section~\ref{sec:geometric}, we estimate the displacement
$\int\sup_r|X_r-X^0|\,\dd\lambda$ in both systems. We first consider
laws supported on a set of points with a positive lower bound on
the distance between distinct points.

\begin{theorem}[Uniformly separated initial positions]\label{cor:sep}
Let \((\Lambda,\lambda)\) be a probability space and suppose
\(X^0\in L^1(\lambda;\R^d)\) takes values in a set of points with pairwise distance at least \(g_0>0\).
For a solution of either \eqref{eq:disc} or \eqref{eq:cont} at constant \(h\downarrow0\) and
\(s_{\mathfrak a}\le\kappa\),
\begin{equation}\label{eq:sep-main}
 \int \sup_{r\in I_{\mathfrak a}}|X(r)-X^0|\,\dd\lambda
 \le C_{d,\kappa,g_0}e^{-c_d g_0^2/h^2}.
\end{equation}
The estimate is independent of the masses of the atoms.
The left-hand side of \eqref{eq:sep-main} also tends to zero for
variable schedules with \(h_*\to0\) and \(H_{\mathfrak a}h_*^2\to0\).
For constant \(h\downarrow0\), it tends to zero under
\(T_{\mathfrak a}\le c_{d,g_0}h^{-3}\) for sufficiently small
\(c_{d,g_0}>0\). The quantities \(h_*\) and \(H_{\mathfrak a}\)
are defined in Section~\ref{sec:time}. For i.i.d.\ initialization
\(E_{\mathfrak a,N}\to0\) in \(L^1\) and almost surely in all three
regimes.
\end{theorem}

\begin{theorem}[Atomic and singular initial laws]\label{cor:atomcompact}\label{cor:accumulating-intro}
Use constant bandwidth \(h_N\to0\) and \(s_{\mathfrak a}\le\kappa\).
\textup{(i)} If \(\rho_0\) is compactly supported and purely atomic,
or if \(d=1\), \(\rho_0\) has compact support and
\(\rho_0(\overline{\{x:\rho_0\{x\}>0\}})=1\), then \(E_{\mathfrak a,N}\to0\)
in \(L^1\) and almost surely.
\textup{(ii)} Every prescribed countable set of distinct points
admits positive weights of sum one and finite first moment
for which \(E_{\mathfrak a,N}\to0\) in $L^1$ and almost surely for every
such parameter sequence. In every dimension there are purely
atomic laws with full support and finite first moment for which the convergence holds in mean
for all such sequences. On the line there are also noncompact
laws with a singular continuous component of positive mass for which
$E_{\mathfrak a,N}\to0$ in $L^1$ and almost surely for every such
sequence. The assertions hold in both models.
\end{theorem}

Section~\ref{sec:geometric} establishes these assertions by estimating
the displacement of atoms and of labels initially in separated intervals.
Remark~\ref{rem:bridge-example} gives a law with full support on the line
with positive absolutely continuous mass, finite first moment and
infinite moments of every higher order, for which the error tends
to zero in \(L^1\) and almost surely. Example~\ref{ex:cantor}
gives a compact singular continuous example.

The preceding results establish propagation of chaos for certain
classes of initial laws by controlling the displacement from the
initial positions in both the particle and mean-field dynamics.
At sufficiently low temperatures, however, the displacement
of the particles tends to zero for every initial probability measure
with finite first moment. In this regime, propagation of chaos is
therefore equivalent to the convergence of the mean-field laws to
the initial law, uniformly over the time interval under consideration.

\begin{theorem}[Vanishing particle displacement at low temperatures]
\label{thm:extremesparse}
Let $\rho_0\in\mathcal P_1(\R^d)$ be fixed and let $\kappa>0$.
For each $N$, consider either the discrete or the continuous
particle system with constant kernel parameter
$h_N=\beta_N^{-1/2}$ and deterministic parameters satisfying
\[
 s_{\mathfrak a}=h_N^2T_{\mathfrak a}\le\kappa,
 \qquad
 \frac{\beta_N\log N}{N^2}\longrightarrow\infty.
\]
Then
\begin{equation}\label{eq:vanishing-displacement}
 A_N:=
 \max_{1\le i\le N}\sup_{r\in I_{\mathfrak a}}
 |X_{\mathfrak a,i}^N(r)-X_i^0|
 \longrightarrow0
\end{equation}
in $L^1$ and almost surely. More precisely, for some $c>0$ and
all sufficiently large $N$,
\[
 \E A_N\le C_d\frac{N}{\log N}
 \sqrt{\frac{\log(N+\beta_N)}{\beta_N}}
 +C_d N m_1(\rho_0)e^{-N^c},
\]
and almost surely, for all sufficiently large $N$,
\[
 A_N\le C_d\frac{N}{\log N}
 \sqrt{\frac{\log(N+\beta_N)}{\beta_N}}.
\]

Furthermore, setting
\[
 F_N:=\sup_{r\in I_{\mathfrak a}}
 W_1(\rho_{\mathfrak a,r},\rho_0),
\]
we have
\begin{equation}\label{eq:extreme-chaos-criterion}
 E_{\mathfrak a,N}-F_N\longrightarrow0
\end{equation}
in $L^1$ and almost surely. In particular, the following
conditions are equivalent:
\begin{enumerate}[label=\textup{(\roman*)}]
 \item $F_N\to0$;
 \item $E_{\mathfrak a,N}\to0$ in $L^1$;
 \item $E_{\mathfrak a,N}\to0$ in probability;
 \item $E_{\mathfrak a,N}\to0$ almost surely.
\end{enumerate}
\end{theorem}

The distinction between particle displacement and mean-field
displacement is essential in joint limits. Indeed, under the
hypotheses of Theorem~\ref{thm:extremesparse}, the empirical measures
converge to $\rho_0$ uniformly over the time interval, regardless
of the behavior of the mean-field laws. Consequently, if
\[
 \liminf_{N\to\infty}
 \sup_{r\in I_{\mathfrak a}}W_1(\rho_{\mathfrak a,r},\rho_0)>0,
\]
then propagation of chaos fails.

Under additional assumptions on the initial law, vanishing particle
displacement can be established at higher temperatures.
In particular, Proposition~\ref{prop:smallball} gives a sufficient
condition in terms of the exponent $\alpha>0$ in the estimate
\[
 \sup_{x\in\R^d}\rho_0(B(x,r))\le Cr^\alpha,
 \qquad 0<r\le1.
\]
These estimates, together with explicit formulas for the mean-field
dynamics, yield counterexamples to propagation of chaos.

For a real symmetric matrix $A$ with spectral decomposition
$A=U\operatorname{diag}(\lambda_1,\ldots,\lambda_d)U^\top$,
define its positive part by
\[
 A_+:=U\operatorname{diag}
 \bigl(\max\{\lambda_1,0\},\ldots,\max\{\lambda_d,0\}\bigr)U^\top.
\]
For Gaussian initial laws, Proposition~\ref{thm:cov} shows that,
as the kernel parameter tends to zero, the mean-field covariance
at rescaled time $s$ converges to $(\Sigma_0-2sI_d)_+$.
Combining this covariance limit with the estimates for particle
displacement gives the following result.

\begin{theorem}[Failure of propagation of chaos for Gaussian initial laws]\label{cor:gaussfail}\label{thm:rank-intro}
Let \(\rho_0=\mathcal N(m,\Sigma_0)\) have rank \(r>0\).
Use a constant bandwidth \(h_N=\beta_N^{-1/2}\) in each evolution.
\textup{(i)} Suppose
\[
 \liminf_N\frac{\beta_N\log N}{N^2}>0,\qquad
 0<\liminf_N s_{\mathfrak a}\le\limsup_N s_{\mathfrak a}<\infty .
\]
There exist a unit eigenvector \(u\) of \(\Sigma_0\) with positive
eigenvalue, a compactly supported Lipschitz function \(\psi:\R\to\R\),
and \(\delta>0\) such that
\(f(x)=\psi(u\cdot(x-m))\) satisfies
\begin{equation}\label{eq:projected-discrepancy}
 \liminf_N\int f\,\dd(\mu^N_{\mathfrak a,\mathrm{end}}-
                           \rho_{\mathfrak a,\mathrm{end}})
 \ge \delta \quad\text{almost surely}.
\end{equation}
In particular, almost surely
\(\liminf_N E_{\mathfrak a,N}\ge\delta/\operatorname{Lip}(f)\),
and the same lower bound holds for \(\liminf_N\mathcal E_{\mathfrak a,N}\).
More generally, suppose that the rescaled terminal times are bounded and
\[
 \liminf_N\frac{\beta_N\log N}{N^2}>\frac{3}{\pi\lambda_{\min}^+},
\]
where \(\lambda_{\min}^+\) is the smallest positive eigenvalue of
\(\Sigma_0\). Then
\(\sup_r W_1(\mu^N_{\mathfrak a,r},\mu^N_{\mathfrak a,0})\to0\)
in \(L^1\) and almost surely. Uniformly over the attained rescaled
times \(s\), the distance between the empirical and mean-field laws is
\begin{equation}\label{eq:sparse-profile}
 W_1(\rho_0,\mathcal N(m,(\Sigma_0-2sI)_+))+o_{L^1}(1).
\end{equation}
The difference also tends to zero almost surely, uniformly over the
attained times. On such bounded rescaled intervals, \(\mathcal E_{\mathfrak a,N}\to0\)
if and only if the terminal rescaled time tends to zero.

\textup{(ii)} Suppose \(s_{\mathfrak a}\to s>0\) and
\(\beta_N\ge C_* N^{2/r}(\log N)^{3-2/r}\) for sufficiently
large \(C_*\). Then
\[
 W_1(\mu^N_{\mathfrak a,\mathrm{end}},\rho_{\mathfrak a,\mathrm{end}})
 \longrightarrow W_1(\rho_0,\mathcal N(m,(\Sigma_0-2sI)_+))>0
\]
in \(L^1\) and almost surely. In particular this holds for
\(\beta_N=N^b\), \(b>2/r\). Both parts hold in either time model.
\end{theorem}

The two failure criteria use intervals containing no projected sample points
and upper bounds on small-ball probabilities, respectively.
Section~\ref{sec:geometric} also gives counterexamples for
spherical products and selected components of noncompact mixtures.

For reconstruction, the initial observations are
$O_i=U_i+\sqrt\tau G_i$, where $(U_i,G_i)$ are i.i.d.\ with law
$P\otimes\mathcal N(0,I_d)$ and $\tau>0$ is known. The observations
have law \(G_{\sqrt\tau}*P\), where \(G_{\sqrt\tau}\) is the centered Gaussian
of covariance \(\tau I_d\).
For a probability measure $\nu$ representing an estimate of the prior,
we define its Gaussian posterior mean by
\begin{equation}\label{eq:decoder}
 m_{\nu,\tau}(y)=
 \frac{\int xK_{\sqrt\tau}(x-y)\,\dd\nu(x)}
      {\int K_{\sqrt\tau}(x-y)\,\dd\nu(x)}.
\end{equation}
The observation model and the two choices of the pair \((U,Y)\)
are specified in Section~\ref{sec:bayes}: either \((U,Y)\) is a pair with the same law as \((U_1,O_1)\),
independent of the sample and any auxiliary randomness used in the
estimator, or \((U,Y)=(U_j,O_j)\) for a deterministic sample index \(j\). The excess squared risk
\(\mathcal R_N\) is defined in \eqref{eq:risk-identity}.

\begin{theorem}[Gaussian prior reconstruction]\label{thm:bayes}
Let \(P=\mathcal N(m,\Sigma_P)\) with \(\Sigma_P\succeq0\).
Initialize i.i.d.\ from \(G_{\sqrt\tau}*P\) and let
\(\nu_N=\mu^N_{\mathfrak a,\mathrm{end}}\).
Fix \(\kappa>\tau/2\), and assume
\(s_{\mathfrak a}\le\kappa\), \(s_{\mathfrak a}\to\tau/2\),
\(h_*\to0\), and \(\sup_r h(r)^{-2}\le c\log N\).
For sufficiently small \(c=c(d,\Sigma_P,\tau,\kappa)>0\),
there is $b>0$ such that, with
\[
 B_N=\begin{cases}
 h_*^2+|s_{\mathfrak a}-\tau/2|,&\Sigma_P\succ0,\\
 h_*^2\log(e/h_*)+|s_{\mathfrak a}-\tau/2|,&\Sigma_P\text{ singular},
 \end{cases}
\]
we have, for all sufficiently large $N$,
\begin{equation}\label{eq:reconstruction}
 \E W_1(\nu_N,P)\le C\begin{cases}
 N^{-b}+B_N,&\Sigma_P\succ0,\\
 N^{-b}+B_N^{1/2},&\Sigma_P\text{ singular}.
 \end{cases}
\end{equation}
Moreover, \(W_1(\nu_N,P)=O(N^{-b}+B_N)\) almost surely for
\(\Sigma_P\succ0\), and \(O(N^{-b}+B_N^{1/2})\) almost surely for
singular \(\Sigma_P\). For every \(R>0\), put
\[
 Q_{N,R}:=\sup_{|y-m|\le R}
 |m_{\nu_N,\tau}(y)-m_{P,\tau}(y)|.
\]
Then \(\E Q_{N,R}\le C_R(N^{-b}+B_N)\) and
\(Q_{N,R}=O(N^{-b}+B_N)\) almost surely, simultaneously for all
integer \(R\ge1\).
For either choice of $(U,Y)$ and every
$0<b'<b\tau/(\tau+\|\Sigma_P+\tau I_d\|)$,
\[
 \mathcal R_N\le CN^{-b'}+CB_N^2.
\]
The constants depend only on $d,\Sigma_P,\tau,\kappa$, and,
where applicable, on $R$ and the choice of $b'$.
\end{theorem}

At constant bandwidth $h=\beta_N^{-1/2}$ with
$\beta_N\to\infty$ and $\beta_N\le c\log N$ for sufficiently
small $c>0$, Theorems~\ref{thm:adaptive} and
\ref{cor:matrix-adaptive} choose a terminal time using only the
sample covariance and the known noise variance $\tau$.
For the rule in Theorem~\ref{cor:matrix-adaptive}, set
\[
 p_h=\begin{cases}
 0,&\Sigma_P=v_*I_d,\ v_*>0,\\
 h^2,&\Sigma_P\succ0,\ \Sigma_P\ne v I_d\ \text{for all }v>0,\\
 h^2\log(e/h),&0<\operatorname{rank}\Sigma_P<d,\\
 h^{P_0},&\Sigma_P=0,
 \end{cases}
 \qquad
 q_h=\begin{cases}
 h^{2P_0},&\Sigma_P=0,\\
 p_h,&\Sigma_P\ne0,
 \end{cases}
\]
where $P_0\ge2$ is fixed. Without knowledge of the rank
or isotropy of $\Sigma_P$, this rule gives, for some $b>0$,
\[
 \E W_1(\mu^N_{\rm stop},P)\le C(N^{-b}+p_h),\qquad
 \mathcal R_N\le C(N^{-b}+q_h^2).
\]
$W_1(\mu^N_{\rm stop},P)=O(N^{-b}+p_h)$ almost surely.
For the scalar rule of Theorem~\ref{thm:adaptive} the same bounds
in the isotropic and zero-covariance cases hold for any fixed
$P_0>1$. In both theorems the risk is computed with
$\nu_N=\mu^N_{\rm stop}$.
For a positive-definite prior covariance with at least two distinct
eigenvalues, or a covariance of rank strictly between zero and $d$,
the lower bounds $c p_h$ for mean Wasserstein error and $c p_h^2$
for excess risk hold for every sample-measurable common terminal
duration in $0\le h^2t_N\le C_0$, for any fixed $C_0<\infty$.
The matching upper bounds are attained on every such interval with
$C_0>\tau/2$ for sufficiently small $h$. The required bandwidth
constant may depend on $C_0$.
Proposition~\ref{prop:scalar-stop-lower} also gives the optimal orders
for $C_0\le\tau/2$.

Section~\ref{sec:preliminaries} establishes the notation and
conventions used throughout the paper. The organization of the paper is described in
Section~\ref{sec:organization}.

\section{Preliminaries and notation}
\label{sec:preliminaries}

\subsection{Notation and conventions}
\label{sec:notation}

Throughout the paper, $d\ge1$ is an integer, $|\cdot|$ denotes
the Euclidean norm on $\R^d$, and $\|\cdot\|$ denotes the
induced operator norm on matrices. We write $I_d$ for the
$d\times d$ identity matrix and $\operatorname{Id}$ for the
identity map. We write $\langle x,y\rangle=x\cdot y$
for the Euclidean inner product. For vectors
$x,y\in\R^d$, the notation $x\otimes y$ denotes
the matrix $xy^\top$. For a matrix $A$, we write
$\operatorname{tr}A$ and $\operatorname{rank}A$
for its trace (when $A$ is square) and rank,
respectively.
For real symmetric matrices $A$ and $B$,
we write $A\preceq B$ if $B-A$ is positive semidefinite and
$A\prec B$ if $B-A$ is positive definite. The positive part
of a real number $a$ is $a_+=\max\{a,0\}$; for symmetric
matrices we use the spectral definition given in
Section~\ref{sec:intro}.
For a positive semidefinite matrix $A$, we denote
by $A^{1/2}$ its unique positive semidefinite square
root.

For $x\in\R^d$ and $r>0$, let $B(x,r)$ denote the open
Euclidean ball with centre $x$ and radius $r$, and write
$B_r=B(0,r)$. We denote the closure and convex hull of a
set $A$ by $\overline A$ and $\operatorname{conv}(A)$,
respectively. Its diameter and distance from a point are
given by
\[
 \diam A=\sup_{x,y\in A}|x-y|,
 \qquad
 \dist(x,A)=\inf_{y\in A}|x-y|.
\]
For a nonempty closed convex set $A$ and $r\ge0$, we write
$\overline{B}_r=\{x:|x|\le r\}$ and use the identity
\[
 A+\overline{B}_r=\{x\in\R^d:\dist(x,A)\le r\}
\]
for its closed $r$-neighbourhood.

We denote the support of a Borel measure $\mu$ by
$\supp\mu$. An atom of $\mu$ is a point $x$ with
$\mu(\{x\})>0$. A probability measure is purely atomic if it
assigns mass one to its set of atoms. A singular continuous
measure is a nonatomic measure singular with respect to
Lebesgue measure. For a probability measure $\mu$ on $\R^d$,
we call $\mu(B(x,r))$ a small-ball probability. The spaces $\mathcal P(\R^d)$ and
$\mathcal P_q(\R^d)$, the moments $m_q(\mu)$, and the
first-moment tail $M_\mu(R)$ are as defined in
Section~\ref{sec:intro}. We omit the ambient space from
$\mathcal P_q(\R^d)$ when it is clear from the context.

If $F$ is a measurable map and $\mu$ is a measure on its
domain, then $F_\#\mu$ denotes the pushforward measure,
defined by
\[
 (F_\#\mu)(A)=\mu(F^{-1}(A))
\]
for every measurable set $A$ in the target space.
In particular, if $X$ is a random variable on a probability
space $(\Lambda,\lambda)$, then
$\operatorname{Law}(X)=X_\#\lambda$.
We write $\one_A$ for the indicator function of a
measurable set $A$. For positive measures $\mu$ and
$\nu$ on the same measurable space, we write
$\mu\le\nu$ if $\mu(A)\le\nu(A)$ for every measurable
set $A$. The restriction of $\mu$ to a measurable
set $A$ is denoted by $\mu|_A$ and is defined by
\[
 (\mu|_A)(B)=\mu(A\cap B).
\]
A positive measure of total mass at most one is
called a subprobability measure.

For a complete separable metric space $S$, we denote
the space of Borel probability measures on $S$ by
$\mathcal P(S)$. We write $\mu\otimes\nu$ for the
product measure and $\mu^{\otimes m}$ for the
$m$-fold product of $\mu$ with itself.
For probability measures $\mu,\nu$ on $\R^d$,
their convolution is
\[
 \mu*\nu=\mathcal S_\#(\mu\otimes\nu),
 \qquad
 \mathcal S(x,y)=x+y.
\]
In particular, $\mu*\nu$ is the law of the sum
of independent random vectors with laws $\mu$
and $\nu$, respectively.
For a Borel function $f$ and a finite positive measure
$\mu$ on $\R^d$, we write
\[
 (f*\mu)(x):=\int_{\R^d}f(x-y)\,\dd\mu(y)
\]
whenever the integral is well defined. In particular,
$Z_{h,\mu}=K_h*\mu$ for $\mu\in\mathcal P(\R^d)$.

For Borel probability measures $\mu$ and $\nu$ on a
complete separable metric space $(S,\mathsf d)$,
let $\Pi(\mu,\nu)$ denote the set of their couplings, that is, Borel probability measures on $S\times S$ with first marginal $\mu$ and
second marginal $\nu$. The first Wasserstein distance is
\[
 W_{1,\mathsf d}(\mu,\nu)
 :=
 \inf_{\pi\in\Pi(\mu,\nu)}
 \int_{S\times S}\mathsf d(x,y)\,\dd\pi(x,y).
\]
This distance may take the value $+\infty$ on
$\mathcal P(S)$, but is finite on the space
\[
 \mathcal P_1(S):=
 \left\{\mu\in\mathcal P(S):
 \int_S\mathsf d(x,x_0)\,\dd\mu(x)<\infty\right\},
\]
where $x_0\in S$ is arbitrary. By the triangle inequality,
this space is independent of the choice of $x_0$.
On $\R^d$ with the Euclidean metric we write $W_1$.
We also use the bounded metric
\[
 c_h(x,y):=\min\{1,|x-y|/h\},
 \qquad h>0,
\]
and its associated Wasserstein distance
\[
 W_{1,h}^{\rm cap}(\mu,\nu)
 :=
 \inf_{\pi\in\Pi(\mu,\nu)}
 \int_{\R^d\times\R^d}c_h(x,y)\,\dd\pi(x,y).
\]
We refer to $c_h$ as the truncated transportation cost.
For a coupling $\pi\in\Pi(\mu,\nu)$, its truncated
transportation cost is $\int c_h(x,y)\,\dd\pi(x,y)$.
In particular, $W_{1,h}^{\rm cap}$ is finite for arbitrary
$\mu,\nu\in\mathcal P(\R^d)$.
For background on Wasserstein distances, see \cite{Villani}.

Narrow convergence of probability measures means convergence
against every bounded continuous real-valued function.
A curve $t\mapsto\mu_t\in\mathcal P(\R^d)$ is narrowly
continuous if, for every bounded continuous function
$f:\R^d\to\R$, the map
\[
 t\longmapsto\int_{\R^d}f(x)\,\dd\mu_t(x)
\]
is continuous.
For a Lipschitz map $f$ between metric spaces,
$\operatorname{Lip}(f)$ denotes its Lipschitz seminorm.

For a random vector $X$ with finite second moment, we write
\[
 \Cov(X):=\E[(X-\E X)(X-\E X)^\top].
\]
For a real-valued random variable $Z$ with finite
second moment, we write
\[
 \operatorname{Var}(Z):=\E[(Z-\E Z)^2].
\]
We denote by $\mathcal N(m,\Sigma)$ the Gaussian
probability measure with mean $m\in\R^d$ and
covariance matrix $\Sigma\succeq0$. Equivalently,
it is the law of $m+\Sigma^{1/2}G$, where $G$ is
a standard Gaussian random vector in $\R^d$.
The Gaussian measure is called nondegenerate if
$\Sigma\succ0$ and singular if $\Sigma$ is singular.
Our definition includes both cases.

For an integer $k\ge1$, we write
\[
 S^{k-1}:=\{x\in\R^k:|x|=1\}.
\]
The uniform probability measure on $S^{k-1}$ is
the normalized surface measure for $k\ge2$ and
$\frac12(\delta_{-1}+\delta_1)$ for $k=1$.
Uniform probability measures on spheres of arbitrary
positive radius are obtained by dilation and
translation of these measures. 

For a measure $\mu\in\mathcal P_1$, its barycentre is $\int x\,\dd\mu(x)$. For a measure with finite second moment, $\Cov_\mu(Y)$ denotes the covariance of a random vector $Y$ with law $\mu$. 
The Gaussian kernel $K_h$, the normalizing function
$Z_{h,\mu}$, the probability kernel $P_{h,\mu}$, the
vector field $b_{h,\mu}$, and its associated mean
$M_{h,\mu}$ are defined in Section~\ref{sec:intro};
see \eqref{eq:kernel} and \eqref{eq:drift}.
The vector field $b_{h,\mu}$ is also referred to as the
drift of the corresponding system.

Let $\mathfrak c_d=(2\pi)^{d/2}$ and define
\[
 G_h(x):=(\mathfrak c_d h^d)^{-1}K_h(x).
\]
Thus $G_h$ is the probability density of
$\mathcal N(0,h^2I_d)$ with respect to Lebesgue measure.
When writing a convolution of probability measures,
we also use $G_h$ to denote this Gaussian measure.
We omit $h$ from the subscripts of $Z_{h,\mu}$,
$P_{h,\mu}$, $b_{h,\mu}$ and $M_{h,\mu}$ whenever the
kernel parameter is fixed and there is no ambiguity.

For fixed $y\in\R^d$, an integral of the form
\[
 \int_{\R^d}\frac{K_h(x-y)}{Z_{h,\mu}(x)}\,\dd\mu(x)
\]
is referred to as a column integral of the normalized
Gaussian kernel. The terminology refers to integration
in the first variable, in contrast to the identity
\[
 \int_{\R^d}\frac{K_h(x-y)}{Z_{h,\mu}(x)}\,\dd\mu(y)=1
 \qquad(x\in\R^d).
\]

Constants $C,c>0$ may change from one occurrence to
another. Their permitted dependence is specified by
subscripts or by the statement in which they occur.
Unless otherwise indicated, all asymptotic assertions
involving $N$ are understood as $N\to\infty$.
For nonnegative quantities $a_N$ and positive quantities
$b_N$, we write $a_N=O(b_N)$ if $a_N/b_N$ is bounded
for sufficiently large $N$, and $a_N=o(b_N)$ if
$a_N/b_N\to0$. We write $a_N\asymp b_N$ if there exist constants
$0<c\le C<\infty$ such that
\[
 cb_N\le a_N\le Cb_N
\]
for all sufficiently large $N$.
The same asymptotic notation is used for other
limiting variables, with the limit specified in
the corresponding statement.
Subscripts on $O$ and $\asymp$ indicate the
permitted dependence of the implicit constants.
For random variables, $o_{L^1}(1)$ denotes a
quantity converging to zero in $L^1$.

\subsection{Time variables and interaction parameters}
\label{sec:time}

The discrete and continuous systems are indexed by
$\mathfrak a\in\{\mathrm D,\mathrm C\}$, as in
Section~\ref{sec:intro}. A discrete choice of parameters
consists of a nonnegative integer $L$ and deterministic
numbers
\[
 h_k>0,\qquad 0<\eta_k\le1,
 \qquad 0\le k<L.
\]
A continuous choice of parameters consists of a finite
terminal time $T\ge0$ and a deterministic measurable
function $h$ that is essentially bounded above and
away from zero on $[0,T]$ when $T>0$.
We refer to either choice of parameters satisfying
these conditions as an admissible schedule.
Unless otherwise specified, the two systems being
compared use the same schedule.

The discrete index set and the continuous time interval
are
\[
 I_{\mathrm D}=\{0,\ldots,L\},
 \qquad I_{\mathrm C}=[0,T].
\]
The notation $r=\mathrm{end}$ denotes $r=L$ in discrete
time and $r=T$ in continuous time. When $h$ is used
as a function of $r$, it denotes $h_k$ at a discrete
step $r=k<L$ and $h(t)$ at a continuous time $r=t$.
The inverse temperature at the corresponding step or
time is $\beta(r)=h(r)^{-2}$.

Define the total time $T_{\mathfrak a}$, the integrated
kernel parameter $H_{\mathfrak a}$, and the rescaled
terminal time $s_{\mathfrak a}$ by
\begin{equation}\label{eq:clocks}
\begin{array}{lll}
 T_{\mathrm D}=\displaystyle\sum_{k<L}\eta_k,
 &
 H_{\mathrm D}=\displaystyle\sum_{k<L}\eta_kh_k,
 &
 s_{\mathrm D}=\displaystyle\sum_{k<L}\eta_kh_k^2,
 \\[6pt]
 T_{\mathrm C}=T,
 &
 H_{\mathrm C}=\displaystyle\int_0^T h(t)\dd t,
 &
 s_{\mathrm C}=\displaystyle\int_0^T h(t)^2\dd t.
\end{array}
\end{equation}
In particular, when the kernel parameter is constant
in time,
\[
 H_{\mathfrak a}=hT_{\mathfrak a},
 \qquad
 s_{\mathfrak a}=h^2T_{\mathfrak a}.
\]

For $r\in I_{\mathfrak a}$, let $T(r)$, $H(r)$ and
$s(r)$ denote the corresponding quantities accumulated
up to $r$. More precisely, in discrete time,
\[
 T_k:=\sum_{j<k}\eta_j,\qquad
 H_k:=\sum_{j<k}\eta_jh_j,\qquad
 s_k:=\sum_{j<k}\eta_jh_j^2,
\]
whereas in continuous time,
\[
 T(t):=t,\qquad
 H(t):=\int_0^t h(u)\dd u,\qquad
 s(t):=\int_0^t h(u)^2\dd u.
\]
Thus $T(\mathrm{end})=T_{\mathfrak a}$,
$H(\mathrm{end})=H_{\mathfrak a}$ and
$s(\mathrm{end})=s_{\mathfrak a}$.

For a nonzero total time, write
\[
 h_*=
 \begin{cases}
 \max_{0\le k<L}h_k,&\mathfrak a=\mathrm D,\\
 \operatorname*{ess\,sup}_{0\le t\le T}h(t),
     &\mathfrak a=\mathrm C,
 \end{cases}
\]
and
\[
 h_{\min}=
 \begin{cases}
 \min_{0\le k<L}h_k,&\mathfrak a=\mathrm D,\\
 \operatorname*{ess\,inf}_{0\le t\le T}h(t),
     &\mathfrak a=\mathrm C.
 \end{cases}
\]
In discrete time, all extrema involving $h(r)$
are taken over $0\le r<L$, rather than over the
entire index set $I_{\mathrm D}$.
In continuous time, inequalities involving $h(t)$
are understood to hold almost everywhere, and
extrema are understood in the essential sense.
In particular, for positive total time,
\[
 \sup_r h(r)^{-2}=h_{\min}^{-2}.
\]

If the total time is zero, both systems return their
initial data and
\[
 T_{\mathfrak a}=H_{\mathfrak a}=s_{\mathfrak a}=0.
\]
In this case we set $h_*=h_{\min}=1$ in expressions
involving these extrema. Conditions imposed at the
individual steps, or almost everywhere on the continuous
time interval, are then vacuous.

When the schedule depends on $N$, the notation
$h_{\min,N}=N^{-o(1)}$ means
\[
 \log(h_{\min,N}^{-1})=o(\log N).
\]

To treat summation in discrete time and integration in
continuous time with common notation, let
\[
 \vartheta_{\mathrm D}
 :=\sum_{k<L}\eta_k\delta_k,
 \qquad
 \vartheta_{\mathrm C}
 :=\mathcal L^1|_{[0,T]},
\]
where $\mathcal L^1$ denotes Lebesgue measure on $\R$.
Thus
\begin{equation}\label{eq:integrals}
 \int f\,\dd\vartheta_{\mathrm D}
 =\sum_{k<L}\eta_k f_k,
 \qquad
 \int f\,\dd\vartheta_{\mathrm C}
 =\int_0^T f(t)\dd t.
\end{equation}
Integrals over a subinterval of $I_{\mathfrak a}$ are
understood with respect to these measures. In particular,
for $r=k$ in discrete time, integration over $[0,r)$
means summation over $0\le j<k$.

When the choice of dynamics is clear from the context,
we omit the index $\mathfrak a$ from the trajectories,
measures and associated quantities. In discrete time,
we use the equivalent notations $X^k$, $X(k)$ and $X_k$
for the value of a trajectory at step $k$, and similarly
for the particle trajectories. We also omit the
superscript $N$ from particle trajectories and empirical
measures when there is no ambiguity. The dependence
of the schedules and mean-field laws on $N$ is generally
left implicit.

\subsection{Couplings and path spaces}
\label{sec:couplings}

Let $(\Lambda,\lambda)$ be a probability space.
A solution of the mean-field system is represented by
measurable maps
\[
 X_r:\Lambda\longrightarrow\R^d,
 \qquad r\in I_{\mathfrak a},
\]
satisfying \eqref{eq:disc} or \eqref{eq:cont} with
$\mu_r=(X_r)_\#\lambda$ in place of $\rho_r$.
We refer to an element of $\Lambda$ as a label and
to the path $r\mapsto X_r(a)$ associated with a label $a$
as a trajectory. A characteristic of the mean-field
system is a trajectory satisfying the discrete recursion
\eqref{eq:disc} or, in continuous time, an absolutely
continuous trajectory satisfying \eqref{eq:cont} almost
everywhere in time. We call the family $(X_r)_{r\in I_{\mathfrak a}}$
a characteristic solution if its trajectories satisfy
these conditions for $\lambda$-almost every $a\in\Lambda$.
The existence and uniqueness of these solutions for
$X^0\in L^1(\lambda;\R^d)$ are established in
Theorem~\ref{thm:euler}.

The empirical particle system is included in this
formulation by taking
\[
 \Lambda=\{1,\ldots,N\},
 \qquad
 \lambda=\frac1N\sum_{i=1}^N\delta_i.
\]
For a general probability space, assertions about
individual trajectories are understood to hold
$\lambda$-almost everywhere unless stated otherwise.
On a finite probability space with positive weights,
they therefore hold at every label.

Let $X_r$ and $Y_r$ be two solutions represented on
the same probability space, with laws
$\mu_r=(X_r)_\#\lambda$ and
$\rho_r=(Y_r)_\#\lambda$. Then
$(X_r,Y_r)_\#\lambda$ is a coupling of $\mu_r$ and
$\rho_r$ for every $r\in I_{\mathfrak a}$.
We use the quantities
\[
 D^0:=\int_\Lambda|X^0-Y^0|\,\dd\lambda,
 \qquad
 D^*:=\int_\Lambda
       \sup_{r\in I_{\mathfrak a}}|X_r-Y_r|\,\dd\lambda.
\]
If both initial maps belong to $L^1(\lambda;\R^d)$,
then $D^*$ is finite for every finite schedule by
Lemma~\ref{lem:column}.

The corresponding path spaces are
\[
 \mathsf X_{\mathrm D}:=(\R^d)^{L+1},
 \qquad
 \mathsf X_{\mathrm C}:=C([0,T];\R^d).
\]
In discrete time, measurability of each $X_r$ implies
measurability of the trajectory map
$a\mapsto(X_r(a))_{r\in I_{\mathrm D}}$.
In continuous time, after modifying the trajectories
on a measurable $\lambda$-null set if necessary,
the map $a\mapsto X_\cdot(a)$ is measurable with
values in $\mathsf X_{\mathrm C}$ equipped with
the uniform topology. Indeed, the Borel
$\sigma$-algebra of $\mathsf X_{\mathrm C}$ is
generated by evaluations at a countable dense
subset of $[0,T]$.

For $x,y\in\mathsf X_{\mathfrak a}$ and
$\mathbf x,\mathbf y\in\mathsf X_{\mathfrak a}^m$,
define
\begin{equation}\label{eq:path-metrics}
 \begin{gathered}
 d_\infty(x,y)
 :=\sup_{r\in I_{\mathfrak a}}|x(r)-y(r)|,\\
 d_m(\mathbf x,\mathbf y)
 :=\sum_{j=1}^m d_\infty(x_j,y_j),\\
 Q_N:=\operatorname{Law}(Y_{\mathfrak a,1}).
 \end{gathered}
\end{equation}
Here $Y_{\mathfrak a,1}$ is the mean-field trajectory
with initial value $X_1^0$ introduced in
Section~\ref{sec:intro}. The product law
$Q_N^{\otimes m}$ is the joint law of $m$ independent
mean-field trajectories.

For a measurable trajectory map
$X_\cdot:\Lambda\to\mathsf X_{\mathfrak a}$,
we call $Q_X=(X_\cdot)_\#\lambda$ its path law.
For two such trajectory maps $X_\cdot,Y_\cdot$,
let $Q_X,Q_Y$ be their respective path laws.
Evaluation at each $r\in I_{\mathfrak a}$ is
$1$-Lipschitz with respect to $d_\infty$. Moreover, the common probability space
defines a coupling of $Q_X$ and $Q_Y$ with transportation
cost $D^*$. Consequently,
\begin{equation}\label{eq:path-coupling}
 \sup_{r\in I_{\mathfrak a}}
 W_1((X_r)_\#\lambda,(Y_r)_\#\lambda)
 \le W_{1,d_\infty}(Q_X,Q_Y)\le D^*.
\end{equation}
In comparisons involving an $N$-dependent schedule,
both path laws are defined on the same path space
for each $N$.

For a measurable path map $X:\Lambda\to\mathsf X_{\mathfrak a}$,
we write $X\in L^1(\lambda;\mathsf X_{\mathfrak a})$ if
\[
 \|X\|_{L^1(\lambda;\mathsf X_{\mathfrak a})}
 :=
 \int_\Lambda\sup_{r\in I_{\mathfrak a}}
 |X_r(a)|\,\dd\lambda(a)<\infty.
\]
In particular, for two such path maps,
\[
 \|X-Y\|_{L^1(\lambda;\mathsf X_{\mathfrak a})}
 =\int_\Lambda d_\infty(X(a),Y(a))\,\dd\lambda(a).
\]

The quantities $E_{\mathfrak a,N}$,
$\mathcal E_{\mathfrak a,N}$ and
$\mathcal D_{\mathfrak a,N}$ are defined in
\eqref{eq:err} and \eqref{eq:labelerr}.
Thus $E_{\mathfrak a,N}$ is the supremum over time of the
Wasserstein distance between the empirical and mean-field laws,
and $\mathcal E_{\mathfrak a,N}$ is its expectation.
The quantity $\mathcal D_{\mathfrak a,N}$ is the expected supremum
over time of the distance between the first particle trajectory
and the mean-field trajectory with the same initial value. Since the initial observations
are i.i.d.\ and the particle dynamics are invariant under
permutations of the particle indices, the joint law of the
paired trajectories
$(X_{\mathfrak a,i}^N,Y_{\mathfrak a,i})_{i=1}^N$
is invariant under permutations of the indices. Thus these
pairs are exchangeable, and
\[
 \mathcal D_{\mathfrak a,N}
 =
 \E\frac1N\sum_{i=1}^N
 \sup_{r\in I_{\mathfrak a}}
 |X_{\mathfrak a,i}^N(r)-Y_{\mathfrak a,i}(r)|.
\]
We say that propagation of chaos holds in the
empirical-measure sense if $E_{\mathfrak a,N}\to0$
in the specified mode of convergence ($L^1$, in
probability, or almost surely). In joint limits,
both the mean-field laws and the index set
$I_{\mathfrak a}$ may depend on $N$.
Propagation of chaos on path space is expressed by
\[
 W_{1,d_m}\left(
 \operatorname{Law}((X_{\mathfrak a,i_j}^N)_{j=1}^m),
 Q_N^{\otimes m}
 \right)\longrightarrow0
\]
for every fixed $m$ and distinct particle indices
$i_1,\ldots,i_m$. In particular, the coupling above
gives
\[
 W_{1,d_m}\left(
 \operatorname{Law}((X_{\mathfrak a,i_j}^N)_{j=1}^m),
 Q_N^{\otimes m}
 \right)
 \le m\mathcal D_{\mathfrak a,N}.
\]
When comparing two solutions, we refer to the law
of the solution with which the other solution is
compared as the reference law. Its trajectories are
called reference trajectories. In the propagation-of-chaos
estimates, $\rho_{\mathfrak a,r}$ is the reference law.
Some comparison results, in particular those based on
Lemma~\ref{lem:restricted}, impose additional hypotheses
on its drift.

\subsection{Organization of the paper}
\label{sec:organization}

Section~\ref{sec:setup} establishes the integrated kernel estimates,
constructs characteristic solutions by Euler approximation and derives
empirical sampling estimates. Section~\ref{sec:joint} proves stability
and propagation of chaos using scalar comparison inequalities, with
separate estimates for compactly supported laws.
Section~\ref{sec:gaussian} treats Gaussian laws, orthogonal products
and Gaussian mixtures on parallel affine subspaces, including
estimates on growing and unrestricted time intervals.
Section~\ref{sec:geometric} uses displacement estimates to prove
propagation of chaos for certain initial laws and combines these
estimates with covariance and radius limits to obtain counterexamples.
Section~\ref{sec:bayes} establishes Gaussian reconstruction bounds,
quantifies covariance bias and treats data-dependent stopping.

\section{Kernel estimates and well-posedness}
\label{sec:setup}

The normalizing function $Z_{h,\mu}$ in \eqref{eq:kernel}
need not admit a positive lower bound on $\supp\mu$.
The estimates in this section instead control the normalized
kernel after integration with respect to $\mu$ in its first
variable. These estimates yield bounds for the drift and
its dependence on the measure, which are subsequently used
to establish well-posedness and stability of the mean-field
equations and to control their empirical approximations.

\subsection{Integrated kernel and drift estimates}
\label{sec:kernel-estimates}

For every $h>0$, $\rho\in\mathcal P(\R^d)$ and
$x\in\R^d$, the definition of $Z_{h,\rho}$ gives
\[
 \int_{\R^d}\frac{K_h(x-y)}{Z_{h,\rho}(x)}
 \,\dd\rho(y)=1.
\]
We first establish a uniform bound for the corresponding
integral in the first variable, including an exponential
weight. This estimate does not require any moment
assumption on $\rho$.

Define the normalized second moment of the displacement
with respect to $P_{h,\rho}(x,\cdot)$ by
\[
 r_{h,\rho}(x):=
 \int_{\R^d}\frac{|y-x|^2}{h^2}
 P_{h,\rho}(x,\dd y).
\]
For a solution $X_r$ of the discrete or continuous system
on a probability space $(\Lambda,\lambda)$, with
$\mu_r=(X_r)_\#\lambda$, define
\[
 \mathcal L:=
 \int_{I_{\mathfrak a}}
 |b_{h(r),\mu_r}(X_r)|\,\dd\vartheta_{\mathfrak a}(r).
\]
Thus $\mathcal L$ is the length of the piecewise affine
trajectory in discrete time and the length of the
absolutely continuous trajectory in continuous time.
In particular, in either case,
\[
 \sup_{r\in I_{\mathfrak a}}|X_r-X^0|
 \le\mathcal L.
\]
The measures $\vartheta_{\mathfrak a}$ and the quantity
$H_{\mathfrak a}$ are defined in Section~\ref{sec:time}.

\begin{lemma}[Integrated Gaussian kernel estimates]
\label{lem:column}
\textup{(i)} For every $0\le\theta<1/2$, there exists
a constant $C_{d,\theta}>0$ such that, for every $h>0$
and every $\rho\in\mathcal P(\R^d)$,
\begin{equation}\label{eq:column}
 \sup_{y\in\R^d}
 \int_{\R^d}
 \frac{K_h(x-y)}{Z_{h,\rho}(x)}
 e^{\theta|x-y|^2/h^2}\,\dd\rho(x)
 \le C_{d,\theta}.
\end{equation}
Consequently,
\begin{equation}\label{eq:speed}
 \int_{\R^d}e^{\theta|b_{h,\rho}(x)|^2/h^2}\,\dd\rho(x)
 +
 \int_{\R^d}e^{\theta r_{h,\rho}(x)}\,\dd\rho(x)
 \le 2C_{d,\theta}.
\end{equation}

\textup{(ii)} Let $X_r$ be a solution of either
\eqref{eq:disc} or \eqref{eq:cont} on $(\Lambda,\lambda)$
with an admissible finite schedule.
There exists a constant $C_d>0$ such that
\begin{equation}\label{eq:travel}
 \begin{gathered}
 \int_\Lambda
 \exp\left(\frac{\mathcal L^2}{4H_{\mathfrak a}^2}\right)
 \,\dd\lambda\le C_d,\\
 \int_E\mathcal L\,\dd\lambda
 \le C_d H_{\mathfrak a}F(\lambda(E)),
 \qquad E\subset\Lambda\ \text{measurable},
 \end{gathered}
\end{equation}
where
\[
 F(q):=q\sqrt{\log(e/q)}
 \quad(0<q\le1),\qquad F(0):=0.
\]
If $H_{\mathfrak a}=0$, we set
$\mathcal L/H_{\mathfrak a}=0$.
\end{lemma}

\begin{proof}
\textup{(i)} Let $\mathcal Q_h$ be the partition of
$\R^d$ into half-open cubes of side length $h/\sqrt d$.
Since each cube has diameter $h$, for $Q\in\mathcal Q_h$
and $x\in Q$ we have
\begin{equation}\label{eq:cubefloor}
 Z_{h,\rho}(x)
 \ge\int_Q K_h(x-y)\,\dd\rho(y)
 \ge e^{-1/2}\rho(Q).
\end{equation}
Fix $y\in\R^d$ and put $a=1/2-\theta>0$.
It follows that
\begin{align*}
 &\int_{\R^d}
 \frac{K_h(x-y)}{Z_{h,\rho}(x)}
 e^{\theta|x-y|^2/h^2}\,\dd\rho(x)\\
 &\quad\le
 e^{1/2}
 \sum_{\substack{Q\in\mathcal Q_h\\\rho(Q)>0}}
 \frac{1}{\rho(Q)}
 \int_Q e^{-a|x-y|^2/h^2}\,\dd\rho(x)\\
 &\quad\le
 e^{1/2}\sum_{Q\in\mathcal Q_h}
 e^{-a\dist(y,Q)^2/h^2}.
\end{align*}
Index the cubes by $j\in\mathbb Z^d$, with $Q_0$
the cube containing $y$. Then
\[
 \dist(y,Q_j)
 \ge\frac{h}{\sqrt d}(|j|_\infty-1)_+,
\]
where $|j|_\infty=\max_{1\le i\le d}|j_i|$.
Consequently,
\[
 \sum_{Q\in\mathcal Q_h}
 e^{-a\dist(y,Q)^2/h^2}
 \le
 \sum_{j\in\mathbb Z^d}
 \exp\left(-\frac{a}{d}(|j|_\infty-1)_+^2\right)
 <\infty.
\]
The last sum depends only on $d$ and $\theta$.
This proves \eqref{eq:column}.

For every $p\ge0$, the inequality
$u^p\le C_p e^{u^2/4}$ for $u\ge0$, together with
\eqref{eq:column} at $\theta=1/4$, gives
\begin{equation}\label{eq:polcolumn}
 \sup_{y\in\R^d}
 \int_{\R^d}
 \frac{K_h(x-y)}{Z_{h,\rho}(x)}
 \left(\frac{|x-y|}{h}\right)^p\,\dd\rho(x)
 \le C_{d,p}.
\end{equation}
Similarly, since
$u e^{u^2/8}\le C e^{u^2/4}$ for $u\ge0$,
\begin{equation}\label{eq:columnkey}
 \sup_{y\in\R^d}
 \int_{\R^d}
 \frac{|x-y|K_h(x-y)}{Z_{h,\rho}(x)}
 e^{|x-y|^2/(8h^2)}\,\dd\rho(x)
 \le C_dh.
\end{equation}

By Jensen's inequality with respect to the probability
measure $P_{h,\rho}(x,\cdot)$,
\[
 \frac{|b_{h,\rho}(x)|^2}{h^2}
 \le r_{h,\rho}(x).
\]
A second application of Jensen's inequality, followed
by Tonelli's theorem and \eqref{eq:column}, gives
\begin{align*}
 \int_{\R^d}e^{\theta r_{h,\rho}(x)}\,\dd\rho(x)
 &\le
 \int_{\R^d}\int_{\R^d}
 e^{\theta|x-y|^2/h^2}
 P_{h,\rho}(x,\dd y)\,\dd\rho(x)\\
 &=
 \int_{\R^d}
 \left[
 \int_{\R^d}
 \frac{K_h(x-y)}{Z_{h,\rho}(x)}
 e^{\theta|x-y|^2/h^2}\,\dd\rho(x)
 \right]\dd\rho(y)\\
 &\le C_{d,\theta}.
\end{align*}
This proves \eqref{eq:speed}.

\textup{(ii)} Suppose first that $H_{\mathfrak a}>0$.
Since
\[
 H_{\mathfrak a}
 =\int_{I_{\mathfrak a}}h(r)\,
 \dd\vartheta_{\mathfrak a}(r),
\]
the measure
\[
 \dd\omega(r):=
 \frac{h(r)}{H_{\mathfrak a}}\,
 \dd\vartheta_{\mathfrak a}(r)
\]
is a probability measure on $I_{\mathfrak a}$.
We may therefore write
\[
 \frac{\mathcal L}{H_{\mathfrak a}}
 =
 \int_{I_{\mathfrak a}}
 \frac{|b_{h(r),\mu_r}(X_r)|}{h(r)}\,\dd\omega(r).
\]
By Jensen's inequality, Tonelli's theorem and
\eqref{eq:speed} with $\theta=1/4$,
\begin{align*}
 \int_\Lambda
 \exp\left(\frac{\mathcal L^2}{4H_{\mathfrak a}^2}\right)
 \,\dd\lambda
 &\le
 \int_{I_{\mathfrak a}}\int_\Lambda
 \exp\left(
 \frac{|b_{h(r),\mu_r}(X_r)|^2}{4h(r)^2}
 \right)\dd\lambda\,\dd\omega(r)\\
 &=
 \int_{I_{\mathfrak a}}\int_{\R^d}
 \exp\left(
 \frac{|b_{h(r),\mu_r}(x)|^2}{4h(r)^2}
 \right)\dd\mu_r(x)\,\dd\omega(r)\\
 &\le C_d.
\end{align*}

We also record the following consequence of exponential
integrability. Let $f:\Lambda\to\R$ be measurable,
let $0\le w\le1$, and suppose that
\[
 q:=\int_\Lambda w\,\dd\lambda>0,\qquad
 \int_\Lambda e^{cf^2}\,\dd\lambda\le C
\]
for some $c>0$. Applying Jensen's inequality with
respect to the probability measure $w\lambda/q$ yields
\[
 \exp\left(
 c\left(\frac1q\int_\Lambda w|f|\,\dd\lambda\right)^2
 \right)
 \le
 \frac1q\int_\Lambda we^{cf^2}\,\dd\lambda
 \le\frac Cq.
\]
Taking logarithms gives
\begin{equation}\label{eq:weightedexp}
 \int_\Lambda w|f|\,\dd\lambda
 \le q\sqrt{\frac1c\log\left(\frac Cq\right)}.
\end{equation}
If $q=0$, the integral on the left is zero.

Applying \eqref{eq:weightedexp} with
$w=\one_E$, $f=\mathcal L/H_{\mathfrak a}$ and
$c=1/4$ gives the second inequality in
\eqref{eq:travel}, since
\[
 \log(C_d/q)\le C_d'\log(e/q),
 \qquad 0<q\le1.
\]
When $H_{\mathfrak a}=0$, we have $\mathcal L=0$,
so both assertions follow immediately.
\end{proof}

We record two consequences of Lemma~\ref{lem:column}
that will be used throughout the paper.

First, for every $1\le p<\infty$, the exponential
integrability estimates \eqref{eq:speed} and
\eqref{eq:travel} imply
\begin{equation}\label{eq:drift-path-moments}
 \|b_{h,\rho}\|_{L^p(\rho)}\le C_{d,p}h,
 \qquad
 \|\mathcal L\|_{L^p(\lambda)}
 \le C_{d,p}H_{\mathfrak a}.
\end{equation}
In particular,
\begin{equation}\label{eq:displacement-moments}
 \left\|
 \sup_{r\in I_{\mathfrak a}}|X_r-X^0|
 \right\|_{L^p(\lambda)}
 \le C_{d,p}H_{\mathfrak a}.
\end{equation}
These estimates require no $p$-th moment assumption
on the initial law.

Second, the function $F$ defined in
Lemma~\ref{lem:column} is increasing and concave on
$[0,1]$. Indeed, for $\ell=\log(e/q)$ and $0<q<1$,
\[
 F'(q)=\sqrt\ell-\frac1{2\sqrt\ell}>0,
 \qquad
 F''(q)=-\frac1q
 \left(
 \frac1{2\sqrt\ell}+\frac1{4\ell^{3/2}}
 \right)<0.
\]
Moreover, for every $a,b\in[0,1]$,
\begin{equation}\label{eq:F-subadditivity}
 F(\min\{1,a+b\})\le F(a)+F(b).
\end{equation}
If $0<a+b\le1$, concavity and $F(0)=0$ give
\[
 F(a)\ge\frac{a}{a+b}F(a+b),
 \qquad
 F(b)\ge\frac{b}{a+b}F(a+b).
\]
Adding these inequalities proves
\eqref{eq:F-subadditivity} in this case.
If $a+b>1$, the same conclusion follows from
$F(q)\ge q$ on $[0,1]$ and $F(1)=1$.
The case $a=b=0$ is immediate.
For every $h>0$ and $\rho\in\mathcal P(\R^d)$,
the maps $b_{h,\rho}$ and $M_{h,\rho}$ are smooth.
Indeed, all derivatives with respect to $x$ of the
numerator and denominator defining $b_{h,\rho}$ in
\eqref{eq:drift} are obtained by integrating functions
of the form $P(x-y)K_h(x-y)$, where $P$ is a polynomial.
Such functions are bounded, so differentiation under
the integral sign is justified by dominated convergence.
Since $Z_{h,\rho}>0$ and
$M_{h,\rho}=\operatorname{Id}+b_{h,\rho}$, the assertion follows.

Moreover, the Gaussian weight ensures that
$P_{h,\rho}(x,\cdot)$ has finite moments of every order
for each $x\in\R^d$. Differentiating the quotient defining
$M_{h,\rho}$ gives
\begin{align*}
 \partial_{x_j}M_{h,\rho,i}(x)
 &=
 h^{-2}\int_{\R^d}
 (y_i-M_{h,\rho,i}(x))(y_j-x_j)
 P_{h,\rho}(x,\dd y)\\
 &=
 h^{-2}\int_{\R^d}
 (y_i-M_{h,\rho,i}(x))
 (y_j-M_{h,\rho,j}(x))
 P_{h,\rho}(x,\dd y),
\end{align*}
where the second equality follows from
\[
 \int_{\R^d}(y_i-M_{h,\rho,i}(x))
 P_{h,\rho}(x,\dd y)=0.
\]
Thus
\begin{equation}\label{eq:posterior-jacobian}
 D_xM_{h,\rho}(x)
 =h^{-2}\Cov_{P_{h,\rho}(x,\cdot)}(Y),
\end{equation}
where $Y$ has law $P_{h,\rho}(x,\cdot)$.
This is the multivariate Hatsell--Nolte identity
\cite[Proposition~1, (17)]{DytsoPoorShamai}.

For $0\le\eta\le1$, the discrete update map is
\[
 \operatorname{Id}+\eta b_{h,\rho}
 =(1-\eta)\operatorname{Id}+\eta M_{h,\rho}.
\]
By \eqref{eq:posterior-jacobian}, its derivative satisfies
\[
 D_x(\operatorname{Id}+\eta b_{h,\rho})(x)
 =(1-\eta)I_d+
 \eta h^{-2}\Cov_{P_{h,\rho}(x,\cdot)}(Y)
 \succeq0.
\]
In particular, when $d=1$, the update map is nondecreasing.

If $\rho\in\mathcal P_1$, then
$(\operatorname{Id}+\eta b_{h,\rho})_\#\rho
\in\mathcal P_1$, since \eqref{eq:drift-path-moments} gives
\[
 \int_{\R^d}|x+\eta b_{h,\rho}(x)|\,\dd\rho(x)
 \le m_1(\rho)+C_d\eta h.
\]
Furthermore, if $C\subset\R^d$ is closed and convex
and $\rho(C)=1$, then $M_{h,\rho}(x)\in C$ for every
$x\in\R^d$, because it is the barycentre of a probability
measure supported in $C$. Consequently,
\[
 ((\operatorname{Id}+\eta b_{h,\rho})_\#\rho)(C)=1.
\]
The corresponding invariance property in continuous time
is established in the proof of Theorem~\ref{thm:euler};
see also \cite[Proposition~E.3]{base} for invariant balls.

There exists a constant $C_d>0$ such that, for every
$\rho\in\mathcal P(\R^d)$, $h,\tilde h>0$ and
$\eta,\tilde\eta\in[0,1]$,
\begin{equation}\label{eq:param}
 \begin{split}
 \|b_{h,\rho}-b_{\tilde h,\rho}\|_{L^1(\rho)}
 &\le C_d|h-\tilde h|,\\
 \|\eta b_{h,\rho}-\tilde\eta b_{\tilde h,\rho}\|_{L^1(\rho)}
 &\le C_d\bigl(
 |\eta-\tilde\eta|\tilde h+\eta|h-\tilde h|
 \bigr).
 \end{split}
\end{equation}
To prove these estimates, fix $x\in\R^d$ and write
$P=P_{h,\rho}(x,\cdot)$ and $u(y)=|y-x|/h$.
Differentiating with respect to $h$ gives
\[
 h\partial_h b_{h,\rho}(x)
 =
 \int_{\R^d}(y-x-b_{h,\rho}(x))u(y)^2\,\dd P(y).
\]
Differentiation under the integral sign is justified
on every compact subinterval of $(0,\infty)$.
Since
\[
 \frac{|b_{h,\rho}(x)|}{h}\le\int u\,\dd P,
\]
H\"older's inequality yields
\begin{align*}
 |\partial_h b_{h,\rho}(x)|
 &\le
 \int u^3\,\dd P+
 \left(\int u\,\dd P\right)
 \left(\int u^2\,\dd P\right)\\
 &\le 2\int u^3\,\dd P.
\end{align*}
By Tonelli's theorem and \eqref{eq:polcolumn} with $p=3$,
\[
 \int_{\R^d}|\partial_h b_{h,\rho}(x)|\,\dd\rho(x)
 \le C_d.
\]
Integrating with respect to the bandwidth therefore gives
the first inequality in \eqref{eq:param}.
The second follows from
\begin{align*}
 &\|\eta b_{h,\rho}-\tilde\eta b_{\tilde h,\rho}\|_{L^1(\rho)}\\
 &\qquad\le
 \eta\|b_{h,\rho}-b_{\tilde h,\rho}\|_{L^1(\rho)}
 +|\eta-\tilde\eta|
   \|b_{\tilde h,\rho}\|_{L^1(\rho)}
\end{align*}
and \eqref{eq:drift-path-moments}.

\begin{lemma}[Integrated logarithmic drift estimate]
\label{lem:capped}
There exists a constant $C_d>0$ with the following
property. Let $(\Lambda,\lambda)$ be a probability
space, let $X,Y:\Lambda\to\R^d$ be measurable maps,
and let $h>0$. Put
\[
 \mu=X_\#\lambda,\qquad
 \rho=Y_\#\lambda,\qquad
 u_h=\int_\Lambda c_h(X,Y)\,\dd\lambda,
\]
where $c_h$ is the truncated transportation cost
defined in Section~\ref{sec:notation}.
Then
\begin{equation}\label{eq:capped}
 \int_\Lambda
 |b_{h,\mu}(X)-b_{h,\rho}(Y)|\,\dd\lambda
 \le C_dh\,\Omega(u_h),
\end{equation}
where
\[
 \Omega(u):=u\log(e/u)\quad(0<u\le1),
 \qquad \Omega(0):=0.
\]
If, in addition, $X=Y$ almost everywhere on $E^c$
for a measurable set $E\subset\Lambda$ of mass
$q=\lambda(E)$, then
\begin{equation}\label{eq:drift-small-mass}
 \int_\Lambda
 |b_{h,\mu}(X)-b_{h,\rho}(Y)|\,\dd\lambda
 \le C_dh F(q),
\end{equation}
where $F$ is defined in Lemma~\ref{lem:column}.
\end{lemma}
\begin{proof}
First assume $|Y-X|\le h$ everywhere (up to a null set). Write $\Delta=Y-X$, $X_t=X+t\Delta$, $\rho_t=(X_t)\push\lambda$. For $(a,c)\in\Lambda\times\Lambda$, let $r=X_t(c)-X_t(a)$, $d_{ac}=\Delta(c)-\Delta(a)$, $b=b_{h,\rho_t}(X_t(a))$. Let $P_a(\dd c)=K_h(r)\lambda(\dd c)/Z_{h,\rho_t}(X_t(a))$. Differentiating the numerator and denominator gives
\begin{equation}\label{eq:driftvariation}
 \frac{\dd b}{\dd t}=\int d_{ac}P_a(\dd c)
  -h^{-2}\int (r-b)(r\cdot d_{ac})P_a(\dd c).
\end{equation}
Differentiation at each fixed label $a$ is justified since $|d_{ac}|\le2h$, the differentiated kernels are bounded, and the positive denominator is continuous in $t$ on $[0,1]$.
Put $R(a)=\int |r|^2/h^2\,P_a(\dd c)$ and
$W(a,c)=K_h(r)/Z_{h,\rho_t}(X_t(a))$. Since
$|b|/h\le\sqrt{R(a)}$, the coefficient of $|d_{ac}|$
in the integrand of \eqref{eq:driftvariation} is bounded by
$C(1+|r|^2/h^2+R(a))$. Splitting $|d_{ac}|\le
|\Delta(a)|+|\Delta(c)|$, integrating and applying
\eqref{eq:polcolumn} give
\[
 \int |\partial_t b|\,\dd\lambda
 \le C_d\int(1+R+J)|\Delta|\,\dd\lambda,\qquad
 J(c)=\int W(a,c)R(a)\dd\lambda(a).
\]
By \eqref{eq:column} with $\theta=0$, we can choose
a dimensional constant $C_0\ge1$ such that
\[
 \int_\Lambda W(a,c)\,\dd\lambda(a)\le C_0
 \qquad(c\in\Lambda).
\]
For each fixed $c$, the measure
$C_0^{-1}W(a,c)\lambda(\dd a)$ has total mass at most one.
Completing it to a probability measure by assigning
the remaining mass to the value zero, Jensen's inequality gives
\[
 e^{\theta J(c)/C_0}
 \le 1+\frac1{C_0}
 \int_\Lambda W(a,c)(e^{\theta R(a)}-1)\,\dd\lambda(a).
\]
Integrating with respect to $c$ and using Tonelli's theorem
and the identity $\int_\Lambda W(a,c)\,\dd\lambda(c)=1$,
we obtain
\[
 \int_\Lambda e^{\theta J/C_0}\,\dd\lambda
 \le 1+\frac1{C_0}
 \int_\Lambda(e^{\theta R}-1)\,\dd\lambda
 \le C_d
\]
for $\theta=1/4$, by \eqref{eq:speed}. Thus $S=1+R+J$ has $\int e^{c_d S}\dd\lambda\le C_d$ by
\eqref{eq:speed} and Cauchy--Schwarz. With
$w=|\Delta|/h$ and $u=\int w\dd\lambda$, Jensen for $w\lambda/u$
gives $\int wS\dd\lambda\le c_d^{-1}u\log(C_d/u)$ if $u>0$.
The bound is uniform in $t$ and is zero at $u=0$.
Integrating in $t$ proves the estimate for $|X-Y|\le h$.

Next, suppose that $X=Y$ almost everywhere on $E^c$,
where $E\subset\Lambda$ is measurable and $\lambda(E)=q$.
Define the subprobability measures
\[
 \alpha=X_\#(\lambda|_{E^c})
       =Y_\#(\lambda|_{E^c}),\qquad
 \xi=X_\#(\lambda|_E),\qquad
 \zeta=Y_\#(\lambda|_E).
\]
Then $\mu=\alpha+\xi$, $\rho=\alpha+\zeta$, and
\[
 \alpha(\R^d)=1-q,\qquad
 \xi(\R^d)=\zeta(\R^d)=q.
\]
For $0<t<1$, put
\[
 \rho_t=\alpha+(1-t)\xi+t\zeta,\qquad
 m_t=\min\{t,1-t\},\qquad
 V_t=\frac{K_h*(\xi+\zeta)}{Z_{h,\rho_t}}.
\]
At each fixed $x\in\R^d$, differentiation gives
\begin{align*}
 \partial_t b_{h,\rho_t}(x)&=\frac{\int (y-x-b_{h,\rho_t}(x))K_h(x-y)\dd(\zeta-\xi)(y)}{Z_{h,\rho_t}(x)},\\
 \int |\partial_t b_{h,\rho_t}|\dd\alpha&\le C_d h q+\int |b_{h,\rho_t}|V_t\dd\rho_t.
\end{align*}
The first term uses $\alpha\le\rho_t$ and
\eqref{eq:polcolumn}. For $q>0$ set $w_t=m_t V_t$. Then
$0\le w_t\le1$ and $\int w_t\dd\rho_t\le
\min(1,2C_dqm_t)$. The function $F$ in \eqref{eq:travel} is
increasing on $[0,1]$, and \eqref{eq:weightedexp} yields
\[
 \int |b_{h,\rho_t}|V_t\dd\rho_t
 \le \frac{C_dh}{m_t}F(\min(1,2C_dqm_t))
 \le C_d h q\sqrt{\log(e/(qm_t))}.
\]
The last square root is integrable in $t$, with integral at most
$C\sqrt{\log(e/q)}$ by splitting the logarithm into
$\log(e/q)$ and $\log(1/m_t)$. The quotient is continuous at
$t=0,1$ for each fixed $x$. Integrating its derivative on
$[\varepsilon,1-\varepsilon]$ and applying Fatou's lemma with respect to $\alpha$
gives $\int |b_{h,\mu}(x)-b_{h,\rho}(x)|\,\dd\alpha(x)\le C_dhF(q)$.
On $E$, \eqref{eq:speed} and \eqref{eq:weightedexp} bound the
sum of the two drift norms by $C_dhF(q)$ after integration.
The case $q=0$ is immediate.

For general $X,Y$, set
\[
 E=\{a\in\Lambda:|X(a)-Y(a)|>h\},
 \qquad
 X'=Y\one_{E^c}+X\one_E,
 \qquad
 \mu'=(X')_\#\lambda.
\]
Then $|X-X'|\le h$ and
\[
 \int_\Lambda c_h(X,X')\,\dd\lambda
 =\int_{E^c}\frac{|X-Y|}{h}\,\dd\lambda
 \le u_h.
\]
Moreover, $X'=Y$ on $E^c$ and $\lambda(E)\le u_h$.
Applying the first part of the proof to $X,X'$
and the second part to $X',Y$, we obtain
\begin{align*}
 &\int_\Lambda|b_{h,\mu}(X)-b_{h,\rho}(Y)|\,\dd\lambda\\
 &\qquad\le
 \int_\Lambda|b_{h,\mu}(X)-b_{h,\mu'}(X')|\,\dd\lambda\\
 &\qquad\quad+
 \int_\Lambda|b_{h,\mu'}(X')-b_{h,\rho}(Y)|\,\dd\lambda\\
 &\qquad\le C_dh\bigl(\Omega(u_h)+F(u_h)\bigr)\\
 &\qquad\le C_dh\,\Omega(u_h).
\end{align*}
Here we used the monotonicity of $\Omega$ and $F$ on
$[0,1]$, and the inequality $F\le\Omega$ on this interval.
\end{proof}

\begin{lemma}[Drift comparison relative to a reference measure]
\label{lem:restricted}
Let $(\Lambda,\lambda)$ be a probability space,
let $P,Q:\Lambda\to\R^d$ be measurable maps, and
let $h>0$. Put $\mu=P_\#\lambda$ and $\nu=Q_\#\lambda$.
Suppose that $G\subset\Lambda$ is measurable,
$P=Q$ almost everywhere on $G^c$, and
\[
 D:=\int_G|P-Q|\,\dd\lambda<\infty.
\]
Assume that there exist constants $l,B\ge0$ satisfying
the following conditions:
\begin{enumerate}[label=\textup{(\roman*)}]
 \item For $\lambda$-almost every $a\in G$ and every
 $x\in\R^d$,
 \[
  |b_{h,\nu}(x)-b_{h,\nu}(Q(a))|
  \le l|x-Q(a)|.
 \]
 \item If $B>0$, then
 \[
  \int_G\exp\left(
  \frac{|b_{h,\nu}(Q)|^2}{B^2}
  \right)\,\dd\lambda\le2.
 \]
 If $B=0$, assume that $b_{h,\nu}(Q)=0$
 almost everywhere on $G$.
\end{enumerate}
Then
\begin{equation}\label{eq:center}
 \int_\Lambda|b_{h,\mu}(P)-b_{h,\nu}(Q)|\,\dd\lambda
 \le C_dD\left(
 1+l+\frac{B}{h}\sqrt{\log(e+h/D)}
 \right),
\end{equation}
where $C_d>0$ depends only on $d$.
The right-hand side is defined to be zero when $D=0$.
\end{lemma}
\begin{proof}
For $a,c\in\Lambda$, write $x=P(a)$, $z=Q(c)$,
$z'=P(c)$, and $d_c=|z'-z|$. For
$f_x(y)=(y-x-b_{h,\nu}(x))K_h(x-y)$,
\[
 \int f_x(y)\,d\nu(y)
 =Z_{h,\nu}(x)b_{h,\nu}(x)
  -b_{h,\nu}(x)Z_{h,\nu}(x)=0.
\]
Since $P=Q$ on $G^c$,
\begin{equation}\label{eq:centidentity}
 b_{h,\mu}(x)-b_{h,\nu}(x)=\frac{1}{Z_{h,\mu}(x)}\int_G (f_x(z')-f_x(z))\dd\lambda(c).
\end{equation}
For $c\in G$, let $b_z=|b_{h,\nu}(z)|$. If $d_c\le h$, then for $y=z+t(z'-z)$ the hypothesis $|b_{h,\nu}(x)-b_{h,\nu}(z)|\le l|x-z|$ and $|y-z|\le h$ give $|b_{h,\nu}(x)|\le b_z+l(|x-y|+h)$. The kernel derivative consequently satisfies
\begin{align*}
 \|D_y f_x(y)\|
 &\le K_h(x-y)\left(1+\frac{(|x-y|+|b_{h,\nu}(x)|)|x-y|}{h^2}\right)\\
 &\le C K_h(x-y)\left[(1+l)(1+|x-y|^2/h^2)+\frac{b_z}{h}\frac{|x-y|}{h}\right].
\end{align*}
Integrate along the segment and apply \eqref{eq:polcolumn} with measure in the first variable $\mu$ at each segment point. It follows that
\begin{equation}\label{eq:centnear}
 \int\frac{|f_x(z')-f_x(z)|}{Z_{h,\mu}(x)}\dd\mu(x)\le C_d d_c(1+l+b_z/h).
\end{equation}
If $d_c>h$, use $|b_{h,\nu}(x)|\le b_z+l(|x-y|+d_c)$ at each endpoint $y=z,z'$. Then \eqref{eq:polcolumn} with $p=0,1$ yields
\begin{align*}
 \int\frac{|f_x(z')|+|f_x(z)|}{Z_{h,\mu}(x)}\dd\mu(x)
 &\le C_d((1+l)h+l d_c+b_z)\\
 &\le C_d((1+l)d_c+b_z).
\end{align*}
Together with \eqref{eq:centidentity} and the estimate for the change in the first variable $\int |b_{h,\nu}(P)-b_{h,\nu}(Q)|\dd\lambda\le lD$, this proves
\begin{equation}\label{eq:centweight}
 \int |b_{h,\mu}(P)-b_{h,\nu}(Q)|\dd\lambda
 \le C_d(1+l)D+C_d\int_G b_z\min(1,d_c/h)\dd\lambda(c).
\end{equation}
If $D=0$, then $P=Q$ almost everywhere and the assertion
is immediate. Suppose therefore that $D>0$ and put
\[
 w(c)=\one_G(c)c_h(P(c),Q(c)),\qquad
 q=\int_\Lambda w\,\dd\lambda
 \le\min\{1,D/h\}.
\]
If $B>0$, define $f(c)=|b_{h,\nu}(Q(c))|\one_G(c)$.
By condition \textup{(ii)},
\[
 \int_\Lambda e^{f^2/B^2}\,\dd\lambda
 =\lambda(G^c)+
 \int_G e^{|b_{h,\nu}(Q)|^2/B^2}\,\dd\lambda
 \le3.
\]
Consequently, \eqref{eq:weightedexp} and the monotonicity
of $F$ give
\begin{align*}
 \int_G b_z\min\{1,d_c/h\}\,\dd\lambda(c)
 &\le CB F(q)\\
 &\le CB F(\min\{1,D/h\})\\
 &\le C\frac{BD}{h}\sqrt{\log(e+h/D)}.
\end{align*}
The last inequality follows directly from the definition
of $F$, considering $D/h\le1$ and $D/h>1$ separately.
If $B=0$, the integral is zero by condition \textup{(ii)}.
Substitution into \eqref{eq:centweight} proves
\eqref{eq:center}.
\end{proof}

\subsection{Well-posedness}
\label{sec:wellposedness}

We establish existence and uniqueness of the continuous
mean-field dynamics for initial laws with finite first
moment by constructing the characteristic solution as
a limit of discrete Euler approximations.

\begin{theorem}[Well-posedness and Euler approximation]
\label{thm:euler}
Let $(\Lambda,\lambda)$ be a probability space,
let $X^0\in L^1(\lambda;\R^d)$, and put
$\rho_0=(X^0)_\#\lambda$.

\textup{(i)} For every admissible continuous schedule
on $[0,T]$, there exists a unique characteristic solution
$X\in L^1(\lambda;C([0,T];\R^d))$ of \eqref{eq:cont}
with initial map $X^0$. Its law $\mu_t=X(t)_\#\lambda$
is the unique narrowly continuous curve of probability
measures satisfying
\begin{equation}\label{eq:pde}
 \partial_t\mu_t+
 \nabla\cdot(\mu_t b_{h(t),\mu_t})=0,
 \qquad \mu_0=\rho_0,
\end{equation}
in the sense of distributions. Moreover,
$\mu_t\in\mathcal P_1(\R^d)$ for every $t\in[0,T]$, and
\[
 W_1(\mu_s,\mu_t)
 \le C_d\int_s^t h(r)\,\dd r,
 \qquad 0\le s\le t\le T.
\]
If $h$ is admissible on every finite time interval,
these solutions define a unique global solution.

\textup{(ii)} For every admissible discrete schedule,
\eqref{eq:disc} defines a unique solution with
$X^k\in L^1(\lambda;\R^d)$ for every $0\le k\le L$.
In either the discrete or the continuous system,
if $C\subset\R^d$ is closed and convex and
$\mu_{r_0}(C)=1$ at some $r_0\in I_{\mathfrak a}$,
then $\mu_r(C)=1$ for every $r\ge r_0$ in
$I_{\mathfrak a}$.

\textup{(iii)} Fix $T>0$ and suppose that
\[
 0<\underline h\le h(t)\le\overline h<\infty
 \qquad\text{for almost every }t\in[0,T].
\]
Let
\[
 \pi_n=\{0=t_{n,0}<\cdots<t_{n,L_n}=T\}
\]
be partitions of $[0,T]$ with mesh $|\pi_n|\to0$,
and let $h_n$ be constant on each interval
$[t_{n,k},t_{n,k+1})$, with the same lower and
upper bounds as $h$. Assume that
\[
 \|\log h_n-\log h\|_{L^1(0,T)}\to0.
\]
For all sufficiently large $n$, let $X_n$ be the
piecewise affine interpolation of the discrete solution with initial map $X^0$, step sizes $\eta_{n,k}=t_{n,k+1}-t_{n,k}$, and
bandwidths $h_{n,k}$ given by the values of $h_n$
on these intervals. Then
\[
 \|X_n-X\|_{L^1(\lambda;C([0,T];\R^d))}
 \longrightarrow0,
\]
where $X$ is the continuous characteristic solution
in \textup{(i)}.
\end{theorem}

For $T>0$, a narrowly continuous curve
$\mu:[0,T]\to\mathcal P(\R^d)$ is a distributional
solution of \eqref{eq:pde} with initial law $\rho_0$
if, for every $\varphi\in C_c^1([0,T)\times\R^d)$,
\[
 \int_0^T\int_{\R^d}
 \left(
 \partial_t\varphi(t,x)+
 \nabla_x\varphi(t,x)\cdot b_{h(t),\mu_t}(x)
 \right)\dd\mu_t(x)\,\dd t
 +\int_{\R^d}\varphi(0,x)\,\dd\rho_0(x)=0.
\]
The integrability of the drift follows from
\eqref{eq:drift-path-moments} with $p=1$.

\begin{proof}
We first note that the discrete recursion is well defined
for every admissible schedule. Indeed,
$x\mapsto b_{h,\rho}(x)$ is Borel measurable, and
\eqref{eq:drift-path-moments} gives
\[
 \int_\Lambda|X^{k+1}|\,\dd\lambda
 \le\int_\Lambda|X^k|\,\dd\lambda+C_d\eta_kh_k.
\]
Thus iteration defines the discrete solution uniquely,
and
\[
 m_1(\mu_k)\le m_1(\rho_0)+C_dH_k.
\]
Preservation of closed convex sets follows from the
representation of the update as a convex combination
established in Section~\ref{sec:kernel-estimates}.

The continuous assertions for $T=0$ are immediate
from the initial condition. We henceforth assume $T>0$
and fix bounds $0<\underline h\le h(t)\le\overline h<\infty$
holding almost everywhere on $[0,T]$.
Write $g=\overline h$.
Let $\pi_n$ and $h_n$ satisfy
the assumptions of \textup{(iii)}, and put
\[
 \delta_n:=|\pi_n|
 =\max_{0\le k<L_n}(t_{n,k+1}-t_{n,k}).
\]
Since $\delta_n\to0$, we may assume that $\delta_n\le1$.
Define $X_{n,0}=X^0$ and, for $0\le k<L_n$,
\[
 \begin{aligned}
 \mu_{n,k}&=(X_{n,k})_\#\lambda,\\
 X_{n,k+1}&=X_{n,k}+
 (t_{n,k+1}-t_{n,k})
 b_{h_{n,k},\mu_{n,k}}(X_{n,k}).
 \end{aligned}
\]
For $t\in[t_{n,k},t_{n,k+1})$, define
\[
 \begin{aligned}
 \bar X_n(t)&=X_{n,k},\\
 X_n(t)&=X_{n,k}+
 (t-t_{n,k})b_{h_{n,k},\mu_{n,k}}(X_{n,k}).
 \end{aligned}
\]
At $t=T$, set $\bar X_n(T)=X_n(T)=X_{n,L_n}$.
Writing
\[
 \bar\mu_n(t)=(\bar X_n(t))_\#\lambda,
 \qquad
 F_n(t)=b_{h_n(t),\bar\mu_n(t)}(\bar X_n(t)),
\]
we obtain
\[
 X_n(t)=X^0+\int_0^t F_n(r)\,\dd r.
\]
Moreover, by \eqref{eq:drift-path-moments},
\begin{align*}
 \|F_n(t)\|_{L^1(\lambda)}
 &\le C_dg
 \qquad\text{for almost every }t\in[0,T],\\
 \sup_{0\le t\le T}
 \|X_n(t)-\bar X_n(t)\|_{L^1(\lambda)}
 &\le C_dg\delta_n.
\end{align*}
In particular, $X_n\in L^1(\lambda;C([0,T];\R^d))$. For $0<h\le g$ and $v\in[0,1]$, we have
\begin{equation}\label{eq:scalemod}
 h\Omega(\min\{1,gv/h\})\le g\Omega(v).
\end{equation}
Indeed, the assertion is immediate for $v=0$.
If $0<gv\le h$, then
\[
 h\Omega(gv/h)
 =gv\log(eh/(gv))
 \le gv\log(e/v)=g\Omega(v).
\]
If $gv>h$, then $h\Omega(1)=h<gv\le g\Omega(v)$.

For $n,m\ge1$, put
\[
 u(t):=\int_\Lambda c_g(X_n(t),X_m(t))\,\dd\lambda,
 \qquad
 \delta:=C_d(\delta_n+\delta_m).
\]
By the triangle inequality for $c_g$ and the estimates
for $X_n-\bar X_n$ and $X_m-\bar X_m$, we have
\[
 \int_\Lambda c_g(\bar X_n(t),\bar X_m(t))\,\dd\lambda
 \le\min\{1,u(t)+\delta\}.
\]
We have
\[
 \begin{split}
 F_n-F_m={}&b_{h_n,\bar\mu_n}(\bar X_n)
                  -b_{h_n,\bar\mu_m}(\bar X_m)\\
 &+b_{h_n,\bar\mu_m}(\bar X_m)
                  -b_{h_m,\bar\mu_m}(\bar X_m).
 \end{split}
\]
Equations~\eqref{eq:capped}, \eqref{eq:scalemod}, and \eqref{eq:param}
give
\begin{align}
 g^{-1}\|F_n-F_m\|_{L^1(\lambda)}
 &\le C_d\Omega(\min(1,u+\delta))+a_{nm}(t),
       \label{eq:eulerdiff}\\
 a_{nm}(t)&=C_d|\log h_n(t)-\log h_m(t)|.\notag
\end{align}
Here $|h_n-h_m|\le g|\log h_n-\log h_m|$.
Since the map $z\mapsto\min\{1,|z|/g\}$ is
$1/g$-Lipschitz and
\[
 X_n(t)-X_m(t)=\int_0^t(F_n(r)-F_m(r))\,\dd r,
\]
the function $u$ is absolutely continuous and satisfies
\[
 u'(t)\le g^{-1}\|F_n(t)-F_m(t)\|_{L^1(\lambda)}
\]
for almost every $t\in[0,T]$.
Extend $\Omega$ to $[0,\infty)$ by setting
$\Omega(v)=1$ for $v\ge1$, and put
\[
 w(t):=u(t)+\delta+\int_t^T a_{nm}(r)\,\dd r,
 \qquad
 \epsilon_{nm}:=\delta+\|a_{nm}\|_{L^1(0,T)}.
\]
Since $\Omega$ is nondecreasing, \eqref{eq:eulerdiff}
gives
\[
 w'(t)\le C_d\Omega(w(t))
 \quad\text{a.e.},\qquad
 w(0)=\epsilon_{nm}\longrightarrow0.
\]
For $0<\epsilon_{nm}<1$, as long as $w(t)<1$,
we have
\[
 \frac{\dd}{\dd t}\log(e/w(t))
 =-\frac{w'(t)}{w(t)}
 \ge-C_d\log(e/w(t)).
\]
Integration gives
\[
 w(t)\le
 e^{1-e^{-C_dt}}\epsilon_{nm}^{e^{-C_dt}}.
\]
For sufficiently large $n,m$, the right-hand side
is strictly less than one throughout $[0,T]$.
By continuity, $w$ therefore cannot reach one.
Consequently, with $\gamma_T=e^{-C_dT}$,
\[
 \sup_{0\le t\le T}u(t)
 \le e^{1-\gamma_T}\epsilon_{nm}^{\gamma_T}
 \longrightarrow0.
\] 
Integrating \eqref{eq:eulerdiff} in time and using
the common initial map $X^0$, we obtain
\[
 \int_\Lambda\sup_{0\le t\le T}
 |X_n(t)-X_m(t)|\,\dd\lambda
 \le C_dgT\,\Omega\!\left(
 \min\{1,\sup_{0\le t\le T}u(t)+\delta\}\right)
 +g\|a_{nm}\|_{L^1(0,T)}
 \longrightarrow0.
\]
By completeness of $L^1(\lambda;C([0,T];\R^d))$,
there exists $X$ in this space such that
\[
 \|X_n-X\|_{L^1(\lambda;C([0,T];\R^d))}
 \longrightarrow0.
\]
Put $\mu_t=X(t)_\#\lambda$ and
\[
 \epsilon_n:=
 g^{-1}\sup_{0\le t\le T}
 \|\bar X_n(t)-X(t)\|_{L^1(\lambda)}.
\]
The convergence of $X_n$ and the estimate for
$X_n-\bar X_n$ imply that $\epsilon_n\to0$.
Applying \eqref{eq:capped}, \eqref{eq:scalemod}
and \eqref{eq:param} as above, we obtain
\[
 \begin{aligned}
 &\int_0^T
 \|F_n(t)-b_{h(t),\mu_t}(X(t))\|_{L^1(\lambda)}
 \,\dd t\\
 &\qquad\le
 C_dgT\,\Omega(\min\{1,\epsilon_n\})
 +C_dg\|\log h_n-\log h\|_{L^1(0,T)}
 \longrightarrow0.
 \end{aligned}
\]
Hence
\[
 \begin{aligned}
 &\int_\Lambda\sup_{0\le t\le T}
 \left|X(t)-X^0-
 \int_0^t b_{h(r),\mu_r}(X(r))\,\dd r\right|
 \dd\lambda\\
 &\qquad\le
 \|X-X_n\|_{L^1(\lambda;C([0,T];\R^d))}\\
 &\qquad\quad+
 \int_0^T
 \|F_n(t)-b_{h(t),\mu_t}(X(t))\|_{L^1(\lambda)}
 \,\dd t
 \longrightarrow0.
 \end{aligned}
\]
It follows that, for $\lambda$-almost every $a\in\Lambda$
and every $t\in[0,T]$,
\[
 X(t,a)=X^0(a)+
 \int_0^t b_{h(r),\mu_r}(X(r,a))\,\dd r.
\]
In particular, almost every trajectory is absolutely
continuous and satisfies \eqref{eq:cont}.

To complete the existence argument, we verify that
approximating bandwidths satisfying \textup{(iii)}
can always be chosen. For any sequence of partitions
with mesh tending to zero, define
\[
 h_{n,k}:=
 \exp\left(
 \frac{1}{t_{n,k+1}-t_{n,k}}
 \int_{t_{n,k}}^{t_{n,k+1}}\log h(r)\,\dd r
 \right).
\]
Then $\underline h\le h_{n,k}\le\overline h$.
The averaging operators associated with the partitions
are contractions on $L^1(0,T)$, and their action on
continuous functions converges uniformly to the
identity. By density of continuous functions in
$L^1(0,T)$,
\[
 \|\log h_n-\log h\|_{L^1(0,T)}\longrightarrow0.
\]
Moreover, since $v\mapsto e^{jv}$ is Lipschitz on
$[\log\underline h,\log\overline h]$ for $j=1,2$,
\[
 \|h_n^j-h^j\|_{L^1(0,T)}\longrightarrow0,
 \qquad j=1,2.
\]
This proves existence and the asserted convergence
of the Euler approximations.

To prove uniqueness, let $X,Y$ be two characteristic
solutions on $(\Lambda,\lambda)$ with the same initial map,
and write $\mu_t=X(t)_\#\lambda$, $\rho_t=Y(t)_\#\lambda$.
Put
\[
 u(t):=\int_\Lambda c_g(X(t),Y(t))\,\dd\lambda.
\]
By \eqref{eq:capped} and \eqref{eq:scalemod},
\[
 \begin{aligned}
 u'(t)
 &\le g^{-1}\int_\Lambda
 |b_{h(t),\mu_t}(X(t))-b_{h(t),\rho_t}(Y(t))|
 \,\dd\lambda\\
 &\le C_d\Omega(u(t))
 \end{aligned}
\]
for almost every $t\in[0,T]$, with $u(0)=0$.
For $\varepsilon>0$, the function
$w_\varepsilon=u+\varepsilon$ satisfies
\[
 w_\varepsilon'\le C_d\Omega(w_\varepsilon),
 \qquad w_\varepsilon(0)=\varepsilon.
\]
The scalar comparison argument above gives, for
sufficiently small $\varepsilon$,
\[
 u(t)\le w_\varepsilon(t)
 \le e^{1-e^{-C_dt}}\varepsilon^{e^{-C_dt}},
 \qquad 0\le t\le T.
\]
Letting $\varepsilon\downarrow0$, we conclude that
$u(t)=0$ for every $t\in[0,T]$. Since the trajectories
have the same initial map,
\[
 \begin{aligned}
 \int_\Lambda\sup_{0\le t\le T}|X(t)-Y(t)|\,\dd\lambda
 &\le C_dg\int_0^T\Omega(u(t))\,\dd t\\
 &=0.
 \end{aligned}
\]
Thus the two solutions agree as elements of
$L^1(\lambda;C([0,T];\R^d))$.
Uniqueness implies that solutions on different finite
intervals agree on their intersections, which gives
global existence whenever the bandwidth is admissible
on every finite interval.

We next establish the assertions concerning the continuity
equation. If $X$ is the characteristic solution constructed
above, then $\mu_t=X(t)_\#\lambda$ is narrowly continuous.
For $\varphi\in C_c^1([0,T)\times\R^d)$, the chain rule
along almost every trajectory gives
\[
 \frac{\dd}{\dd t}\varphi(t,X(t))
 =
 \partial_t\varphi(t,X(t))+
 \nabla_x\varphi(t,X(t))\cdot
 b_{h(t),\mu_t}(X(t)).
\]
Integrating with respect to time and $\lambda$ gives
the distributional formulation of \eqref{eq:pde}.

Conversely, let $\mu_t$ be any narrowly continuous
probability solution of \eqref{eq:pde} with initial law
$\rho_0\in\mathcal P_1(\R^d)$. We choose a Borel
representative of $h$ satisfying
$\underline h\le h(t)\le g$ on $[0,T]$.
By narrow continuity and compactness of $[0,T]$,
the family $(\mu_t)_{0\le t\le T}$ is uniformly tight.
Choose $R>0$ such that
\[
 \inf_{0\le t\le T}\mu_t(B_R)\ge\frac12.
\]
For every $M>0$ and $|x|\le M$, we have
\[
 \begin{aligned}
 Z_{h(t),\mu_t}(x)
 &\ge\int_{B_R}K_{h(t)}(x-y)\,\dd\mu_t(y)\\
 &\ge\frac12
 \exp\left(-\frac{(M+R)^2}{2\underline h^2}\right).
 \end{aligned}
\]
The continuity of the kernel integrals in their spatial
and measure variables implies that
\[
 b(t,x):=b_{h(t),\mu_t}(x)
\]
is Borel measurable. Gaussian differentiation and the
preceding denominator bound also give
\[
 \sup_{0\le t\le T}\sup_{|x|\le M}
 \|D_xb(t,x)\|<\infty
 \qquad(M>0).
\]
Moreover, \eqref{eq:drift-path-moments} with $p=2$ yields
\[
 \int_0^T\int_{\R^d}|b(t,x)|^2\,\dd\mu_t(x)\,\dd t
 \le C_d\int_0^T h(t)^2\,\dd t<\infty.
\]
Thus the hypotheses of the superposition principle
\cite[Theorem~8.2.1]{AGS} are satisfied, with $p=2$
in condition (8.1.21) of that reference.

Let $\pi$ be the resulting probability measure on
$C([0,T];\R^d)$. Writing $e_t(\gamma)=\gamma(t)$
for the evaluation map, we have
\[
 (e_t)_\#\pi=\mu_t,\qquad 0\le t\le T,
\]
and $\pi$ is concentrated on absolutely continuous
paths satisfying
\[
 \gamma(t)=\gamma(0)+
 \int_0^t b_{h(r),\mu_r}(\gamma(r))\,\dd r.
\]
By \eqref{eq:drift-path-moments},
\[
 \begin{aligned}
 \int\sup_{0\le t\le T}|\gamma(t)|\,\dd\pi(\gamma)
 &\le m_1(\rho_0)+
 \int_0^T\int_{\R^d}|b_{h(t),\mu_t}(x)|
 \,\dd\mu_t(x)\,\dd t\\
 &\le m_1(\rho_0)+C_d\int_0^T h(t)\,\dd t
 <\infty.
 \end{aligned}
\]
In particular, $\mu_t\in\mathcal P_1(\R^d)$ for
every $t\in[0,T]$.

Suppose now that $\mu_t^1,\mu_t^2$ are two narrowly
continuous probability solutions with initial law $\rho_0$,
and let $\pi^1,\pi^2$ be their superposition measures.
Disintegrate them with respect to the initial evaluation
map $e_0$:
\[
 \pi^j=\int_{\R^d}\pi_x^j\,\dd\rho_0(x),
 \qquad j=1,2.
\]
For $\rho_0$-almost every $x$, the measures $\pi_x^j$
are concentrated on paths starting at $x$.
Define the coupling
\[
 \widetilde\lambda:=
 \int_{\R^d}\pi_x^1\otimes\pi_x^2\,\dd\rho_0(x)
\]
on $C([0,T];\R^d)^2$. On this probability space,
the coordinate trajectories
\[
 X(t)(\gamma,\widetilde\gamma)=\gamma(t),
 \qquad
 Y(t)(\gamma,\widetilde\gamma)=\widetilde\gamma(t)
\]
are characteristic solutions with the same initial map.
The uniqueness of characteristic solutions proved above
therefore gives
\[
 \int d_\infty(\gamma,\widetilde\gamma)
 \,\dd\widetilde\lambda(\gamma,\widetilde\gamma)=0.
\]
In particular, their laws agree at every time,
so $\mu_t^1=\mu_t^2$ for all $t\in[0,T]$.

For $0\le s\le t\le T$, the characteristic coupling
and \eqref{eq:drift-path-moments} give
\[
 \begin{aligned}
 W_1(\mu_s,\mu_t)
 &\le\int_\Lambda|X(t)-X(s)|\,\dd\lambda\\
 &\le\int_s^t\int_{\R^d}
 |b_{h(r),\mu_r}(x)|\,\dd\mu_r(x)\,\dd r\\
 &\le C_d\int_s^t h(r)\,\dd r.
 \end{aligned}
\]
This proves the asserted Wasserstein continuity estimate.

For a fixed law curve, the local Lipschitz bounds for
$b(t,\cdot)$ imply uniqueness of characteristics on
their common intervals of existence. In dimension one,
this implies that characteristics cannot cross.

Finally, suppose that $\mu_{t_0}(C)=1$ for some
$t_0\in[0,T]$ and a closed convex set $C\subset\R^d$.
The discrete Euler approximations on $[t_0,T]$
with initial map $X(t_0)$ remain in $C$ for almost
every label. By the convergence proved above, a
subsequence of these approximations converges uniformly
in time for almost every label. Closedness of $C$
and uniqueness of the characteristic solution give
\[
 X(t,a)\in C
 \qquad(t_0\le t\le T)
\]
for $\lambda$-almost every $a\in\Lambda$.
Consequently, $\mu_t(C)=1$ for every $t\ge t_0$.
This completes the proof.
\end{proof}

\begin{remark}
\label{rem:transfer}
Let $X^{\pi_n}$ be the piecewise affine Euler
approximations of Theorem~\ref{thm:euler}, with the
same initial map $X^0$ as the continuous solution $X$.
For every Lipschitz function
$\Phi:\mathsf X_{\mathrm C}\to\R$ and every measurable
set $A\subset\Lambda$,
\[
 \left|
 \int_A\Phi(X^{\pi_n})\,\dd\lambda-
 \int_A\Phi(X)\,\dd\lambda
 \right|
 \le\operatorname{Lip}(\Phi)
 \int_\Lambda d_\infty(X^{\pi_n},X)\,\dd\lambda
 \longrightarrow0.
\]
In particular, for each $a\in\Lambda$, the path
functionals
\[
 \begin{aligned}
 x&\longmapsto\sup_{0\le t\le T}|x(t)-X^0(a)|,\\
 x&\longmapsto
 \min\left\{1,\sup_{0\le t\le T}|x(t)-X^0(a)|\right\},\\
 x&\longmapsto
 \left(\sup_{0\le t\le T}|x(t)|-R\right)_+
 \end{aligned}
\]
are $1$-Lipschitz with respect to $d_\infty$.
The preceding integral estimate also applies to these
functionals, with their dependence on $a$ understood.
By convexity of the Euclidean norm, the corresponding
suprema for piecewise affine paths are attained at
partition points.

For an empirical measure with fixed $N$, convergence
in $L^1(\lambda;C([0,T];\R^d))$ implies
\[
 \max_{1\le i\le N}
 \sup_{0\le t\le T}
 |X_i^{\pi_n}(t)-X_i(t)|\longrightarrow0.
\]
For two coupled solutions $X,Y$, their Euler
approximations satisfy
\[
 \begin{aligned}
 &\left|\int_\Lambda
 d_\infty(X^{\pi_n},Y^{\pi_n})\,\dd\lambda
 -\int_\Lambda d_\infty(X,Y)\,\dd\lambda\right|\\
 &\qquad\le
 \int_\Lambda
 \bigl(d_\infty(X^{\pi_n},X)+
 d_\infty(Y^{\pi_n},Y)\bigr)\,\dd\lambda
 \longrightarrow0.
 \end{aligned}
\]
The corresponding law curves converge uniformly
in $W_1$ by \eqref{eq:path-coupling}. In particular,
bounds on the Wasserstein discrepancy at partition
points pass to the continuous law curves, since the
partition mesh tends to zero and the limiting law
curves are $W_1$-continuous.

Thus estimates for these functionals that are uniform
over the partitions pass to the continuous solution.
For random initial data, the convergence holds for
each admissible realization, and upper bounds in
expectation pass by Fatou's lemma.

We always take the Euler approximation limit at fixed
$N,T$ and fixed bandwidth function before varying
these parameters. For variable bandwidths, the logarithmic
averages used in Theorem~\ref{thm:euler} preserve the
bandwidth bounds and give convergence of the integrated
quantities $H_{\mathrm D}$ and $s_{\mathrm D}$ to
$H_{\mathrm C}$ and $s_{\mathrm C}$, respectively.
The uniform comparison for data-dependent terminal times is
established in Lemma~\ref{lem:fractional-comparison}.
\end{remark}

\subsection{Empirical sampling and conditional drift estimates}
\label{sec:sampling}

We first estimate the expected Wasserstein distance
associated with the truncated transportation cost between
a probability measure and its empirical approximation.
We then estimate the difference between the corresponding
drifts evaluated at a sample point.

For $M>0$, define
\begin{equation}\label{eq:psi}
 \Psi_d(M):=
 \begin{cases}
 \displaystyle\min\left\{1,M^{-1/(d+1)}\right\},
 &d\ge2,\\[4pt]
 \displaystyle\min\left\{1,
 \sqrt{\frac{\log(e+M)}{M}}\right\},
 &d=1.
 \end{cases}
\end{equation}

\begin{lemma}
\label{lem:cube-sum}
Let $\rho\in\mathcal P_1(\R^d)$, let $N\ge1$ be an
integer, and let $\mathcal Q$ be a partition of $\R^d$
into half-open cubes of side length $0<\ell\le1$.
Put
\[
 m=1+m_1(\rho),\qquad M=N\ell^d,\qquad
 p_Q=\rho(Q)\quad(Q\in\mathcal Q).
\]
There exists a constant $C_d>0$, depending only on $d$,
such that
\[
 \sum_{Q\in\mathcal Q}
 \min\left\{p_Q,\sqrt{\frac{p_Q}{N}}\right\}
 \le
 \begin{cases}
 \displaystyle
 \min\left\{1,C_d m^{d/(d+1)}M^{-1/(d+1)}\right\},
 &d\ge2,\\[4pt]
 \displaystyle
 \min\left\{1,C_d\sqrt{\frac{m\log(e+mM)}{M}}\right\},
 &d=1.
 \end{cases}
\]
In particular,
\[
 \sum_{Q\in\mathcal Q}
 \min\left\{p_Q,\sqrt{\frac{p_Q}{N}}\right\}
 \le C_dm\Psi_d(M).
\]
\end{lemma}
\begin{proof}
Write $w_Q$ for the centre of $Q$. Since
$|x-w_Q|\le\sqrt d\,\ell/2$, the cubes with $|w_Q|>R$
have total mass at most $C_dm/R$ for $R\ge 2\sqrt d$.
The other cubes contribute at most
\[
 N^{-1/2}\Big(\sum_Q(1+|w_Q|)p_Q\Big)^{1/2}
 \Big(\sum_{|w_Q|\le R}(1+|w_Q|)^{-1}\Big)^{1/2}.
\]
Since $\ell\le1$, the first sum satisfies
\[
 \sum_{Q\in\mathcal Q}(1+|w_Q|)p_Q
 \le\int_{\R^d}
 \left(1+|x|+\frac{\sqrt d\,\ell}{2}\right)
 \,\dd\rho(x)
 \le C_dm.
\]
For each nonnegative integer $n$, the cubes whose
centres satisfy $n\le|w_Q|<n+1$ are contained in the
annulus
\[
 \left\{x\in\R^d:
 (n-\sqrt d/2)_+\le|x|\le n+1+\sqrt d/2\right\}.
\]
Since the cubes are disjoint and each has volume $\ell^d$,
the number of such centres is at most
$C_d\ell^{-d}(1+n)^{d-1}$. Consequently, for
$R\ge2\sqrt d$,
\begin{align*}
 \sum_{|w_Q|\le R}(1+|w_Q|)^{-1}
 &\le C_d\ell^{-d}
 \sum_{n=0}^{\lfloor R\rfloor}(1+n)^{d-2}\\
 &\le C_d\ell^{-d}
 \begin{cases}
 R^{d-1},&d\ge2,\\
 \log(e+R),&d=1.
 \end{cases}
\end{align*}
Writing $S$ for the sum in the statement, we obtain
\[
 S\le C_d\left[
 \frac mR+\sqrt{\frac mM}
 \begin{cases}
 R^{(d-1)/2},&d\ge2,\\
 \sqrt{\log(e+R)},&d=1
 \end{cases}
 \right].
\]
For $M\ge1$, choose
\[
 R=
 \begin{cases}
 2\sqrt d\,(mM)^{1/(d+1)},&d\ge2,\\
 2\sqrt{mM},&d=1.
 \end{cases}
\]
Substitution gives
\[
 S\le
 \begin{cases}
 C_dm^{d/(d+1)}M^{-1/(d+1)},&d\ge2,\\[2pt]
 C_d\sqrt{m\log(e+mM)/M},&d=1.
 \end{cases}
\]
Since $S\le1$, these estimates also hold with the
minimum of the respective upper bounds and one.
For $M<1$, the assertion follows directly from
$S\le1$ after increasing $C_d$.

Finally, since $m\ge1$ and
\[
 \log(e+mM)\le\log m+\log(e+M)
 \le m\log(e+M),
\]
the bound $S\le C_dm\Psi_d(M)$ follows.
\end{proof}

\begin{proposition}[Empirical approximation in the truncated transportation distance]
\label{prop:multiscale}
Let $\rho_0\in\mathcal P_1(\R^d)$, let $N\ge1$ be an
integer, and let $X_1^0,\ldots,X_N^0$ be independent
random vectors with common law $\rho_0$. Put
\[
 \mu_0^N=\frac1N\sum_{i=1}^N\delta_{X_i^0}.
\]

\textup{(i)} There exists a constant $C_d>0$ such that,
for every $0<h\le1$,
\[
 \E W_{1,h}^{\rm cap}(\mu_0^N,\rho_0)
 \le C_d(1+m_1(\rho_0))\Psi_d(Nh^d).
\]

\textup{(ii)} For every $h>0$, replacing one observation
in the sample changes $W_{1,h}^{\rm cap}(\mu_0^N,\rho_0)$
by at most $1/N$. Consequently, for every $t>0$,
\begin{equation}\label{eq:capconcentration}
 \PP\left\{
 W_{1,h}^{\rm cap}(\mu_0^N,\rho_0)>
 \E W_{1,h}^{\rm cap}(\mu_0^N,\rho_0)+t
 \right\}
 \le e^{-2Nt^2}.
\end{equation}

\textup{(iii)} There exist constants $M_0(d)\ge1$ and
$c_d>0$ such that, for every $0<h\le1$ and integer
$N\ge1$ with $M:=Nh^d\ge M_0(d)$, there exists a
probability measure $\rho_{N,h}\in\mathcal P_1(\R^d)$
satisfying $m_1(\rho_{N,h})\le1$ and
\[
 \E W_{1,h}^{\rm cap}(\mu_{N,h}^N,\rho_{N,h})
 \ge c_d\Psi_d(M),
\]
where $\mu_{N,h}^N$ is the empirical measure of $N$
independent random vectors with common law $\rho_{N,h}$.
\end{proposition}
\begin{proof}
\textup{(i)} Put $M=Nh^d$ and $m=1+m_1(\rho_0)$.
For each integer $j\ge0$, let $\mathcal Q_j$ be the
partition of $\R^d$ into half-open cubes of the form
\[
 Q=\frac{h2^{-j}}{\sqrt d}
 \bigl(k+[0,1)^d\bigr),\qquad k\in\mathbb Z^d.
\]
These partitions are nested, and every cube in
$\mathcal Q_j$ has diameter $h2^{-j}$.
Set
\[
 \Delta_j:=
 \sum_{Q\in\mathcal Q_j}
 |\mu_0^N(Q)-\rho_0(Q)|.
\]

Fix an integer $J\ge0$. Within each cube
$Q\in\mathcal Q_J$, we first couple a mass
$\min\{\mu_0^N(Q),\rho_0(Q)\}$ of the two measures.
The total transportation cost of these couplings
is at most $2^{-J}$.

Proceeding successively from $j=J$ down to $j=1$,
we couple the remaining unmatched masses of the two measures
in cubes belonging to the same parent cube in
$\mathcal Q_{j-1}$. At the beginning of this step,
the total unmatched mass in each marginal is
$\Delta_j/2$, and the cost per unit mass of these
couplings is at most $2^{-(j-1)}$.

Finally, the unmatched masses in distinct cubes of
$\mathcal Q_0$ can be coupled at cost per unit mass
at most one. Their total mass in each marginal is
$\Delta_0/2$. Hence
\begin{equation}\label{eq:dyadiccap}
 W_{1,h}^{\rm cap}(\mu_0^N,\rho_0)
 \le2^{-J}+\sum_{j=0}^J2^{-j}\Delta_j.
\end{equation}
This is a bounded-cost analogue of the nested-cube estimate in
\cite[Lemma~5, Step~1]{FG}, which builds on \cite[Lemma~2]{DSS}.
Here the level-zero partition is countable, and the cost between
distinct level-zero cubes is bounded.
For $Q\in\mathcal Q_j$, put $p_Q=\rho_0(Q)$.
The random variable $N\mu_0^N(Q)$ has the binomial
distribution with parameters $N$ and $p_Q$. Hence
\[
 \E|\mu_0^N(Q)-p_Q|
 \le
 \min\left\{2p_Q,
 \sqrt{\frac{p_Q(1-p_Q)}{N}}\right\}.
\]
Summing over the cubes and applying
Lemma~\ref{lem:cube-sum}, we obtain
\[
 \E\Delta_j
 \le C_dm\Psi_d(d^{-d/2}M2^{-dj})
 \le C_dm\Psi_d(M2^{-dj}).
\]
Here the second inequality follows from
\eqref{eq:psi}, after increasing the dimensional
constant.
For $M\ge1$, the summand $2^{-j}\Psi_d(M2^{-dj})$ is at most
$M^{-1/(d+1)}2^{-j/(d+1)}$ if $d\ge2$ and at most
$\sqrt{\log(e+M)/M}\,2^{-j/2}$ if $d=1$. Taking expectations
in \eqref{eq:dyadiccap} and then $J\to\infty$ gives the upper
bound. For $M<1$ it follows from $W_{1,h}^{\rm cap}\le1$.

\textup{(ii)} Let $\widetilde\mu_0^N$ be the empirical
measure obtained by replacing one observation $X_i^0$
by $\widetilde X_i^0$. Coupling all the other
observations with themselves gives
\[
 W_{1,h}^{\rm cap}(\mu_0^N,\widetilde\mu_0^N)
 \le\frac1N c_h(X_i^0,\widetilde X_i^0)
 \le\frac1N.
\]
By the triangle inequality,
\[
 \left|
 W_{1,h}^{\rm cap}(\mu_0^N,\rho_0)
 -W_{1,h}^{\rm cap}(\widetilde\mu_0^N,\rho_0)
 \right|
 \le\frac1N.
\]
The bounded differences inequality
\cite[Theorem~6.2, pp.~171--172]{BLM2013}
therefore gives \eqref{eq:capconcentration}.

\textup{(iii)} First suppose $d=1$ and write $M=Nh$.
For $M$ sufficiently large let
\[
 j_0=\lceil h^{-1}\rceil,\qquad j_1=\lfloor M^{1/4}/h\rfloor,
 \qquad p_j=\frac{c}{h j^2\log M}\quad(j_0\le j\le j_1).
\]
Define
\[
 \rho_{N,h}=\left(1-\sum_{j=j_0}^{j_1}p_j\right)\delta_0
 +\sum_{j=j_0}^{j_1}p_j\delta_{hj}.
\]
Its first moment is
\[
 \frac{c}{\log M}\sum_{j=j_0}^{j_1}\frac1j\le1
\]
for a sufficiently small absolute $c$, since the harmonic sum
is at most $1+\frac14\log M$. As $hj\ge1$, this also bounds
the total mass at the nonzero sites, so the coefficient at zero
is nonnegative. For large $M$ we have
$p_j\le1/2$ and $Np_j\ge c M^{1/2}/\log M\ge1$ uniformly in $j$.

On the support of $\rho_{N,h}$ the cost $c_h$ is one between
distinct points.
For $B_j\sim\mathrm{Bin}(N,p_j)$,
the expected truncated distance is at least
$\tfrac1{2N}\sum_{j=j_0}^{j_1}\E|B_j-Np_j|$.
If $Z=B_j-Np_j$ has variance $\sigma^2=Np_j(1-p_j)$, independence
of centered Bernoulli summands gives
$\E Z^4\le\sigma^2+3\sigma^4\le5\sigma^4$.
H\"older's inequality
$\E Z^2\le(\E|Z|)^{2/3}(\E Z^4)^{1/3}$ gives
$\E|Z|\ge \sigma/\sqrt5$. Consequently,
\[
 \E W_{1,h}^{\rm cap}(\mu_{N,h}^N,\rho_{N,h})
 \ge \frac{c'}{\sqrt{Nh\log M}}\sum_{j=j_0}^{j_1}\frac1j
 \ge c''\sqrt{\frac{\log M}{M}}.
\]
The last step uses
$\sum_{j=j_0}^{j_1}j^{-1}\ge\log((j_1+1)/j_0)
\ge \tfrac14\log M-\log 2$. This is the required bound for $d=1$.

For $d\ge2$, let $M=Nh^d\ge M_0(d)$ and put $R=M^{1/(d+1)}$.
Consider the finite set
\[
 \mathcal S_{N,h}
 :=
 h\mathbb Z^d\cap
 \bigl([R,2R]\times[0,R]^{d-1}\bigr).
\]
Write $J=\#\mathcal S_{N,h}$. Since $R\ge1\ge h$,
\[
 J\asymp_d(R/h)^d.
\]
The distance between any two distinct points of
$\mathcal S_{N,h}\cup\{0\}$ is at least $h$, and
\[
 R\le|z|\le C_dR
 \qquad(z\in\mathcal S_{N,h}).
\]

Choose a sufficiently small dimensional constant
$c>0$, put $q=c/R$ and $p=q/J$, and define
\[
 \rho_{N,h}
 =(1-q)\delta_0+
 p\sum_{z\in\mathcal S_{N,h}}\delta_z.
\]
Then
\[
 m_1(\rho_{N,h})
 =p\sum_{z\in\mathcal S_{N,h}}|z|
 \le C_dqR=C_dc\le1.
\]
Moreover,
\[
 Np=\frac{Nq}{J}
 \le C_dc\frac{Nh^d}{R^{d+1}}
 =C_dc.
\]

If a point $z\in\mathcal S_{N,h}$ is absent from the
sample, every coupling of $\mu_{N,h}^N$ and
$\rho_{N,h}$ must transport mass $p$ to $z$ from
points at distance at least $h$. Therefore
\[
 W_{1,h}^{\rm cap}(\mu_{N,h}^N,\rho_{N,h})
 \ge p\sum_{z\in\mathcal S_{N,h}}
 \one_{\{\mu_{N,h}^N(\{z\})=0\}}.
\]
Taking expectations gives
\begin{align*}
 \E W_{1,h}^{\rm cap}(\mu_{N,h}^N,\rho_{N,h})
 &\ge Jp(1-p)^N\\
 &\ge q e^{-2Np}\\
 &\ge c_dM^{-1/(d+1)}.
\end{align*}
In the second inequality we used $p\le1/2$,
which holds for our choice of $c$.

The measures $\rho_{N,h}$ constructed here may depend
on both $N$ and $h$. Thus the lower bound concerns
uniform estimates over the class of probability measures
with first moment at most one.
\end{proof}

\begin{lemma}
\label{lem:initial-selection}
Fix $\rho_0\in\mathcal P_1(\R^d)$ and an integer $N\ge1$.
For $\mathbf x=(x_1,\ldots,x_N)\in(\R^d)^N$, write
\[
 \mu_{\mathbf x}:=\frac1N\sum_{i=1}^N\delta_{x_i}.
\]
Equip $\mathcal P(\R^{2d})$ with the topology of
narrow convergence.

\textup{(i)} There exists a Borel map
\[
 \pi_N:(\R^d)^N\times(0,\infty)
 \longrightarrow\mathcal P(\R^{2d})
\]
such that, for every $(\mathbf x,g)$,
$\pi_N(\mathbf x,g)\in\Pi(\mu_{\mathbf x},\rho_0)$ and
\begin{equation}\label{eq:initial-coupling-selection}
 \int_{\R^d\times\R^d}c_g(x,y)\,
 \dd\pi_N(\mathbf x,g)(x,y)
 =W_{1,g}^{\rm cap}(\mu_{\mathbf x},\rho_0).
\end{equation}
There also exists a Borel map
$\pi_N^{(1)}:(\R^d)^N\to\mathcal P(\R^{2d})$
such that $\pi_N^{(1)}(\mathbf x)\in
\Pi(\mu_{\mathbf x},\rho_0)$ and
\[
 \int_{\R^d\times\R^d}|x-y|\,
 \dd\pi_N^{(1)}(\mathbf x)(x,y)
 =W_1(\mu_{\mathbf x},\rho_0).
\]

\textup{(ii)} Fix an admissible deterministic schedule
in either time model. The couplings of the corresponding
path laws obtained by evolving the two coordinates of
these initial couplings are Borel functions of their
respective parameters, with values in
$\mathcal P(\mathsf X_{\mathfrak a}^2)$ equipped
with the topology of narrow convergence.
In particular, the integrals of nonnegative Borel
functions on $\mathsf X_{\mathfrak a}^2$ against
these couplings are Borel measurable.
\end{lemma}
\begin{proof}
\textup{(i)} Let $D_g(x)=x/g$. Both marginals
$(D_g)_\#\mu_{\mathbf x}$ and $(D_g)_\#\rho_0$
depend continuously on $(\mathbf x,g)$ in the topology
of narrow convergence. By the measurable selection
theorem \cite[Corollary~5.22]{Villani}, there exists
a Borel choice $\widetilde\pi_N(\mathbf x,g)$ of an
optimal coupling of these marginals for the continuous
bounded cost $c_1$. Since
\[
 c_g(x,y)=c_1(D_g(x),D_g(y)),
\]
the map
\[
 \pi_N(\mathbf x,g)
 =(D_g^{-1},D_g^{-1})_\#
 \widetilde\pi_N(\mathbf x,g)
\]
is Borel and satisfies \eqref{eq:initial-coupling-selection}.
Applying the same selection theorem directly to the
continuous cost $(x,y)\mapsto|x-y|$ and the marginals
$\mu_{\mathbf x},\rho_0$ gives the map
$\pi_N^{(1)}$. The optimal cost is finite since both
marginals have finite first moment.

\textup{(ii)} For each $1\le i\le N$, let
$\Gamma_i^N(\mathbf x)\in\mathsf X_{\mathfrak a}$
be the trajectory of the $i$-th particle in the system
initialized at $\mathbf x$.

In continuous time, the vector field of the particle
system is uniformly Lipschitz on bounded sets of
configurations over the fixed time interval. This follows
by differentiation of \eqref{eq:particles}, using
$Z_{h,\mu^N}(X_i)\ge1/N$ and the bandwidth bounds.
By Theorem~\ref{thm:euler}, particles starting in a
closed ball remain in that ball. Continuous dependence
on the initial configuration, obtained by Gronwall's
inequality, therefore shows that
\[
 \mathbf x\longmapsto\Gamma_i^N(\mathbf x)
\]
is continuous with respect to $d_\infty$.
In discrete time the same conclusion follows by
composition of the continuous update maps.

On the probability space $(\R^d,\rho_0)$, take the
initial map $Y^0(y)=y$. In continuous time,
Theorem~\ref{thm:euler} gives a Borel path map
\[
 \Gamma_{\rho_0}:\R^d\longrightarrow\mathsf X_{\mathrm C}
\]
by taking the limit of a subsequence of Euler path maps
on a Borel set of full $\rho_0$-measure and defining
$\Gamma_{\rho_0}(y)$ to be the constant path at $y$
on its complement. In discrete time, the path map
$\Gamma_{\rho_0}:\R^d\to\mathsf X_{\mathrm D}$ is
obtained directly by iteration.

For $x\in\supp\mu_{\mathbf x}$, define
\[
 i(\mathbf x,x):=\min\{i:x_i=x\},\qquad
 \Gamma_{\mathbf x}(x):=
 \Gamma_{i(\mathbf x,x)}^N(\mathbf x).
\]
If two particles have the same initial position,
their trajectories coincide by uniqueness.
Consequently, this choice of index does not affect
the path associated with $x$.
The map $(\mathbf x,x)\mapsto\Gamma_{\mathbf x}(x)$
is Borel on the set $\{(\mathbf x,x):x\in\supp\mu_{\mathbf x}\}$.
Extend it to the complement by assigning the constant
path at $x$.

The coupling of path laws obtained from
$\pi_N(\mathbf x,g)$ is
\[
 \boldsymbol\pi_N(\mathbf x,g)
 :=
 (\Gamma_{\mathbf x},\Gamma_{\rho_0})_\#
 \pi_N(\mathbf x,g).
\]
Since the map
\[
 (\mathbf x,x,y)\longmapsto
 (\Gamma_{\mathbf x}(x),\Gamma_{\rho_0}(y))
\]
is Borel and $\pi_N$ is a Borel probability kernel,
$\boldsymbol\pi_N$ is a Borel map into
$\mathcal P(\mathsf X_{\mathfrak a}^2)$.
The same argument applies to $\pi_N^{(1)}$.
Integration of a nonnegative Borel function against
either of these probability kernels is Borel measurable.
The exceptional set on which the mean-field path map
was modified has zero mass under the second marginal
of every initial coupling.
\end{proof}

Let $\pi\in\Pi(\mu_0^N,\rho_0)$ and $g>0$, and put
\[
 u_0:=\int c_g(x,y)\,\dd\pi(x,y),\qquad
 D^0:=\int|x-y|\,\dd\pi(x,y).
\]
For every $R\ge1$,
\begin{equation}\label{eq:initial-truncation}
 D^0\le(g+2R)u_0+
 2\int_{|x|>R}|x|\,\dd(\mu_0^N+\rho_0)(x).
\end{equation}
Indeed, for every $x,y\in\R^d$,
\[
 \begin{aligned}
 |x-y|
 &\le(g+2R)c_g(x,y)\\
 &\quad+2|x|\one_{\{|x|>R\}}
       +2|y|\one_{\{|y|>R\}}.
 \end{aligned}
\]
If $|x-y|\le g$, then $|x-y|=gc_g(x,y)$.
If $|x-y|>g$ and $x,y\in\overline B_R$, then
$|x-y|\le2R$ and $c_g(x,y)=1$.
In the remaining case, at least one of the two points
lies outside $\overline B_R$, and the triangle
inequality gives
\[
 |x-y|\le
 2|x|\one_{\{|x|>R\}}+
 2|y|\one_{\{|y|>R\}}.
\]
Integrating the pointwise inequality against $\pi$
gives \eqref{eq:initial-truncation}.

Suppose that $\rho_0\in\mathcal P_1(\R^d)$ is fixed
and that $g=g_N>0$ is deterministic with
$|\log g_N|=o(\log N)$. Let $\pi$ be the optimal
coupling of $\mu_0^N$ and $\rho_0$ for the cost
$c_{g_N}$ selected according to
Lemma~\ref{lem:initial-selection}.
Since $c_{g_N}\le c_{\min\{g_N,1\}}$,
Proposition~\ref{prop:multiscale} gives
\[
 \E u_0
 \le C_d(1+m_1(\rho_0))
 \Psi_d\bigl(N\min\{g_N,1\}^d\bigr)
 =o(N^{-b})
\]
for every $0<b<1/(d+1)$.
In particular, $\E u_0\le N^{-b}/2$ for sufficiently
large $N$. By \eqref{eq:capconcentration},
\[
 \PP\{u_0>N^{-b}\}
 \le\exp\left(-\frac12N^{1-2b}\right)
\]
for all sufficiently large $N$.

Choose $R=N^{b/2}$. Then $g_N\le R$ for sufficiently
large $N$. Since
\[
 \E\int_{|x|>R}|x|\,\dd\mu_0^N(x)
 =M_{\rho_0}(R),
\]
taking expectations in \eqref{eq:initial-truncation}
gives
\begin{equation}\label{eq:initial-uncapped}
 \E D^0\le
 C\left[N^{-b/2}+M_{\rho_0}(N^{b/2})\right].
\end{equation}

We also record the corresponding almost-sure estimate.
Let $(R_N)$ be any deterministic sequence tending
to infinity. For each positive integer $R$, we have
$R_N\ge R$ for all sufficiently large $N$, and the
strong law of large numbers gives
\[
 \begin{aligned}
 \limsup_{N\to\infty}
 \int_{|x|>R_N}|x|\,\dd\mu_0^N(x)
 &\le
 \lim_{N\to\infty}
 \int_{|x|>R}|x|\,\dd\mu_0^N(x)\\
 &=M_{\rho_0}(R)
 \end{aligned}
\]
almost surely. These inequalities hold simultaneously
for all positive integers $R$ on a set of probability
one. Letting $R\to\infty$, we obtain
\begin{equation}\label{eq:moving-tail}
 \int_{|x|>R_N}|x|\,\dd\mu_0^N(x)
 \longrightarrow0
 \qquad\text{almost surely}.
\end{equation}
The convergence also holds in $L^1$, since the
expectation of the integral is $M_{\rho_0}(R_N)$.

Since $b<1/(d+1)\le1/2$, the probability bounds for
$\{u_0>N^{-b}\}$ are summable in $N$.
By the Borel--Cantelli lemma, almost surely
$u_0\le N^{-b}$ for all sufficiently large $N$.
Applying \eqref{eq:initial-truncation} with
$R_N=N^{b/2}$ and using \eqref{eq:moving-tail},
we conclude that $D^0\to0$ almost surely.
Together with \eqref{eq:initial-uncapped}, this
also gives convergence in $L^1$.

In particular, since
$W_1(\mu_0^N,\rho_0)\le D^0$, taking $g_N=1$
gives the empirical Wasserstein law of large numbers:
\[
 W_1(\mu_0^N,\rho_0)\longrightarrow0
 \qquad\text{in }L^1\text{ and almost surely}
\]
for every $\rho_0\in\mathcal P_1(\R^d)$.

\begin{lemma}
\label{lem:force}
Let $\rho\in\mathcal P(\R^d)$, let $h>0$ and let
$N\ge2$ be an integer. Let $Y_1,\ldots,Y_N$ be
independent random vectors with common law $\rho$,
and put
\[
 \widehat\rho=\frac1N\sum_{i=1}^N\delta_{Y_i}.
\]

\textup{(i)} For every $x\in\R^d$,
\[
 \E\left[
 |b_{h,\widehat\rho}(x)-b_{h,\rho}(x)|
 \mid Y_1=x\right]
 \le
 \frac{C(h+|b_{h,\rho}(x)|)}
 {\sqrt{1+(N-1)Z_{h,\rho}(x)}},
\]
where the conditional expectation is taken with
respect to the version obtained by setting $Y_1=x$
and giving $(Y_2,\ldots,Y_N)$ the law
$\rho^{\otimes(N-1)}$. Here $C>0$ is an absolute constant.

\textup{(ii)} Define
\[
 Q:=\int_{\R^d}
 \frac{1}{\sqrt{1+(N-1)Z_{h,\rho}(x)}}\,\dd\rho(x).
\]
Then
\[
 \E|b_{h,\widehat\rho}(Y_1)-b_{h,\rho}(Y_1)|
 \le C_dhF(Q),
\]
where $F$ is defined in Lemma~\ref{lem:column}.

If, in addition, $\rho\in\mathcal P_1(\R^d)$ and
$0<h\le1$, then, with $M=Nh^d$ and $m=1+m_1(\rho)$,
\begin{equation}\label{eq:Q}
 \begin{gathered}
 Q\le\min\{1,C_dm\Psi_d(M)\},\\
 \E|b_{h,\widehat\rho}(Y_1)-b_{h,\rho}(Y_1)|
 \le C_dhF(Q).
 \end{gathered}
\end{equation}
The constants $C_d$ depend only on $d$.
\end{lemma}
\begin{proof}
\textup{(i)} Fix $x\in\R^d$ and let $\E_x$ denote
expectation with respect to $\rho^{\otimes n}$, where
$n=N-1$ and $Y_1=x$. Put
\[
 U_j=K_h(x-Y_j),\qquad
 p=Z_{h,\rho}(x),\qquad
 S=\sum_{j=2}^N U_j,\qquad b=b_{h,\rho}(x).
\]
For $2\le j\le N$, define
$\zeta_j=(Y_j-x-b)U_j$.
By the definition of the drift,
\[
 \E_x\zeta_j
 =\int_{\R^d}(y-x-b)K_h(x-y)\,\dd\rho(y)=0.
\]
Since $K_h(0)=1$ and $Y_1-x=0$, we obtain
\begin{equation}\label{eq:conditionalratio}
 b_{h,\widehat\rho}(x)-b=\frac{\sum_{j=2}^N\zeta_j-b}{1+S}.
\end{equation}
Since $|y-x|^2K_h(x-y)\le Ch^2$ and $K_h^2\le K_h$,
\[
 \E_x|\zeta_j|^2\le C(h^2+|b|^2)p,\qquad
 \E_x\left|\sum_{j=2}^N\zeta_j-b\right|^2
 = \sum_{j=2}^N\E_x|\zeta_j|^2+|b|^2
 \le C(h^2+|b|^2)(1+np).
\]
For $0<t<1$, convexity of the function $u\mapsto t^u$
on $[0,1]$ gives
\[
 t^u\le1-(1-t)u,\qquad 0\le u\le1.
\]
Since $0\le U_j\le1$ and $\E_x U_j=p$,
independence yields
\[
 \E_x t^S
 =\prod_{j=2}^N\E_x t^{U_j}
 \le(1-(1-t)p)^n
 \le e^{-np(1-t)}.
\]
For every $s\ge0$,
\[
 \frac1{(1+s)^2}
 \le\frac{2}{(1+s)(2+s)}
 =2\int_0^1(1-t)t^s\,\dd t.
\]
Consequently, by Tonelli's theorem,
\begin{align*}
 \E_x(1+S)^{-2}
 &\le2\int_0^1(1-t)\E_x t^S\,\dd t\\
 &\le2\int_0^1(1-t)e^{-np(1-t)}\,\dd t\\
 &\le C(1+np)^{-2}.
\end{align*}
The last inequality follows from
\[
 \int_0^1u e^{-au}\,\dd u
 \le\min\left\{\frac12,\frac1{a^2}\right\},
 \qquad a>0.
\]
Applying the Cauchy--Schwarz inequality to
\eqref{eq:conditionalratio}, we obtain
\begin{align*}
 &\E_x|b_{h,\widehat\rho}(x)-b|\\
 &\quad\le
 \left(\E_x\left|
 \sum_{j=2}^N\zeta_j-b\right|^2\right)^{1/2}
 \left(\E_x(1+S)^{-2}\right)^{1/2}\\
 &\quad\le
 \frac{C(h+|b|)}{\sqrt{1+np}}.
\end{align*}
This proves \textup{(i)}.

\textup{(ii)} Put
\[
 w(x)=(1+nZ_{h,\rho}(x))^{-1/2}.
\]
Then $0<w\le1$ and $\int_{\R^d}w\,\dd\rho=Q$.
Integrating the conditional estimate in \textup{(i)}
with respect to $\rho$ gives
\[
 \begin{aligned}
 &\E|b_{h,\widehat\rho}(Y_1)-b_{h,\rho}(Y_1)|\\
 &\qquad\le ChQ+
 C\int_{\R^d}w(x)|b_{h,\rho}(x)|\,\dd\rho(x).
 \end{aligned}
\]
By \eqref{eq:speed} and \eqref{eq:weightedexp},
\[
 \int_{\R^d}w(x)|b_{h,\rho}(x)|\,\dd\rho(x)
 \le C_dhQ\sqrt{\log(e/Q)}
 =C_dhF(Q).
\]
Since $Q\le F(Q)$, we conclude that
\[
 \E|b_{h,\widehat\rho}(Y_1)-b_{h,\rho}(Y_1)|
 \le C_dhF(Q).
\]

Suppose now that $\rho\in\mathcal P_1(\R^d)$ and
$0<h\le1$. Let $\mathcal Q_h$ be the partition into
half-open cubes of side length $h/\sqrt d$ used in
the proof of Lemma~\ref{lem:column}.
For $I\in\mathcal Q_h$, put $p_I=\rho(I)$.
By \eqref{eq:cubefloor},
\[
 Z_{h,\rho}(x)\ge e^{-1/2}p_I
 \qquad(x\in I).
\]
Since $n=N-1\ge N/2$, it follows that
\[
 \begin{aligned}
 \int_Iw(x)\,\dd\rho(x)
 &\le\frac{p_I}{\sqrt{1+ne^{-1/2}p_I}}\\
 &\le C\min\left\{p_I,\sqrt{\frac{p_I}{N}}\right\}.
 \end{aligned}
\]
Summing over $I\in\mathcal Q_h$ and applying
Lemma~\ref{lem:cube-sum}, we obtain
\[
 Q\le C_dm\Psi_d(d^{-d/2}Nh^d)
 \le C_dm\Psi_d(Nh^d).
\]
Together with $Q\le1$ and the averaged drift estimate
proved above, this gives \eqref{eq:Q}.
\end{proof}

\section{Stability and propagation of chaos}
\label{sec:joint}

We first establish deterministic stability estimates for
solutions whose initial laws are coupled on a common
probability space. For interacting particles and independent
mean-field characteristics with the same initial observations,
we combine these stability estimates with the conditional
drift estimate of Lemma~\ref{lem:force}.

\subsection{Characteristic stability}
\label{sec:characteristic-stability}

Let $\Omega$ be the function defined in Lemma~\ref{lem:capped},
and fix a sufficiently large dimensional constant $C_d>0$
for which \eqref{eq:capped} holds. The constant $C_d$
appearing in the scalar comparison functions and their
associated differential and difference inequalities
is kept fixed throughout this section. Other dimensional
constants may be enlarged independently.
For $u\in[0,1]$ and $t,T\ge0$, define
\begin{equation}\label{eq:comparison-cont}
 \begin{aligned}
 f_t(u)&=\min\left\{1,
 e^{1-e^{-C_dt}}u^{e^{-C_dt}}\right\},\\
 B_T(u)&=C_d\int_0^T\Omega(f_t(u))\,\dd t.
 \end{aligned}
\end{equation}
For an admissible discrete schedule, define
\begin{equation}\label{eq:comparison-disc}
 \begin{aligned}
 U_0(u)&=u,\\
 U_{k+1}(u)&=
 \min\left\{1,U_k(u)+C_d\eta_k\Omega(U_k(u))\right\},
 \qquad 0\le k<L,\\
 B_{\mathrm D,L}(u)&=
 C_d\sum_{k<L}\eta_k\Omega(U_k(u)).
 \end{aligned}
\end{equation}
We write $B_{\mathrm C,T}=B_T$ and use
$B_{\mathfrak a}$ to denote the comparison function
associated with the entire schedule in either time model.

Finally, define
\[
 \tau(u):=\frac1{C_d}\log\log(e/u)
 \quad(0<u\le1),\qquad
 \tau(0):=+\infty.
\]
We interpret $(t-\tau(0))_+$ as zero for every finite $t$.

\begin{theorem}[Characteristic stability]
\label{thm:basic}
Let $(\Lambda,\lambda)$ be a probability space and let
$X^0,Y^0\in L^1(\lambda;\R^d)$. Let $X_r,Y_r$ be the
corresponding characteristic solutions under the same
admissible schedule, with laws
\[
 \mu_r=(X_r)_\#\lambda,\qquad
 \rho_r=(Y_r)_\#\lambda.
\]
Suppose that $g>0$ is an upper bound for the bandwidths
of the schedule. Put
\[
 u_0=\int_\Lambda c_g(X^0,Y^0)\,\dd\lambda,
\]
and let $D^0,D^*$ be as defined in
Section~\ref{sec:couplings}. Then
\begin{equation}\label{eq:basic-jensen}
 D^*\le D^0+gB_{\mathfrak a}(u_0).
\end{equation}

The functions $B_T$ and $B_{\mathrm D,L}$ are
nondecreasing and concave on $[0,1]$. Moreover, for
every $u\in[0,1]$,
\begin{equation}\label{eq:basic}
 \begin{aligned}
 B_T(u)&=f_T(u)-u+C_d(T-\tau(u))_+,\\
 B_{\mathrm D,L}(u)&\le B_{T_{\mathrm D}}(u).
 \end{aligned}
\end{equation}

In particular, for random initial couplings whose
transported path costs are measurable, with a common
deterministic schedule and deterministic bandwidth
bound $g$, if $\E D^0<\infty$, then
\begin{equation}\label{eq:jensen-cost}
 \E D^*\le\E D^0+gB_{\mathfrak a}(\E u_0).
\end{equation}
\end{theorem}
\begin{proof}
For $r\in I_{\mathfrak a}$, put
\[
 u(r):=\int_\Lambda c_g(X_r,Y_r)\,\dd\lambda.
\]
Since $h(r)\le g$, Lemma~\ref{lem:capped} and
\eqref{eq:scalemod} give
\[
 \int_\Lambda
 |b_{h(r),\mu_r}(X_r)-b_{h(r),\rho_r}(Y_r)|
 \,\dd\lambda
 \le C_dg\Omega(u(r)).
\]
In particular, in either time model,
\begin{equation}\label{eq:integrated-characteristic-comparison}
 D^*\le D^0+
 C_dg\int_{I_{\mathfrak a}}\Omega(u(r))
 \,\dd\vartheta_{\mathfrak a}(r).
\end{equation}

Consider first the continuous system. By the absolute
continuity of the trajectories and the Lipschitz continuity
of $z\mapsto\min\{1,|z|/g\}$, as in the proof of
Theorem~\ref{thm:euler}, the function $u$ is absolutely
continuous and satisfies
\begin{equation}\label{eq:scalarC}
 u'(t)\le C_d\Omega(u(t))
 \qquad\text{for almost every }t\in[0,T].
\end{equation}
For $v\in[0,1]$, consider the scalar initial-value problem
\[
 z_v'(t)=C_d\Omega(\min\{1,z_v(t)\}),
 \qquad z_v(0)=v.
\]
If $0<v<1$, then, as long as $z_v(t)<1$,
\[
 \frac{\dd}{\dd t}\log(e/z_v(t))
 =-C_d\log(e/z_v(t)).
\]
Consequently,
\[
 z_v(t)=e^{1-e^{-C_dt}}v^{e^{-C_dt}}
 \qquad(0\le t\le\tau(v)),
\]
where $\tau(v)$ is the first time at which $z_v$ reaches
one. For $t\ge\tau(v)$, we have $z_v'(t)=C_d$.
Thus, including the cases $v=0$ and $v=1$,
\[
 z_v(t)=f_t(v)+C_d(t-\tau(v))_+.
\]
Here $z_0\equiv0$.

The scalar comparison principle gives
$u(t)\le z_{u_0}(t)$. For $u_0>0$, this follows
from local Lipschitz continuity of the scalar vector
field on $(0,\infty)$; for $u_0=0$, comparison with
$z_\varepsilon$ and passage to the limit
$\varepsilon\downarrow0$ give the same conclusion.
Since $u(t)\le1$, it follows that
\[
 u(t)\le f_t(u_0).
\]
Substituting into
\eqref{eq:integrated-characteristic-comparison} proves
\eqref{eq:basic-jensen} in continuous time. Moreover,
\[
 \begin{aligned}
 B_T(v)
 &=\int_0^T z_v'(t)\,\dd t\\
 &=z_v(T)-v\\
 &=f_T(v)-v+C_d(T-\tau(v))_+.
 \end{aligned}
\]

In discrete time, the recursion \eqref{eq:disc} gives
\begin{equation}\label{eq:scalarD}
 u_{k+1}\le
 \min\{1,u_k+C_d\eta_k\Omega(u_k)\}.
\end{equation}
Since the map
$v\mapsto\min\{1,v+C_d\eta_k\Omega(v)\}$
is nondecreasing, induction gives $u_k\le U_k(u_0)$.
Together with
\eqref{eq:integrated-characteristic-comparison},
this proves \eqref{eq:basic-jensen} in discrete time.

To compare $U_k(v)$ with $f_{T_k}(v)$, note that
$z_v$ is nondecreasing in time and hence
\[
 z_v(T_{k+1})\ge z_v(T_k)+
 C_d\eta_k\Omega(\min\{1,z_v(T_k)\}).
\]
It follows by induction that
$U_k(v)\le f_{T_k}(v)$ for every $0\le k\le L$.
Using the monotonicity of $t\mapsto\Omega(f_t(v))$,
we obtain
\begin{align*}
 B_{\mathrm D,L}(v)
 &\le C_d\sum_{k<L}\eta_k\Omega(f_{T_k}(v))\\
 &\le C_d\sum_{k<L}
 \int_{T_k}^{T_{k+1}}\Omega(f_t(v))\,\dd t\\
 &=B_{T_{\mathrm D}}(v).
\end{align*}
This proves \eqref{eq:basic}.

Finally, since
\[
 \Omega'(v)=-\log v,\qquad
 \Omega''(v)=-1/v
 \qquad(0<v<1),
\]
$\Omega$ is nondecreasing and concave on $[0,1]$.
For each $t\ge0$, the map $v\mapsto f_t(v)$ has the
same properties, as does
\[
 v\longmapsto
 \min\{1,v+C_d\eta_k\Omega(v)\}.
\]
Composition therefore shows that each $U_k$,
$\Omega\circ U_k$ and $\Omega\circ f_t$ is
nondecreasing and concave. By integration and summation,
the same is true of $B_T$ and $B_{\mathrm D,L}$.
Applying Jensen's inequality to
\eqref{eq:basic-jensen} gives
\[
 \E D^*
 \le\E D^0+g\E B_{\mathfrak a}(u_0)
 \le\E D^0+gB_{\mathfrak a}(\E u_0),
\]
which is \eqref{eq:jensen-cost}.
\end{proof}

The next proposition shows that the logarithmic factor in
\eqref{eq:capped} cannot be removed from an estimate that
is uniform over bandwidths and probability measures.

\begin{proposition}
\label{prop:sharp-layer}
There exist a compactly supported purely atomic probability
measure $\rho$ on $\R$, probability measures $\mu_j$
on $\R$, couplings $\pi_j\in\Pi(\rho,\mu_j)$, and
bandwidths $h_j\downarrow0$ such that
\[
 u_j:=\int_{\R\times\R}c_{h_j}(x,y)\,
 \dd\pi_j(x,y)\downarrow0
\]
and, for some absolute constant $c>0$,
\[
 \int_{\R\times\R}
 |b_{h_j,\rho}(x)-b_{h_j,\mu_j}(y)|\,
 \dd\pi_j(x,y)
 \ge ch_j\Omega(u_j).
\]

Moreover, for each fixed $0<\eta\le1$, define
\[
 \pi_j^+:=
 \bigl(\operatorname{Id}+\eta b_{h_j,\rho},
       \operatorname{Id}+\eta b_{h_j,\mu_j}\bigr)_\#\pi_j.
\]
Then
\[
 \int_{\R\times\R}c_{h_j}(x,y)\,\dd\pi_j^+(x,y)
 \ge c\eta\Omega(u_j)
\]
for all sufficiently large $j$.
\end{proposition}
\begin{proof}\label{proof:prop:sharp-layer}
For $j\ge1$, put
\[
 w_j=c_j=2^{-j},\qquad R_j=j+2,\qquad
 h_j=e^{-(j+10)^3},\qquad p_j=e^{-R_j^2/2}.
\]
Define
\[
 \rho=\sum_{j\ge1}w_j\left[
 p_j\delta_{c_j}+
 \frac{1-p_j}{2}
 \left(\delta_{c_j-h_jR_j}+\delta_{c_j+h_jR_j}\right)
 \right].
\]
Since $\sum_{j\ge1}w_j=1$, this is a compactly
supported purely atomic probability measure.
The sets
\[
 S_j=\{c_j-h_jR_j,c_j,c_j+h_jR_j\}
\]
are pairwise disjoint, and
\[
 \inf_{\substack{k\ne j\\x\in S_j,\ y\in S_k}}
 |x-y|\ge c2^{-j}
\]
for an absolute constant $c>0$.

Put $v_j=R_j^{-2}$ and define
\[
 T_j(x)=x+h_jv_j\one_{\{c_j\}}(x),\qquad
 \mu_j=(T_j)_\#\rho,\qquad
 \pi_j=(\operatorname{Id},T_j)_\#\rho.
\]
The truncated transportation cost of $\pi_j$ is
\[
 u_j=w_jp_jv_j.
\]

For all sufficiently large $j$, both $c_j$ and
$T_j(c_j)$ are at distance at least
$\ell_j=c'2^{-j}$ from the sets $S_k$ with $k\ne j$,
where $c'>0$ is an absolute constant.
The contributions of these sets to the normalizing
function and to the absolute drift numerator divided
by $h_j$ are bounded by
\[
 \sup_{t\ge\ell_j/h_j}(1+t)e^{-t^2/2}
 \le C e^{-\ell_j^2/(4h_j^2)}
 =o(w_jp_j).
\]
At $c_j$, the contributions to the drift numerator
from the two atoms $c_j\pm h_jR_j$ cancel, and
\[
 Z_{h_j,\rho}(c_j)
 =w_jp_j(2-p_j+o(1)).
\]
Consequently,
\[
 b_{h_j,\rho}(c_j)=o(h_j).
\]

At $T_j(c_j)=c_j+h_jv_j$, the normalizing function
for $\mu_j$ satisfies
\begin{align*}
 \frac{Z_{h_j,\mu_j}(T_j(c_j))}{w_jp_j}
 &=1+(1-p_j)e^{-v_j^2/2}\cosh(R_jv_j)+o(1)\\
 &=2+o(1).
\end{align*}
The corresponding drift numerator satisfies
\begin{align*}
 &\frac{1}{h_jw_jp_j}
 \int_{\R}(y-T_j(c_j))
 K_{h_j}(T_j(c_j)-y)\,\dd\mu_j(y)\\
 &\quad=(1-p_j)e^{-v_j^2/2}
 \left[R_j\sinh(R_jv_j)-v_j\cosh(R_jv_j)\right]
 +o(1)\\
 &\quad=1+o(1),
\end{align*}
since $R_jv_j=R_j^{-1}$. Thus
\[
 b_{h_j,\mu_j}(T_j(c_j))-b_{h_j,\rho}(c_j)
 =h_j(1/2+o(1)).
\]
On the other hand,
\[
 \log(e/u_j)=\frac{R_j^2}{2}
 +O(R_j+\log R_j).
\]
Since $\pi_j$ assigns mass $w_jp_j$ to the pair
$(c_j,T_j(c_j))$, we obtain
\begin{align*}
 &\int_{\R\times\R}
 |b_{h_j,\rho}(x)-b_{h_j,\mu_j}(y)|
 \,\dd\pi_j(x,y)\\
 &\qquad\ge
 w_jp_j|b_{h_j,\mu_j}(T_j(c_j))-b_{h_j,\rho}(c_j)|\\
 &\qquad\ge ch_ju_j\log(e/u_j)
 =ch_j\Omega(u_j).
\end{align*}
Discarding finitely many indices and reindexing if
necessary gives the first assertion.

After a discrete update of step size $\eta$, the
displacement of this pair, divided by $h_j$, is
\[
 v_j+\eta(1/2+o(1)).
\]
For each fixed $0<\eta\le1$, the pair therefore
contributes at least $c\eta w_jp_j$ to the truncated
transportation cost of $\pi_j^+$ for all sufficiently
large $j$. Since
\[
 w_jp_j=u_jR_j^2\ge c'\Omega(u_j),
\]
the second assertion follows.
\end{proof}

Combining Theorem~\ref{thm:basic} with the empirical
approximation estimates of Proposition~\ref{prop:multiscale}
gives the following corollary.

\begin{corollary}\label{cor:empirical-concavity}
Let $\rho_0\in\mathcal P_1(\R^d)$ and consider the
particle and mean-field systems with i.i.d.\
initialization from $\rho_0$ and a common admissible
deterministic schedule. Let $g>0$ be an upper bound
for its bandwidths. For $N\ge2$, define
\begin{equation}\label{eq:vn}
 v_N=
 \begin{cases}
 \min\left\{
 1,\,
 C_d(1+m_1(\rho_0)/g)\Psi_d(N),\,
 C_d(1+m_1(\rho_0))\Psi_d(Ng^d)
 \right\},&0<g\le1,\\[3pt]
 \min\left\{
 1,\,
 C_d(1+m_1(\rho_0)/g)\Psi_d(N)
 \right\},&g>1,
 \end{cases}
\end{equation}
where $C_d>0$ is a sufficiently large dimensional
constant. Then, for every $R\ge1$,
\begin{equation}\label{eq:jensen-empirical}
 \mathcal E_{\mathfrak a,N}
 \le (g+2R)v_N+4M_{\rho_0}(R)+gB_{\mathfrak a}(v_N).
\end{equation}
If, in addition, $\rho_0\in\mathcal P_q(\R^d)$ for
some $q>1$, then
\begin{equation}\label{eq:jensen-moment}
 \begin{aligned}
 \mathcal E_{\mathfrak a,N}
 &\le (g+2)v_N+
 C_qm_q(\rho_0)^{1/q}v_N^{1-1/q}\\
 &\quad+gB_{\mathfrak a}(v_N).
 \end{aligned}
\end{equation}
\end{corollary}
\begin{proof}
Let $\pi_N$ be the optimal coupling of $\mu_0^N$
and $\rho_0$ for the cost $c_g$, selected according
to Lemma~\ref{lem:initial-selection}, and put
\[
 u_0=\int_{\R^d\times\R^d}c_g(x,y)\,\dd\pi_N(x,y).
\]
Dilation by \(D_g(x)=x/g\) changes the cost \(c_g\) to \(c_1\)
and the first moment of the mean-field law to \(m_1(\rho_0)/g\).
Thus Proposition~\ref{prop:multiscale} with truncation parameter $g=1$ gives
\(\E u_0\le C_d(1+m_1(\rho_0)/g)\Psi_d(N)\).
If \(g\le1\), its direct application with truncation parameter $g$ gives
\(\E u_0\le C_d(1+m_1(\rho_0))\Psi_d(Ng^d)\).
Together with \(u_0\le1\), these give \(\E u_0\le v_N\).
Equation~\eqref{eq:initial-truncation} yields
\[
 \E D^0\le(g+2R)v_N+4M_{\rho_0}(R).
\]
By \eqref{eq:path-coupling} and \eqref{eq:jensen-cost},
\[
 \mathcal E_{\mathfrak a,N}
 \le\E D^*
 \le\E D^0+gB_{\mathfrak a}(\E u_0)
 \le\E D^0+gB_{\mathfrak a}(v_N).
\]
This proves \eqref{eq:jensen-empirical}.
To obtain \eqref{eq:jensen-moment}, note that
\[
 M_{\rho_0}(R)\le m_q(\rho_0)R^{1-q}.
\]
Choosing
\[
 R=\max\left\{1,
 \left(\frac{m_q(\rho_0)}{v_N}\right)^{1/q}
 \right\},
\]
we obtain
\[
 2Rv_N+4M_{\rho_0}(R)
 \le2v_N+C_q m_q(\rho_0)^{1/q}v_N^{1-1/q}.
\]
This yields \eqref{eq:jensen-moment}, including $m_q(\rho_0)=0$.
\end{proof}

\begin{remark}\label{rem:jensen-W1}
Under the hypotheses of Corollary~\ref{cor:empirical-concavity},
suppose that $\widehat A_N$ is a deterministic upper bound
for $\E W_1(\mu_0^N,\rho_0)$.
For a $W_1$-optimal coupling selected according to
Lemma~\ref{lem:initial-selection}, we have
\[
 \E D^0=\E W_1(\mu_0^N,\rho_0)\le\widehat A_N,
 \qquad
 \E u_0\le\min\{1,\widehat A_N/g\}.
\]
Consequently, \eqref{eq:path-coupling},
\eqref{eq:jensen-cost} and the monotonicity of
$B_{\mathfrak a}$ give
\begin{equation}\label{eq:jensen-ordinary}
 \mathcal E_{\mathfrak a,N}
 \le\widehat A_N+
 gB_{\mathfrak a}(\min\{1,\widehat A_N/g\}).
\end{equation}
One may take the minimum of the upper bounds in
\eqref{eq:jensen-ordinary} and \eqref{eq:jensen-empirical}.
\end{remark}

We next compare the interacting particle trajectories with
the mean-field characteristics having the same initial
observations. The initial discrepancy is zero, and the
additional error in the drift is controlled by
Lemma~\ref{lem:force}.

\begin{theorem}[Comparison of particle and mean-field trajectories]
\label{thm:forced}
Let $\rho_0\in\mathcal P_1(\R^d)$ and $N\ge2$.
Consider the particle trajectories $X_{\mathfrak a,i}^N$
and the mean-field trajectories $Y_{\mathfrak a,i}$
with the same i.i.d.\ initial observations
$X_1^0,\ldots,X_N^0$ of law $\rho_0$.
Suppose that their common admissible deterministic
schedule has bandwidths bounded above by $g\in(0,1]$.

Put
\begin{equation}\label{eq:forcing}
 \begin{aligned}
 m(r)&=1+m_1(\rho_{\mathfrak a,r})
 \le1+m_1(\rho_0)+C_dH(r),\\
 a(r)&=C_d\frac{h(r)}{g}
 F\left(\min\{1,C_dm(r)\Psi_d(Nh(r)^d)\}\right),\\
 A&=\int_{I_{\mathfrak a}}a(r)\,
 \dd\vartheta_{\mathfrak a}(r),
 \end{aligned}
\end{equation}
where the dimensional constants in the definition of $a$
are chosen sufficiently large. If $A\le1$, then
\begin{equation}\label{eq:labcommon-sharp}
 \mathcal D_{\mathfrak a,N}
 \le g\left[A+B_{\mathfrak a}(A)\right].
\end{equation}
In particular,
\begin{equation}\label{eq:labcommon}
 \mathcal D_{\mathfrak a,N}
 \le g\left[
 f_{T_{\mathfrak a}}(A)+
 C_d(T_{\mathfrak a}-\tau(A))_+
 \right].
\end{equation}

In discrete time, if the untruncated recursion
\[
 \widetilde U_0=A,\qquad
 \widetilde U_{k+1}=
 \widetilde U_k+C_d\eta_k\Omega(\widetilde U_k)
\]
satisfies $\widetilde U_k\le1$ for every $0\le k\le L$,
then
\[
 \mathcal D_{\mathrm D,N}\le g\widetilde U_L.
\]
All constants in these estimates depend only on $d$.
The path-space estimate \eqref{eq:path-chaos} holds
for every $1\le m\le N$.
\end{theorem}
\begin{proof}
We use the common initial sample for $X_i,Y_i$ and write $\widehat\rho_r=N^{-1}\sum_i\delta_{Y_i(r)}$. For $h=h(r)$, let
\begin{align*}
 L_i(r)&=|b_{h,\mu^N_r}(X_i(r))-b_{h,\widehat\rho_r}(Y_i(r))|,\\
 R_i(r)&=|b_{h,\widehat\rho_r}(Y_i(r))-b_{h,\rho_r}(Y_i(r))|,\\
 u(r)&=\E c_g(X_1(r),Y_1(r)).
\end{align*}
For each realization, $N^{-1}\sum_{i=1}^N\delta_{(X_i^N(r),Y_i(r))}$ couples the two empirical measures. Exchangeability, \eqref{eq:capped}, concavity of $\Omega$ and \eqref{eq:scalemod} give
\begin{align*}
 \E L_1(r)&=\E\frac1N\sum_i L_i(r)\\
  &\le C_dh\E\Omega\left(
 \frac1N\sum_{i=1}^N c_h(X_i(r),Y_i(r))
 \right)\\
 &\le C_d g\Omega(u(r)).
\end{align*}
For every deterministic index $r$,
$\operatorname{Law}(Y_1(r),\ldots,Y_N(r))=\rho_r^{\otimes N}$.
Lemma~\ref{lem:force} therefore gives $\E R_1(r)\le ga(r)$.
In either time model, \eqref{eq:drift-path-moments}
with $p=1$ gives
\begin{align*}
 m_1(\rho_r)
 &\le m_1(\rho_0)+
 \int_{[0,r)}\int_{\R^d}
 |b_{h(v),\rho_v}(x)|\,\dd\rho_v(x)
 \,\dd\vartheta_{\mathfrak a}(v)\\
 &\le m_1(\rho_0)+C_dH(r).
\end{align*}
This proves the moment bound in \eqref{eq:forcing}.
Since $X_1^0=Y_1^0$, integration of the difference
of the velocities in continuous time, or summation
of the differences of the increments in discrete time,
gives
\begin{align*}
 \mathcal D_{\mathfrak a,N}
 &\le\int_{I_{\mathfrak a}}
 \E\left[L_1(r)+R_1(r)\right]\,
 \dd\vartheta_{\mathfrak a}(r)\\
 &\le C_dg\int_{I_{\mathfrak a}}
 \Omega(u(r))\,\dd\vartheta_{\mathfrak a}(r)+gA.
\end{align*}
Thus
\begin{equation}\label{eq:forceuncap}
 g^{-1}\mathcal D_{\mathfrak a,N}
 \le A+C_d\int_{I_{\mathfrak a}}
 \Omega(u(r))\,\dd\vartheta_{\mathfrak a}(r).
\end{equation}

Consider first continuous time. Since
$z\mapsto\min\{1,|z|/g\}$ is $1/g$-Lipschitz
and the velocities are integrable, $u$ is absolutely
continuous and satisfies
\begin{equation}\label{eq:forcedC}
 u'(t)\le C_d\Omega(u(t))+a(t)
 \qquad\text{for almost every }t\in[0,T],
\end{equation}
with $u(0)=0$. Define
\[
 w(t):=u(t)+\int_t^T a(r)\,\dd r.
\]
Since $u(t)\le\min\{1,w(t)\}$, we have
\[
 w'(t)\le C_d\Omega(u(t))
 \le C_d\Omega(\min\{1,w(t)\}),
 \qquad w(0)=A.
\]
By the scalar comparison established in the proof of
Theorem~\ref{thm:basic}, it follows that
$w(t)\le z_A(t)$ and hence
\[
 u(t)\le\min\{1,w(t)\}
 \le f_t(A).
\]
This also holds when $A=0$, by comparison with
positive initial values and passage to the limit.
Substituting into \eqref{eq:forceuncap} gives
\[
 g^{-1}\mathcal D_{\mathrm C,N}
 \le A+C_d\int_0^T\Omega(f_t(A))\,\dd t
 =A+B_T(A).
\]

In discrete time, the same Lipschitz estimate gives
\begin{equation}\label{eq:forcedD}
 u_{k+1}\le
 u_k+C_d\eta_k\Omega(u_k)+\eta_ka_k,
 \qquad u_0=0.
\end{equation}
Put
\[
 w_k:=u_k+\sum_{j=k}^{L-1}\eta_ja_j.
\]
Then $w_0=A$ and
\[
 w_{k+1}\le
 w_k+C_d\eta_k\Omega(u_k).
\]
Since $u_k\le\min\{1,w_k\}$, it follows that
\[
 \min\{1,w_{k+1}\}
 \le\min\left\{1,\min\{1,w_k\}
 +C_d\eta_k\Omega(\min\{1,w_k\})\right\}.
\]
By induction and the definition of $U_k$ in
\eqref{eq:comparison-disc}, we obtain
\[
 u_k\le\min\{1,w_k\}\le U_k(A).
\]
Consequently, \eqref{eq:forceuncap} gives
\[
 g^{-1}\mathcal D_{\mathrm D,N}
 \le A+C_d\sum_{k<L}\eta_k\Omega(U_k(A))
 =A+B_{\mathrm D,L}(A).
\]
This proves \eqref{eq:labcommon-sharp} in both models.
The estimate \eqref{eq:labcommon} follows immediately
from \eqref{eq:basic}.

If the untruncated discrete sequence $\widetilde U_k$
in the statement remains in $[0,1]$, then
$U_k(A)=\widetilde U_k$ for every $0\le k\le L$.
Summing its increments gives
\[
 A+B_{\mathrm D,L}(A)
 =A+C_d\sum_{k<L}\eta_k\Omega(\widetilde U_k)
 =\widetilde U_L.
\]
Hence $\mathcal D_{\mathrm D,N}\le g\widetilde U_L$.

Finally, the path-space estimate \eqref{eq:path-chaos}
follows from the coupling of the particle trajectories
with the independent mean-field trajectories, as
established in Section~\ref{sec:couplings}.
\end{proof}

\begin{proof}[Proof of Theorem~\ref{thm:fixed}]
Existence and uniqueness follow from
Theorem~\ref{thm:euler}. Let $\pi$ be a $W_1$-optimal
coupling of the initial laws $\rho_0$ and $\nu_0$.
Then
\[
 D^0=D=W_1(\rho_0,\nu_0),\qquad
 u_0=\int_{\R^d\times\R^d}c_h(x,y)\,\dd\pi(x,y)
 \le\min\{1,D/h\}.
\]
By Theorem~\ref{thm:basic}, with $g=h$, and the
monotonicity of $T\mapsto B_T(u_0)$,
\begin{align*}
 D^*&\le D+h\big[f_T(u_0)-u_0+C_d(T-\tau(u_0))_+\big]\\
 &\le D+h(1+C_dT) f_T(u_0)\\
 &\le D+e(1+C_dT)h^{1-\gamma}D^\gamma.
\end{align*}
The term $(T-\tau(u_0))_+$ vanishes unless $f_T(u_0)=1$.
A single sufficiently large dimensional constant in the scalar
comparison gives \eqref{eq:fixed-stability}: for $D\le h$ its
power term increases if $\gamma$ is decreased, while for $D>h$
the bound $h(1+C_dT)\le(1+C_dT)h^{1-\gamma}D^\gamma$ applies.
Since $E_{\mathfrak a,N}\le D^*$ with
$D=W_1(\mu_0^N,\rho_0)$, the initial Wasserstein law of large numbers
and
\[
 \mathcal E_{\mathfrak a,N}\le \E D+
 C_d(1+T)h^{1-\gamma}(\E D)^\gamma
\]
give convergence in mean; the pathwise stability bound gives
almost-sure convergence.

The dilation $x=hz$ changes the bandwidth to one, multiplies
the trajectory error by $h$ when scaled back, and leaves the total
time and step sizes unchanged. In the dilated variables
$m(r)\le1+h^{-1}m_1(\rho_0)+C_dT$. Thus \eqref{eq:forcing} gives
$A\le C F(\min(1,C\Psi_d(N)))$. For all sufficiently large $N$,
$f_T(A)<1$ and \eqref{eq:labcommon} gives
$\mathcal D_{\mathfrak a,N}\le ehA^\gamma$.
Since $F(\min(1,C\Psi_1(N)))=O(N^{-1/2}\log(eN))$ and
$F(\min(1,C\Psi_d(N)))=O(N^{-1/(d+1)}\sqrt{\log(eN)})$ for
$d\ge2$, we obtain
\begin{equation}\label{eq:fixed-endpoint}
 \mathcal D_{\mathfrak a,N}\le
 \begin{cases} C N^{-\gamma/2}(\log(eN))^\gamma,&d=1,\\
 C N^{-\gamma/(d+1)}(\log(eN))^{\gamma/2},&d\ge2.
 \end{cases}
\end{equation}
Here $C$ depends on $d,h,T,m_1(\rho_0)$.
The same bound holds for the finitely many smaller $N$ after
enlarging $C$, by \eqref{eq:travel}. This proves
\eqref{eq:fixed-label} for every stated $a$. The coupling
in Theorem~\ref{thm:forced} gives \eqref{eq:path-chaos}.

Let $q>1$ and
$0<\alpha<\min\{1/\max(d,2),1-1/q\}$.
Choose $q'\in(1,q)$ such that $1-1/q'>\alpha$ and
\[
 q'\ne
 \begin{cases}
 2,&d=1,2,\\
 d/(d-1),&d\ge3.
 \end{cases}
\]
Since $\rho_0\in\mathcal P_{q'}(\R^d)$,
the empirical $W_1$ estimate of
\cite[Theorem~1]{FG} gives
\[
 \E D\le C_{d,q'}m_{q'}(\rho_0)^{1/q'}\left[a_d(N)+N^{-(q'-1)/q'}\right],\quad
 a_d(N)=\begin{cases}N^{-1/2}&d=1,\\N^{-1/2}\log(1+N)&d=2,\\N^{-1/d}&d\ge3.\end{cases}
\]
With $M_q=m_q(\rho_0)^{1/q}$, the preceding bound is
$\E D\le CM_qN^{-\alpha}$. Consequently
\[
 \mathcal E_{\mathfrak a,N}
 \le CM_qN^{-\alpha}
    +C_{d,h,T}(M_qN^{-\alpha})^\gamma
 \le C_{d,q,\alpha,h,T}(1+M_q)N^{-\alpha\gamma},
\]
since $M_q^\gamma\le1+M_q$. If $m_q=0$, both initial laws and
their evolutions are the same point mass.
\end{proof}

\begin{corollary}\label{cor:local-drift}
Fix $h,R,M>0$. There exists a constant
$C=C(d,h,R,M)>0$ such that, for any
$\mu,\nu\in\mathcal P_1(\R^d)$ with $m_1(\nu)\le M$,
\begin{equation}\label{eq:local-drift-stability}
 \sup_{|x|\le R}|b_{h,\mu}(x)-b_{h,\nu}(x)|
 \le C W_1(\mu,\nu).
\end{equation}
In particular, under the hypotheses of
Theorem~\ref{thm:fixed}, for every $R>0$ there exists
$C=C(d,h,T,R,m_1(\rho_0))>0$ such that
\begin{equation}\label{eq:local-drift-convergence}
 \sup_{r\in I_{\mathfrak a}}\sup_{|x|\le R}
 |b_{h,\mu_{\mathfrak a,r}^N}(x)
   -b_{h,\rho_{\mathfrak a,r}}(x)|
 \le C E_{\mathfrak a,N}
\end{equation}
almost surely. Consequently, the left-hand side of
\eqref{eq:local-drift-convergence} converges to zero
in $L^1$ and almost surely.
\end{corollary}

\begin{proof}
We first observe that, for every
$\mu\in\mathcal P_1(\R^d)$ and $x\in\R^d$,
\[
 |b_{h,\mu}(x)|\le |x|+m_1(\mu).
\]
Indeed, put $u(y)=|y-x|$ and $w(y)=K_h(x-y)$.
Since $w$ is a nonincreasing function of $u$,
\begin{align*}
 &2\left(
 \int uw\,\dd\mu
 -\int u\,\dd\mu\int w\,\dd\mu
 \right)\\
 &\qquad=
 \iint (u(y)-u(z))(w(y)-w(z))
 \,\dd\mu(y)\,\dd\mu(z)
 \le0.
\end{align*}
Consequently,
\[
 |b_{h,\mu}(x)|
 \le\frac{\int uw\,\dd\mu}{\int w\,\dd\mu}
 \le\int u\,\dd\mu
 \le|x|+m_1(\mu).
\]

Now suppose that $m_1(\nu)\le M$ and write
$D=W_1(\mu,\nu)$. By Markov's inequality,
$\nu(B_{2M})\ge1/2$, so that for $|x|\le R$,
\[
 Z_{h,\nu}(x)
 \ge\frac12
 \exp\left(-\frac{(R+2M)^2}{2h^2}\right)
 =:c_{h,R,M}>0.
\]
Put
\[
 L_h=\operatorname{Lip}(K_h),\qquad
 J_h=\operatorname{Lip}(\nabla K_h).
\]
Both constants are finite. By integration against
an optimal coupling of $\mu$ and $\nu$,
\begin{align*}
 |Z_{h,\mu}(x)-Z_{h,\nu}(x)|
 &\le\min\{1,L_hD\},\\
 |\nabla Z_{h,\mu}(x)-\nabla Z_{h,\nu}(x)|
 &\le J_hD.
\end{align*}
The first estimate also uses $0<Z_{h,\mu},Z_{h,\nu}\le1$.
Moreover, $m_1(\mu)\le m_1(\nu)+D\le M+D$.

Using $Z_{h,\mu}b_{h,\mu}=h^2\nabla Z_{h,\mu}$,
we obtain
\begin{align*}
 Z_{h,\nu}(b_{h,\mu}-b_{h,\nu})
 &=h^2(\nabla Z_{h,\mu}-\nabla Z_{h,\nu})\\
 &\quad+(Z_{h,\nu}-Z_{h,\mu})b_{h,\mu}.
\end{align*}
Hence, for $|x|\le R$,
\begin{align*}
 c_{h,R,M}|b_{h,\mu}(x)-b_{h,\nu}(x)|
 &\le h^2J_hD+(R+M+D)\min\{1,L_hD\}\\
 &\le \bigl(h^2J_h+(R+M)L_h+1\bigr)D.
\end{align*}
This proves \eqref{eq:local-drift-stability}.

For the mean-field evolution,
\eqref{eq:drift-path-moments} gives
\[
 \sup_{r\in I_{\mathfrak a}}m_1(\rho_{\mathfrak a,r})
 \le m_1(\rho_0)+C_dhT.
\]
Thus \eqref{eq:local-drift-stability} applies uniformly
over $r\in I_{\mathfrak a}$ with
$\mu=\mu_{\mathfrak a,r}^N$ and
$\nu=\rho_{\mathfrak a,r}$, giving
\eqref{eq:local-drift-convergence}.
The convergence assertions now follow from
Theorem~\ref{thm:fixed}.
\end{proof}

\begin{remark}\label{rem:fixed-all-h}
Let $\rho_0\in\mathcal P_q(\R^d)$ for some $q>1$.
Choose $q'\in(1,q)$ satisfying $q'\ne2$ if $d\le2$
and $q'\ne d/(d-1)$ if $d\ge3$. By
\cite[Theorem~1]{FG}, the quantity
\[
 \widehat A_N=
 C_{d,q'}m_q(\rho_0)^{1/q}
 \left[a_d(N)+N^{-(q'-1)/q'}\right],
\]
where $a_d(N)$ is defined in the proof of
Theorem~\ref{thm:fixed}, is an upper bound for
$\E W_1(\mu_0^N,\rho_0)$.
For every constant bandwidth $h>0$ and every schedule
with total time at most $T<\infty$,
\eqref{eq:fixed-stability} and Jensen's inequality give
\[
 \mathcal E_{\mathfrak a,N}
 \le\widehat A_N+
 C_d(1+T)h^{1-e^{-C_dT}}
 \widehat A_N^{e^{-C_dT}}.
\]
Alternatively, \eqref{eq:jensen-ordinary} gives
\[
 \mathcal E_{\mathfrak a,N}
 \le\widehat A_N+
 hB_{\mathfrak a}(\min\{1,\widehat A_N/h\}).
\]
Both estimates hold when $h$ and $T$ depend
deterministically on $N$. In discrete time, the
second estimate retains the dependence on the
individual step sizes through $B_{\mathrm D,L}$.
\end{remark}

\subsection{Joint limits for initial laws with finite first moment}
\label{sec:discrete}

\begin{proof}[Proof of Theorem~\ref{cor:univ}]
If the total time is zero, then
\[
 \mathcal D_{\mathfrak a,N}=0,\qquad
 E_{\mathfrak a,N}=W_1(\mu_0^N,\rho_0).
\]
The empirical Wasserstein law of large numbers
established in Section~\ref{sec:sampling} gives
convergence in $L^1$ and almost surely. Uniform
convergence in mean over families with uniformly
vanishing first-moment tails follows from
\eqref{eq:jensen-empirical} with $g=1$ and
$B_{\mathfrak a}=0$.

We henceforth consider schedules with positive
total time and fix $M<\infty$ such that
$m_1(\rho_0)\le M$. All estimates below are uniform
over initial laws satisfying this moment bound,
unless otherwise indicated.

Since $h_{\min,N}\le g_N\le1$ and
$\log(h_{\min,N}^{-1})=o(\log N)$, we have
\[
 Nh_{\min,N}^d=N^{1-o(1)}.
\]
By \eqref{eq:psi}, it follows that
\[
 \sup_r\Psi_d(Nh(r)^d)\le N^{-p+o(1)},
 \qquad
 \Psi_d(Ng_N^d)\le N^{-p+o(1)}.
\]
Let $\pi_N$ be the optimal coupling of $\mu_0^N$
and $\rho_0$ for the cost $c_{g_N}$, selected
according to Lemma~\ref{lem:initial-selection}.
Put
\[
 u_0=\int_{\R^d\times\R^d}c_{g_N}(x,y)\,
 \dd\pi_N(x,y),
\]
and let $v_N$ be defined by \eqref{eq:vn} with
$g=g_N$. Then
\[
 \E u_0\le v_N\le N^{-p+o(1)}.
\]

Next, let $A$ be the quantity defined by
\eqref{eq:forcing}, again with $g=g_N$.
In both regimes of the theorem,
$T_{\mathfrak a}=O(\log N)$, since
$T_{\mathrm D}\le L_N$ in discrete time.
Moreover,
\[
 \begin{aligned}
 m(r)
 &\le1+m_1(\rho_0)+C_dH(r)\\
 &\le1+M+C_dg_NT_{\mathfrak a}\\
 &\le C_{d,M}(1+T_{\mathfrak a}).
 \end{aligned}
\]
Using $h(r)/g_N\le1$ in \eqref{eq:forcing}
and the monotonicity of $F$, we obtain
\[
 \begin{aligned}
 A
 &\le C_dT_{\mathfrak a}
 F\left(\min\left\{1,
 C_d\sup_r m(r)\Psi_d(Nh(r)^d)
 \right\}\right)\\
 &\le N^{-p+o(1)}.
 \end{aligned}
\]
Indeed, $T_{\mathfrak a}$ and $\sup_r m(r)$
are $N^{o(1)}$, and
$F(q)=q\sqrt{\log(e/q)}$ for $0<q\le1$.

Consequently, for every fixed $0<a<p$, we have
\[
 v_N\le\frac12N^{-a},\qquad
 A\le N^{-a}
\]
for all sufficiently large $N$.
The threshold is uniform over
$m_1(\rho_0)\le M$.
Since $u_0=W_{1,g_N}^{\rm cap}(\mu_0^N,\rho_0)$,
the concentration estimate \eqref{eq:capconcentration}
gives
\[
 \PP\{u_0>N^{-a}\}
 \le\exp\left(-\frac12N^{1-2a}\right).
\]

\medskip
\noindent\textup{Proof of (i).}
Put $\gamma_N=e^{-C_dT_{\mathfrak a}}$.
Under the assumed bound on the total time,
\[
 \gamma_N\ge(\log N)^{-C_dc}.
\]
Therefore,
\[
 \begin{aligned}
 f_{T_{\mathfrak a}}(N^{-a})
 &\le e\exp(-a\gamma_N\log N)\\
 &\le e\exp\left[-a(\log N)^{1-C_dc}\right].
 \end{aligned}
\]
Since $C_dc<1$, this upper bound tends to zero.
In particular,
$f_{T_{\mathfrak a}}(N^{-a})<1$ for all sufficiently
large $N$. By \eqref{eq:basic},
\[
 B_{\mathfrak a}(N^{-a})
 \le B_{T_{\mathfrak a}}(N^{-a})
 =f_{T_{\mathfrak a}}(N^{-a})-N^{-a}.
\]
As $A\le N^{-a}$, Theorem~\ref{thm:forced}
and the monotonicity of the comparison functions give
\begin{align*}
 \mathcal D_{\mathfrak a,N}
 &\le g_N\left[A+B_{\mathfrak a}(A)\right]\\
 &\le g_N\left[N^{-a}
              +B_{T_{\mathfrak a}}(N^{-a})\right]\\
 &=g_Nf_{T_{\mathfrak a}}(N^{-a})\\
 &\le eg_N
 \exp\left[-a(\log N)^{1-C_dc}\right].
\end{align*}
If instead $T_{\mathfrak a}\le T_0<\infty$,
then $\gamma_N\ge e^{-C_dT_0}$, and the same
argument gives
\[
 \mathcal D_{\mathfrak a,N}
 \le eg_NN^{-ae^{-C_dT_0}}.
\]
This proves the trajectory estimates in \textup{(i)}.

\medskip
\noindent\textup{Proof of (ii).}
We now use the discrete comparison functions
directly. Choose
\[
 a=p-\epsilon/2,\qquad \delta=\epsilon/4.
\]
For $0\le k\le L_N$, define
\begin{equation}\label{eq:scalarproduct}
 V_k=N^{-a}
 \prod_{j<k}\left[1+C_d\eta_j(1+a\log N)\right],
\end{equation}
where the empty product is one.
By \eqref{eq:layerbound} and $\eta_j\le1$,
\begin{align*}
 \log V_k
 &\le-a\log N+
 L_N\log\left(1+C_d(1+a\log N)\right)\\
 &\le-a\log N+
 L_N\left[\log\log N+O_d(1)\right]\\
 &\le-\frac{\epsilon}{2}\log N
 +O_d\left(\frac{\log N}{\log\log N}\right)\\
 &\le-\delta\log N
\end{align*}
for all sufficiently large $N$.
In particular,
\[
 N^{-a}\le V_k\le N^{-\delta}<1
 \qquad(0\le k\le L_N).
\]

Since $V_k\ge N^{-a}$, we have
\[
 \Omega(V_k)
 =V_k\log(e/V_k)
 \le V_k(1+a\log N).
\]
It follows that
\[
 V_k+C_d\eta_k\Omega(V_k)\le V_{k+1}.
\]
The function $v\mapsto v+C_d\eta_k\Omega(v)$
is nondecreasing on $[0,1]$. Hence, for every
$0\le v\le N^{-a}$, induction gives
\[
 U_k(v)\le V_k\le N^{-\delta}
 \qquad(0\le k\le L_N).
\]
Moreover, the induction shows that the iterates
remain strictly below one even before taking the
minimum with one in \eqref{eq:comparison-disc}.
Thus
\[
 \begin{aligned}
 B_{\mathrm D,L_N}(v)
 &=C_d\sum_{k<L_N}\eta_k\Omega(U_k(v))\\
 &=U_{L_N}(v)-v\\
 &\le N^{-\delta}.
 \end{aligned}
\]
In particular, taking $v=A\le N^{-a}$ and
using Theorem~\ref{thm:forced}, we obtain
\[
 \mathcal D_{\mathrm D,N}
 \le g_N\left[A+B_{\mathrm D,L_N}(A)\right]
 =g_NU_{L_N}(A)
 \le g_NN^{-\delta}.
\]
This proves \eqref{eq:labelD}.

More generally, for fixed $a,\delta>0$, the same
argument applies whenever the product in
\eqref{eq:scalarproduct} satisfies
\[
 V_{L_N}\le N^{-\delta}.
\]
Under this condition,
$B_{\mathrm D,L_N}(v)\le N^{-\delta}$
for every $0\le v\le N^{-a}$, and
$\mathcal D_{\mathrm D,N}\le g_NN^{-\delta}$
whenever $A\le N^{-a}$.

\medskip
\noindent\textup{Convergence of the empirical measures.}
In both regimes, with the corresponding choice
of $a\in(0,p)$, we have proved that
\[
 B_{\mathfrak a}(N^{-a})\longrightarrow0.
\]
Since $a<p\le1/2$, the probability bounds for
$\{u_0>N^{-a}\}$ are summable. The Borel--Cantelli
lemma therefore gives $u_0\le N^{-a}$ for all
sufficiently large $N$, almost surely.

On this event, \eqref{eq:initial-truncation},
with $R_N=N^{a/2}$ and $g_N\le1$, yields
\[
 D^0\le3N^{-a/2}
 +2\int_{|x|>R_N}|x|\,\dd\mu_0^N(x)
 +2M_{\rho_0}(R_N).
\]
By \eqref{eq:moving-tail}, the right-hand side
tends to zero almost surely. Consequently,
\eqref{eq:path-coupling} and
\eqref{eq:basic-jensen} give, almost surely
for all sufficiently large $N$,
\[
 E_{\mathfrak a,N}
 \le D^0+g_NB_{\mathfrak a}(N^{-a})
 \longrightarrow0.
\]

For convergence in mean, apply
\eqref{eq:jensen-empirical} with $R=R_N$ and
use $v_N\le N^{-a}$ to obtain
\[
 \begin{aligned}
 \mathcal E_{\mathfrak a,N}
 &\le3N^{-a/2}
 +4M_{\rho_0}(N^{a/2})
 +g_NB_{\mathfrak a}(N^{-a})\\
 &\longrightarrow0.
 \end{aligned}
\]
If $\mathcal F\subset\mathcal P_1(\R^d)$ satisfies
$\sup_{\rho\in\mathcal F}M_\rho(R)\to0$ as
$R\to\infty$, then
\[
 \sup_{\rho\in\mathcal F}m_1(\rho)
 \le R+\sup_{\rho\in\mathcal F}M_\rho(R)<\infty
\]
for some fixed $R$. All the preceding estimates
therefore hold uniformly over $\mathcal F$, and
the displayed estimate gives uniform convergence
in mean.

It remains to prove the assertions concerning inverse
temperatures. We establish them for variable bandwidths
as well. Suppose that $0<h(r)\le g_N\le1$ and that
$s_{\mathfrak a}\le\kappa$ for some $\kappa>0$.
By the definition of $s_{\mathfrak a}$,
\[
 h_{\min,N}^2T_{\mathfrak a}
 \le\int_{I_{\mathfrak a}}h(r)^2\,
 \dd\vartheta_{\mathfrak a}(r)
 =s_{\mathfrak a}\le\kappa.
\]
Consequently,
$T_{\mathfrak a}\le\kappa h_{\min,N}^{-2}$.

In particular, Theorem~\ref{cor:univ}\textup{(i)}
applies when
\[
 h_{\min,N}^{-2}\le c_{d,\kappa}\log\log N,
 \qquad C_d\kappa c_{d,\kappa}<1.
\]
In discrete time, if $\eta_k\ge\eta_0>0$ for every
$0\le k<L_N$, then
\[
 \eta_0L_N\le T_{\mathrm D}
 \le\kappa h_{\min,N}^{-2}.
\]
Writing $p=1/(d+1)$, we see that
\eqref{eq:layerbound} follows from
\begin{equation}\label{eq:betaD}
 h_{\min,N}^{-2}
 \le\frac{\eta_0}{\kappa}(p-\epsilon)
 \frac{\log N}{\log\log N},
 \qquad 0<\epsilon<p.
\end{equation}
In both cases the condition
$\log(h_{\min,N}^{-1})=o(\log N)$
is automatically satisfied. For constant bandwidths,
$h_{\min,N}^{-2}=\beta_N$, which gives the remaining
assertions of the theorem.
\end{proof}

The difference between the continuous and discrete
comparison estimates can also be seen by a logarithmic
change of variables. For $0<u\le1$, put
\[
 x_k=\log(e/U_k(u)).
\]
As long as the minimum with one in
\eqref{eq:comparison-disc} is unnecessary,
\begin{align*}
 U_{k+1}(u)
 &=U_k(u)\left[1+C_d\eta_k\log(e/U_k(u))\right]\\
 &=U_k(u)(1+C_d\eta_k x_k).
\end{align*}
Taking logarithms gives
\begin{equation}\label{eq:logscalar}
 x_{k+1}=x_k-\log(1+C_d\eta_kx_k).
\end{equation}
In continuous time, putting $x(t)=\log(e/z_u(t))$,
where $z_u$ is the scalar solution in the proof of
Theorem~\ref{thm:basic}, gives
\[
 x'(t)=-C_dx(t)
\]
before $z_u$ reaches one.

The dependence of the empirical Wasserstein error on
the first-moment tails is given by
\eqref{eq:jensen-empirical}, which holds for every
$R\ge1$ under the hypotheses of
Corollary~\ref{cor:empirical-concavity}.
If the continuous scalar solution with initial value
$v_N$ remains at most one, or if the discrete recursion
with initial value $v_N$ remains at most one without
truncation, respectively, then
\begin{equation}\label{eq:joint-tail-explicit}
 gB_{\mathfrak a}(v_N)=
 \begin{cases}
 g(f_{T_{\mathrm C}}(v_N)-v_N),
 &\mathfrak a=\mathrm C,\\
 g(U_L(v_N)-v_N),
 &\mathfrak a=\mathrm D.
 \end{cases}
\end{equation}

The uniform convergence in mean in
Theorem~\ref{cor:univ} cannot hold over the entire
class of probability measures with first moment
bounded by one. Indeed, let
\[
 \rho_N=(1-N^{-1})\delta_0+N^{-1}\delta_{Ne_1},
\]
where $e_1=(1,0,\ldots,0)\in\R^d$, and let
$\mu_0^N$ be the empirical measure of an i.i.d.\
sample of size $N$ from $\rho_N$.
Then $m_1(\rho_N)=1$, and
\[
 \PP\{\mu_0^N=\delta_0\}=(1-N^{-1})^N
 \longrightarrow e^{-1}.
\]
On this event,
\[
 W_1(\mu_0^N,\rho_N)=1.
\]
Since the uniform Wasserstein error includes the
initial time, it follows that
\[
 \liminf_{N\to\infty}
 \mathcal E_{\mathfrak a,N}\ge e^{-1}.
\]

There is also a comparison estimate that does not
use the scalar comparison functions. By
\eqref{eq:displacement-moments} with $p=1$,
\[
 \begin{aligned}
 \sup_{r\in I_{\mathfrak a}}
 W_1(\mu^N_{\mathfrak a,r},\mu_0^N)
 &\le C_dH_{\mathfrak a},\\
 \sup_{r\in I_{\mathfrak a}}
 W_1(\rho_{\mathfrak a,r},\rho_0)
 &\le C_dH_{\mathfrak a}.
 \end{aligned}
\]
The first inequality holds for every realization of
the initial sample. The triangle inequality therefore
gives
\[
 E_{\mathfrak a,N}
 \le W_1(\mu_0^N,\rho_0)+2C_dH_{\mathfrak a}.
\]
In particular,
\[
 \mathcal E_{\mathfrak a,N}
 \le\E W_1(\mu_0^N,\rho_0)+2C_dH_{\mathfrak a}.
\]
For a fixed initial law $\rho_0\in\mathcal P_1(\R^d)$,
it follows that $E_{\mathfrak a,N}\to0$ in $L^1$
and almost surely whenever $H_{\mathfrak a}\to0$.
At constant bandwidth, this condition is equivalent to
\[
 T_{\mathfrak a}=o(\sqrt{\beta_N}).
\]

\subsection{Stability relative to a reference measure}

Under the additional hypotheses on the reference drift in
Lemma~\ref{lem:restricted}, the dependence of the drift on the
coupled positions is controlled by the function
\[
 \varphi_h(v):=v\sqrt{\log(e+h/v)}\quad(v>0),
 \qquad \varphi_h(0):=0.
\]
For a given admissible schedule and nonnegative measurable
coefficients $l(r),B(r)$, define, for $z>0$,
\begin{align}
 \mathcal P_{\mathrm C}(z)
 &=\exp\left(C_d\int_0^T
 \left[1+l(t)+\frac{B(t)}{h(t)}
 \sqrt{\log(e+h(t)/z)}\right]\dd t\right),
 \label{eq:prodC}\\
 \mathcal P_{\mathrm D}(z)
 &=\prod_{k<L}\left[1+C_d\eta_k\left(
 1+l_k+\frac{B_k}{h_k}\sqrt{\log(e+h_k/z)}
 \right)\right].\label{eq:prodD}
\end{align}
Here $C_d$ is a sufficiently large dimensional constant,
fixed in these comparison functions and the associated
scalar inequalities. It may be chosen independently of
the constant in \eqref{eq:comparison-cont}.
We write $\mathcal P_{\mathfrak a}(z)$ for the corresponding
quantity in either time model. Since $\log(1+x)\le x$ for
$x\ge0$, in both models we have
\[
 \log\mathcal P_{\mathfrak a}(z)
 \le C_d\int_{I_{\mathfrak a}}
 \left[1+l(r)+\frac{B(r)}{h(r)}
 \sqrt{\log(e+h(r)/z)}\right]\dd\vartheta_{\mathfrak a}(r).
\]

\begin{lemma}\label{lem:reference-product}
Let $A:I_{\mathfrak a}\to[0,\infty)$ be absolutely continuous
in continuous time, and let $a\ge0$ be integrable with respect
to $\vartheta_{\mathfrak a}$. Suppose that the derivative of $A$
in continuous time, almost everywhere, or the quotient
$(A_{k+1}-A_k)/\eta_k$ in discrete time, is bounded above by
\[
 C_d(1+l)A+C_d\frac{B}{h}\varphi_h(A)+a
\]
at the corresponding time or step. Then, for every $z>0$
with $\mathcal P_{\mathfrak a}(z)<\infty$,
\[
 A(\mathrm{end})\le
 \left[A(0)+z+\int_{I_{\mathfrak a}}a\,
 \dd\vartheta_{\mathfrak a}\right]\mathcal P_{\mathfrak a}(z).
\]
\end{lemma}
\begin{proof}
The function $\varphi_h$ is continuous and nondecreasing on
$[0,\infty)$. Indeed, for $v>0$, writing
$\ell=\log(e+h/v)\ge1$, we have
\[
 \varphi_h'(v)=\sqrt\ell-
 \frac{h/v}{2(e+h/v)\sqrt\ell}>0.
\]
Put
\[
 W(r)=A(r)+z+\int_{[r,\mathrm{end})}a\,
 \dd\vartheta_{\mathfrak a}.
\]
Since $W\ge A$ and $W\ge z$, monotonicity gives
\[
 \varphi_h(A)\le\varphi_h(W)
 \le W\sqrt{\log(e+h/z)}.
\]
In continuous time, $W'=A'-a$ almost everywhere, and hence
\[
 W'(t)\le C_d\left[1+l(t)+\frac{B(t)}{h(t)}
 \sqrt{\log(e+h(t)/z)}\right]W(t).
\]
Gronwall's inequality yields $W(T)\le W(0)\mathcal P_{\mathrm C}(z)$.
In discrete time the same calculation, using
$W_{k+1}-W_k=A_{k+1}-A_k-\eta_ka_k$, gives
\[
 W_{k+1}\le\left[1+C_d\eta_k\left(
 1+l_k+\frac{B_k}{h_k}\sqrt{\log(e+h_k/z)}\right)\right]W_k.
\]
Iteration yields $W_L\le W_0\mathcal P_{\mathrm D}(z)$.
Since $A(\mathrm{end})\le W(\mathrm{end})$ and
$W(0)=A(0)+z+\int a\,\dd\vartheta_{\mathfrak a}$,
the assertion follows.
\end{proof}

\begin{theorem}\label{thm:hybrid}
Let $X_r,Y_r$ be characteristic solutions on a probability
space $(\Lambda,\lambda)$, with initial maps in
$L^1(\lambda;\R^d)$ and the same admissible schedule.
Let $B_0\subset\Lambda$ be measurable, put $q=\lambda(B_0)$
and $G=B_0^c$, and suppose that conditions \textup{(i)} and
\textup{(ii)} of Lemma~\ref{lem:restricted} hold for the
reference map $Y_r$ on $G$, with measurable coefficients
$l(r),B(r)$, at each discrete step or almost every continuous
time. For a measurable set $J\subset\Lambda$, write
\[
 D_J^0=\int_J|X^0-Y^0|\,\dd\lambda.
\]
Then, for every $z>0$ with $\mathcal P_{\mathfrak a}(z)<\infty$,
\begin{equation}\label{eq:hybrid}
 \begin{aligned}
 D^*&\le D_{B_0}^0+C_dH_{\mathfrak a}F(q)\\
 &\quad+\left[z+D_G^0+C_dH_{\mathfrak a}F(q)\right]
 \mathcal P_{\mathfrak a}(z).
 \end{aligned}
\end{equation}
\end{theorem}
\begin{proof}
Put $P_r=X_r\one_G+Y_r\one_{B_0}$ and write
$\mu_r=(X_r)_\#\lambda$, $\nu_r=(Y_r)_\#\lambda$ and
$\widetilde\mu_r=(P_r)_\#\lambda$.
The maps $X_r$ and $P_r$ coincide on $G$, so
\eqref{eq:drift-small-mass} gives
\[
 \int_\Lambda|b_{h,\mu_r}(X_r)-b_{h,\widetilde\mu_r}(P_r)|
 \,\dd\lambda\le C_dhF(q),
\]
where $h=h(r)$. Since $P_r=Y_r$ on $B_0$,
Lemma~\ref{lem:restricted} applies to $P_r,Y_r$ on $G$.
Writing $D(r)=\int_G|X_r-Y_r|\,\dd\lambda$, we obtain
\[
 \begin{aligned}
 &\int_G|b_{h,\mu_r}(X_r)-b_{h,\nu_r}(Y_r)|\,\dd\lambda\\
 &\quad\le C_d\left[(1+l)D(r)+\frac Bh\varphi_h(D(r))
 +hF(q)\right].
 \end{aligned}
\]
Define
\[
 A(r)=\int_G\sup_{v\in I_{\mathfrak a},\,v\le r}
 |X_v-Y_v|\,\dd\lambda.
\]
In continuous time, for $0\le s\le t\le T$,
\[
 0\le A(t)-A(s)\le\int_s^t\int_G
 |b_{h(r),\mu_r}(X_r)-b_{h(r),\nu_r}(Y_r)|
 \,\dd\lambda\,\dd r.
\]
The integrand is integrable by \eqref{eq:drift-path-moments}.
Thus $A$ is absolutely continuous. Since $D(r)\le A(r)$,
\[
 A'(t)\le C_d\left[(1+l)A+\frac Bh\varphi_h(A)+hF(q)\right]
\]
almost everywhere. In discrete time the change in the running
maximum is bounded by the difference of the increments of the
two trajectories. The corresponding inequality is
\begin{equation}\label{eq:refinc}
 \frac{A_{k+1}-A_k}{\eta_k}
 \le C_d\left[(1+l_k)A_k+\frac{B_k}{h_k}\varphi_{h_k}(A_k)
 +h_kF(q)\right].
\end{equation}
Since $A(0)=D_G^0$, Lemma~\ref{lem:reference-product} gives,
in either model,
\[
 A(\mathrm{end})\le
 \left[z+D_G^0+C_dH_{\mathfrak a}F(q)\right]
 \mathcal P_{\mathfrak a}(z).
\]
On $B_0$, using the trajectory lengths $\mathcal L_X,\mathcal L_Y$
and \eqref{eq:travel}, we have
\begin{align*}
 \int_{B_0}\sup_{r\in I_{\mathfrak a}}|X_r-Y_r|\,\dd\lambda
 &\le D_{B_0}^0+\int_{B_0}(\mathcal L_X+\mathcal L_Y)\,\dd\lambda\\
 &\le D_{B_0}^0+C_dH_{\mathfrak a}F(q).
\end{align*}
Adding the two estimates proves \eqref{eq:hybrid}.
\end{proof}

\begin{corollary}\label{cor:moment-free}
Let $\rho_0\in\mathcal P_1(\R^d)$ be fixed and consider
i.i.d.\ initialization under a sequence of admissible deterministic
schedules. Suppose that the mean-field characteristics satisfy
conditions \textup{(i)} and \textup{(ii)} of
Lemma~\ref{lem:restricted} on the entire reference label space,
with deterministic measurable coefficients $l(r),B(r)$.
For some fixed $0<a<1/(d+1)$, assume that
\[
 H_{\mathfrak a}\le N^{a/4},\qquad
 \log\mathcal P_{\mathfrak a}(N^{-a/2})\le\frac a4\log N
\]
for all sufficiently large $N$. Then, for such $N$,
\begin{equation}\label{eq:mean-hybrid}
 \mathcal E_{\mathfrak a,N}\le C_{d,a,m_1(\rho_0)}
 \left[N^{-a/4}+M_{\rho_0}(N^{a/2})\right].
\end{equation}
Moreover, $E_{\mathfrak a,N}\to0$ almost surely. If
$\rho_0\in\mathcal P_q(\R^d)$ for some $q>1$, then
\[
 E_{\mathfrak a,N}
 =O\big(N^{-a/4}+N^{-a(q-1)/2}\big)\quad\text{almost surely}.
\]
If $h(r)\le1$ throughout the schedule (almost everywhere in
continuous time), a sufficient condition for the bound on
$\log\mathcal P_{\mathfrak a}(N^{-a/2})$ is
\begin{equation}\label{eq:integrated}
 \begin{aligned}
 &C_d\int_{I_{\mathfrak a}}(1+l)\,\dd\vartheta_{\mathfrak a}
 +C_d\sqrt{\log(e+N^{a/2})}
 \int_{I_{\mathfrak a}}\frac Bh\,\dd\vartheta_{\mathfrak a}\\
 &\qquad\le\frac a4\log N.
 \end{aligned}
\end{equation}
\end{corollary}
\begin{proof}
Select the optimal initial coupling for the cost $c_1$ according
to Lemma~\ref{lem:initial-selection} and evolve its two coordinates
as the characteristic solutions $X,Y$. Since the second marginal
is $\rho_0$, the reference conditions hold on this coupling space
and therefore on every measurable subset of it, with the same
coefficients. Put
\[
 G=\{|X^0-Y^0|\le1\},\qquad q=\lambda(G^c),\qquad
 u_0=D_G^0+q=W_{1,1}^{\rm cap}(\mu_0^N,\rho_0).
\]
Let $E_N=\{u_0\le N^{-a}\}$. By the sampling and concentration
estimates in Section~\ref{sec:sampling}, for sufficiently large $N$,
\[
 \PP(E_N^c)\le\exp(-N^{1-2a}/2).
\]
On $E_N$ we have $q,D_G^0\le N^{-a}$. The monotonicity of $F$
and the bound on $H_{\mathfrak a}$ give
\[
 H_{\mathfrak a}F(q)\le N^{-3a/4}\sqrt{1+a\log N}
 \le C_aN^{-a/2}.
\]
Taking $z=N^{-a/2}$ in Theorem~\ref{thm:hybrid} and using
$\mathcal P_{\mathfrak a}(z)\le N^{a/4}$, we obtain
$D^*\le D^0+CN^{-a/4}$ on $E_N$.
On $E_N^c$, the trajectory length estimate \eqref{eq:travel}
gives $D^*\le D^0+2C_dH_{\mathfrak a}$.
Thus \eqref{eq:path-coupling} implies
\[
 \mathcal E_{\mathfrak a,N}
 \le\E D^0+CN^{-a/4}
 +2C_dN^{a/4}\exp(-N^{1-2a}/2).
\]
By \eqref{eq:initial-uncapped} with $g_N=1$ and $b=a$,
\[
 \E D^0\le C_{d,a,m_1(\rho_0)}
 \left[N^{-a/2}+M_{\rho_0}(N^{a/2})\right],
\]
which proves \eqref{eq:mean-hybrid}. Since $a<1/2$,
Borel--Cantelli gives that $E_N$ occurs eventually almost surely.
The convergence $D^0\to0$ almost surely was established in
Section~\ref{sec:sampling} for the selected initial coupling
with truncation parameter $g=1$. Therefore, almost surely for all sufficiently
large $N$,
\[
 E_{\mathfrak a,N}\le D^*\le D^0+CN^{-a/4}\longrightarrow0.
\]
If $\rho_0\in\mathcal P_q$, use \eqref{eq:initial-truncation} on $E_N$
with $R_N=N^{a/2}$ to obtain
\[
 D^0\le(1+2R_N)N^{-a}
 +2R_N^{1-q}(m_q(\mu_0^N)+m_q(\rho_0)).
\]
The strong law gives $m_q(\mu_0^N)\to m_q(\rho_0)$ almost surely,
so $D^0=O(N^{-a/2}+N^{-a(q-1)/2})$ almost surely. Combining this
with the preceding bound for $E_{\mathfrak a,N}$ proves the rate.

Finally, when $h\le1$, the bound on
$\log\mathcal P_{\mathfrak a}(z)$ preceding
Lemma~\ref{lem:reference-product}, with $z=N^{-a/2}$,
shows that \eqref{eq:integrated} implies the required product bound.
\end{proof}

\subsection{Compactly supported initial laws}

For compactly supported laws, subtracting the barycentres
from the normalized Gaussian means gives a comparison
estimate with a coefficient proportional to the square of
the support diameter. At fixed bandwidth, the contraction
of the supports makes this coefficient integrable in time,
leading to stability estimates independent of the duration.

\begin{lemma}
\label{lem:center-small}
Let $(\Lambda,\lambda)$ be a probability space,
let $X,Y\in L^1(\lambda;\R^d)$, and put
$\mu=X_\#\lambda$ and $\rho=Y_\#\lambda$.
Suppose that
\[
 \max\{\diam(\supp\mu),\diam(\supp\rho)\}\le D
\]
for some $D\ge0$. Write
\[
 \Delta=X-Y,\qquad
 \bar\Delta=\int_\Lambda\Delta\,\dd\lambda.
\]
For every $h>0$, we have
\[
 M_{h,\mu}(X)-M_{h,\rho}(Y)=\bar\Delta+R,
 \qquad
 \int_\Lambda|R|\,\dd\lambda
 \le C_d\frac{D^2}{h^2}
 \int_\Lambda|\Delta|\,\dd\lambda.
\]
Consequently, for every $0\le\eta\le1$,
\[
 X+\eta b_{h,\mu}(X)-Y-\eta b_{h,\rho}(Y)
 =(1-\eta)\Delta+\eta\bar\Delta+\eta R.
\]
\end{lemma}
\begin{proof}
\label{proof:lem:center-small}
For $0\le t\le1$, put
\[
 X_t=Y+t\Delta,\qquad
 m_t=\int_\Lambda X_t\,\dd\lambda,\qquad
 \widetilde X_t=X_t-m_t,\qquad
 \rho_t=(\widetilde X_t)_\#\lambda.
\]
On a common set of full $\lambda$-measure, for every
pair of labels $a,c$ in this set,
\begin{align*}
 |\widetilde X_t(a)-\widetilde X_t(c)|
 &\le (1-t)|Y(a)-Y(c)|+t|X(a)-X(c)|\\
 &\le D.
\end{align*}
In particular, $\diam(\supp\rho_t)\le D$.
Write $V=\Delta-\bar\Delta$, so that
\[
 \partial_t\widetilde X_t=V,\qquad
 \int_\Lambda V\,\dd\lambda=0.
\]
Define
\[
 \begin{aligned}
 W_t(a,c)
 &:=\frac{K_h(\widetilde X_t(a)-\widetilde X_t(c))}
 {Z_{h,\rho_t}(\widetilde X_t(a))},\\
 P_{t,a}(\dd c)&:=W_t(a,c)\,\dd\lambda(c),\\
 M_t(a)&:=\int_\Lambda\widetilde X_t(c)\,P_{t,a}(\dd c).
 \end{aligned}
\]
Differentiation of the normalized mean gives
\begin{align*}
 \partial_tM_t(a)
 &=\int_\Lambda V(c)\,P_{t,a}(\dd c)\\
 &\quad-\frac1{h^2}\int_\Lambda
 (\widetilde X_t(c)-M_t(a))\\
 &\qquad\qquad\times
 \big\langle\widetilde X_t(c)-\widetilde X_t(a),
 V(c)-V(a)\big\rangle\,P_{t,a}(\dd c).
\end{align*}
Differentiation under the integral sign is justified
by the essential boundedness of $X,Y$ and $V$ and
by the lower bound
\[
 Z_{h,\rho_t}(\widetilde X_t(a))
 \ge e^{-D^2/(2h^2)}
\]
on the set of full measure specified above.

Since $M_t(a)\in\operatorname{conv}(\supp\rho_t)$,
the norm of the second term in the expression for
$\partial_tM_t(a)$ is bounded by
\[
 \frac{D^2}{h^2}
 \left(\int_\Lambda |V(c)|\,P_{t,a}(\dd c)
       +|V(a)|\right).
\]
By \eqref{eq:column} with $\theta=0$,
\[
 \int_\Lambda W_t(a,c)\,\dd\lambda(a)\le C_d.
\]
Consequently, integration with respect to $a$ bounds
the contribution of the second term by
\[
 C_d\frac{D^2}{h^2}\int_\Lambda|V|\,\dd\lambda.
\]

For the first term, since $\int_\Lambda V\,\dd\lambda=0$,
\[
 \int_\Lambda V(c)\,P_{t,a}(\dd c)
 =\int_\Lambda V(c)(W_t(a,c)-1)\,\dd\lambda(c).
\]
If $D\le h$, then both
$K_h(\widetilde X_t(a)-\widetilde X_t(c))$ and
$Z_{h,\rho_t}(\widetilde X_t(a))$ belong to
$[e^{-D^2/(2h^2)},1]$. It follows that
\[
 |W_t(a,c)-1|
 \le e^{D^2/(2h^2)}-1
 \le C\frac{D^2}{h^2}.
\]
If $D>h$, the column estimate instead gives
\[
 \int_\Lambda|W_t(a,c)-1|\,\dd\lambda(a)
 \le C_d+1\le C_d'\frac{D^2}{h^2}.
\]
Thus in both cases,
\[
 \int_\Lambda
 \left|\int_\Lambda V(c)\,P_{t,a}(\dd c)\right|
 \dd\lambda(a)
 \le C_d\frac{D^2}{h^2}\int_\Lambda|V|\,\dd\lambda.
\]
Combining the two estimates and integrating in $t$ gives
\[
 \int_\Lambda|M_1-M_0|\,\dd\lambda
 \le C_d\frac{D^2}{h^2}\int_\Lambda|V|\,\dd\lambda.
\]
By translation invariance of the Gaussian kernel,
\[
 M_{h,\mu}(X)-M_{h,\rho}(Y)
 =m_1-m_0+M_1-M_0.
\]
Since $m_1-m_0=\bar\Delta$ and
\[
 \int_\Lambda|V|\,\dd\lambda
 \le2\int_\Lambda|\Delta|\,\dd\lambda,
\]
the asserted estimate follows with $R=M_1-M_0$.
The formula for the difference of the discrete updates
then follows from $b_{h,\mu}=M_{h,\mu}-\operatorname{Id}$.
\end{proof}

\begin{proof}[Proof of Theorem~\ref{thm:compact}(ii)]
Fix a constant bandwidth $h>0$ and put
\[
 k_0=e^{-D_0^2/(2h^2)},\qquad
 B_0=e^{D_0^2/(2h^2)}-1.
\]
We shall prove that for any two solutions on a common
probability space, whose initial laws have support
diameters at most $D_0$ and which use the same schedule,
\[
 D^*\le C_de^{C_dB_0}D^0.
\]
For i.i.d.\ initialization from $\rho_0$, we shall
also establish
\begin{equation}\label{eq:compact-labelled}
 \mathcal D_{\mathfrak a,N}
 \le\frac{C_dD_0}{\sqrt N\,k_0^{3/2}}e^{C_dB_0},
\end{equation}
and the pathwise estimate
\begin{equation}\label{eq:compact-empirical}
 E_{\mathfrak a,N}
 \le C_de^{C_dB_0}W_1(\mu_0^N,\rho_0).
\end{equation}
The constants are independent of the total time
and the choice of admissible step sizes.

If $D_0=0$, each initial law is a point mass and
the corresponding solutions are stationary. The
three estimates are then immediate. We henceforth
assume that $D_0>0$.

Let $\mu$ be a probability measure whose support has
diameter at most $D_0$, and put
\[
 C=\operatorname{conv}(\supp\mu),\qquad
 m_\mu=\int_{\R^d}x\,\dd\mu(x).
\]
For $x\in C$ and $y\in\supp\mu$,
$K_h(x-y)\ge k_0$. Since $Z_{h,\mu}(x)\le1$,
\[
 P_{h,\mu}(x,\cdot)\ge k_0\mu.
\]
As $k_0<1$, we may write
\[
 P_{h,\mu}(x,\cdot)=k_0\mu+(1-k_0)Q_x,
\]
where $Q_x$ is a probability measure supported in $C$.
Consequently, for $x\in C$,
\begin{align*}
 x+\eta b_{h,\mu}(x)
 &=(1-\eta)x+\eta k_0m_\mu
   +\eta(1-k_0)\int_C y\,\dd Q_x(y)\\
 &\in\eta k_0m_\mu+(1-\eta k_0)C.
\end{align*}
Thus a discrete update reduces the diameter by a
factor of at most $1-\eta k_0$.

For a discrete solution, writing
$D_k=\diam(\supp\mu_k)$, we obtain
\begin{equation}\label{eq:diameter-decay}
 D_k\le D_0\prod_{j<k}(1-\eta_jk_0)
 \le D_0e^{-k_0T_k}.
\end{equation}
The corresponding continuous estimate follows from
Theorem~\ref{thm:euler}. Indeed, for an Euler
approximation associated with a partition $\pi$,
the diameter bound at the partition points and
convexity of the norm give
\[
 |X^\pi(t,a)-X^\pi(t,c)|
 \le D_0e^{-k_0(t-|\pi|)_+}
\]
for all $t\in[0,T]$ and almost every pair of labels.
Passing to a subsequence converging uniformly in time
for almost every label yields
\[
 \diam(\supp\mu_t)\le D_0e^{-k_0t},
 \qquad 0\le t\le T.
\]

Consider two discrete solutions with the same schedule
and initial support diameters at most $D_0$. Write
\[
 \Delta_k=X^k-Y^k,\qquad
 c_k=\int_\Lambda\Delta_k\,\dd\lambda,\qquad
 V_k=\Delta_k-c_k.
\]
In the discrete comparison, write
$\|\cdot\|_1=\|\cdot\|_{L^1(\lambda)}$.
Use the minorization at step $k$ with the current support diameter
$D_k$ in place of $D_0$ (the case $D_k=0$ is stationary).
It gives
\[
 D_{k+1}\le D_k\bigl(1-\eta_k e^{-D_k^2/(2h^2)}\bigr).
\]
Set $z_0=D_0^2/h^2$ and
$z_{k+1}=z_k(1-\eta_k e^{-z_k/2})^2$. The update in $z$ is
nondecreasing on $[0,\infty)$, so $z_k$ bounds the two normalized
squared diameters. Also
\[
 \eta_k z_k e^{-z_k/2}\le z_k-z_{k+1}
 \le 2\eta_k z_k e^{-z_k/2}\le4/e.
\]
For $z_{k+1}\le v\le z_k$, we have
$e^{z_k/2}\le e^{2/e}e^{v/2}$. Summing therefore gives
\[
 \sum_{k<L}\eta_k z_k
 \le e^{2/e}\int_0^{z_0}e^{v/2}\,\dd v
 =2e^{2/e} B_0.
\]

Lemma~\ref{lem:center-small} now gives the recurrence
\begin{align*}
 \Delta_{k+1}&=(1-\eta_k)\Delta_k+\eta_k c_k+\eta_k R_k+\eta_k F_k,\\
 \|R_k\|_1&\le a_k\|\Delta_k\|_1,\qquad a_k=C_d z_k .
\end{align*}
Here $F_k=0$ for the deterministic comparison. We use the
same recurrence with an additive term $F_k$ below when comparing
the particles with independently sampled mean-field trajectories.
Taking the $L^1$ norm, since $|c_k|\le\|\Delta_k\|_1$,
\[
 \|\Delta_{k+1}\|_1\le(1+\eta_ka_k)\|\Delta_k\|_1+\eta_k\|F_k\|_1.
\]
By the preceding bound on the sequence $z_k$,
$\sum_{k<L}\eta_k a_k\le C_d B_0$.
Iterating the recurrence yields
\[
 \sup_{k\le L}\|\Delta_k\|_1\le e^{C_dB_0}(\|\Delta_0\|_1+\sum_{k<L}\eta_k\|F_k\|_1).
\]
In order to bound the maximum path discrepancy, rather than the maximum of its integrated cost, put $S_k=R_k+F_k$ and $\bar S_k=\int S_k\dd\lambda$. Then
\[
 c_{k+1}=c_k+\eta_k\bar S_k,\qquad V_{k+1}=(1-\eta_k)V_k+\eta_k(S_k-\bar S_k).
\]
Since all contraction factors lie in $[0,1]$, $\sup_{j\le L}|V_j|\le |V_0|+\sum\eta_k|S_k-\bar S_k|$ labelwise and $\sup_j|c_j|\le |c_0|+\sum\eta_k|\bar S_k|$. Hence
\begin{align*}
 \int\sup_{j\le L}|\Delta_j|\dd\lambda
 &\le 3\|\Delta_0\|_1+3\sum_{k<L}\eta_k\|S_k\|_1\\
 &\le C_d e^{C_d' B_0}(\|\Delta_0\|_1+\sum_{k<L}\eta_k\|F_k\|_1),
\end{align*}
using $1+B_0\le e^{B_0}$. The constants are independent of $L$.

For the comparison of particle trajectories started at the same
initial observations, let $\widehat\rho_k=N^{-1}\sum_i\delta_{Y_i^k}$.
The difference of the two drifts at label $i$ is the sum of
\[
 b_{h,\mu_k^N}(X_i^k)-b_{h,\widehat\rho_k}(Y_i^k),\qquad
 F_k(i)=b_{h,\widehat\rho_k}(Y_i^k)-b_{h,\rho_k}(Y_i^k).
\]
Lemma~\ref{lem:center-small} applies to the first
difference on the uniform probability space of $N$
labels, since $\supp\widehat\rho_k\subset\supp\rho_k$
almost surely and the squared diameters of $\supp\mu_k^N$
and $\supp\rho_k$, divided by $h^2$, are bounded by $z_k$.
Thus the same coefficient $a_k=C_d z_k$ applies.

For the second difference, we use the proof of
Lemma~\ref{lem:force}(i), with
$D_k=\diam(\supp\rho_k)$.
Conditional on $Y_1^k=x\in\supp\rho_k$, let
\[
 \begin{aligned}
 n&=N-1,\qquad p=Z_{h,\rho_k}(x),\qquad
 b=b_{h,\rho_k}(x),\\
 U_j&=K_h(x-Y_j^k),\\
 \zeta_j&=(Y_j^k-x-b)U_j,\qquad 2\le j\le N.
 \end{aligned}
\]
Since $x$, $Y_j^k$ and $M_{h,\rho_k}(x)$ belong
to the convex hull of $\supp\rho_k$ almost surely,
\[
 |b|\le D_k,\qquad |Y_j^k-x-b|\le D_k.
\]
As $U_j^2\le U_j$, it follows that
\[
 \E_x|\zeta_j|^2\le D_k^2p,
\]
where $\E_x$ denotes conditional expectation as in
Lemma~\ref{lem:force}(i). Using the independence
and zero means of the $\zeta_j$, we obtain
\[
 \E_x\left|\sum_{j=2}^N\zeta_j-b\right|^2
 \le D_k^2(1+np).
\]
The inverse second-moment estimate for the denominator
in the proof of Lemma~\ref{lem:force}(i) remains
unchanged. Applying the Cauchy--Schwarz inequality
to \eqref{eq:conditionalratio} therefore gives
\[
 \E_x|F_k(1)|
 \le\frac{CD_k}{\sqrt{1+np}}
 \le\frac{CD_k}{\sqrt{Nk_0}},
\]
where we used $p\ge k_0$ and $k_0\le1$.
For $N=1$ the same bound follows directly from
$|F_k(1)|=|b_{h,\rho_k}(Y_1^k)|\le D_k$.
By exchangeability and \eqref{eq:diameter-decay},
\[
 \E\|F_k\|_1
 =\E|F_k(1)|
 \le\frac{CD_0}{\sqrt{Nk_0}}e^{-k_0T_k}.
\]
Since
\[
 \sum_{k<L}\eta_ke^{-k_0T_k}
 \le e\int_0^\infty e^{-k_0t}\,\dd t
 =\frac e{k_0},
\]
we conclude that
\[
 \sum_{k<L}\eta_k\E\|F_k\|_1
 \le\frac{CD_0}{\sqrt N\,k_0^{3/2}}.
\]
The initial labelled discrepancy is zero; hence
\[
 \E\frac1N\sum_i\max_{k\le L}|X_i^k-Y_i^k|
 \le \frac{C_dD_0}{\sqrt N\,k_0^{3/2}}e^{C_d'B_0}.
\]
By exchangeability, the preceding estimate gives
\eqref{eq:compact-labelled} in discrete time.
For two solutions with $F_k=0$, we have proved
\[
 D^*\le C_de^{C_dB_0}D^0.
\]
Applying this estimate to a $W_1$-optimal initial
coupling and using \eqref{eq:path-coupling} gives
\eqref{eq:compact-empirical} almost surely.

At fixed bandwidth and on each finite time interval,
Theorem~\ref{thm:euler} and Remark~\ref{rem:transfer}
allow passage to continuous time in both the
deterministic comparison and the coupled particle
estimate. Their constants are independent of the
terminal time. For solutions defined for all times,
the corresponding bounds over the entire time
interval follow by monotone convergence.

It remains to derive the asserted convergence rates.
Choose $x_0\in\supp\rho_0$. The translated law
$(x\mapsto x-x_0)_\#\rho_0$ is supported in
$\overline B_{D_0}$ and has fourth moment at most
$D_0^4$. By translation invariance of $W_1$ and
the empirical Wasserstein estimate of
\cite[Theorem~1]{FG} with moment order four,
\begin{equation}\label{eq:compact-sampling}
 \E W_1(\mu_0^N,\rho_0)\le C_dD_0a_d(N),
\end{equation}
where $a_d(N)$ is defined in the proof of
Theorem~\ref{thm:fixed}.

Moreover, replacing one observation by another
point in $\supp\rho_0$ changes the initial Wasserstein
distance by at most $D_0/N$. Thus the bounded
differences inequality
\cite[Theorem~6.2, pp.~171--172]{BLM2013} gives
\begin{equation}\label{eq:compact-concentration}
 \PP\left\{
 W_1(\mu_0^N,\rho_0)>
 \E W_1(\mu_0^N,\rho_0)+t
 \right\}
 \le e^{-2Nt^2/D_0^2},
 \qquad t>0.
\end{equation}
For $0<a<1/\max(d,2)$, taking $t=D_0N^{-a}$
makes these probability bounds summable. Together
with \eqref{eq:compact-sampling} and the
Borel--Cantelli lemma, this gives
\[
 W_1(\mu_0^N,\rho_0)=O(N^{-a})
\]
almost surely, and the same estimate holds in mean.
At fixed bandwidth, \eqref{eq:compact-empirical}
therefore yields convergence of $E_{\mathfrak a,N}$
in $L^1$ and almost surely, uniformly with respect
to the terminal duration.

Now take $h_N=\beta_N^{-1/2}$ constant within each evolution
and assume that $e^{D_0^2\beta_N/2}=o(\log N)$. Since
\[
 B_0=e^{D_0^2\beta_N/2}-1,\qquad
 k_0^{-3/2}=e^{3D_0^2\beta_N/4},
\]
we have $e^{C_dB_0}=N^{o(1)}$ and
$k_0^{-3/2}=N^{o(1)}$. It follows from
\eqref{eq:compact-labelled},
\eqref{eq:compact-empirical} and
\eqref{eq:compact-sampling} that
\[
 \begin{aligned}
 \mathcal D_{\mathfrak a,N}
 &\le N^{-1/2+o(1)},\\
 \mathcal E_{\mathfrak a,N}
 &\le C_dD_0a_d(N)N^{o(1)}.
 \end{aligned}
\]
For every $0<b<1/\max(d,2)$, choosing
$b<a<1/\max(d,2)$ in the almost-sure estimate
for the initial Wasserstein distance gives
\[
 E_{\mathfrak a,N}=O(N^{-b})
 \qquad\text{almost surely}.
\]
This completes the proof.
\end{proof}

The condition $e^{D_0^2\beta_N/2}=o(\log N)$ is equivalent to
$D_0^2\beta_N/2-\log\log N\to-\infty$. In particular, it holds
if $\beta_N\le c_0\log\log N$ with $c_0D_0^2/2<1$.
At fixed bandwidth, consider an evolution with
unbounded total time, where $\sum_k\eta_k=\infty$
in discrete time. The convex hulls of the supports
are nested compact sets by Theorem~\ref{thm:euler},
and their diameters tend to zero by
\eqref{eq:diameter-decay} and its continuous analogue.
Their intersection is therefore a singleton, to
which the evolving laws converge in $W_1$.
For a sequence of evolutions with possibly
$N$-dependent constant bandwidths, the same diameter
estimates give convergence of the terminal diameters
to zero whenever $k_{0,N}T_N\to\infty$.
At fixed bandwidth, the estimate
$D^*\le C_de^{C_dB_0}D^0$ also bounds the distance
between the limiting points of two such evolutions.

\begin{corollary}\label{cor:compactfinite}
Let $\rho_0$ be a compactly supported probability
measure with support diameter $D_0$. In either time
model, for a constant bandwidth $h=\beta^{-1/2}$,
we have almost surely
\begin{equation}\label{eq:compactfinite}
 E_{\mathfrak a,N}
 \le e^{C_dD_0^2\beta T_{\mathfrak a}}
 W_1(\mu_0^N,\rho_0).
\end{equation}
In particular,
\[
 \mathcal E_{\mathfrak a,N}
 \le e^{C_dD_0^2\beta T_{\mathfrak a}}
 \E W_1(\mu_0^N,\rho_0).
\]
\end{corollary}
\begin{proof}
Almost surely, the initial observations belong to
$\supp\rho_0$. By Theorem~\ref{thm:euler}, the convex
hulls of the evolving empirical and mean-field supports
are contained in $\operatorname{conv}(\supp\rho_0)$.

In discrete time, take a $W_1$-optimal coupling of
$\mu_0^N$ and $\rho_0$, and denote the corresponding
coupled solutions by $X^k,Y^k$. Writing
$\Delta_k=X^k-Y^k$, Lemma~\ref{lem:center-small}
gives
\[
 \|\Delta_{k+1}\|_{L^1(\lambda)}
 \le(1+C_d\eta_kD_0^2/h^2)
 \|\Delta_k\|_{L^1(\lambda)}.
\]
Since
$\|\Delta_0\|_{L^1(\lambda)}=W_1(\mu_0^N,\rho_0)$,
iteration yields
\begin{align*}
 \|\Delta_k\|_{L^1(\lambda)}
 &\le\prod_{j<k}(1+C_d\eta_jD_0^2/h^2)
 W_1(\mu_0^N,\rho_0)\\
 &\le e^{C_dD_0^2\beta T_k}
 W_1(\mu_0^N,\rho_0).
\end{align*}
The transported coupling therefore gives
\[
 \max_{k\le L}W_1(\mu_k^N,\rho_k)
 \le e^{C_dD_0^2\beta T_{\mathrm D}}
 W_1(\mu_0^N,\rho_0).
\]
The continuous estimate follows by applying
Theorem~\ref{thm:euler} to Euler approximations
at fixed $N,h,T$, as in Remark~\ref{rem:transfer}.
Taking expectations gives the remaining assertion.
\end{proof}

\begin{proof}[Proof of Theorem~\ref{thm:compact}(i)]
If $D_0=0$, both evolutions are stationary at the
same point. Assume therefore that $D_0>0$ and fix
$a=1/(2\max(d,2))$.
By \eqref{eq:compact-sampling},
\eqref{eq:compact-concentration} and the
Borel--Cantelli lemma,
\[
 \E W_1(\mu_0^N,\rho_0)\le C_dD_0N^{-a},
 \qquad
 W_1(\mu_0^N,\rho_0)=O(N^{-a})
 \quad\text{almost surely}.
\]
At constant bandwidth $h_N=\beta_N^{-1/2}$,
the assumption $s_{\mathfrak a}\le\kappa$ gives
$T_{\mathfrak a}\le\kappa\beta_N$.
Hence \eqref{eq:compactfinite} yields
\[
 E_{\mathfrak a,N}
 \le e^{C_dD_0^2\kappa\beta_N^2}
 W_1(\mu_0^N,\rho_0).
\]
Choose $c=c(d,D_0,\kappa)>0$ sufficiently small
that $C_dD_0^2\kappa c^2<a/2$.
If $1\le\beta_N\le c\sqrt{\log N}$, then
\[
 e^{C_dD_0^2\kappa\beta_N^2}\le N^{a/2}.
\]
Consequently,
\[
 \mathcal E_{\mathfrak a,N}\le CN^{-a/2},
 \qquad
 E_{\mathfrak a,N}=O(N^{-a/2})
 \quad\text{almost surely}.
\]
\end{proof}

\section{Gaussian laws, orthogonal products and Gaussian mixtures}\label{sec:gaussian}
For a Gaussian mean-field law the drift is affine. The decrease
of the covariance eigenvalues bounds the time integral of its
first absolute moment along the mean-field trajectories. We use
these estimates first for Gaussian laws and then for orthogonal
products and mixtures supported on separated parallel subspaces.

\subsection{Gaussian covariance evolution}

Let $\rho_0=\mathcal N(m,\Sigma_0)$ with $\Sigma_0\succeq0$.
The Gaussian mean-field update with unit step size is
derived in \cite[Section~2, (6)--(8)]{Carreira2006}
and used in \cite[Section~4]{Chen}.
The explicit update with a scalar relaxation parameter is derived in
\cite[Appendix~A, (8)--(10)]{Carreira2008}.
The continuous covariance equation at constant bandwidth
and for positive-definite initial covariance is derived
in \cite[Lemma~E.10]{base}.
We derive the corresponding formulas for variable
bandwidths, allowing singular covariance matrices.

For every $\Sigma\succeq0$ and $h>0$,
\begin{equation}\label{eq:gaussian-posterior}
 \begin{split}
 M_{h,\mathcal N(m,\Sigma)}(x)
 &=m+\Sigma(\Sigma+h^2I_d)^{-1}(x-m),\\
 b_{h,\mathcal N(m,\Sigma)}(x)
 &=-h^2(\Sigma+h^2I_d)^{-1}(x-m).
 \end{split}
\end{equation}
Indeed, in an orthonormal eigenbasis of $\Sigma$,
the Gaussian measure and the kernel factor across
coordinates. For a coordinate with mean $m_j$
and positive variance $V$,
\[
 -\frac{(y-m_j)^2}{2V}
 -\frac{(x-y)^2}{2h^2}
 =
 -\frac{V+h^2}{2Vh^2}
 \left(y-\frac{h^2m_j+Vx}{V+h^2}\right)^2
 -\frac{(x-m_j)^2}{2(V+h^2)}.
\]
The corresponding coordinate of the normalized
Gaussian mean is therefore $(h^2m_j+Vx)/(V+h^2)$.
When $V=0$, the coordinate law is $\delta_{m_j}$,
and the normalized mean is $m_j$.
This proves \eqref{eq:gaussian-posterior}.

Fix an orthonormal eigenbasis of $\Sigma_0$.
In discrete time, \eqref{eq:gaussian-posterior}
shows that the update is affine and diagonal in
this basis. Hence the mean-field law remains
Gaussian with mean $m$, and each covariance
eigenvalue satisfies
\begin{equation}\label{eq:gaussianrec}
 V_{k+1}
 =V_k\left(1-\frac{\eta_kh_k^2}{V_k+h_k^2}\right)^2.
\end{equation}

In continuous time, consider the scalar equation
\begin{equation}\label{eq:gaussianode}
 \dot V(t)=-\frac{2h(t)^2V(t)}{V(t)+h(t)^2}.
\end{equation}
Its right-hand side is measurable in time
and uniformly Lipschitz in $V\ge0$.
Since $\dot V\ge-2V$ and $\dot V\le0$,
a solution with $V(0)>0$ satisfies
\[
 V(0)e^{-2t}\le V(t)\le V(0).
\]
A solution with zero initial variance is
identically zero.

Let $V_j(t)$ be these scalar solutions with
initial values given by the eigenvalues of
$\Sigma_0$. If $G$ is a standard Gaussian random
vector, define, in the chosen eigenbasis,
\[
 Y_j(t)=m_j+\sqrt{V_j(t)}G_j.
\]
By \eqref{eq:gaussianode},
\[
 \dot Y_j(t)
 =-\frac{h(t)^2}{V_j(t)+h(t)^2}
 (Y_j(t)-m_j)
\]
almost everywhere. Consequently, the resulting
Gaussian law and its trajectories satisfy
\eqref{eq:cont}, by \eqref{eq:gaussian-posterior}.
Uniqueness in Theorem~\ref{thm:euler} identifies
them with the mean-field evolution.

In either model, the covariance remains diagonal
in the initial eigenbasis, its eigenvalues are
nonincreasing, and zero eigenvalues remain zero.
For each eigenvalue $V$, write $\sigma=\sqrt V$.
Equations \eqref{eq:gaussianrec} and
\eqref{eq:gaussianode} give, respectively,
\[
 \sigma_{k+1}-\sigma_k
 =-\frac{\eta_kh_k^2\sigma_k}{V_k+h_k^2},
 \qquad
 \dot\sigma(t)=-\frac{h(t)^2\sigma(t)}{V(t)+h(t)^2}.
\]
Thus
\begin{equation}\label{eq:telescoping}
 \int_{I_{\mathfrak a}}
 \frac{h(r)^2\sqrt{V(r)}}{V(r)+h(r)^2}
 \,\dd\vartheta_{\mathfrak a}(r)
 =\sigma(0)-\sigma(\mathrm{end}).
\end{equation}

We now verify the hypotheses of
Lemma~\ref{lem:restricted} for the Gaussian
mean-field laws. Write $V_j(r)$ for the covariance
eigenvalues and put
\[
 A_j(r)=\frac{h(r)^2}{V_j(r)+h(r)^2}.
\]
Since $0<A_j(r)\le1$, \eqref{eq:gaussian-posterior}
gives
\[
 |b_{h,\rho_r}(x)-b_{h,\rho_r}(z)|
 \le|x-z|,
 \qquad x,z\in\R^d.
\]
Moreover, for $Y=m+\Sigma_r^{1/2}G$,
\[
 |b_{h,\rho_r}(Y)|^2
 =\sum_{j=1}^d A_j^2V_jG_j^2
 \le\left(\sum_{j=1}^d A_j\sqrt{V_j}\right)^2|G|^2.
\]
Taking
\[
 B(r)=C_d\sum_{j=1}^d A_j(r)\sqrt{V_j(r)}
\]
with a sufficiently large dimensional constant,
we obtain
\[
 \E\exp\left(\frac{|b_{h,\rho_r}(Y)|^2}{B(r)^2}\right)
 \le2
\]
whenever $B(r)>0$. If $B(r)=0$, the drift vanishes
$\rho_r$-almost everywhere. Hence the reference
conditions hold with $l(r)=1$ and the above
choice of $B(r)$. Furthermore, by
\eqref{eq:telescoping},
\begin{align*}
 \int_{I_{\mathfrak a}}B(r)\,\dd\vartheta_{\mathfrak a}(r)
 &=C_d\sum_{j=1}^d
 \left(\sqrt{V_j(0)}-\sqrt{V_j(\mathrm{end})}\right)\\
 &\le C_d\operatorname{tr}(\Sigma_0^{1/2}).
\end{align*}

\begin{proof}[Proof of Theorem~\ref{thm:gauss}]
By translation invariance, we may assume that $m=0$.
Put
\[
 a=\frac1{2(d+1)},\qquad
 z=N^{-a/2},\qquad
 \bar\beta=\max\{1,h_{\min}^{-2}\},\qquad
 S_0=\operatorname{tr}(\Sigma_0^{1/2}).
\]
The preceding estimates verify the reference
conditions of Lemma~\ref{lem:restricted}
with $l=1$ and
\[
 \int_{I_{\mathfrak a}}B\,\dd\vartheta_{\mathfrak a}
 \le C_dS_0.
\]
Since $s_{\mathfrak a}\le\kappa$,
\[
 T_{\mathfrak a}\le\kappa\bar\beta.
\]
The Cauchy--Schwarz inequality also gives
\[
 H_{\mathfrak a}
 \le\sqrt{T_{\mathfrak a}s_{\mathfrak a}}
 \le\kappa\sqrt{\bar\beta}.
\]

For fixed $z>0$, the function
$h\mapsto h^{-1}\sqrt{\log(e+h/z)}$
is decreasing on $(0,\infty)$. Indeed,
\[
 \frac{\dd}{\dd h}
 \left(\frac{\sqrt{\log(e+h/z)}}h\right)
 =
 -\frac{\sqrt{\log(e+h/z)}}{h^2}
 \left(
 1-\frac{h/z}{2(e+h/z)\log(e+h/z)}
 \right)<0.
\]
Since $\bar\beta^{-1/2}\le h_{\min}$ and
$\bar\beta\ge1$, it follows that
\[
 \frac1h\sqrt{\log(e+h/z)}
 \le\sqrt{\bar\beta\log(e+1/z)}
\]
at every step or almost every time.
The bound for $\log\mathcal P_{\mathfrak a}(z)$
preceding Lemma~\ref{lem:reference-product}
therefore gives
\[
 \log\mathcal P_{\mathfrak a}(z)
 \le C_d\left[
 2\kappa\bar\beta+
 S_0\sqrt{\bar\beta\log(e+N^{a/2})}
 \right].
\]
If $\sup_r h(r)^{-2}\le c\log N$, then
$\bar\beta\le\max\{1,c\log N\}$ and hence
\[
 \limsup_{N\to\infty}
 \frac{\log\mathcal P_{\mathfrak a}(z)}{\log N}
 \le C_d\left(2\kappa c+S_0\sqrt{ca/2}\right).
\]
Choose $c=c(d,\Sigma_0,\kappa)>0$ sufficiently
small that the right-hand side is less than $a/8$.
For all sufficiently large $N$, we then have
\[
 \log\mathcal P_{\mathfrak a}(N^{-a/2})
 \le\frac a4\log N,\qquad
 H_{\mathfrak a}\le N^{a/4}.
\]
By Corollary~\ref{cor:moment-free},
\[
 \mathcal E_{\mathfrak a,N}
 \le C\left[N^{-a/4}+M_{\rho_0}(N^{a/2})\right],
 \qquad
 E_{\mathfrak a,N}=O(N^{-a/4})\quad\text{almost surely}.
\]
Since the Gaussian law has moments of every
positive order,
\[
 M_{\rho_0}(N^{a/2})
 \le m_2(\rho_0)N^{-a/2}.
\]
Consequently,
$\mathcal E_{\mathfrak a,N}\le CN^{-a/4}$,
which proves the assertion with $b=a/4$.
\end{proof}

\begin{proposition}\label{thm:cov}
Let $V$ be a covariance eigenvalue of the Gaussian
mean-field evolution, with initial value $\lambda>0$.
Suppose that $h(r)\le h_*\le1$ throughout the schedule
(almost everywhere in continuous time).
Then, at every $r\in I_{\mathfrak a}$, writing $s=s(r)$,
\begin{equation}\label{eq:covuniform}
 0\le V(r)-(\lambda-2s)_+
 \le C_\lambda h_*^2\log(e/h_*).
\end{equation}
If $s\le s_0<\lambda/2$, the upper bound improves to
$C_{\lambda,s_0}h_*^2$.
Zero initial eigenvalues remain zero.
\end{proposition}

\begin{proof}
By \eqref{eq:gaussianrec} and \eqref{eq:gaussianode},
an initially positive eigenvalue remains positive
and nonincreasing.

In discrete time, put
\[
 q_k=\frac{\eta_kh_k^2}{V_k+h_k^2}.
\]
Since $0\le q_k<1$ and
$q_kV_k=\eta_kh_k^2-q_kh_k^2$, we obtain
\begin{align}
 V_{k+1}-V_k+2\eta_kh_k^2
 &=2h_k^2q_k+q_k^2V_k
 \notag\\
 &\in[0,3h_k^2q_k],
 \label{eq:covdefect}
\end{align}
where the upper bound follows from
$q_kV_k\le\eta_kh_k^2\le h_k^2$.
Moreover,
\begin{equation}\label{eq:covlog}
 \log(\lambda/V_\ell)
 =-2\sum_{k<\ell}\log(1-q_k)
 \ge2\sum_{k<\ell}q_k.
\end{equation}
Summing \eqref{eq:covdefect} and applying
\eqref{eq:covlog} gives
\[
 0\le V_\ell-\lambda+2s_\ell
 \le\frac32h_*^2\log(\lambda/V_\ell).
\]

In continuous time, \eqref{eq:gaussianode} and
$s'(t)=h(t)^2$ give
\begin{align*}
 \frac{\dd}{\dd t}(V(t)+2s(t))
 &=\frac{2h(t)^4}{V(t)+h(t)^2},\\
 -\frac{\dd}{\dd t}\log V(t)
 &=\frac{2h(t)^2}{V(t)+h(t)^2}.
\end{align*}
Consequently,
\[
 0\le\frac{\dd}{\dd t}(V+2s)
 \le-h_*^2\frac{\dd}{\dd t}\log V.
\]
Integration gives
\[
 0\le V(t)-\lambda+2s(t)
 \le h_*^2\log(\lambda/V(t)).
\]

Thus, in either model, writing $V=V(r)$ and $s=s(r)$,
\[
 0\le V-\lambda+2s
 \le\frac32h_*^2\log(\lambda/V).
\]
Since $V\ge0$, we have
\[
 V\ge(\lambda-2s)_+.
\]
Furthermore,
\[
 0\le V-(\lambda-2s)_+
 \le\min\{V,V-\lambda+2s\}.
\]
If $V\le h_*^2$, the desired error is therefore at most
$h_*^2$. If $V>h_*^2$, then
\begin{align*}
 V-(\lambda-2s)_+
 &\le\frac32h_*^2\log(\lambda/V)\\
 &\le\frac32h_*^2\log(\lambda/h_*^2)\\
 &\le C_\lambda h_*^2\log(e/h_*).
\end{align*}
This proves \eqref{eq:covuniform}.

Finally, if $s\le s_0<\lambda/2$, then
$V\ge\lambda-2s_0>0$, so
\[
 0\le V-(\lambda-2s)
 \le\frac32h_*^2
 \log\left(\frac{\lambda}{\lambda-2s_0}\right).
\]
This gives the improved estimate. The assertion for
zero initial eigenvalues follows directly from
\eqref{eq:gaussianrec} and \eqref{eq:gaussianode}.
\end{proof}

\subsection{Orthogonal products}

For orthogonal products, the Gaussian kernel and the
associated normalizing function factor across the
constituent subspaces. We first establish estimates
for exponentially weighted uniform measures on spheres,
which will also be used in
Section~\ref{sec:geometric}.

\begin{lemma}\label{lem:sphere-moments}
Let $U$ be uniform on $S^{k-1}\subset\R^k$ and put
$f_k(q)=\E[U_1 e^{qU_1}]/\E e^{qU_1}$ for $q\ge0$.
For $k=1$, $f_1(q)=\tanh q$ and $0\le f_1'(q)\le4e^{-2q}$.
For $k\ge2$,
\begin{equation}\label{eq:tilted-sphere-bounds}
 0\le f_k'(q)\le C_k(1+q)^{-2},\qquad
 c_k(1+q)^{-1}\le1-f_k(q)\le C_k(1+q)^{-1}.
\end{equation}
With $a=(k-1)/2$ and $b=(k-1)(k-3)/8$, as $q\to\infty$,
\begin{equation}\label{eq:tilted-sphere-expansion}
 f_k(q)=1-a/q+b/q^2+O_k(q^{-3}),\qquad
 f_k'(q)=a/q^2+O_k(q^{-3}).
\end{equation}
\end{lemma}

\begin{proof}
For $k=1$, we have
\[
 f_1(q)=\tanh q,\qquad
 f_1'(q)=\frac{4e^{-2q}}{(1+e^{-2q})^2}.
\]
Suppose now that $k\ge2$. The density of $U_1$ is
proportional to $(1-u^2)^{(k-3)/2}$ on $(-1,1)$.
Writing $\nu=k/2-1$, the integral representation
\cite[10.32.2]{DLMF} gives
\[
 \E e^{qU_1}
 =\Gamma(\nu+1)(2/q)^\nu I_\nu(q),
 \qquad q>0,
\]
where $I_\nu$ is the modified Bessel function of the
first kind. By the differentiation and recurrence
formulas \cite[10.29.1--2]{DLMF},
\[
 f_k(q)=\frac{I_{\nu+1}(q)}{I_\nu(q)},
 \qquad
 f_k'(q)=1-f_k(q)^2-\frac{2a}{q}f_k(q).
\]
The large-argument expansion and its coefficients
\cite[10.40.1 and 10.17.1]{DLMF} give, for fixed $\nu$,
\[
 I_\nu(q)=\frac{e^q}{\sqrt{2\pi q}}
 \left(
 1-\frac{4\nu^2-1}{8q}
 +\frac{(4\nu^2-1)(4\nu^2-9)}{128q^2}
 +O_\nu(q^{-3})
 \right).
\]
Taking the quotient yields
\[
 f_k(q)
 =1-\frac{2\nu+1}{2q}
 +\frac{4\nu^2-1}{8q^2}
 +O_k(q^{-3})
 =1-\frac aq+\frac b{q^2}+O_k(q^{-3}).
\]
Substitution into the identity for $f_k'$ gives
\[
 f_k'(q)=\frac{a^2-2b}{q^2}+O_k(q^{-3})
 =\frac a{q^2}+O_k(q^{-3}).
\]
This proves \eqref{eq:tilted-sphere-expansion}.

For every $q\ge0$, differentiation of the quotient
defining $f_k$ gives
\[
 f_k'(q)
 =\frac{\E[U_1^2e^{qU_1}]}{\E e^{qU_1}}
 -f_k(q)^2\ge0.
\]
By symmetry, $f_k(0)=0$, and since $U_1<1$ almost
surely, $f_k(q)<1$ for every finite $q$.
Thus $1-f_k$ is continuous and strictly positive
on compact intervals. Together with
\eqref{eq:tilted-sphere-expansion}, these observations
give \eqref{eq:tilted-sphere-bounds}.
\end{proof}

\begin{theorem}\label{thm:heavy}
Let $\rho_0\in\mathcal P_1(\R^d)$ be an orthogonal product
of finitely many fixed probability measures, each of which
is Gaussian, uniform on a sphere, or purely atomic.
For each purely atomic factor $\sum_i p_i\delta_{a_i}$,
assume that $p_i>0$, $\sum_i p_i=1$, and that there exists
$g>0$ such that
\[
 |a_i-a_j|\ge g\qquad(i\ne j).
\]
Assume also that, for some constant $C>0$,
\begin{equation}\label{eq:ratios}
 |\log(p_i/p_j)|\le C(1+|a_i-a_j|^2).
\end{equation}
Fix $\kappa>0$ and $0<a<1/(d+1)$. There are $c,C>0$,
depending on these choices and the fixed factors, such that
for every deterministic sequence of schedules in either model,
\[
 h_*\to0,\qquad s_{\mathfrak a}\le\kappa,\qquad
 \sup_r h(r)^{-2}\le c\log N
\]
imply, for all sufficiently large $N$,
\[
 \mathcal E_{\mathfrak a,N}
 \le C\big[N^{-a/4}+M_{\rho_0}(N^{a/2})\big],
 \qquad E_{\mathfrak a,N}\to0\quad\hbox{almost surely}.
\]
In particular, this holds at constant bandwidth if
$\beta_N\to\infty$, $\beta_N\le c\log N$ and
$T_{\mathfrak a}\le\kappa\beta_N$.
The discrete assertion holds for every $0<\eta_k\le1$.
\end{theorem}
\label{proof:thm:heavy}
\begin{proof}
Let $E_1,\ldots,E_m$ be the mutually orthogonal
subspaces supporting the factors, and write
\[
 x=x_\perp+\sum_{j=1}^m x_j,
 \qquad x_j\in E_j,\qquad
 x_\perp\in(E_1\oplus\cdots\oplus E_m)^\perp.
\]
If $\rho$ is the orthogonal product of the measures
$\rho_1,\ldots,\rho_m$, then
\[
 Z_{h,\rho}(x)
 =e^{-|x_\perp|^2/(2h^2)}
 \prod_{j=1}^m Z_{h,\rho_j}(x_j).
\]
Consequently,
\[
 M_{h,\rho}(x)=\sum_{j=1}^m M_{h,\rho_j}(x_j),
 \qquad
 b_{h,\rho}(x)=-x_\perp+
 \sum_{j=1}^m b_{h,\rho_j}(x_j).
\]
It follows that the sum of independent characteristic
solutions associated with the individual factors
is a characteristic solution for the product law.
By Theorem~\ref{thm:euler}, this is the mean-field
evolution in either time model.

We shall verify the hypotheses of
Lemma~\ref{lem:restricted} for each factor, with
\[
 l\le C,\qquad
 \int_{I_{\mathfrak a}}B(r)\,
 \dd\vartheta_{\mathfrak a}(r)\le C,
\]
where the constants depend only on the fixed factors
and $\kappa$. For Gaussian factors, these bounds
were established in Section~\ref{sec:gaussian}
using \eqref{eq:telescoping}.

Consider next a uniform measure $\rho$ on a sphere
of radius $R>0$ in $\R^k$. By translation invariance,
we may assume that the sphere is centered at zero.
For $x\ne0$, put
\[
 q=\frac{R|x|}{h^2},\qquad e=\frac{x}{|x|},
 \qquad f=f_k,
\]
where $f_k$ is defined in Lemma~\ref{lem:sphere-moments}.
Since $|y|=R$ on the support of $\rho$,
\[
 K_h(x-y)
 =e^{-(|x|^2+R^2)/(2h^2)}e^{x\cdot y/h^2}.
\]
Rotational invariance therefore gives
\[
 M_{h,\rho}(x)=Rf(q)e,\qquad
 b_{h,\rho}(x)=M_{h,\rho}(x)-x.
\]
At $x=0$, the normalized mean is zero. For $x\ne0$,
differentiation gives
\begin{equation}\label{eq:spherejac}
 D_xM_{h,\rho}(x)
 =\frac{R^2}{h^2}f'(q)e\otimes e
 +\frac{Rf(q)}{|x|}(I_k-e\otimes e).
\end{equation}

Fix $z$ with $|z|=R$. If $|x-z|<R/2$, then every
point $w$ on the segment $[z,x]$ satisfies $|w|\ge R/2$.
Writing $q_w=R|w|/h^2$, we have
\[
 \frac{R^2}{h^2}f'(q_w)\le2q_wf'(q_w)\le C_k,
 \qquad
 \frac{Rf(q_w)}{|w|}\le2.
\]
Here we used Lemma~\ref{lem:sphere-moments}, including
the case $k=1$. Thus
$\|D_xM_{h,\rho}(w)\|\le C_k$ along the segment.
If instead $|x-z|\ge R/2$, then
\[
 |M_{h,\rho}(x)-M_{h,\rho}(z)|
 \le2R\le4|x-z|.
\]
Combining these estimates gives
\[
 |b_{h,\rho}(x)-b_{h,\rho}(z)|
 \le C_k|x-z|
 \qquad(x\in\R^k,\ |z|=R).
\]

On the sphere, the drift has the form
\[
 b_{h,\rho}(Ru)
 =-R\bigl(1-f(R^2/h^2)\bigr)u,
 \qquad |u|=1.
\]
Consequently, the evolving law remains uniform on
a sphere whose radius satisfies
\[
 R_{j+1}
 =R_j\bigl[1-\eta_j(1-f(R_j^2/h_j^2))\bigr],
 \qquad
 \dot R(t)=-R(t)\bigl(1-f(R(t)^2/h(t)^2)\bigr)
\]
in discrete and continuous time, respectively.
Indeed, the trajectories obtained by scaling the
initial sphere according to these equations satisfy
the characteristic equations and hence give the
unique solution by Theorem~\ref{thm:euler}.
The radii are nonnegative and nonincreasing.

At each step or time, the drift has constant
magnitude on the support of the reference law.
Thus the choice
\[
 B=\frac{R(1-f(R^2/h^2))}{\sqrt{\log2}}
\]
gives
\[
 \int e^{|b_{h,\rho}|^2/B^2}\,\dd\rho=2
\]
when $B>0$. The equations for the radius yield
\[
 \int_{I_{\mathfrak a}}B(r)\,
 \dd\vartheta_{\mathfrak a}(r)
 =\frac{R(0)-R(\mathrm{end})}{\sqrt{\log2}}
 \le\frac{R(0)}{\sqrt{\log2}}.
\]
For a Dirac measure $\rho=\delta_z$, we have
$b_{h,\rho}(x)=z-x$. The measure is therefore
stationary, and the reference conditions hold
with $l=1$ and $B=0$.

Consider now a purely atomic factor with initial law
$\sum_{i\in J}p_i\delta_{a_i}$ satisfying \eqref{eq:ratios},
where $J$ is a finite or countably infinite index set.
On the probability space $(J,\lambda)$ with
$\lambda(\{i\})=p_i$, let $X$ be the characteristic
solution with initial map $X^0(i)=a_i$. At a given
step or time $r$, write $z_i=X_r(i)$ and
$\rho=\sum_{i\in J}p_i\delta_{z_i}$. Suppose that
\begin{equation}\label{eq:product-site-bound}
 \sup_i|z_i-a_i|\le g/8.
\end{equation}
Then, for $i\ne j$,
\[
 D_{ij}:=|z_i-z_j|\ge3g/4,
 \qquad
 |\log(p_j/p_i)|\le C'(1+D_{ij}^2).
\]
The second estimate follows from
$|a_i-a_j|\le D_{ij}+g/4$ and \eqref{eq:ratios}.
We first derive estimates under
\eqref{eq:product-site-bound} and then show that this
condition is preserved throughout the evolution.

Fix $i$ and $x\in\R^d$, and put $v=|x-z_i|$.
For $D_{ij}\ge4v$,
\[
 |x-z_j|^2-|x-z_i|^2
 \ge D_{ij}^2-2vD_{ij}
 \ge D_{ij}^2/2.
\]
Since $Z_{h,\rho}(x)\ge p_iK_h(x-z_i)$,
it follows that
\begin{align*}
 P_{h,\rho}(x,\{z_j\})
 &\le\frac{p_j}{p_i}
 \exp\left(
 -\frac{|x-z_j|^2-|x-z_i|^2}{2h^2}
 \right)\\
 &\le e^{C'}e^{-D_{ij}^2/(8h^2)}
\end{align*}
provided that $C'h^2\le1/8$.

By the separation of the points $z_j$, the number of points
$z_j$ with
\[
 ng/2\le D_{ij}<(n+1)g/2
\]
is at most $C_d(n+1)^d$. This follows by comparing
the volumes of disjoint balls of radius $3g/8$
centered at these points.
For $m=1,2$, we consequently obtain
\begin{align*}
 &\sum_{\substack{j\ne i\\D_{ij}\ge4v}}
 D_{ij}^m P_{h,\rho}(x,\{z_j\})\\
 &\quad\le C\sum_{j\ne i}D_{ij}^m
 e^{-D_{ij}^2/(8h^2)}\\
 &\quad\le Ch^m\sum_{n\ge1}(n+1)^d
 e^{-n^2g^2/(64h^2)}\\
 &\quad\le Ch^m e^{-g^2/(64h^2)}
\end{align*}
for all sufficiently small $h$, uniformly in $i$ and $x$.

Taking $x=z_i$ and $m=1$ gives
\begin{equation}\label{eq:product-atomic-drift}
 |b_{h,\rho}(z_i)|
 \le Ch e^{-g^2/(64h^2)}.
\end{equation}
If $|x-z_i|<g/16$, then $D_{ij}\ge4v$ for every
$j\ne i$. Taking $m=2$ gives
\[
 \int|y-z_i|^2P_{h,\rho}(x,\dd y)\le Ch^2.
\]
By \eqref{eq:posterior-jacobian},
\[
 \|D_xb_{h,\rho}(x)\|
 \le1+h^{-2}\int|y-z_i|^2
 P_{h,\rho}(x,\dd y)
 \le C.
\]
This proves the required drift comparison when
$|x-z_i|<g/16$.

For $v=|x-z_i|\ge g/16$, we instead split the
normalized measure into the regions
$|y-z_i|<4v$ and $|y-z_i|\ge4v$.
The preceding first-moment estimate gives
\[
 \int|y-z_i|P_{h,\rho}(x,\dd y)\le4v+Ch.
\]
Hence, using \eqref{eq:product-atomic-drift}
and $h\le g/8$,
\begin{align*}
 |b_{h,\rho}(x)-b_{h,\rho}(z_i)|
 &\le v+|M_{h,\rho}(x)-z_i|
       +|b_{h,\rho}(z_i)|\\
 &\le5v+Ch \le Cv.
\end{align*}
Thus, in both cases,
\[
 |b_{h,\rho}(x)-b_{h,\rho}(z_i)|
 \le C|x-z_i|
 \qquad(x\in\R^d).
\]
Moreover, by \eqref{eq:product-atomic-drift}, choosing
\[
 B=Ch e^{-g^2/(64h^2)}
\]
with $C$ sufficiently large gives
\[
 \sum_i p_i
 \exp\left(\frac{|b_{h,\rho}(z_i)|^2}{B^2}\right)
 \le2.
\]

It remains to verify \eqref{eq:product-site-bound}.
In discrete time, suppose that the condition first
fails at step $\ell$. Up to that step,
\eqref{eq:product-atomic-drift} gives
\begin{align*}
 \sup_i|z_i^\ell-a_i|
 &\le C\sum_{j<\ell}\eta_jh_j
 e^{-g^2/(64h_j^2)}\\
 &\le Cs_{\mathrm D}
 \sup_{0<h\le h_*}
 \left(h^{-1}e^{-g^2/(64h^2)}\right)\\
 &\le C\kappa
 \sup_{0<h\le h_*}
 \left(h^{-1}e^{-g^2/(64h^2)}\right)
 <g/8
\end{align*}
for sufficiently small $h_*$, a contradiction.
Thus \eqref{eq:product-site-bound} holds at every step.

For continuous time, apply this argument to the
Euler approximations of Theorem~\ref{thm:euler}.
Their bandwidths are bounded above by $h_*$,
and their rescaled terminal times converge to
$s_{\mathrm C}\le\kappa$. In particular, these
rescaled times are at most $\kappa+1$ for all
sufficiently fine partitions. The same argument
therefore gives, for each Euler approximation,
\[
 \sup_i\sup_{0\le t\le T}|z_i^\pi(t)-a_i|
 \le Cs_{\mathrm D,\pi}
 \sup_{0<h\le h_*}
 \left(h^{-1}e^{-g^2/(64h^2)}\right).
\]
Here the estimate between partition points follows
from piecewise affine interpolation.
For each fixed $i$,
\[
 p_i\sup_{0\le t\le T}|z_i^\pi(t)-z_i(t)|
 \le\|X^\pi-X\|_{L^1(\lambda;C([0,T];\R^d))}
 \longrightarrow0.
\]
Passing to the limit for each $i$ and then taking
the supremum over $i$ gives the same displacement
bound with $s_{\mathrm C}$ in place of
$s_{\mathrm D,\pi}$.

Thus \eqref{eq:product-site-bound} holds in both
models for sufficiently small $h_*$, and the
reference-drift estimates apply throughout.
In particular,
\[
 \int_{I_{\mathfrak a}}B(r)\,
 \dd\vartheta_{\mathfrak a}(r)
 \le C\kappa\sup_{0<h\le h_*}
 \left(h^{-1}e^{-g^2/(64h^2)}\right)
 \longrightarrow0
 \qquad(h_*\to0).
\]

For the $j$th factor, write $b_j=b_{h,\rho_j}$
and let $l_j,B_j$ be the coefficients established
above. By orthogonality, for $z\in\supp\rho$ and
$x\in\R^d$,
\begin{align*}
 |b_{h,\rho}(x)-b_{h,\rho}(z)|^2
 &=|x_\perp|^2+
 \sum_{j=1}^m|b_j(x_j)-b_j(z_j)|^2\\
 &\le |x_\perp|^2+
 \sum_{j=1}^m l_j^2|x_j-z_j|^2\\
 &\le l^2|x-z|^2,
\end{align*}
where $l=\max\{1,l_1,\ldots,l_m\}\le C$.

Put $B=\sum_{j=1}^m B_j$. If $B>0$, convexity gives,
for $\rho$-almost every $x$,
\[
 \exp\left(\frac{|b_{h,\rho}(x)|^2}{B^2}\right)
 \le
 \sum_{j:B_j>0}\frac{B_j}{B}
 \exp\left(\frac{|b_j(x_j)|^2}{B_j^2}\right).
\]
Integrating with respect to the product law gives
\[
 \int_{\R^d}
 \exp\left(\frac{|b_{h,\rho}|^2}{B^2}\right)
 \,\dd\rho\le2.
\]
If $B=0$, the drift vanishes $\rho$-almost everywhere.
The estimates for the individual factors also give
\[
 \int_{I_{\mathfrak a}}B(r)\,
 \dd\vartheta_{\mathfrak a}(r)\le C.
\]
Thus the hypotheses of Lemma~\ref{lem:restricted}
hold for the product law.

Since $h_*\to0$, we may assume that $h_*\le1$.
Writing $\bar\beta=h_{\min}^{-2}$, we have
\[
 T_{\mathfrak a}\le\kappa\bar\beta,\qquad
 H_{\mathfrak a}\le\kappa\sqrt{\bar\beta},\qquad
 \int_{I_{\mathfrak a}}\frac Bh\,
 \dd\vartheta_{\mathfrak a}
 \le C\sqrt{\bar\beta}.
\]
Consequently, the left-hand side of
\eqref{eq:integrated} is bounded by
\[
 C\left[
 \kappa\bar\beta+
 \sqrt{\bar\beta\log(e+N^{a/2})}
 \right].
\]
For $\bar\beta\le c\log N$ and sufficiently large $N$,
this is at most
\[
 C\left[\kappa c+\sqrt{c(a/2+1)}\right]\log N.
\]
Choose $c>0$ sufficiently small that the coefficient
of $\log N$ is less than $a/4$.
Moreover,
\[
 H_{\mathfrak a}\le\kappa\sqrt{c\log N}
 \le N^{a/4}
\]
for all sufficiently large $N$.
Corollary~\ref{cor:moment-free} therefore gives
the asserted convergence in mean and almost surely.
At constant bandwidth,
$s_{\mathfrak a}=T_{\mathfrak a}/\beta_N$,
which gives the final assertion.
\end{proof}

\begin{remark}\label{rem:product-weights}
Consider the points $a_i=i$, $i\in\mathbb Z$, with
positive weights of sum one satisfying
\[
 p_i\asymp(1+|i|)^{-2}\log^{-2}(e+|i|).
\]
The resulting probability measure has finite first
moment, since
\[
 \sum_{i\ge2}\frac1{i\log^2i}<\infty.
\]
On the other hand, for every $q>1$,
\[
 \sum_{i\ge2}\frac{i^{q-2}}{\log^2i}=\infty,
\]
so its $q$th moment is infinite.

Writing $n=|i-j|$, the inequalities
\[
 \begin{aligned}
 1+|i|&\le(1+n)(1+|j|),\\
 \log(e+|i|)
 &\le\log(e+|j|)+\log(1+n)
 \end{aligned}
\]
and their analogues with $i$ and $j$ interchanged give
\[
 |\log(p_i/p_j)|
 \le C+4\log(1+n)\le C'(1+n^2).
\]
Thus \eqref{eq:ratios} holds, and
Theorem~\ref{thm:heavy} applies to orthogonal products
of this measure with fixed Gaussian or spherical
measures.

Another family satisfying \eqref{eq:ratios} is given
by the normalized weights
$p_i\propto(1+|i|)^{-p}$ on $\mathbb Z$, with $p>2$.
Indeed,
\[
 |\log(p_i/p_j)|\le p\log(1+|i-j|),
\]
and the first moment is finite.
\end{remark}

\subsection{Parallel Gaussian mixtures}

Write $\R^d=\R^{d_1}\times\R^{d_2}$ and let $J$ be a finite or
countably infinite index set. Consider the probability measure
\begin{equation}\label{eq:parallel}
\begin{gathered}
 \nu_0=\sum_{j\in J}p_j\big(\mathcal N(m_j,\Sigma_j)\otimes\delta_{a_j}\big),
 \qquad p_j>0,\quad\sum_{j\in J}p_j=1,\\
 \sum_{j\in J}p_j(1+|m_j|+|a_j|)<\infty,\qquad
 |a_j-a_k|\ge g>0\quad(j\ne k),
\end{gathered}
\end{equation}
where $m_j\in\R^{d_1}$, $a_j\in\R^{d_2}$ and
$0\preceq\Sigma_j\preceq V_{\max}I_{d_1}$ for a fixed $V_{\max}<\infty$.
In particular, $\nu_0\in\mathcal P_1(\R^d)$.

Fix a constant bandwidth $0<h\le1$ and an admissible schedule.
Let $\Sigma_{j,r}$ be the covariance obtained from $\Sigma_j$ by
\eqref{eq:gaussianrec} or \eqref{eq:gaussianode}, and put
\[
 \nu_{r,j}=\mathcal N(m_j,\Sigma_{j,r})\otimes\delta_{a_j},\qquad
 \nu_r=\sum_jp_j\nu_{r,j},\qquad \gamma_{d_1}=\mathcal N(0,I_{d_1}).
\]
The components $\nu_{r,j}$ evolve under their own normalized
Gaussian interactions, whereas $\nu_r$ need not solve the
mean-field system. The auxiliary trajectories are
\[
 Y_r(j,z)=(m_j+\Sigma_{j,r}^{1/2}z,a_j),\qquad z\sim\gamma_{d_1},
\]
with component probabilities $p_j$. Equivalently, in initial
positions $(y,a_j)$, set
\[
 G_j(y)=(\Sigma_j^\dagger)^{1/2}(y-m_j),\qquad
 Y_r(y,a_j)=(m_j+\Sigma_{j,r}^{1/2}G_j(y),a_j),
\]
where $\Sigma_j^\dagger$ is the Moore--Penrose pseudoinverse,
and $\Pi_j$ is the orthogonal projection onto $\operatorname{Ran}\Sigma_j$.
Under component $j$, $G_j(y)$ has law $\Pi_j z$ for $z\sim\gamma_{d_1}$.
Since $\Sigma_{j,r}^{1/2}(I_{d_1}-\Pi_j)=0$, these representations
agree at $y=m_j+\Sigma_j^{1/2}z$. The initial-position map is Borel
on the countable union of the affine subspaces $\R^{d_1}\times\{a_j\}$,
with $Y_0=\operatorname{Id}$ $\nu_0$-almost everywhere and
$(Y_r)_\#\nu_0=\nu_r$.

Fix $\kappa>0$. Let $s_{\rm int}$ be the supremum of
\[
 \int_{I_{\mathfrak a}}\sup_j\sum_{i=1}^{d_1}
 \frac{h^2\sqrt{V_{j,i}(r)}}{V_{j,i}(r)+h^2}\,\dd\vartheta_{\mathfrak a}(r)
\]
over both time models and all admissible constant-bandwidth schedules
with $0<h\le1$ and $s_{\mathfrak a}\le\kappa$, where $V_{j,i}(r)$
are the eigenvalues of $\Sigma_{j,r}$. If the set $\mathcal S$ of
distinct initial spectra (listed in nondecreasing order) is finite,
\eqref{eq:telescoping} gives
$s_{\rm int}\le\sum_{\lambda\in\mathcal S}\sum_i\sqrt{\lambda_i}$.
If every positive initial eigenvalue is at least $2\kappa+v_*$ for
some $v_*>0$, \eqref{eq:covuniform} bounds each initially positive
variance below by $v_*$, and $s_{\rm int}\le d_1\kappa/\sqrt{v_*}$.

\begin{theorem}\label{thm:parallel}
Assume \eqref{eq:parallel}, $g\ge1$, $s_{\rm int}<\infty$, and
\[
 g^2\ge C_{d,V_{\max}}(\kappa+g s_{\rm int})
\]
for a sufficiently large constant $C_{d,V_{\max}}$.
Let $X$ be the characteristic solution with initial law $\nu_0$,
represented on the same probability space as the auxiliary
trajectories $Y$, with $X^0=Y^0$. There exist $b,C>0$ such that,
for all sufficiently small constant bandwidths $h$ and all
admissible schedules with $s_{\mathfrak a}\le\kappa$,
\[
 \sum_jp_j\int\sup_{r\in I_{\mathfrak a}}
 |X_r(j,z)-Y_r(j,z)|\,\dd\gamma_{d_1}(z)
 \le Ce^{-bg^2/h^2}.
\]
For i.i.d.\ initialization from $\nu_0$, there exist $b_0,c_0>0$
such that, if $\beta_N=h_N^{-2}\to\infty$,
$\beta_N\le c_0\log N$ and $s_{\mathfrak a}\le\kappa$, then
\[
 \mathcal E_{\mathfrak a,N}
 \le C\big[N^{-b_0}+M_{\nu_0}(N^{b_0})+e^{-bg^2\beta_N}\big].
\]
For each fixed deterministic sequence of such schedules,
$E_{\mathfrak a,N}\to0$ almost surely.
The constants may depend only on
$d,\kappa,V_{\max},g,s_{\rm int}$ and $1+m_1(\nu_0)$.
The quantitative estimates hold in both time models, uniformly
over the admissible schedules just specified.
\end{theorem}

\begin{proof}\label{proof:thm:parallel}
Write $\beta=h^{-2}$ and $b_{r,j}=b_{h,\nu_{r,j}}$.
We verify the reference conditions for $\nu_r$ outside a set
of initial positions of exponentially small mass.
Fix \(c_1=1/64\) and \(\theta=\sqrt{c_1/10}\). These satisfy
\[
 c_1<1/32,\qquad \theta<1/8,\qquad
 2c_1<(1-\theta)^2/4,\qquad 5\theta^2/2=c_1/4 .
\]
Write \(D_{jk}=|a_j-a_k|\) and
\(I_j(h)=p_j^{-1}\sum_{k\ne j}p_k e^{-c_1D_{jk}^2/h^2}\).
By separation, the number of points $a_j$ satisfying
$ng\le|a_j-a_k|<(n+1)g$ is at most $C_d(n+1)^d$. Tonelli and \(g/h\ge1\) give
\[
 \sum_j p_j I_j(h)
 \le C_d\sum_{n\ge1}(n+1)^d e^{-c_1 n^2g^2/h^2}
 \le C_d e^{-c_1g^2/(2h^2)}.
\]
Define the exceptional set of initial positions by
\[
 B_h=\{(y,a_j): I_j(h)>e^{-c_1g^2/(4h^2)}
                         \ \text{or}\ |G_j(y)|>\theta g/h\}.
\]
By Markov's inequality and
$\int e^{|\Pi_jz|^2/4}\,\dd\gamma_{d_1}(z)\le2^{d_1/2}$, its mass satisfies
\(q_h:=\nu_0(B_h)\le C_d e^{-b_1g^2/h^2}\), where
\(b_1=\min(c_1,\theta^2)/4\).

Fix $r$ and $(y_0,a_j)\notin B_h$ and let $x_0=Y_r(y_0,a_j)$.
Write $x=(x_\parallel,x_\perp)$ and $Z_j(x)=p_jZ_{h,\nu_{r,j}}(x)$.
For \(|x-x_0|\le\theta g\),
\[
 |(\Sigma_{j,r}+h^2I_{d_1})^{-1/2}(x_\parallel-m_j)|
 \le |G_j(y_0)|+|x-x_0|/h\le 2\theta g/h,\qquad
 |x_\perp-a_j|\le\theta g .
\]
Completion of squares gives the component contribution
\[
 \begin{aligned}
 Z_j(x)&=p_j\prod_{i=1}^{d_1}\frac h{\sqrt{V_{j,i}(r)+h^2}}\\
 &\quad\times\exp\!\left(-\tfrac12|(\Sigma_{j,r}+h^2I_{d_1})^{-1/2}
 (x_\parallel-m_j)|^2-\tfrac{|x_\perp-a_j|^2}{2h^2}\right)\\
 &\ge c\,p_jh^{d_1}e^{-5\theta^2g^2/(2h^2)} ,
 \end{aligned}
\]
where \(c>0\) depends on \(d,V_{\max}\). For $y\in\supp\nu_{r,k}$ with $k\ne j$,
\(|y-x|\ge(1-\theta)D_{jk}\). For \(u=0,1,2\),
\[
 \int |y-x|^uK_h(x-y)\dd\nu_{r,k}(y)
 \le C_u h^u e^{-(1-\theta)^2D_{jk}^2/(4h^2)}
 \le C_u h^u e^{-2c_1D_{jk}^2/h^2}.
\]
The sum with weights \(p_k\), \(k\ne j\), is at most
\(C_u h^u p_j I_j(h)e^{-c_1g^2/h^2}\).
Dividing by \(Z_j(x)\) therefore gives
\[
 T_u(x):=Z_j(x)^{-1}\sum_{k\ne j}p_k
       \int |y-x|^uK_h(x-y)\dd\nu_{r,k}(y)
 \le Ch^{u-d_1}e^{-c_1 g^2/h^2},
\]
since \(5c_1/4-5\theta^2/2=c_1\).

Let \(M_j(x)\) be the component posterior mean and write
\(P=P_{h,\nu_r}(x,\cdot)\). The covariance of the $j$th component under the normalized kernel
has eigenvalues $h^2V_{j,i}(r)/(V_{j,i}(r)+h^2)$ in the first
subspace and zero in the second, so it is bounded by $h^2 I_d$. Also,
\[
 |M_j(x)-x|
 \le |x_\perp-a_j|
       +h|(\Sigma_{j,r}+h^2I_{d_1})^{-1/2}(x_\parallel-m_j)|
 \le 3\theta g .
\]
Since $Z_{h,\nu_r}(x)\ge Z_j(x)$,
\[
 \int |y-M_j(x)|^2 P(\dd y)
 \le d_1h^2+2T_2(x)+18\theta^2g^2 T_0(x)\le Ch^2.
\]
For the last inequality, set \(t=g/h\ge1\), use \(h^{-1}\le t\)
and absorb each polynomial in \(t\) into the Gaussian. Thus
\(\|D b_{h,\nu_r}(x)\|\le C\)
by \eqref{eq:posterior-jacobian}. At \(x_0\) the integral over
component \(j\) of \(y-M_j(x_0)\) against the posterior vanishes.
With \(b_2=c_1/16\) we obtain
\[
 |b_{h,\nu_r}(x_0)-b_{r,j}(x_0)|
 \le T_1(x_0)+3\theta g T_0(x_0)\le Ch e^{-b_2g^2/h^2},
\]
using \(h^{-{d_1}}(1+g/h)e^{-(c_1-b_2)g^2/h^2}\le C\).

For \(u=|x-x_0|\ge\theta g\), the corresponding standardized
tangential norm is at most \(2u/h\) and the transverse distance
is at most \(u\). Thus \(Z_j(x)\ge cp_jh^{d_1}e^{-5u^2/(2h^2)}\).
On \(D=|y-x_0|>12u\), one has \(|x-y|\ge D/2\) and
\(D\ge D_{jk}\) for $y\in\supp\nu_{r,k}$. Hence
\[
 DK_h(x-y)\le Ch e^{-D^2/(16h^2)}
 \le Ch e^{-144u^2/(32h^2)} e^{-c_1D_{jk}^2/h^2}.
\]
After summing the components and dividing by \(Z_j(x)\),
the contribution of these points to the posterior first moment
about \(x_0\) is at most
\[
 Ch^{1-d_1}(1+I_j(h))e^{-2u^2/h^2}\le Cu .
\]
Indeed, for \(t=u/h\) one has \(h^{-1}\le t/\theta\),
\(t\ge\theta\), and \(t^{d_1-1}e^{-2t^2}\) is bounded on this range.
The remaining contribution is at most \(12u\).
Since \(|b_{h,\nu_r}(x_0)|\le Cg\le (C/\theta)u\),
we obtain
\[
 |b_{h,\nu_r}(x)-b_{h,\nu_r}(x_0)|
 \le |M_{h,\nu_r}(x)-x_0|+u+|b_{h,\nu_r}(x_0)|\le Cu.
\]
Together with the derivative bound on $|x-x_0|\le\theta g$, this
proves condition \textup{(i)} of Lemma~\ref{lem:restricted} with $l=C$
for initial positions outside $B_h$.
For condition \textup{(ii)}, put
\[
 B(r)=C\left(\sup_j\sum_{i=1}^{d_1}
 \frac{h^2\sqrt{V_{j,i}(r)}}{V_{j,i}(r)+h^2}
 +he^{-b_2g^2/h^2}\right).
\]
The component formula and the drift error at $x_0$ show that,
for $(y,a_j)\notin B_h$,
\[
 |b_{h,\nu_r}(Y_r(y,a_j))|\le (C_0/C)B(r)(1+|G_j(y)|),
\]
where $C_0$ depends only on $d,V_{\max}$. Since $G_j(y)$ has law
$\Pi_j z$ under component $j$, with $z\sim\gamma_{d_1}$,
choosing $C$ sufficiently large gives
\[
 \int_{B_h^c}e^{|b_{h,\nu_r}(Y_r)|^2/B(r)^2}\,\dd\nu_0\le2.
\]
By the definition of $s_{\rm int}$ and $T_{\mathfrak a}\le\kappa\beta$,
\[
 \int B(r)\,\dd\vartheta_{\mathfrak a}(r)
 \le C(s_{\rm int}+\kappa\sqrt\beta e^{-b_2g^2\beta}).
\]

Let $(\Lambda,\lambda)$ carry a coupling of the initial law of an
exact solution $X$ with $\nu_0$, and let $Y$ be the auxiliary map
applied to the second initial coordinate $Y^0$. Write $\mathcal L_X$
and $\mathcal L_Y$ for the two path lengths. Conditional on component
$j$, $Y$ is a characteristic of $\nu_{r,j}$. Thus the exponential
bound in \eqref{eq:travel} holds for $\mathcal L_Y$ on each component,
and averaging over $j$ gives the same bound on $(\Lambda,\lambda)$
when $H_{\mathfrak a}>0$.
By \eqref{eq:weightedexp} and \eqref{eq:travel}, for every measurable $E$,
\[
 \int_E(\mathcal L_X+\mathcal L_Y)\,\dd\lambda
 \le C_dH_{\mathfrak a}F(\lambda(E)).
\]
The estimate is immediate when $H_{\mathfrak a}=0$.
Let $B_0\supset(Y^0)^{-1}(B_h)$, $q=\lambda(B_0)$ and $G=B_0^c$.
Put $P_r=X_r\one_G+Y_r\one_{B_0}$ and denote the laws of
$X_r$ and $P_r$ by $\mu_r$ and $\widetilde\mu_r$, respectively. Set
\[
 A(r)=\int_G\sup_{v\in I_{\mathfrak a},\,v\le r}|X_v-Y_v|\,\dd\lambda.
\]
By \eqref{eq:drift-small-mass}, the integral of the drift difference
between $b_{h,\mu_r}(X_r)$ and $b_{h,\widetilde\mu_r}(P_r)$
is at most $ChF(q)$. Lemma~\ref{lem:restricted}
then compares the drift at $P_r$ with $b_{h,\nu_r}(Y_r)$, which
on $G$ differs from the auxiliary velocity $b_{r,j}(Y_r)$ by at most
$Che^{-b_2g^2\beta}$. Using $\int_G|X_r-Y_r|\,\dd\lambda\le A(r)$
and monotonicity of $\varphi_h$ gives an upper bound for the integral
over $G$ of the exact and auxiliary velocity difference:
\[
 C_d(1+l)A(r)+C_d\frac{B(r)}h\varphi_h(A(r))
 +Ch(F(q)+e^{-b_2g^2\beta}).
\]
In continuous time $A$ is absolutely continuous and its derivative
is bounded above almost everywhere by this expression, since increments
of the running supremum are bounded by the integral of the velocity
difference. In discrete time the same bound holds for
$(A(k+1)-A(k))/\eta_k$ by the triangle inequality.
Writing $D_E^0=\int_E|X^0-Y^0|\,\dd\lambda$, we have $A(0)=D_G^0$.
Lemma~\ref{lem:reference-product} and the path-length estimate on $B_0$
therefore give, for $\zeta>0$,
\begin{equation}\label{eq:parallel-comparison}
 \begin{aligned}
 D^*&\le D_{B_0}^0+CH_{\mathfrak a}F(q)\\
 &\quad+[\zeta+D_G^0+CH_{\mathfrak a}(F(q)+e^{-b_2g^2\beta})]
 \mathcal P_{\mathfrak a}(\zeta).
 \end{aligned}
\end{equation}
The bounds on \(l,B\), \(T_{\mathfrak a}\le\kappa\beta\),
and \(h\le1\) give a constant \(C_\diamond=C_\diamond(d,V_{\max})\)
such that
\[
 \log\mathcal P_{\mathfrak a}(\zeta)
 \le C_\diamond\left[\kappa\beta+
  \sqrt\beta\big(s_{\rm int}+\kappa\sqrt\beta e^{-b_2g^2\beta}\big)
                      \sqrt{\log(e+1/\zeta)}\right].
\]

Take \(b_3=\min(b_1,b_2)/16\). Since \(H_{\mathfrak a}\le\kappa\sqrt\beta\),
\[
 H_{\mathfrak a}F(q_h)\le C\sqrt\beta(1+g\sqrt\beta)e^{-b_1g^2\beta},
 \qquad H_{\mathfrak a}e^{-b_2g^2\beta}\le\kappa\sqrt\beta e^{-b_2g^2\beta}.
\]
Both are \(O(e^{-b_3g^2\beta})\) at fixed \(g\). If
\(\zeta\ge e^{-b_3g^2\beta}\), then
\(\log(e+1/\zeta)\le b_3g^2\beta+\log(1+e)\). Consequently
\[
 \beta^{-1}\log\mathcal P_{\mathfrak a}(\zeta)
 \le C_\diamond(\kappa+\sqrt{b_3}\,g s_{\rm int})+o(1),
\]
uniformly in the schedules. It suffices to require
\(g^2\ge (4C_\diamond/b_3)(\kappa+g s_{\rm int})\)
to make \(\log\mathcal P_{\mathfrak a}(\zeta)\le
(b_3/2)g^2\beta\) for all sufficiently small \(h\).
Taking identical initial positions and $B_0=(Y^0)^{-1}(B_h)$, \(D_G^0=D_{B_0}^0=0,\ q=q_h\).
Taking \(\zeta=e^{-b_3g^2\beta}\) gives
\(D^*\le Ce^{-b_3g^2\beta/2}\), proving the claimed mean-field
trajectory estimate with $b=b_3/2$. In particular, if $\rho_r$
is the exact mean-field law from $\nu_0$, then
$\sup_r W_1(\rho_r,\nu_r)\le Ce^{-bg^2\beta}$.

For the sample, let the initial coupling minimize the truncated
cost with truncation parameter $g=1$, as in Lemma~\ref{lem:initial-selection}. Fix \(a=1/(2(d+1))\)
and let \(\mathcal G_N=\{u_0\le N^{-a}\}\), with \(u_0\) its
initial truncated cost. Proposition~\ref{prop:multiscale} gives
\(\E u_0=o(N^{-a})\) and
\(\PP(\mathcal G_N^c)\le e^{-N^{1-2a}/2}\) for large \(N\).
Take $B_0=(Y^0)^{-1}(B_h)\cup\{|X^0-Y^0|>1\}$. On \(\mathcal G_N\), \(q\le q_h+N^{-a}\), \(D_G^0\le N^{-a}\),
and \(F(q)\le F(q_h)+F(N^{-a})\) by \eqref{eq:F-subadditivity}.
For \(\beta\le c_0\log N\), \(H_{\mathfrak a}F(N^{-a})=O(N^{-a}\log N)\).
Choose \(\zeta=N^{-a/2}+e^{-b_3g^2\beta}\).
Since \(\log(e+1/\zeta)\le(a/2+1)\log N\) for large \(N\),
the additional choice
\[
 C_\diamond[\kappa c_0+(s_{\rm int}+1)\sqrt{c_0(a/2+1)}]\le a/4
\]
gives $\log\mathcal P_{\mathfrak a}(\zeta)\le(a/4)\log N$ for
sufficiently large $N$, since $\beta_N\to\infty$ and
$\kappa\sqrt\beta e^{-b_2g^2\beta}\le1$.
Using both upper bounds on \(\mathcal P_{\mathfrak a}(\zeta)\),
the amplified term in the path estimate is at most
\[
 C(N^{-a/2}N^{a/4}+e^{-b_3g^2\beta}e^{(b_3/2)g^2\beta})
 \le C(N^{-a/4}+e^{-b_3g^2\beta/2}).
\]
On \(\mathcal G_N^c\) the path lengths give \(D^*\le D^0+CH_{\mathfrak a}\).
Over the whole sample space,
\(\E D^0\le C[N^{-a/2}+M_{\nu_0}(N^{a/2})]\)
by \eqref{eq:initial-uncapped}. Hence \(\E[\one_{\mathcal G_N^c}(D^*-D^0)_+]\le
C\sqrt\beta e^{-N^{1-2a}/2}\).
The triangle inequality gives
\(E_{\mathfrak a,N}\le D^*+\sup_r W_1(\nu_r,\rho_r)\), where
\(\sup_r W_1(\nu_r,\rho_r)\le Ce^{-b_3g^2\beta/2}\).
This proves the asserted bound with $b_0=a/4$ and $b=b_3/2$, since $M_{\nu_0}$ is nonincreasing.
Finally, the events $\mathcal G_N^c$ have summable probabilities, and the initial
coupling estimate following \eqref{eq:moving-tail} gives $D^0\to0$
almost surely. On $\mathcal G_N$, \eqref{eq:parallel-comparison} gives
$D^*\le D^0+C(N^{-a/4}+e^{-bg^2\beta})$. Thus $E_{\mathfrak a,N}\to0$
almost surely.
\end{proof}

\begin{remark}\label{rem:parallel-sparse}
Fix a component $j$ in \eqref{eq:parallel} with $p_j>0$
and a unit eigenvector $e$ of $\Sigma_j$ with eigenvalue $v>0$.
For $(z,u)\in\R^{d_1}\times\R^{d_2}$, define
\begin{equation}\label{eq:parallel-test}
 f(z,u)=\left(1-\frac{2|u-a_j|}{g}\right)_+
        \frac{|e\cdot(z-m_j)|}{1+|e\cdot(z-m_j)|}.
\end{equation}
The function is bounded and Lipschitz and vanishes on every
other component's affine subspace. Suppose the hypotheses of the
deterministic comparison estimate in Theorem~\ref{thm:parallel}
hold and $s(r_h)\to s\in(0,\kappa]$, where $r_h$ is an attained
index at constant bandwidth $h\downarrow0$.
By Proposition~\ref{thm:cov}, for $Z\sim\mathcal N(0,1)$,
\begin{align*}
 \int f\,\dd\nu_0&=p_j\E\frac{\sqrt v|Z|}{1+\sqrt v|Z|},\\
 \lim_{h\downarrow0}\int f\,\dd\nu_{r_h}
 &=p_j\E\frac{\sqrt{(v-2s)_+}|Z|}{1+\sqrt{(v-2s)_+}|Z|}
 <\int f\,\dd\nu_0 .
\end{align*}
The inequality follows from $(v-2s)_+<v$, $\PP(|Z|>0)=1$,
and strict monotonicity of $t\mapsto t/(1+t)$ on $[0,\infty)$.
Writing $\rho_r$ for the exact law from $\nu_0$,
Theorem~\ref{thm:parallel} gives the same limit for
$\int f\,\dd\rho_{r_h}$, since the test discrepancy between
$\rho_{r_h}$ and $\nu_{r_h}$ is at most
$\operatorname{Lip}(f)Ce^{-bg^2/h^2}$.
On the other hand, in the regime of
Theorem~\ref{thm:extremesparse}, with $h=h_N$,
\[
 \left|\int f\,\dd(\mu^N_{\mathfrak a,r_h}-\nu_0)\right|
 \le \operatorname{Lip}(f)\big(
 W_1(\mu^N_{\mathfrak a,r_h},\mu_0^N)+W_1(\mu_0^N,\nu_0)\big)
 \longrightarrow0
\]
in $L^1$ and almost surely, by that theorem and the empirical
Wasserstein law of large numbers. Thus the empirical and
mean-field integrals have distinct limits, and propagation of
chaos fails in this regime.
\end{remark}

\subsection{Empirical field estimates for product laws}

We now estimate the discrepancy of coupled trajectories for
orthogonal products of Gaussian and purely atomic measures.
The following estimate allows the measure in the first variable
of the normalized kernel to depend on the entire sample.

\begin{lemma}\label{lem:component-field}
Fix $h>0$ and let $\rho$ be the orthogonal product of
$\mathcal N(m,\Sigma_G)$ and $\sum_{j\in J}p_j\delta_{z_j}$,
where $J$ is finite or countable, the $z_j$ are distinct,
$p_j>0$ and $\sum_jp_j=1$. Write $b_{\rm at}$ for the drift
of the atomic factor at bandwidth $h$. Let $V_1,\ldots,V_r$
be the positive eigenvalues of $\Sigma_G$ and put
\begin{equation}\label{eq:component-complexity}
 Q=\prod_{i=1}^r(1+V_i/h^2)^{1/4},
\end{equation}
with the empty product equal to one. Suppose that
\[
 |b_{h,\rho}(x)-b_{h,\rho}(z)|\le l|x-z|
 \qquad(x\in\R^d,\ \rho\text{-a.e. }z),
 \qquad
 \sup_j|b_{\rm at}(z_j)|\le C_{\rm at}h.
\]
Let $Y_1,\ldots,Y_N$ be independent random vectors with law
$\rho$, and put $\widehat\rho=N^{-1}\sum_i\delta_{Y_i}$.
Let $\mu$ be a random probability measure, measurable for the
Borel $\sigma$-algebra of the narrow topology, on the same
probability space as the sample. Define
\[
 H(x)=\int (y-x-b_{h,\rho}(x))K_h(x-y)
                         \,\dd(\widehat\rho-\rho)(y).
\]
Then
\begin{equation}\label{eq:component-field}
 \E\int \frac{|H(x)|}{Z_{h,\mu}(x)}\,\dd\mu(x)
 \le Ch\sum_j\min\{p_j,Q\sqrt{p_j/N}\},
\end{equation}
where $C$ depends only on $d,l,C_{\rm at}$.
\end{lemma}
\begin{proof}
Choose orthonormal coordinates whose first $r$ axes are
eigenvectors corresponding to positive eigenvalues of $\Sigma_G$.
Write
$\rho=\sum_jp_j\rho_j$, where $\rho_j$ is Gaussian in the
first $r$ coordinates and has fixed remaining coordinates
$\zeta_j$, consisting of the projection of $m$ onto the
null space of $\Sigma_G$ in the Gaussian factor, the atomic
coordinate $z_j$, and zero coordinates in the orthogonal
complement of the two factor subspaces.
Let $\mathcal Q$ be the partition into half-open cubes of side
length $\ell=h/\sqrt d$ in these coordinates, and let $w_C$
be the centre of $C\in\mathcal Q$. By \eqref{eq:cubefloor},
for every realization of $\mu$ and the sample,
\[
 \int\frac{|H|}{Z_{h,\mu}}\,\dd\mu
 \le e^{1/2}\sum_{C\in\mathcal Q}\sup_C|H|.
\]
Cubes with $\mu(C)=0$ contribute nothing. The integrand is
jointly Borel, since the Gaussian integrals defining $H$
and $(x,\mu)\mapsto Z_{h,\mu}(x)$ are continuous in their
arguments. Integration against the random measure is thus
measurable. Since $H$ is continuous in $x$, each supremum
can be taken over a countable dense subset of the cube.

For $e=0,1$, respectively, put
$B_x^{(0)}(y)=K_h(x-y)$ and
$B_x^{(1)}(y)=(y-x)K_h(x-y)$. Let $J_i$ be the component
index of $Y_i$, which is determined by its atomic coordinate.
Define
\[
 U_j^{(e)}(x)=\frac1N\sum_i\one_{\{J_i=j\}}B_x^{(e)}(Y_i)
                    -p_j\int B_x^{(e)}\,\dd\rho_j.
\]
For a sufficiently large dimensional constant $C_0\ge1$, set
$S_j(w)=\int K_{C_0h}(w-y)\,\dd\rho_j(y)$.
Every differentiated kernel is a polynomial in $(y-x)/h$
times a Gaussian, multiplied by the appropriate power of $h$.
Since $|x-w_C|\le h$, for $\alpha\in\{0,1\}^d$ and $x\in C$,
\[
 |h^{|\alpha|}\partial_x^\alpha B_x^{(e)}(y)|
 \le C_dh^e K_{C_0h}(w_C-y).
\]
Using independence, $K_{C_0h}^2\le K_{C_0h}$, and
$\PP(J_i=j)=p_j$, we obtain
\[
 \E|\partial_x^\alpha U_j^{(e)}(x)|^2
 \le C_d h^{2(e-|\alpha|)}p_j S_j(w_C)/N.
\]
The inequality $\sup_{[0,1]}|f|\le\int_0^1|f|+\int_0^1|f'|$,
applied successively in each coordinate and rescaled to $C$,
gives, for smooth scalar or vector-valued $U$,
\[
 \sup_C|U|\le C_d\sum_{\alpha\in\{0,1\}^d}
 \ell^{|\alpha|-d}\int_C|\partial^\alpha U(x)|\,\dd x.
\]
By Cauchy--Schwarz and the preceding second-moment estimate,
\[
 \E\sup_C|U_j^{(e)}|
 \le C_d h^e\sqrt{p_j S_j(w_C)/N}.
\]
The undifferentiated kernel bound and the triangle inequality
also give
\[
 \E\sup_C|U_j^{(e)}|\le C_dh^e p_j S_j(w_C).
\]
Writing $H_j=U_j^{(1)}-b_{h,\rho}U_j^{(0)}$, it follows that
\[
 \E\sup_C|H_j|
 \le C_d(h+\sup_C|b_{h,\rho}|)
       \min\{p_jS_j(w_C),\sqrt{p_jS_j(w_C)/N}\}.
\]
The identity $H=\sum_jH_j$ holds pointwise, with absolute
convergence, because the two undifferentiated kernels are bounded
for fixed $h$ and the component masses sum to one.

Put $s_i^2=V_i+C_0^2h^2$. Completion of squares gives
\[
 S_j(w)=e^{-|w_\perp-\zeta_j|^2/(2C_0^2h^2)}
        \prod_{i=1}^r\frac{C_0h}{s_i}
            e^{-(w_i-m_i)^2/(2s_i^2)}.
\]
Here $w_\perp$ denotes the remaining coordinates.
Since $p_j>0$, the assumed drift comparison holds at
$\rho_j$-almost every point of $\supp\rho_j$, hence at every
point of $\supp\rho_j$ by continuity of the drift.
In particular, for $x\in C$ we may take
$z=(w_{C,\parallel},\zeta_j)$, so that
$|x-z|\le h+|w_{C,\perp}-\zeta_j|$.
The product formula for the drift and
\eqref{eq:gaussian-posterior} give
\[
 |b_{h,\rho}(z)|/h
 \le \sum_{i=1}^r\frac{h|w_{C,i}-m_i|}{V_i+h^2}+C_{\rm at}.
\]
Thus $1+\sup_C|b_{h,\rho}|/h\le C W_j(w_C)$, where
\[
 W_j(w)=1+\sum_{i=1}^r\frac{h|w_i-m_i|}{V_i+h^2}
                  +\frac{|w_\perp-\zeta_j|}{h}.
\]
Using $1+\sum_i a_i\le\prod_i(1+a_i)$ for $a_i\ge0$,
and bounding the transverse norm by the sum of the absolute
values of its coordinates, the lattice sums separate into
one-dimensional sums. For $t\in\{1/2,1\}$, the sum in a
positive-variance coordinate is bounded by
\[
 C\left(\frac{C_0h}{s_i}\right)^t(1+s_i/h)
     \sum_{n\ge0}(n+2)e^{-tn^2/2}
 \le C(s_i/h)^{1-t}.
\]
Indeed, each of the sets $ns_i\le |w_i-m_i|<(n+1)s_i$
contains at most $C_d(1+s_i/h)$ grid coordinates, and
$hs_i/(V_i+h^2)\le C_0$. Each remaining coordinate has
Gaussian scale $C_0h$, and its corresponding sum is bounded
by a dimensional constant. Consequently,
\[
 \sum_C W_j(w_C)S_j(w_C)\le C_d,
 \qquad
 \sum_C W_j(w_C)S_j(w_C)^{1/2}\le C_d Q.
\]
For the second inequality we used
$(s_i/h)^{1/2}\le C(1+V_i/h^2)^{1/4}$.
Both bounds include the case $r=0$. Summing the estimate
for $\E\sup_C|H_j|$ over $C$ and taking the smaller of the
two resulting bounds for each $j$ gives
\[
 \E\sum_C\sup_C|H|
 \le Ch\sum_j\min\{p_j,Q\sqrt{p_j/N}\}.
\]
The first estimate of the proof now yields
\eqref{eq:component-field}.
\end{proof}

\begin{theorem}\label{thm:label}
Suppose that the mean-field law is a product as in
Lemma~\ref{lem:component-field} at each $r\in I_{\mathfrak a}$,
with the drift bounds of that lemma at every discrete step
or almost every continuous time, with uniformly bounded $l$
and $C_{\rm at}$. Allow the atomic factor to be a Dirac measure.
For i.i.d.\ initialization, let $V_i$ be the positive covariance
eigenvalues and $Q$ the quantity in \eqref{eq:component-complexity}
at each interaction time. Fix a dimensional constant $C_d$ such
that $\E\exp((1+|G|)^2/C_d^2)\le2$ for
$G\sim\mathcal N(0,I_r)$, $0\le r\le d$, and put
\[
 B=C_d\left[\sum_{i=1}^r\frac{h^2\sqrt{V_i}}{V_i+h^2}
                        +\sup_j|b_{\rm at}(z_j)|\right],
 \qquad
 \varepsilon=Ch\sum_j\min\{p_j,Q\sqrt{p_j/N}\},
\]
where $C$ is the constant in Lemma~\ref{lem:component-field},
chosen uniformly over the schedule. With these coefficients
$l,B$ in \eqref{eq:prodD}--\eqref{eq:prodC}, for every $z>0$,
\begin{equation}\label{eq:newlabel}
 \mathcal D_{\mathfrak a,N}
 \le\left(z+\int_{I_{\mathfrak a}}\varepsilon\,
 \dd\vartheta_{\mathfrak a}\right)\mathcal P_{\mathfrak a}(z).
\end{equation}
\end{theorem}
\begin{proof}\label{proof:thm:label}
Suppress the interaction time in the notation. The reference
positions $Y_i$ are i.i.d.\ with law $\rho$. By factorization,
for a reference position $Y$ with positive-variance coordinates
$m_i+\sqrt{V_i}G_i$ and atomic coordinate $z_j$,
\[
 |b_{h,\rho}(Y)|\le
 \sum_{i=1}^r\frac{h^2\sqrt{V_i}}{V_i+h^2}|G_i|
       +|b_{\rm at}(z_j)|
 \le (B/C_d)(1+|G|).
\]
It follows that $\E e^{|b_{h,\rho}(Y)|^2/B^2}\le2$ for $B>0$,
while the drift vanishes $\rho$-almost everywhere if $B=0$.

Put $\widehat\rho=N^{-1}\sum_i\delta_{Y_i}$ and
$\mu=N^{-1}\sum_i\delta_{X_i}$. For
$F_x(y)=(y-x-b_{h,\rho}(x))K_h(x-y)$, we have
$\int F_x\,\dd\rho=0$. Hence, for $x=X_i$,
\begin{align*}
 b_{h,\mu}(x)-b_{h,\rho}(Y_i)
 &=b_{h,\rho}(x)-b_{h,\rho}(Y_i)\\
 &\quad+\frac{1}{NZ_{h,\mu}(x)}
         \sum_j\big(F_x(X_j)-F_x(Y_j)\big)
       +\frac{H(x)}{Z_{h,\mu}(x)},\\
 H(x)&=\int F_x\,\dd(\widehat\rho-\rho).
\end{align*}
The first difference is bounded by $l|X_i-Y_i|$. For each
pair $(Y_j,X_j)$, the estimates for displacements at most $h$
and greater than $h$ in the proof of Lemma~\ref{lem:restricted}
apply with $\mu$ as the measure in the first variable;
see \eqref{eq:centnear} and the subsequent inequality.
With $u_j=\min\{1,|X_j-Y_j|/h\}$ this gives
\begin{align*}
 &\frac1N\sum_i|b_{h,\mu}(X_i)-b_{h,\rho}(Y_i)|\\
 &\quad\le \frac{C_d(1+l)}N\sum_j|X_j-Y_j|
 +\frac{C_d}{N}\sum_j|b_{h,\rho}(Y_j)|u_j
 +\int\frac{|H(x)|}{Z_{h,\mu}(x)}\,\dd\mu(x).
\end{align*}
By Lemma~\ref{lem:component-field},
\begin{equation}\label{eq:label-field-forcing}
 \E\int\frac{|H(x)|}{Z_{h,\mu}(x)}\,\dd\mu(x)\le\varepsilon.
\end{equation}
Define the nondecreasing function
\[
 A(r)=\E\frac1N\sum_i\sup_{v\le r}|X_i(v)-Y_i(v)|.
\]
On the product of the sample probability space and the uniform
probability space on $\{1,\ldots,N\}$, the reference position
has law $\rho$, and the weight $u_j$ has expectation at most
$\min\{1,A(r)/h\}$. By \eqref{eq:weightedexp} and monotonicity
of $F$,
\[
 \E\frac1N\sum_j |b_{h,\rho}(Y_j)|u_j
 \le C_d B F(\min\{1,A/h\})
 \le C_d\frac Bh\varphi_h(A).
\]
The same inequality holds when $B=0$.
In continuous time, the expected increments of the running
supremum defining $A$ are bounded by the time integral of the
expected drift differences. By \eqref{eq:drift-path-moments},
these are integrable, so $A$ is absolutely continuous. The
preceding estimates yield, almost everywhere,
\[
 A'(t)\le C_d(1+l)A+C_d\frac Bh\varphi_h(A)+\varepsilon.
\]
In discrete time the identical upper bound holds for
$(A(k+1)-A(k))/\eta_k$. By factorization, the atomic factor at index $r$ has the form
$\sum_j p_j^0\delta_{a_j(r)}$, where $p_j^0$ are the initial
atomic masses and $a_j(r)$ are the corresponding measurable
characteristics. Enumerate the initial atoms and set
\[
 p_j(r)=
 \one_{\{a_i(r)\ne a_j(r)\ \text{for all }i<j\}}
 \sum_i p_i^0\one_{\{a_i(r)=a_j(r)\}}.
\]
Then $p_j(r)$ are measurable, and the atomic factor is represented
by $\sum_j p_j(r)\delta_{a_j(r)}$, with distinct positions among
the terms of positive mass. The atomic drifts are measurable
by \eqref{eq:drift}, and the covariance eigenvalues are
measurable by their scalar evolution equations. Hence $B$ and
$\varepsilon$ are measurable.

We may take $l$ to be a bounded measurable admissible coefficient.
By covariance monotonicity and the atomic drift bound,
\[
 B(r)\le C_d\left(
 \sum_i\sqrt{V_i(0)}+C_{\rm at}h_*
 \right),
 \qquad
 \varepsilon(r)\le Ch(r).
\]
Since $0<h_{\min}\le h_ *<\infty$ on every finite schedule,
we have, for every $z>0$,
\[
 \mathcal P_{\mathfrak a}(z)<\infty,
 \qquad
 \int_{I_{\mathfrak a}}\varepsilon\,
 \dd\vartheta_{\mathfrak a}\le CH_{\mathfrak a}<\infty.
\]
Applying Lemma~\ref{lem:reference-product} with $A(0)=0$ gives
\[
 A(\mathrm{end})
 \le\left(z+\int_{I_{\mathfrak a}}\varepsilon\,
 \dd\vartheta_{\mathfrak a}\right)
 \mathcal P_{\mathfrak a}(z).
\]
By exchangeability, $A(\mathrm{end})=\mathcal D_{\mathfrak a,N}$,
which proves \eqref{eq:newlabel}.
\end{proof}

The hypotheses of Theorem~\ref{thm:label} hold for the
Gaussian--atomic products and schedules of Theorem~\ref{thm:heavy},
by the reference drift estimates in its proof.

\begin{remark}\label{rem:heavy-label}
Consider a Gaussian--atomic product satisfying the hypotheses of
Theorem~\ref{thm:heavy}, with atomic weights
$p_j\asymp(1+|j|)^{-2}\log^{-2}(e+|j|)$, $j\in\mathbb Z$.
The bounds
\[
 \sum_{|j|\le\sqrt N}\sqrt{p_j}\le C\log\log(e^e+N),
 \qquad \sum_{|j|>\sqrt N}p_j\le CN^{-1/2}
\]
give $\varepsilon\le Ch(1+Q)N^{-1/2}\log\log(e^e+N)$.
At constant bandwidth, suppose $T_{\mathfrak a}\le\kappa\beta_N$,
$\beta_N\to\infty$ and $\beta_N\le c\log N$.
Covariance monotonicity implies $Q\le Ch^{-r/2}$ for $h\le1$,
so
\[
 \int_{I_{\mathfrak a}}\varepsilon\,\dd\vartheta_{\mathfrak a}
 \le C hT_{\mathfrak a}(1+h^{-r/2})N^{-1/2}
                \log\log(e^e+N)\le N^{-1/2+o(1)}.
\]
The integrated reference estimates from the proof of
Theorem~\ref{thm:heavy} give $l\le C$ and
$\int B\,\dd\vartheta_{\mathfrak a}\le C$. Hence
\[
 \log\mathcal P_{\mathfrak a}(N^{-1/2})
 \le C\big[\kappa\beta_N+\sqrt{\beta_N\log N}\big].
\]
Given $\epsilon>0$, choose $c$ sufficiently small that the
right-hand side is at most $(\epsilon/2)\log N$.
Substitution into \eqref{eq:newlabel} gives
$\mathcal D_{\mathfrak a,N}=O(N^{-1/2+\epsilon})$ in both time
models, including arbitrary admissible discrete step sizes.
The constants may depend on the reference law, $\epsilon$ and
$\kappa$.

\label{rem:product-tail}
In contrast, for the example of Remark~\ref{rem:product-weights}
with atomic factor on the line and initial positions $z_j(0)=j$,
the expected Wasserstein error of the empirical measure cannot
decay at a polynomial rate. Writing $x_\perp$ for the coordinate
on the atomic line,
let $f_N(x)=(|x_\perp|-N)_+$. Then
\[
 \int f_N\,\dd\rho_0\ge\sum_{|j|\ge2N}(|j|-N)p_j
 \ge\frac{c}{\log(e+N)}.
\]
The event that all $|X_{i,\perp}^0|\le N$ has probability
at least $1-N\sum_{|j|>N}p_j\ge1-C\log^{-2}(e+N)$.
On this event $\int f_N\,\dd\mu_0^N=0$. Since
$\operatorname{Lip}(f_N)\le1$, integrating against any coupling and
then taking the infimum gives
$W_1(\mu_0^N,\rho_0)\ge c/\log(e+N)$ on the event.
In particular, $\E W_1(\mu_0^N,\rho_0)\ge c'/\log(e+N)$
for all sufficiently large $N$.
\end{remark}

\subsection{Long-time comparison}

We first compare the two evolutions until the reference law
has concentrated near its centre. The following lemma controls
the subsequent displacement of the particles or characteristics
in a small ball.

\begin{lemma}\label{lem:bulk}
Let $X$ be a characteristic solution on $(\Lambda,\lambda)$
with initial map in $L^1(\lambda;\R^d)$, and consider a finite
subinterval of its schedule starting at $r_0$. Let
$G\subset\Lambda$ be measurable with $\lambda(G)=1-q\ge1/2$.
Suppose that $X_{r_0}\in\overline B(m,R)$ almost everywhere
on $G$. Denote by $H$ and $h_{\min}$ the integrated kernel
parameter and the minimum bandwidth on this subinterval,
with the conventions of Section~\ref{sec:time}.
There exists an absolute constant $C>0$ such that, if
$R+CqH\le h_{\min}/4$, then, for almost every $a\in G$,
\[
 \sup_{u\ge r_0}|X_u(a)-m|\le R+CqH,
\]
where the supremum is restricted to the given subinterval.
If additionally $X_{r_0}\in\overline B(m,R_0)$ almost
everywhere on $\Lambda$, then
\[
 \int_\Lambda\sup_{u\ge r_0}|X_u-m|\,\dd\lambda
 \le R+CqH+qR_0.
\]
\end{lemma}
\begin{proof}
The case of a subinterval of zero duration is immediate.
At a given step or time, write $\mu=X_\#\lambda$ and define
\[
 Z_G(x)=\int_G K_h(x-X)\,\dd\lambda,\qquad
 M_G(x)=Z_G(x)^{-1}\int_G X K_h(x-X)\,\dd\lambda.
\]
If the positions on $G$ lie almost everywhere in
$\overline B(m,S)$ with $S\le h/2$, then for $x$ in this ball,
$Z_G(x)\ge(1-q)e^{-1/2}$ and $M_G(x)\in\overline B(m,S)$.
Using $|x-M_G(x)|\le2S\le h$, we obtain
\begin{equation}\label{eq:bulk-perturbation}
 \begin{aligned}
 |M_{h,\mu}(x)-M_G(x)|
 &\le\frac{\int_{G^c}(|X-x|+h)K_h(x-X)\,\dd\lambda}
 {(1-q)e^{-1/2}}\\
 &\le C_0qh .
 \end{aligned}
\end{equation}
Here we used $Z_{h,\mu}\ge Z_G$ and the boundedness of
$(1+|z|)e^{-|z|^2/2}$ on $\R^d$.

In continuous time, write $t_0=r_0$ and set
$S(t)=\operatorname*{ess\,sup}_{a\in G}|X_t(a)-m|$.
The pointwise drift bound in the proof of
Corollary~\ref{cor:local-drift} and the uniform first-moment
bound from \eqref{eq:drift-path-moments} imply, by Gronwall's
inequality, that the trajectories on $G$ are uniformly bounded
and uniformly Lipschitz on the given finite interval, up to a
null set. Hence $S$ is Lipschitz. On any interval where
$S(t)\le h_{\min}/2$, \eqref{eq:bulk-perturbation} gives
\[
 \frac{\dd}{\dd t}|X_t(a)-m|
 \le S(t)-|X_t(a)-m|+C_0qh(t)
\]
for almost every $t$ and almost every $a\in G$.
The inequality also holds almost everywhere on the zero set
of $|X_t(a)-m|$, where its derivative vanishes. Integrating
with an exponential factor and taking the essential supremum
yields, for $s\le t$ in such an interval,
\[
 S(t)\le e^{-(t-s)}S(s)
       +\int_s^t e^{-(t-v)}[S(v)+C_0qh(v)]\,\dd v.
\]
At points of differentiability of $S$ which are Lebesgue
points of $h$, this implies $S'(t)\le C_0qh(t)$.
If $C\ge C_0$ and $R+CqH\le h_{\min}/4$, integration up to
any first time at which $S=h_{\min}/2$ contradicts that equality.
Thus $S(t)\le R+CqH$ throughout the interval. Continuity of
the trajectories and a countable dense set of times give
the assertion for almost every label simultaneously at all times.

In discrete time, put $S_k=\operatorname*{ess\,sup}_{a\in G}|X_k(a)-m|$.
Whenever $S_k\le h_k/2$, the update using $M_G$ stays in
$\overline B(m,S_k)$, and \eqref{eq:bulk-perturbation} gives
$S_{k+1}\le S_k+C_0q\eta_k h_k$. Induction yields
$S_k\le R+CqH\le h_{\min}/4$ at every step, including the
terminal index.

The invariance of closed convex sets in Theorem~\ref{thm:euler}
keeps all positions in $\overline B(m,R_0)$ if they belong to
that ball at $r_0$. Integrating the supremum separately on
$G$ and $G^c$ proves the second assertion.
\end{proof}

\begin{proof}[Proof of Theorem~\ref{thm:long}]
We use the notation of Section~\ref{sec:time} in both models.
Write $M=\log N$, $\beta=h^{-2}\ge1$, and let $m$ be the
Gaussian mean or the sum of the centres of the spherical and
Dirac factors. The case of a Dirac initial law is immediate.

For a Gaussian variance $V_k\ge h^2$, \eqref{eq:gaussianrec} gives
\begin{equation}\label{eq:long-var-dec}
 V_k-V_{k+1}
 =\eta_k\frac{h^2 V_k}{V_k+h^2}
       \left(2-\frac{\eta_kh^2}{V_k+h^2}\right)
 \ge\tfrac12\eta_k h^2.
\end{equation}
In continuous time, \eqref{eq:gaussianode} gives
$-\dot V\ge h^2$ whenever $V\ge h^2$.
By monotonicity and integration or summation of these bounds,
each variance reaches $h^2$ or less by total time
$2\beta V(0)+1$, provided that time is attained. In discrete
time the added one accounts for the possible overshoot of the
first step at or above $2\beta V(0)$. Once $V\le h^2$,
its square root satisfies $\frac{\dd}{\dd t}\sqrt V\le-\sqrt V/2$ or
$\sqrt{V_{k+1}}\le e^{-\eta_k/2}\sqrt{V_k}$, respectively.
Coordinates of zero variance are constant.

For a spherical factor of radius $R$ in ambient dimension
$k\ge2$, write $f=f_k$ and let $c_k>0$ be the lower-bound
constant in \eqref{eq:tilted-sphere-bounds}. The radial
equations in the proof of Theorem~\ref{thm:heavy} give
\[
 -\frac{\dd}{\dd t}R^2\ge c_k h^2\quad(R\ge h),\qquad
 \dot R\le-\tfrac12c_k R\quad(R\le h)
\]
in continuous time. In discrete time, with $R^+$ the next radius,
\[
 R^2-(R^+)^2\ge\tfrac12c_k\eta h^2\quad(R\ge h),\qquad
 R^+\le(1-\tfrac12c_k\eta)R\quad(R\le h).
\]
Indeed, $1-f(R^2/h^2)\ge c_k/(1+R^2/h^2)$, and
$R^2-(R^+)^2=\eta R^2(1-f)[2-\eta(1-f)]$.
Thus each radius reaches $h$ or less by total time
$2\beta R(0)^2/c_k+1$, if attained. There is consequently a
constant $C_0$, depending only on the initial covariance or
spherical product, such that all these thresholds are reached
by total time $C_0\beta$, if attained. After that time the
standard deviations or radii decrease at an exponential rate
$c_2>0$, where $c_2=1/2$ for Gaussian laws.

Fix $0<a<1/(d+1)$ and set $T_*=C_0\beta+\delta M$, with
$\delta>0$ to be chosen. Let $r_*$ be the first index or time
with $T(r_*)\ge T_*$, or the terminal index if no such index
exists. Thus $T(r_*)\le T_*+1$. The reference bounds from
\eqref{eq:telescoping} and the spherical part of the proof of
Theorem~\ref{thm:heavy} give $l\le C$ and
$\int B\,\dd\vartheta_{\mathfrak a}\le C$ on $[0,r_*]$;
these bounds follow from the decrease of the standard
deviations or radii and do not require a bound on the duration.
On the restricted schedule, for $z=N^{-a/2}$ or $N^{-1/2}$,
\begin{equation}\label{eq:long-prefix-product}
 \log\mathcal P_{\mathfrak a}(z)\le
 C\big[C_0\beta+\delta M+1+\sqrt{\beta\log(e+N^{1/2})}\big].
\end{equation}
Choose $\delta,c>0$ sufficiently small that, for $\beta\le cM$,
the right-hand side is at most $\min(a/4,1/8)M$ for all
sufficiently large $N$.

For both classes of initial laws, $H\le T_*+1=O(M)$ on this
restricted schedule. Applying Corollary~\ref{cor:moment-free}
and using the finite second moment after translation by $m$,
we obtain
\[
 \E\sup_{r\le r_*}W_1(\mu_r^N,\rho_r)\le CN^{-a/4}.
\]
We also need the corresponding pathwise estimate on an event
of large probability. Let $u_0=W_{1,1}^{\rm cap}(\mu_0^N,\rho_0)$
and $R_N=\max_i|X_i^0-m|$. For Gaussian data,
$\PP(R_N>x)\le\min(1,CNe^{-c_1x^2})$, so that
$\E R_N^2\le C\log(e+N)$. For spherical products $R_N$ is
bounded deterministically. Choose $C_1$ sufficiently large and put
\[
 \mathcal G_N=\{u_0\le N^{-a},\quad R_N\le C_1\sqrt{\log(e+N)}\}.
\]
The concentration bound \eqref{eq:capconcentration}, the sampling
estimate of Proposition~\ref{prop:multiscale}, and the preceding
Gaussian tail bound give $\PP(\mathcal G_N^c)\le CN^{-3}$ for
all sufficiently large $N$. On $\mathcal G_N$,
\eqref{eq:initial-truncation} with truncation radius $N^{a/2}$
in coordinates centred at $m$ gives $D^0\le CN^{-a/2}$ for the
selected optimal coupling for $c_1$. The proof of
Corollary~\ref{cor:moment-free} then gives
\[
 \sup_{r\le r_*}W_1(\mu_r^N,\rho_r)\le CN^{-a/4}
 \quad\text{on }\mathcal G_N.
\]
For Gaussian data of rank $r_g>0$, Theorem~\ref{thm:label}
with a Dirac measure as the atomic factor gives
$\varepsilon\le Ch^{1-r_g/2}N^{-1/2}$. Its integral on
$[0,r_*]$ is at most $C(1+M)^{C_d}N^{-1/2}$.
Hence \eqref{eq:newlabel} with $z=N^{-1/2}$ bounds the expected
average maximum coupled trajectory error through $r_*$ by
$CN^{-1/4}$.

If $r_*=\mathrm{end}$, these estimates suffice. Otherwise the
reference mean distance from $m$ at $r_*$ is at most
$CN^{-c_2\delta}$. By the triangle inequality,
\begin{equation}\label{eq:long-terminal}
 \E W_1(\mu_{r_*}^N,\delta_m)\le C(N^{-a/4}+N^{-c_2\delta}),
\end{equation}
and the same bound holds without expectation on $\mathcal G_N$.
Choose $0<b<\min(a/4,c_2\delta,1/4)$ and put $u=b/4$.
Let $r^\dagger$ be the first index or time after $r_*$ with
$T(r^\dagger)-T(r_*)\ge N^{u/2}$, or the terminal index if
none exists. In either case $T(r^\dagger)-T(r_*)\le N^{u/2}+1$.
Set
\[
 G_N=\{i:|X_i^N(r_*)-m|\le N^{-u}\},\qquad q=1-|G_N|/N.
\]
Since $qN^{-u}\le W_1(\mu_{r_*}^N,\delta_m)$,
we have $q\le N^{-u}$ on $\mathcal G_N$ for large $N$.
In particular,
\begin{equation}\label{eq:long-core-event}
 \PP(q>N^{-u})\le\PP(\mathcal G_N^c)\le CN^{-3}.
\end{equation}
On $q\le N^{-u}$, Lemma~\ref{lem:bulk} applies to the interval
$[r_*,r^\dagger]$ since
\[
 N^{-u}+Cqh(T(r^\dagger)-T(r_*))
 \le N^{-u}+ChN^{-u}(N^{u/2}+1)<h/4
\]
for all sufficiently large $N$, by $\beta\le c\log N$.
The positions indexed by $G_N$ stay within $N^{-u}+ChN^{-u/2}$
of $m$. All other positions, and all positions on the event
$q>N^{-u}$, stay within distance $R_N$ by convex-set invariance.
Consequently,
\begin{align}
 \E\frac1N\sum_i\sup_{r_*\le v\le r^\dagger}|X_i^N(v)-m|
 &\le N^{-u}+ChN^{-u/2}+N^{-u}\E R_N\notag\\
 &\quad+(\E R_N^2)^{1/2}\PP(q>N^{-u})^{1/2}\notag\\
 &\le C N^{-u/2}\sqrt{\log(e+N)}.
 \label{eq:long-suffix}
\end{align}
For spherical products the last bound improves to $CN^{-u/2}$,
since $R_N$ is bounded. The same bounds hold without expectation
on $\mathcal G_N$.

For Gaussian data with $T_{\mathfrak a}\le N^{u/2}$,
$r^\dagger=\mathrm{end}$. The reference standard deviations are
nonincreasing, and in the fixed eigenbasis the reference paths
are coordinatewise scalar contractions about $m$. Thus
\[
 \E\frac1N\sum_i\sup_{r_*\le v\le\mathrm{end}}|Y_i(v)-m|
 =\E|Y_1(r_*)-m|\le CN^{-\delta/2}.
\]
The triangle inequality at $m$, the coupled trajectory estimates
through $r_*$, and \eqref{eq:long-suffix} prove (i) with
$\xi=u/2$. In particular the path-law estimate follows from
\eqref{eq:path-chaos}.

For a spherical product, the reference mean distance from $m$
is nonincreasing. If $r^\dagger\ne\mathrm{end}$, the initial
support diameter $D$ and \eqref{eq:diameter-decay}, including
its continuous analogue, give
\[
 \diam(\supp\mu_{r^\dagger}^N)
 \le D\exp(-e^{-D^2/(2h^2)}N^{u/2})
 \le D\exp(-N^{u/4}),
\]
after decreasing $c$ so that $cD^2/2\le u/4$.
On $q\le N^{-u}$ the empirical support at $r^\dagger$ contains
a point indexed by $G_N$ within $N^{-u}+ChN^{-u/2}$ of $m$.
Its convex hull is therefore contained in the ball about $m$
of radius $N^{-u}+ChN^{-u/2}+De^{-N^{u/4}}$, and all later
positions remain in this ball. The complement of the event
$q\le N^{-u}$ contributes at most $C\PP(q>N^{-u})$ to the
expected supremum of the mean radius, by boundedness of $R_N$.
This proves (ii) with $\xi=u/2$, with constants independent of
the terminal time and step sizes.

Moreover, the preceding pathwise estimates on $\mathcal G_N$
and the triangle inequality with $\delta_m$ imply, in both time
models, $E_{\mathfrak a,N}\le CN^{-\xi}\sqrt{\log(e+N)}$ on
$\mathcal G_N$ in (i), and $E_{\mathfrak a,N}\le CN^{-\xi}$
in (ii). The Borel--Cantelli lemma therefore gives the same
rates almost surely for all sufficiently large $N$, for each
fixed deterministic sequence of schedules in the respective
ranges. For the spherical product, the uniform expectation
bound also applies to the supremum over an infinite admissible
schedule by monotone convergence.
\end{proof}

For a two-point sphere, $1-f_1(q)=1-\tanh q$ decays
exponentially in $q$. The radial decrement estimate for radii
at least $h$ used above therefore applies only to spherical
factors of ambient dimension at least two.

\subsection{Maximum coupled trajectory error for Gaussian initial laws}

We now estimate the maximum distance between paired particle and mean-field
trajectories for Gaussian initial laws, uniformly over the duration of the evolution.

\begin{proposition}\label{prop:allgauss-quantitative}
Under the hypotheses of Theorem~\ref{thm:allgauss}, put
$M=\log N$ and
\[
 \ell_N=\begin{cases}
 1,&1\le\beta_N\le c_{\Sigma_0}M^{1/3}
       \text{ in either model},\\
 \log(e+M),&1\le\beta_N\le c_{\Sigma_0,\eta_0}
       \sqrt{M/\log M}\text{ in discrete time with }\eta_k\ge\eta_0.
 \end{cases}
\]
In the range common to both cases one may use $\ell_N=1$.
For sufficiently small inverse-temperature constants in the
respective hypotheses, there exist $C,b>0$ such that, for $N\ge3$,
\[
 \E M_{\mathfrak a,N}\le C\exp\left(-\frac{bM}{\beta_N\ell_N}\right).
\]
The constants depend only on $\Sigma_0$ and, in the second case,
$\eta_0$. The estimate is uniform over terminal times and step sizes
in the indicated class. For each fixed deterministic sequence of
such schedules, the same bound holds for $M_{\mathfrak a,N}$ itself
almost surely for all sufficiently large $N$. In particular, for
every $p>0$ there is $C_p<\infty$ such that
\begin{equation}\label{eq:allgauss-log-rate}
 \E M_{\mathfrak a,N}\le C_p(\log N)^{-p},
 \qquad M_{\mathfrak a,N}=O((\log N)^{-p})
 \quad\text{almost surely}.
\end{equation}
\end{proposition}
\label{proof:thm:allgauss}
\begin{proof}[Proof of Theorem~\ref{thm:allgauss} and
Proposition~\ref{prop:allgauss-quantitative}]
By translation and restriction to the affine support, which is
invariant by Theorem~\ref{thm:euler}, we may assume that the initial
Gaussian is centred and nondegenerate on $\R^{d_0}$, where
$d_0=\operatorname{rank}\Sigma_0$. In an orthonormal eigenbasis of
$\Sigma_0$, write its positive eigenvalues as $\lambda_j$,
$1\le j\le d_0$. In both models, Section~\ref{sec:gaussian} gives
\[
 Y_i(r)=D_rG_i,\qquad
 D_r=\operatorname{diag}(\sqrt{V_j(r)}),\qquad
 A_j(r)=\frac{h^2}{V_j(r)+h^2},
\]
where the $G_i$ are i.i.d.\ standard Gaussian vectors on $\R^{d_0}$.
Write $\beta=\beta_N=h^{-2}$, $M=\log N$ and
$a_\Sigma=(1+\max_j\lambda_j)^{-1}$. We suppress the subscript $N$
on $\beta$. Throughout the proof $C,c>0$ may depend on $\Sigma_0$
and, when a lower bound on the step sizes is used, on $\eta_0$.

Set
\[
 R_N^2=2M+\frac{a_\Sigma M}{2\beta},\qquad
 \mathcal A_N=\{\max_{i\le N}|G_i|\le R_N\}.
\]
The radial Gaussian tail bound and the union bound imply, in both
inverse-temperature ranges and for all sufficiently large $N$,
\[
 \PP(\mathcal A_N^c)
 \le C(1+R_N)^{d_0}e^{-a_\Sigma M/(4\beta)}
 \le C e^{-cM/\beta},
\]
since $R_N=O(\sqrt M)$ and $M/(\beta\log M)\to\infty$ uniformly.

We first prove a uniform concentration estimate for the empirical
Gaussian fields. For a diagonal matrix
$D=\operatorname{diag}(D_j)$ with $0\le D_j\le\sqrt{\lambda_j}$,
let $g_D=\mathcal N(0,D^2)$, $x=Dz$ with $|z|\le R_N$, and put
$Z=Z_{h,g_D}(x)$. The convolution formula gives
\[
 Z=\prod_{j=1}^{d_0}\frac{h}{\sqrt{D_j^2+h^2}}
       \exp\left(-\frac12\sum_{j=1}^{d_0}
                     \frac{D_j^2z_j^2}{D_j^2+h^2}\right)
 \ge c h^{d_0}e^{-(1-a_\Sigma/\beta)R_N^2/2}.
\]
Here we used $h^2/(D_j^2+h^2)\ge a_\Sigma/\beta$ and $h\le1$.
In particular,
\[
 \log(NZ)\ge \frac{3a_\Sigma M}{4\beta}
                 -\frac{d_0}{2}\log\beta-C
 \ge c_1 M/\beta
\]
for some $c_1>0$ and all sufficiently large $N$, uniformly in
$(D,z)$. These formulas also hold when some $D_j=0$.

Let $m_D=M_{h,g_D}(x)$ and consider the functions
$U(y)=K_h(x-y)P((y-m_D)/h)$, where $P$ ranges over the coordinate
monomials of degree at most two. Since $|x-m_D|/h\le CR_N$ by
\eqref{eq:gaussian-posterior}, Gaussian decay gives
$\sup_y|U(y)|\le C(1+R_N^2)$. Completing the square as in the proof
of \eqref{eq:gaussian-posterior}, the probability measure
$P_{h,g_D}(x,\cdot)$ has mean $m_D$ and covariance
$h^2D^2(D^2+h^2I_{d_0})^{-1}\preceq h^2I_{d_0}$. Hence
\[
 \int|U|\,\dd g_D\le CZ,\qquad
 \int U^2\,\dd g_D\le C(1+R_N^2)Z.
\]
Fix $0<c_0<c_1/4$ and set $\delta_N=e^{-c_0M/\beta}$.
Bernstein's inequality \cite[Corollary~2.11, p.~38]{BLM2013}
yields, for each fixed $(D,z)$ and each such monomial,
\[
 \PP\left(\left|\frac1N\sum_i U(DG_i)-\int U\,\dd g_D\right|
          >\frac{\delta_N Z}{2}\right)
 \le2\exp\left(-\frac{N\delta_N^2 Z}{C(1+R_N^2)}\right).
\]

To make the estimate uniform, note that
$(m_D)_j=D_j^3z_j/(D_j^2+h^2)$ has $D_j$ derivative bounded in
absolute value by $3|z_j|$ and $z_j$ derivative bounded by
$\sqrt{\lambda_j}$. Differentiating the kernel and the monomial
therefore gives
\[
 |\nabla_{D,z}[U(DG)]|\le C h^{-4}(1+|G|+|z|)^5,
\]
where the derivative is with respect to the diagonal entries of
$D$ and the coordinates of $z$. On $\mathcal A_N$, both the
empirical average and its expectation (the latter by integration
against the standard Gaussian law) are thus Lipschitz in $(D,z)$
with constant $O(M^5)$, since $\beta\le C\sqrt M$ in both ranges.
This also applies to $Z$, the expectation for $P=1$.
Choose an $N^{-5}$-net in the parameter set, of cardinality at most
$(C(1+R_N)N^5)^{2d_0}$. Let $\mathcal B_N$ be the event that the
Bernstein estimates hold at every net point for all the monomials.
The lower bound for $NZ$ gives, for some $c_2>0$,
\begin{equation}\label{eq:gauss-net-failure}
 \PP(\mathcal B_N^c)\le
 C(C(1+R_N)N^5)^{2d_0}\exp[-\exp(c_2M/\beta)].
\end{equation}
On $\mathcal A_N\cap\mathcal B_N$, the interpolation error is
$O(N^{-5}M^5)=o(\delta_N Z)$, uniformly in the parameter set,
because $\delta_N NZ\ge1$ for all sufficiently large $N$.
Thus all the empirical moment estimates hold throughout the
parameter set with error at most $C\delta_N Z$.
For the empirical probability measure
$\widehat g_D=N^{-1}\sum_i\delta_{DG_i}$ this implies
\begin{align*}
 |Z_{h,\widehat g_D}(x)-Z|&\le C\delta_N Z,\\
 |M_{h,\widehat g_D}(x)-m_D|&\le Ch\delta_N,\\
 \int|y-m_D|^2P_{h,\widehat g_D}(x,\dd y)&\le Ch^2.
\end{align*}
In the last two inequalities we divided the empirical moment
bounds by $Z_{h,\widehat g_D}(x)\ge Z/2$, valid for all sufficiently
large $N$.

We henceforth work on $\mathcal A_N\cap\mathcal B_N$. Put
$e(r)=\max_{i\le N}|X_i^N(r)-Y_i(r)|$ and
$\widehat\rho_r^N=N^{-1}\sum_i\delta_{Y_i(r)}$. We compare the
normalized means of the two empirical configurations whenever
$e=e(r)\le h^2/R_N$. For fixed $r$ define
$\zeta_i(\theta)=Y_i(r)+\theta(X_i^N(r)-Y_i(r))$, $0\le\theta\le1$,
and, for a fixed $i$, write
\[
 P_j(\theta)=\frac{K_h(\zeta_i(\theta)-\zeta_j(\theta))}
                   {\sum_l K_h(\zeta_i(\theta)-\zeta_l(\theta))},
 \qquad m(\theta)=\sum_jP_j(\theta)\zeta_j(\theta).
\]
Since $|Y_i(r)|\le CR_N$ and $e\le h^2/R_N$, we have
\[
 \frac{\big||\zeta_i(\theta)-\zeta_j(\theta)|^2
                -|Y_i(r)-Y_j(r)|^2\big|}{2h^2}
 \le C\frac{eR_N+e^2}{h^2}\le C.
\]
Consequently $P_j(\theta)\le CP_j(0)$. Put
$m_i=M_{h,\rho_r}(Y_i(r))$ and $b_i=b_{h,\rho_r}(Y_i(r))$.
The empirical moment estimates just proved give
\begin{align*}
 \sum_jP_j(\theta)|\zeta_j(\theta)-m(\theta)|^2
 &\le\sum_jP_j(\theta)|\zeta_j(\theta)-m_i|^2\le Ch^2,\\
 \sum_jP_j(\theta)|\zeta_i(\theta)-\zeta_j(\theta)|^2
 &\le C(h^2+|b_i|^2).
\end{align*}
Indeed, $|\zeta_j-Y_j|\le e\le h$ for large $N$, and the first
sum is minimized by the weighted mean. The second bound follows
by writing $Y_i-m_i=-b_i$ and using the first bound about $m_i$.
Differentiation gives
\[
 m'=\sum_jP_j\zeta_j'
 -h^{-2}\sum_jP_j(\zeta_j-m)
       (\zeta_i-\zeta_j)\cdot(\zeta_i'-\zeta_j').
\]
By Cauchy--Schwarz, $|m'|\le Ce(1+|b_i|/h)$. Integrating in
$\theta$, then adding the empirical posterior-mean error at the
reference position, yields
\[
 |M_{h,\mu_r^N}(X_i^N(r))-M_{h,\rho_r}(Y_i(r))|
 \le Ce(1+|b_i|/h)+Ch\delta_N.
\]
Since $|b_i|\le R_N\sum_j A_j(r)\sqrt{V_j(r)}$, put
\[
 L_r=C\left(1+\frac{R_N}{h}\sum_{j=1}^{d_0}
                                 A_j(r)\sqrt{V_j(r)}\right).
\]
In continuous time, the maximum of the finitely many norms of the
coupled differences is absolutely continuous and satisfies
$e'(t)\le L_t e(t)+Ch\delta_N$ almost everywhere while
$e(t)\le h^2/R_N$. This follows from the preceding mean estimate
and $b=M-\operatorname{Id}$, after increasing $C$.
In discrete time the same mean estimate and the representation of
the update as a convex combination give
\begin{equation}\label{eq:maxlabelrec}
 e(k+1)\le(1+\eta_k L_k)e(k)+C\eta_k h\delta_N
 \qquad\text{if }e(k)\le h^2/R_N.
\end{equation}

Define the comparison factor up to index $r$ by
\[
 \Pi(r)=\begin{cases}
 \exp(\int_0^r L_t\dd t),&\mathfrak a=\mathrm C,\\
 \prod_{k<r}(1+\eta_k L_k),&\mathfrak a=\mathrm D.
 \end{cases}
\]
The identity \eqref{eq:telescoping} implies in both models that
\[
 \log\Pi(r)\le C(T(r)+R_N/h).
\]
If $\eta_k\ge\eta_0$, concavity of the logarithm gives the
alternative discrete bound for $k\ge1$,
\begin{align*}
 \log\Pi(k)&\le k\log(1+C(T_k+R_N/h)/k)\\
 &\le\frac{T_k}{\eta_0}
   \log\left(1+C\eta_0\left(1+\frac{R_N}{hT_k}\right)\right).
\end{align*}
The second inequality follows from $k\le T_k/\eta_0$ and the
monotonicity of $v\log(1+b/v)$ for $v>0$ and $b\ge0$.

Choose $C_{\rm hit}>2\max_j\lambda_j+2$, and let $\epsilon>0$ be a
constant to be specified. Put
\[
 u_N=\frac{M}{\beta\ell_N},\qquad
 T_*=C_{\rm hit}\beta+\epsilon u_N,\qquad T_{\max}=T_*+1.
\]
For $T(r)\le T_{\max}$ in the first inverse-temperature range,
\[
 \frac{\beta}{M}\log\Pi(r)
 \le C\left(\frac{C_{\rm hit}\beta^2+\beta}{M}
               +\epsilon+\frac{\beta^{3/2}R_N}{M}\right).
\]
The first term tends uniformly to zero and the last is bounded
by $C c_{\Sigma_0}^{3/2}$. In the second range, $T_k\ge\eta_0$
for $k\ge1$, so the logarithm in the alternative product bound is
at most $C\log(e+M)$ for all sufficiently large $N$. Therefore
\[
 \frac{\beta}{M}\log\Pi(k)
 \le C\left(\frac{(C_{\rm hit}\beta^2+\beta)\log(e+M)}{M}
                 +\epsilon\right)
 \le C\big(c_{\Sigma_0,\eta_0}^2+\epsilon+o(1)\big).
\]
Choose $\epsilon$ and the respective inverse-temperature constants
sufficiently small that these estimates give
$\log\Pi(r)\le c_0 M/(2\beta)$ for all sufficiently large $N$.
All choices are independent of the terminal time and step sizes
within the stated classes.

Gronwall's inequality in continuous time and iteration of
\eqref{eq:maxlabelrec} in discrete time, starting at $e(0)=0$,
now give
\begin{equation}\label{eq:allgaussbound}
 e(r)\le ChT_{\max}\exp[-c_0M/(2\beta)]=o(h^2/R_N)
 \qquad(T(r)\le T_{\max}).
\end{equation}
To justify the condition on $e$ used in deriving the comparison,
apply it up to the first time when $e=h^2/R_N$ in continuous
time, or through the first index where $e>h^2/R_N$ in discrete
time. In the latter case only the earlier values of $e$ enter
the recurrence. The displayed strict bound for large $N$
excludes either crossing while $T(r)\le T_{\max}$.
Here $hT_{\max}$ and $R_N/h$ grow at most polynomially in $M$,
whereas $M/\beta$ grows faster than $\log M$.

By \eqref{eq:long-var-dec} and its continuous analogue in the
proof of Theorem~\ref{thm:long}, all variances are at most $h^2$
by total time $C_{\rm hit}\beta$, if attained. Subsequently their
square roots decay at least exponentially at rate $1/2$ in total
time, as established in the same proof. More precisely, the
first discrete index with $T_k\ge2\beta\max_j\lambda_j$ has
$T_k\le2\beta\max_j\lambda_j+1<C_{\rm hit}\beta$ and all its
variances are at most $h^2$. Thus, at the first index $r_*$ with
$T(r_*)\ge T_*$, if it exists, all standard deviations are at most
$h e^{-\epsilon u_N/2}$. This index satisfies
$T(r_*)\le T_{\max}$, and consequently all reference positions
lie in the ball of radius $R_N h e^{-\epsilon u_N/2}$ about zero.
All particle positions lie in the ball with this radius increased
by the bound in \eqref{eq:allgaussbound}. Gaussian contraction
and convex-hull invariance preserve the two bounds thereafter.
If no such index exists, \eqref{eq:allgaussbound} covers the
entire schedule. We conclude on $\mathcal A_N\cap\mathcal B_N$ that
\[
 \sup_{r\in I_{\mathfrak a}} e(r)
 \le ChT_{\max}e^{-c_0M/(2\beta)}+2R_Nh e^{-\epsilon u_N/2}.
\]

On the complementary event, convex-hull invariance and Gaussian
contraction give $\sup_r e(r)\le C\max_{i\le N}|G_i|$.
The Gaussian tail bound yields $\E\max_i|G_i|^2\le CM$.
Moreover, \eqref{eq:gauss-net-failure} is bounded by
$Ce^{-cM/\beta}$ for all sufficiently large $N$. Cauchy--Schwarz
therefore gives
\begin{equation}\label{eq:allgauss-mean-rate}
 \E\sup_r e(r)\le ChT_{\max}e^{-c_0M/(2\beta)}
      +2R_Nh e^{-\epsilon u_N/2}+C\sqrt M e^{-cM/\beta}.
\end{equation}
In both ranges $u_N/\log M\to\infty$ uniformly. Absorbing the
polynomial factors into the exponent yields the claimed bound
$Ce^{-bu_N}$, for some $b>0$. The finitely many smaller $N$ are
covered by increasing $C$, using the bound by the initial maximum.

For almost-sure convergence we use the shared i.i.d.\ sequence.
For all sufficiently large $N$ in either range, $\beta_N\le\sqrt M$.
If $2^j\le N<2^{j+1}$, then
\[
 R_N^2\ge2j\log2+\frac{a_\Sigma}{2}\sqrt{j\log2}.
\]
The probability that the maximum of $|G_i|^2$ over $i\le2^{j+1}$
exceeds this last bound is at most $C(1+j)^{d_0/2}e^{-c\sqrt j}$,
which is summable in $j$. Thus $\mathcal A_N$ holds eventually
almost surely by Borel--Cantelli. Also \eqref{eq:gauss-net-failure}
is summable in $N$, since $\exp(c_2M/\beta)/M\to\infty$ uniformly
in the two ranges. Hence the deterministic estimate on
$\mathcal A_N\cap\mathcal B_N$ gives the same bound $Ce^{-bu_N}$
for $M_{\mathfrak a,N}$ almost surely for all sufficiently large
$N$. This proves the proposition and Theorem~\ref{thm:allgauss}.
\end{proof}

\begin{remark}\label{rem:allgauss}
The Gaussian characteristic maps, after centring, are linear with
operator norm at most one. Applying these maps to an optimal initial
coupling and comparing the paired empirical configurations gives
\[
 \sup_r W_1(\mu_r^N,\rho_r)
 \le M_{\mathfrak a,N}+W_1(\mu_0^N,\rho_0).
\]
Proposition~\ref{prop:allgauss-quantitative} and the empirical
Wasserstein convergence at the initial time therefore give
$E_{\mathfrak a,N}\to0$ in $L^1$ and almost surely.
At fixed $N,h_N$, for an evolution of unbounded total time, the
reference law converges to $\delta_m$, while the nested convex hulls of the particle configurations have diameters tending to zero by
\eqref{eq:diameter-decay} and its continuous analogue. Their
intersection is a singleton $\{C_N\}$, and
\[
 |C_N-m|\le\sup_{r\ge0}\max_{i\le N}|X_i^N(r)-Y_i(r)|.
\]
The same probability estimates in Proposition~\ref{prop:allgauss-quantitative}
apply to the supremum over an unbounded time interval by increasing
the terminal time (or the number of steps). In its parameter ranges,
$C_N\to m$ in $L^1$ and almost surely.

In contrast, consider constant bandwidths $h_N\to0$ and total
times $T_N=h_N^{-1}$. Then $T_N\to\infty$ but $s_N=h_N\to0$, and
\eqref{eq:covuniform} implies that $W_1(\rho_{\mathfrak a,\mathrm{end}},\rho_0)\to0$
by the Gaussian characteristic coupling. If $Y,Y'$ are independent
with law $\rho_0$ of positive rank, then
\[
 \inf_z W_1(\rho_0,\delta_z)\ge\tfrac12\E|Y-Y'|>0.
\]
Writing $D_N=\diam(\supp\mu^N_{\mathfrak a,\mathrm{end}})$ and choosing
any point of the empirical support, the triangle inequality gives
\[
 D_N\ge\tfrac12\E|Y-Y'|-E_{\mathfrak a,N}
                -W_1(\rho_{\mathfrak a,\mathrm{end}},\rho_0).
\]
Thus even when propagation of chaos holds on such a sequence, the
empirical terminal diameter cannot converge to zero in the same
mode of convergence.
\end{remark}

\section{Geometric confinement and counterexamples}\label{sec:geometric}
For a path \(X\) write \(D_X(a)=\sup_r|X(r,a)-X^0(a)|\).
The coupling $(X_r,X^0)_\#\lambda$ gives \(W_1(\mu_r,\mu_0)\le\int D_X\,\dd\lambda\).
Consequently, if the two integrals of maximum displacement and
the initial Wasserstein distance tend to zero, then so does the
Wasserstein error uniformly in time. If the empirical displacement
tends to zero but the Wasserstein distance from the mean-field law
to its initial law is bounded away from zero at some sequence of
times, the reverse triangle inequality gives a positive lower bound
for the error, provided the initial Wasserstein distance tends to zero.

\subsection{Gaussian interaction integral and displacement estimates}
We first consider constant bandwidth and define
$A_h(\mu)$ by the following Gaussian interaction integral.
\begin{equation}\label{eq:affdefs}
 \begin{gathered}
 A_h(\mu)=\iint K_h(x-y)\,\dd\mu(x)\dd\mu(y),\qquad
 v= h^{-2}b_{h,\mu},\\
 E_h(\mu)=\int Z_{h,\mu}|v|^2\,\dd\mu.
 \end{gathered}
\end{equation}
We use \(J_h=v\mu\) and
\[
 C_h(\mu)=\iint K_h(x-y)v(x)\cdot v(y)\,\dd\mu(x)\dd\mu(y).
\]
The finite-system energy in the proof of
\cite[Theorem~7.3]{MotschTadmor2014} uses the primitive of the
influence as a function of squared distance. For Gaussian
influence this primitive is \(u\mapsto h^2(1-e^{-u/(2h^2)})\);
the tangent-line inequality for this concave function yields a
first-order lower bound for the increment of $A_h$.
See also \cite[Lemma~1]{YT} for monotonicity of the kernel sum
for finite configurations.
For a general probability measure, the following identity expresses
the increment of $A_h$ as a sum involving $E_h$, $C_h$ and a
nonnegative remainder.
\begin{proposition}\label{prop:aff}
Let $\mu\in\mathcal P(\R^d)$ and $h>0$.
For a step of size \(\eta\in[0,1]\), write \(x^+=x+\eta b_{h,\mu}(x)\),
\(\mu^+=(x\mapsto x^+)\push\mu\), and
\(w=(|x-y|^2-|x^+-y^+|^2)/(2h^2)\). Then
\begin{align}
 A_h(\mu^+)-A_h(\mu)&=\eta h^2[(2-\eta)E_h(\mu)+\eta C_h(\mu)]
                  +\mathcal R_h,\label{eq:energy}\\
 \mathcal R_h&=\iint K_h(x-y)(e^w-1-w)\,\dd\mu(x)\dd\mu(y)\ge0.
 \label{eq:remainder}
\end{align}
For the continuous evolution, \(A_h(\mu)\) is locally absolutely
continuous in \(s=h^2t\), and
\begin{equation}\label{eq:contenergy}
 \frac{\dd A_h(\mu)}{\dd s}=2E_h(\mu)\qquad\text{for a.e. }s.
\end{equation}
In either model, for a finite characteristic evolution,
\[
 \int_{I_{\mathfrak a}} E_h(\mu_r)h^2\,\dd\vartheta_{\mathfrak a}(r)
 \le A_h(\mu_{\rm end})-A_h(\mu_0)\le1.
\]
\end{proposition}
\begin{proof}
Let $r=x-y$, $v_x=v(x)$, and $v_y=v(y)$. Then $x^+-y^+=r+\eta h^2(v_x-v_y)$, whence
\[
 w=-\eta r\cdot(v_x-v_y)-\tfrac12\eta^2 h^2|v_x-v_y|^2.
\]
The identity $\int (x-y)K_h(x-y)\dd\mu(y)=-h^2Z_\mu(x)v_x$ gives
\begin{align*}
 -\iint K_h r\cdot(v_x-v_y)\dd\mu(x)\dd\mu(y)&=2h^2 E_h,\\
 \iint K_h|v_x-v_y|^2\dd\mu(x)\dd\mu(y)&=2(E_h-C_h).
\end{align*}
By \eqref{eq:speed}, \(v\in L^2(\mu)\). The boundedness of \(K_h\) and
of \(|r|K_h(r)\) makes both integrals above absolutely convergent.
Since \(K_h(x^+-y^+)=K_h(x-y)e^w\), integrating
\(e^w-1=w+(e^w-1-w)\) gives \eqref{eq:energy}--\eqref{eq:remainder}.
The Gaussian convolution identity gives
\[
 C_h(\mu)=(2\pi)^{d/2}h^d\int_{\R^d}|G_{h/\sqrt2}*J_h(z)|^2\,\dd z\ge0.
\]
Fubini applies since \(J_h\) is a finite vector measure and
\(\int G_{h/\sqrt2}(z-x)G_{h/\sqrt2}(z-y)\,\dd z\le (2\pi h^2)^{-d/2}\).
For two continuous characteristics \(X,Y\) on the product of
 the underlying probability space with itself,
\(\partial_t K_h(X-Y)=-K_h(X-Y)(X-Y)\cdot(v(X)-v(Y))\) a.e.
The integral in time and in both labels of its absolute value is finite
by the bounded gradient of \(K_h\) and the path-length bound
\eqref{eq:travel}. Integrating the chain rule and using the first
pair identity above proves \eqref{eq:contenergy}. Summation or
integration now gives the last assertion since \(0\le A_h\le1\).
\end{proof}

For a spatially localized estimate we use a weight $u$ whose
logarithmic gradient is bounded by $1/r$, with $r\ge C_dh$ in
Lemma~\ref{lem:localprod}.
For a positive $C^2$ function $u$ on $\R^d$ with $u\le1$ and bounded
$\nabla\log u$, set
\[
 A_u(\mu)=\iint u(x)u(y)K_h(x-y)\,\dd\mu(x)\dd\mu(y),\qquad
 E_u(\mu)=\int u^2 Z_{h,\mu}|v|^2\,\dd\mu.
\]
\begin{lemma}\label{lem:localprod}
Fix \(x_0\in\R^d\) and \(r\ge C_d h\), and set
\(u(x)=\exp(-\sqrt{1+|x-x_0|^2/r^2})\). For a step of size
\(\eta\in[0,1]\), with \(\Delta s=\eta h^2\),
\begin{equation}\label{eq:localprod}
 A_u(\mu^+)-A_u(\mu)\ge\Delta s[c_d' E_u(\mu)-C_d r^{-2}A_u(\mu)] .
\end{equation}
For the continuous evolution, $A_u(\mu)$ is locally absolutely
continuous in $s=h^2t$ and satisfies
\[
 \frac{\dd}{\dd s} A_u(\mu)\ge c_d' E_u(\mu)-C_d r^{-2} A_u(\mu)
 \qquad\text{for a.e. }s.
\]
The constants depend only on \(d\).
\end{lemma}
\begin{proof}
Write $u_x=u(x)$, $v_x=v(x)$, $z=x-y$, $\varphi=\log u$, $W(x,y)=u_xu_yK_h(z)$ and $\dd\mu^2=\dd\mu(x)\dd\mu(y)$. The derivatives satisfy $|\nabla\varphi|\le1/r$, $\|D^2\varphi\|\le C/r^2$, and
\begin{equation}\label{eq:weightbounds}
 |u_y-u_x|\le u_xe^{|z|/r}|z|/r,\qquad
 \|D^2(u^2)(x+t(y-x))\|\le Cr^{-2}u_x^2 e^{2|z|/r}\quad(0\le t\le1).
\end{equation}
For fixed $m,a\ge0$ and $r\ge h$, we first prove
\begin{equation}\label{eq:tiltedmoment}
 \iint u_x^2 K_h(z)e^{a|z|/r}(|z|/h)^m\dd\mu^2\le C_{d,a,m} A_u.
\end{equation}
Indeed $u_x\le u_y e^{|z|/r}$ and
$e^{(a+1)t}t^m e^{-t^2/2}\le C_{a,m}e^{-t^2/4}$ for $t\ge0$. Thus the left side is bounded by $C_{a,m}\iint e^{-|x-y|^2/(4h^2)}\dd\sigma(x)\dd\sigma(y)$ for $\sigma=u\mu$. Use cubes of diameter $h$ with masses $m_i=\sigma(Q_i)$ indexed by $i\in\mathbb Z^d$. Then $A_u\ge e^{-1/2}\sum_i m_i^2$ and the enlarged-kernel integral is at most
\[
 \sum_{j\in\mathbb Z^d} e^{-(|j|_\infty-1)_+^2/(4d)}\sum_i m_i m_{i+j}\le C_d\sum_i m_i^2.
\]
The inner sum is bounded by $\sum_i m_i^2$ by Cauchy--Schwarz, proving \eqref{eq:tiltedmoment}.

The case \(\eta=0\) is immediate. For \(\delta=\eta h^2>0\), the tangent calculation applies
to any \(0<u\le1\) with bounded \(\nabla\log u\).
The new pair integrand equals \(W\) times the exponential of
\[
 w+\varphi(x+\delta v_x)-\varphi(x)
   +\varphi(y+\delta v_y)-\varphi(y),\qquad
 w=-\eta z\cdot(v_x-v_y)-\tfrac12\eta^2h^2|v_x-v_y|^2 .
\]
Each tangent term is integrable by \eqref{eq:speed}, bounded
\(\nabla\varphi\), and bounded \(K_h,|z|K_h\). By symmetry
and \(e^t\ge1+t\),
\begin{align}
 \frac{A_u(\mu^+)-A_u(\mu)}{\delta}
 &\ge -\frac2{h^2}\iint Wz\cdot v_x\dd\mu^2
       -\eta\iint W|v_x|^2\dd\mu^2
       +\frac2\delta\iint W[\varphi(x+\delta v_x)-\varphi(x)]\dd\mu^2 .
 \label{eq:weighted-tangent}
\end{align}
The cross term
\(\eta\iint Wv_x\cdot v_y\dd\mu^2\) is nonnegative by the
Gaussian convolution identity for the finite vector measure
\(uv\mu\).
For the continuous evolution, the chain rule in the two characteristic
variables, followed by integration, gives
\[
 \frac{\dd A_u(\mu)}{\dd s}
 =-\frac2{h^2}\iint Wz\cdot v_x\,\dd\mu^2
   +2\iint W v_x\cdot\nabla\varphi(x)\,\dd\mu^2.
\]
Indeed, $(x,y)\mapsto W(x,y)$ has bounded first derivatives,
and \eqref{eq:drift-path-moments} gives integrability of the
velocities on each finite interval. Thus the chain rule also
proves absolute continuity of $A_u$. This is the right-hand
side of \eqref{eq:weighted-tangent} with the term containing
$\eta$ omitted and the difference quotient of $\varphi$ replaced
by $v_x\cdot\nabla\varphi(x)$. The estimates below therefore apply
in both models, with the second-term error and Taylor remainder
absent in continuous time.

For the weight of this lemma, replacing \(u_y\) by
\(u_x\) in the first term gives \(2E_u\).
The error satisfies, with \(t=|z|/h\),
\[
 |R_1|\le (C/r)\iint u_x^2 K_h e^{|z|/r}|v_x|t^2\dd\mu^2\le (C_d/r)\sqrt{E_u A_u},
\]
by pair Cauchy--Schwarz and \eqref{eq:tiltedmoment}. For the second term the replacement gives $-\eta E_u$ and error at most
\begin{align*}
 |R_2|&\le (C/r)\int u_x^2 Z_\mu(x)|v_x| (h|v_x|)\left(\int t e^{|z|/r}P_\mu(x,\dd y)\right)\dd\mu(x)\\
 &\le (C/r)\sqrt{E_u}\left(\iint u_x^2 K_h t^4e^{4|z|/r}\dd\mu^2\right)^{1/2}\le (C_d/r)\sqrt{E_u A_u}.
\end{align*}
Writing \(P=P_{h,\mu}(x,\cdot)\), Jensen gives
\(h^2|v_x|^2\le\int t^2\,\dd P\). Hence
\[
 (h|v_x|)^2\Big(\int t e^{|z|/r}\,\dd P\Big)^2
 \le \Big(\int t^2\,\dd P\Big)\Big(\int t^2e^{2|z|/r}\,\dd P\Big)
 \le \int t^4 e^{4|z|/r}\,\dd P.
\]

For the weight term, in discrete time use
\[
 \big|\varphi(x+\delta v_x)-\varphi(x)-\delta v_x\cdot\nabla\varphi(x)\big|\le C\delta^2|v_x|^2/r^2.
\]
The leading term after replacing $u_y$ by $u_x$ is
\begin{align*}
 \int Z_\mu v\cdot\nabla u^2\dd\mu
 &=\frac1{2h^2}\iint K_h(x-y)(y-x)\cdot[\nabla u^2(x)-\nabla u^2(y)]\dd\mu^2,\\
 \left|\int Z_\mu v\cdot\nabla u^2\dd\mu\right|&\le (C/r^2)\iint u_x^2 K_h t^2 e^{2|z|/r}\dd\mu^2\\&\le (C_d/r^2)A_u.
\end{align*}
The replacement error in this leading term is bounded by
\[
 (Ch/r^2)\iint u_x^2 K_h |v_x|t e^{|z|/r}\dd\mu^2\le(C_d h/r^2)\sqrt{E_u A_u}.
\]
The Taylor remainder divided by $\delta$ has absolute value at most
\[
 C h^2/r^2\iint W|v_x|^2\dd\mu^2\le C h^2r^{-2}[E_u+(C_d/r)\sqrt{E_u A_u}],
\]
by the estimate of the diagonal replacement (with $\eta$ dropped).
Combining the four terms and using $2-\eta\ge1$, $h/r\le1$, we find
\[
 \frac{A_u^+-A_u}{\delta}\ge E_u-C_d h^2r^{-2} E_u-C_dr^{-1}\sqrt{E_u A_u}-C_dr^{-2}A_u.
\]
Let $C_d$ dominate the constants in the preceding line.
For $r/h\ge2\sqrt{C_d}$,
$C_dh^2r^{-2}E_u\le E_u/4$, and
\[
 C_dr^{-1}\sqrt{E_uA_u}
 \le E_u/4+C_d^2r^{-2}A_u.
\]
Thus \eqref{eq:localprod} and its continuous analogue hold with
$c_d'=1/2$ and an enlarged constant in front of $r^{-2}A_u$,
uniformly in the step sizes.
Finiteness follows from \eqref{eq:speed} and
\eqref{eq:tiltedmoment}.
\end{proof}

\begin{corollary}\label{cor:travel}
At fixed bandwidth $h$, every characteristic solution with
initial law in $\mathcal P_1(\R^d)$ and total time at most $T$
satisfies
\[
 \int D_X\,\dd\lambda\le C_d h\min\{T,\sqrt T(1+T)^{d/4}\}.
\]
For i.i.d. initialization at constant bandwidth \(h_N=\beta_N^{-1/2}\)
with $\beta_N\to\infty$, the error $E_{\mathfrak a,N}$ tends to
zero in $L^1$ and almost surely if $T_N=o(\sqrt{\beta_N})$.
If the initial law is supported on an affine line, \(T_N=o(\beta_N^{2/3})\) suffices. Under the respective duration
conditions, deterministic initial measures \(\nu_{0,N}\to\rho_0\)
in \(W_1\) satisfy
\[
 \sup_r W_1(\nu_{\mathfrak a,N,r},\rho_{\mathfrak a,r})\to0.
\]
For the affine-line estimate every \(\nu_{0,N}\) is carried by
the same affine line as \(\rho_0\).
\end{corollary}
\begin{proof}
Fix $r=C_d h\sqrt{1+T}$, with the constant sufficiently large.
In discrete time put $\delta_k=\eta_k h^2$ and
$a_k=1-C_d\delta_k/r^2\in[1/2,1]$. For
$p_k=\prod_{j<k}a_j$, Lemma~\ref{lem:localprod} gives
\[
 p_L\ge e^{-2C_d h^2T/r^2}\ge c_d>0,\qquad
 \frac{A_{u,k+1}}{p_{k+1}}\ge\frac{A_{u,k}}{p_k}
     +c_d'\frac{\delta_k E_{u,k}}{p_{k+1}}.
\]
Summing and using $p_k\le1$ gives
$\sum_{k<L}\delta_k E_{u,k}\le C_d A_{u,L}$.
In continuous time, multiplication of the differential inequality
in Lemma~\ref{lem:localprod} by $e^{C_d s/r^2}$ and integration
from $0$ to $h^2T_{\mathrm C}$ give the same estimate with
integration in place of summation. Thus in either model
\[
 \int_{I_{\mathfrak a}} h^2 E_u(\mu_\ell)\,\dd\vartheta_{\mathfrak a}(\ell)
 \le C_d A_u(\mu_{\rm end}).
\]
To estimate the integral of $Z_{h,\mu}^{-1}$ against the weighted measure, by \eqref{eq:cubefloor},
\[
 \int u^2/Z_\mu\dd\mu\le e^{1/2}\sum_{Q:\mu(Q)>0}\sup_Q u^2\le C_d(r/h)^d.
\]
The last bound follows by summing the exponential over cube centers in shells of radius $nr$ about $x_0$; there are at most $C_d(r/h)^d(1+n)^{d-1}$ cubes in each such shell. Consequently
\begin{align*}
 &\int_{I_{\mathfrak a}}\int u^2 |b_{h,\mu_\ell}|\,\dd\mu_\ell\,
     \dd\vartheta_{\mathfrak a}(\ell)\\
 &\quad\le
 \left(\int_{I_{\mathfrak a}}h^2 E_u(\mu_\ell)\,
                  \dd\vartheta_{\mathfrak a}(\ell)\right)^{1/2}
 \left(\int_{I_{\mathfrak a}}h^2\int \frac{u^2}{Z_{h,\mu_\ell}}\,
            \dd\mu_\ell\,\dd\vartheta_{\mathfrak a}(\ell)\right)^{1/2}\\
 &\quad\le C_d\sqrt{A_u(\mu_{\rm end})}\sqrt{h^2 T (r/h)^d}.
\end{align*}
For a grid of centers $x_0\in r\mathbb Z^d$ let $u_{x_0}$ denote the corresponding weight. For every $x$ there is a center within distance $C_dr$, so $\sum_{x_0}u_{x_0}(x)^2\ge c_d>0$. The exponential decay also gives $\sup_x\sum_{x_0} u_{x_0}(x)\le C_d$. Since $K_h\le1$, $\sqrt{A_u(\mu_{\rm end})}\le\int u\,\dd\mu_{\rm end}$.
Summing the preceding inequality over the centers and using Tonelli's
theorem, we obtain
\[
 \int D_X\,\dd\lambda\le\int\mathcal L\,\dd\lambda
 \le C_d h\sqrt T(1+T)^{d/4}.
\]
The bound $C_dhT$ follows from \eqref{eq:travel}. For any empirical or deterministic initial law,
\[
 \sup_rW_1(\mu_r,\rho_r)\le W_1(\mu_0,\rho_0)
 +C_dh\min\{T,\sqrt T(1+T)^{d/4}\}.
\]
The constant absorbs the two path lengths. On an affine line
$d=1$, so $T=o(\beta^{2/3})$ makes the second term vanish;
in every dimension $T=o(\sqrt\beta)$ makes $hT$ vanish.
The asserted empirical convergence follows from the convergence
of the initial empirical Wasserstein distance in $L^1$ and almost
surely, and the deterministic bound gives the remaining assertion.
\end{proof}

\begin{lemma}\label{lem:pin}
Suppose the initial law has an atom of mass at least \(p\in(0,1]\)
at $a$. For constant $0<h\le1$, writing $S=s_{\mathfrak a}$,
the trajectory of this atom satisfies
\[
 \sup_{\ell\in I_{\mathfrak a}}|X(\ell,a)-a|
 \le C_d p^{-3}\bigl(h+h^{1/4}S^{3/8}\bigr).
\]
In particular, for $S\le\kappa$ this is bounded by
$C_{d,\kappa}p^{-3}h^{1/4}$.
\end{lemma}
\begin{proof}
All labels initially at \(a\) follow the same trajectory and carry
total mass at least $p$, by uniqueness of the characteristics
for a fixed law curve (or the discrete recursion).
Write $S=s_{\mathfrak a}$ and define
\[
 Q_j(\mu)=\iint (|x-y|/h)^j K_h(x-y)\,\dd\mu(x)\dd\mu(y),
 \qquad j\ge2.
\]
We abbreviate the pair measure by \(\dd\mu^2\).
For every coordinate \(i\) and \(c\in\R\), antisymmetry of $(y_i-x_i)K_h(x-y)$ and
Cauchy--Schwarz give
\begin{equation}\label{eq:cut}
 0\le h^{-2}\iint_{x_i\le c<y_i}(y_i-x_i)K_h(x-y)\,\dd\mu^2
 =\int_{x_i\le c}Z_\mu(x)v_i(x)\,\dd\mu(x)
 \le \sqrt{A_h E_h}.
\end{equation}
Integrate over the \(i\)-th coordinate interval of a cube \(B\) of
side \(r_0\), retaining only pairs in \(B^2\). For an oriented pair
\(x_i<y_i\) the length of the interval of $c$ with $x_i\le c<y_i$ is
\(y_i-x_i\). Thus Tonelli and symmetry give
\[
 \frac{1}{2h^2}\iint_{B^2}(y_i-x_i)^2K_h(x-y)\,\dd\mu^2
 \le r_0\sqrt{A_h E_h}.
\]
Summing over \(i\) bounds the contribution of $B^2$ to $Q_2(\mu)$ by
\(2dr_0\sqrt{A_h E_h}\).

Partition into cubes of diameter \(h\). On the shell
\(mh\le |x-y|<(m+1)h\), the contribution to \(Q_j\) from
cubes $Q$ with $\mu(Q)\le\alpha$ is at most \(a_m\alpha\), where
\(a_m=C_{d,j}(1+m)^{d+j}e^{-m^2/2}\): for each fixed \(y\) there are at
most \(C_d(1+m)^d\) such cubes. There are at most \(1/\alpha\)
cubes $Q$ with $\mu(Q)>\alpha$. Each such cube, together with all points at shell distances from it,
is contained in a cube of side \(C_d(m+1)h\). Since the shell's \(j\)-th moment
is at most \((m+1)^{j-2}\) times its second moment, the preceding bound for the integral over $B^2$ gives
a contribution at most \(b_m/\alpha\), where
\(b_m=C_{d,j}(1+m)^{j-1}h\sqrt{A_h E_h}\).
For \(0<b_m<a_m\) take \(\alpha=(b_m/a_m)^{1/2}\). If
\(b_m\ge a_m\), take \(\alpha=1\) so all cubes are in the first
class. If \(b_m=0\), pass to \(\alpha\downarrow0\).
Summing the bound \(2\sqrt{a_m b_m}\) over \(m\) and then using
$A_h\le1$, Proposition~\ref{prop:aff} and H\"older's
inequality gives
\begin{equation}\label{eq:Qmom}
 \begin{gathered}
 Q_j\le C_{d,j}\sqrt h(A_h E_h)^{1/4},\\
 \int_{I_{\mathfrak a}} h^2 Q_j(\mu_\ell)\,\dd\vartheta_{\mathfrak a}(\ell)
 \le C_{d,j}\sqrt h\,S^{3/4}.
 \end{gathered}
\end{equation}

Fix \(\chi\in C_c^\infty(B(0,1))\) with \(0\le\chi\le1\) and
\(\chi(0)=1\). For a center \(x_0\) and radius \(r>0\), set
\[
 u(x)=p/8+(1-p/8)\chi((x-x_0)/r),\qquad \varphi=\log u .
\]
Then \(p/8\le u\le1\), \(u(x_0)=1\) and \(u=p/8\) outside
\(B_r(x_0)\). The derivatives satisfy
\[
 |\nabla u|\le C/r,\quad
 \|D^2(u^2)\|\le C/r^2,\quad
 |\nabla\varphi|\le C/(pr),\quad
 \|D^2\varphi\|\le C/(p^2r^2).
\]
With \(W(x,y)=u(x)u(y)K_h(x-y)\), we have
\(A_u(\mu)=\iint W\,\dd\mu^2\). Write \(v_x=v(x)\).
The cutoff is positive and has bounded \(\nabla\log u\), so
\eqref{eq:weighted-tangent} and the continuous chain-rule formula
in the proof of Lemma~\ref{lem:localprod} apply. In the first two
terms of \eqref{eq:weighted-tangent},
replacing \(u(y)\) by \(u(x)\) gives \((2-\eta)E_u\ge0\).
With \(t=|x-y|/h\), the error in the first term is bounded by
\[
 \frac C r\iint K_h |v_x|t^2\,\dd\mu^2
 \le \frac C r\sqrt{E_h Q_4}.
\]
For the second term the error is bounded by
\[
 \frac C r\int Z_\mu |v_x|\,(h|v_x|)
          \Big(\int t\,P_\mu(x,\dd y)\Big)\dd\mu(x)
 \le \frac C r\sqrt{E_h Q_4},
\]
since \(h|v_x|\le\int t\,P_\mu(x,\dd y)\) and the fourth
power of that row moment is at most the fourth row moment.
In continuous time the second term is absent. In the last term
of \eqref{eq:weighted-tangent}, Taylor's formula
gives the linear term \(2\iint Wv_x\cdot\nabla\varphi(x)\,\dd\mu^2\)
and an error of absolute value at most \(C h^2 E_h/(p^2r^2)\).
In continuous time the same linear term occurs without a remainder.
Replacing \(u(y)\) by \(u(x)\) in the linear term costs at most
\(Ch\sqrt{E_h Q_2}/(pr^2)\). Its remaining part satisfies
\[
 \left|\int Z_\mu v\cdot\nabla u^2\,\dd\mu\right|
 =\left|\frac1{2h^2}\iint K_h(x-y)(y-x)\cdot
     [\nabla u^2(x)-\nabla u^2(y)]\,\dd\mu^2\right|
 \le C Q_2/r^2.
\]
By Cauchy--Schwarz and \eqref{eq:Qmom},
\[
 \int_{I_{\mathfrak a}} h^2\sqrt{E_h(\mu_\ell)Q_j(\mu_\ell)}\,
      \dd\vartheta_{\mathfrak a}(\ell)
 \le C_{d,j}h^{1/4}S^{3/8}.
\]
Summing the increment bounds or integrating the differential
inequality on any subinterval of the evolution gives
\begin{equation}\label{eq:localpin}
 \begin{split}
 A_u(\mathrm{end})\ge A_u(\mathrm{start})-C_d\left[
 \frac{\sqrt h\,S^{3/4}}{r^2}+\frac{h^{1/4}S^{3/8}}r
 +\frac{h^{5/4}S^{3/8}}{pr^2}+\frac{h^2}{p^2r^2}\right].
 \end{split}
\end{equation}

Put $B=h^{1/4}S^{3/8}$ and take $r=C_d p^{-2}(B+h)$.
The four terms in brackets in \eqref{eq:localpin} are
$B^2/r^2$, $B/r$, $hB/(pr^2)$ and $h^2/(p^2r^2)$.
Since $0<p\le1$ and $hB\le(B+h)^2/4$, they are bounded,
respectively, by $p^4/C_d^2$, $p^2/C_d$,
$p^3/(4C_d^2)$ and $p^2/C_d^2$. Choosing the constant in $r$
sufficiently large makes the total loss at most $p^2/2$.

Let $a_\ell=X(\ell,a)$ be the trajectory of the atom. At any index $\ell$,
center the cutoff at $a_\ell$. Its diagonal pair has weight at least
$p^2$, and \eqref{eq:localpin} on the remaining interval gives
$A_u(\mu_{\rm end})\ge p^2/2$. Since $K_h\le1$,
\[
 \mu_{\rm end}(B(a_\ell,r))+p/8\ge\int u\,\dd\mu_{\rm end}
 \ge\sqrt{A_u(\mu_{\rm end})}\ge p/\sqrt2.
\]
Thus every such ball has terminal mass at least $p/2$.
At an atom of mass at least $p$, $Z_{h,\mu}(a_\ell)\ge p$ and
Jensen's inequality gives
\[
 e^{|b_{h,\mu}(a_\ell)|^2/(4h^2)}
 \le Z_{h,\mu}(a_\ell)^{-1}
        \int e^{-|y-a_\ell|^2/(4h^2)}\,\dd\mu(y)\le1/p.
\]
In particular, each discrete step of the atom has length at most
$2h\sqrt{\log(1/p)}\le r$, after increasing the constant in $r$.
Put $D=\sup_\ell|a_\ell-a|$. For $0\le j\le\lfloor D/(4r)\rfloor$,
let $\ell_j$ be the first index at which $|a_{\ell_j}-a|\ge4jr$.
The attained radius belongs to $[4jr,4jr+r]$ in discrete time
and equals $4jr$ in continuous time by continuity of the trajectory.
The centers $a_{\ell_j}$ are therefore at mutual distances at least
$3r$. Their disjoint $r$-balls each have terminal mass at least
$p/2$, so $\lfloor D/(4r)\rfloor+1\le2/p$. Consequently,
\[
 D\le8r/p\le C_d p^{-3}(h+h^{1/4}S^{3/8}),
\]
as required.
\end{proof}

\begin{remark}\label{rem:atomic-freezing}\label{rem:longpin}
Let $\rho_0$ be purely atomic. Fix $0<\epsilon_0<1$, and choose
a finite set of $m$ of its atoms with total mass at least \(1-\epsilon_0\)
and minimum mass \(p>0\). Lemma~\ref{lem:pin} gives
\[
 \int\min\{1,\sup_r|X(r)-X^0|\}\,\dd\lambda
 \le C_{d,\kappa}p^{-3}h^{1/4}+\epsilon_0.
\]
For the sample, let \(E_N\) be the event that each selected atom
has empirical mass at least half its mass under the initial law, and let
\(\widehat q_N\) be the mass outside the selected atoms. Then
\(\PP(E_N^c)\le m e^{-Np/8}\), and
\[
 \frac1N\sum_i\min\{1,\sup_r|X_i^N(r)-X_i^0|\}
 \le C_{d,\kappa}(p/2)^{-3}h_N^{1/4}
                         +\widehat q_N+\one_{E_N^c}.
\]
Here \(\E\widehat q_N\le\epsilon_0\), while the strong law and
Borel--Cantelli give \(\limsup_N(\widehat q_N+\one_{E_N^c})
\le\epsilon_0\) almost surely. Letting \(N\to\infty\) along the given sequence \(h_N\to0\), and then
\(\epsilon_0\downarrow0\) through a countable sequence, proves
convergence to zero in mean and almost surely. For the mean-field system, letting \(h\downarrow0\) and then
\(\epsilon_0\downarrow0\) in the first bound gives the deterministic
conclusion. Both arguments apply to discrete and continuous time.

The same conclusions hold on longer intervals with
$T_{\mathfrak a}=o(h^{-8/3})$ at constant bandwidth as $h\downarrow0$.
Indeed, $h^{1/4}S^{3/8}=hT_{\mathfrak a}^{3/8}\to0$ for
$S=h^2T_{\mathfrak a}$. For every fixed lower bound $p>0$ on
the mass of an atom, Lemma~\ref{lem:pin} therefore gives vanishing
maximum displacement. Applying the preceding finite selection and
frequency argument with this bound in place of
$C_{d,\kappa}p^{-3}h^{1/4}$ gives vanishing truncated displacement
for purely atomic laws, deterministically for the mean-field system
and in $L^1$ and almost surely for their i.i.d.\ samples.
On compact support, convex-hull invariance bounds the untruncated
displacement by a fixed multiple of the truncated displacement,
so the same conclusions hold for the untruncated displacement.
\end{remark}

\begin{proposition}\label{thm:rankgaps}
Let \(\rho_0\in\Pone(\R)\), \(A=\{a:\rho_0\{a\}>0\}\), and
\(S=\overline A\). In either model, at constant bandwidth
\(h\downarrow0\) on \(s_{\mathfrak a}\le\kappa\), the mean-field system
satisfies
\[
 \int_{\{X^0\in S\}}\min\{1,\sup_r|X(r)-X^0|\}\,\dd\lambda
 \longrightarrow0.
\]
For i.i.d.\ initialization from \(\rho_0\) and any deterministic
sequence \(h_N\to0\) with the same duration bound,
\[
 \frac1N\sum_{\{i:X_i^0\in S\}}
       \min\{1,\sup_r|X_i^N(r)-X_i^0|\}
 \longrightarrow0
\]
in mean and almost surely under the shared-sample convention.
For each component \(J\) of \(\R\setminus S\), the essential
supremum over mean-field labels with \(X^0\in J\) of
\(\sup_r\dist(X(r),\overline J)\) tends to zero. For the sample the corresponding maximum tends to zero almost surely
for every component, on a common probability-one event for each fixed
schedule sequence.
The closure is taken in \(\R\) and a supremum over no labels is zero.
\end{proposition}
\begin{proof}
We write $X(r,x)$ for the trajectory with initial position $x$,
using the characteristic solution on $(\R,\rho_0)$ in the mean-field
case and the common trajectory of all particles starting at $x$
in the empirical case. If $S=\varnothing$, both assertions are
immediate. Otherwise choose an increasing sequence of nonempty finite subsets
$A_m$ with union $A$ (eventually constant if $A$ is finite). Set $p_m=\min_{c\in A_m}\rho_0\{c\}$ and $\delta_m=C_{d,\kappa}(p_m/2)^{-3}h^{1/4}$. Lemma~\ref{lem:pin} gives
\begin{equation}\label{eq:rank-atom}
 \sup_r|X(r,c)-c|\le\delta_m\qquad(c\in A_m).
\end{equation}
For the empirical law, let $E_{m,N}=\bigcap_{c\in A_m}\{\mu_0^N\{c\}\ge p_m/2\}$. The binomial lower-tail bound yields
\[
 \PP(E_{m,N}^c)\le |A_m|e^{-Np_m/8},
\]
and \eqref{eq:rank-atom} holds on $E_{m,N}$. For consecutive $c<c'$ in $A_m$, order preservation gives
\[
 c-\delta_m\le X(r,x)\le c'+\delta_m\qquad(c<x<c').
\]
Define $g_m(x)=0$ on $A_m$, $g_m(x)=\min(1,c'-c)$ on $(c,c')$ for consecutive atoms of $A_m$, and $g_m(x)=1$ otherwise. For the mean-field system and, on $E_{m,N}$, the sample,
\begin{equation}\label{eq:rank-cost}
 \int_{\{X^0\in S\}}\min(1,\sup_r|X(r)-X^0|)\dd\lambda
 \le\int_S g_m(x)\dd\mu_0(x)+2\delta_m,
\end{equation}
where $\mu_0$ is the corresponding initial measure. At every $x\in S\setminus A$ that is approached by atoms from both sides, $g_m(x)\to0$. The other non-atomic points of $S$ are endpoints of components of $\R\setminus S$, and form a countable set of $\rho_0$-measure zero. Hence $\int_S g_m\dd\rho_0\to0$. For the sample, $\E\int_S g_m\dd\mu_0^N=\int_S g_m\dd\rho_0$ and the cost in \eqref{eq:rank-cost} is at most one off $E_{m,N}$. Taking the upper limit in $N$ or $h\downarrow0$ with $m$ fixed, followed by $m\to\infty$, gives the conclusions in mean for the particle system and for the mean-field system. The strong law applied to $\one_S g_m$ and Borel--Cantelli applied to $E_{m,N}^c$ give the almost-sure conclusion, simultaneously for every $m$.

Let $(a,b)$ be a component of $\R\setminus S$. For every $\epsilon>0$ and finite $a$, there is $c\in A$ with $a-\epsilon<c\le a$; similarly there is $c'\in A$ with $b\le c'<b+\epsilon$ when $b$ is finite. Choose $m$ containing these atoms. Order preservation and \eqref{eq:rank-atom} imply
\[
 \operatorname*{ess\,sup}_{x\in(a,b)}\sup_r
  \dist(X(r,x),[a,b])\le\epsilon+\delta_m.
\]
If only $a$ is finite, order preservation gives
$X(r,x)\ge a-\epsilon-\delta_m$; if only $b$ is finite, it gives
$X(r,x)\le b+\epsilon+\delta_m$.
For each fixed \(\epsilon\), the upper limit as \(h\downarrow0\)
is at most \(\epsilon\). Now let \(\epsilon\downarrow0\).
For the sample use the maximum over labels initially in the gap.
The events \(E_{m,N}\) hold eventually almost surely for all \(m\)
on one common event, by Borel--Cantelli. There are only countably
many complementary intervals, so the bounds with
\(\epsilon=1/n\) prove all empirical gap assertions on that event.
\end{proof}

\begin{proof}[Proof of Theorem~\ref{cor:atomcompact}(i)]
Let $D_0$ be the diameter of the support. For either evolution convex-hull invariance gives
\[
 \sup_r|X(r)-X^0|\le\max(1,D_0)\min(1,\sup_r|X(r)-X^0|).
\]
Remark~\ref{rem:atomic-freezing} and
Proposition~\ref{thm:rankgaps}, respectively, make the right side
of the preceding inequality tend to zero in the two asserted
classes. Hence the two displacement terms in
\eqref{eq:sep-triangle} vanish in mean and almost surely.
The initial empirical $W_1$ law gives the claimed convergence.
In the purely atomic case, fix a nonempty finite set of $m$ atoms
of minimum mass $p_m>0$ with omitted mass $q_m$. For the mean-field system their path displacements are bounded by $C_{d,\kappa}p_m^{-3}h^{1/4}$. For the empirical law this bound holds with $p_m/2$ except on a set of probability at most $m e^{-Np_m/8}$. On its complement the contribution of unselected observations is bounded by $D_0$ times their empirical mass, whose expectation is $q_m$. On the exceptional event all displacements are bounded by $D_0$. The two displacement terms in \eqref{eq:sep-triangle} therefore give
\begin{equation}\label{eq:compact-atoms-rate}
 \mathcal E_{\mathfrak a,N}\le \E W_1(\mu_0^N,\rho_0)+C_{d,\kappa}p_m^{-3}h^{1/4}+2D_0q_m+D_0m e^{-Np_m/8}.
\end{equation}
For infinitely many atoms, take the joint limit for each finite
selection and then exhaust the set of atoms; for finitely many atoms,
choose the entire set.
\end{proof}
\begin{remark}\label{rem:dense-atomic}
For a probability measure $\nu$ on a compact interval $I$, let $\sigma=\sum_{j\ge1}2^{-j}\delta_{a_j}$ with $\{a_j\}$ dense in $I$. For $0<p\le1$, the law $(1-p)\nu+p\sigma$ has a set of atoms whose closure is $I$; hence Theorem~\ref{cor:atomcompact}(i) applies.
\end{remark}

\begin{theorem}\label{thm:exit}
Let $X^0\in L^1(\Lambda,\lambda;\R^d)$ on a probability space
$(\Lambda,\lambda)$. Let $G_0\subset\Lambda$ be measurable,
$\lambda(G_0^c)=q_0$, and suppose $X^0(G_0)$ is contained,
up to a null set, in a set of points with pairwise distances at least $g_0$,
where $g_0>0$.
There are constants $c>0$ sufficiently small and $C_d<\infty$ such that, for
either mean-field solution, with $h_*$ and $H=H_{\mathfrak a}$ as in
Section~\ref{sec:time},
\[
 E_*=e^{-c g_0^2/h_*^2},\qquad
 S_*=C_dH(E_*+q_0)e^{C_dH/g_0},\qquad
 q_*=\min(1,q_0+4S_*/g_0)
\]
the following estimate holds:
\begin{equation}\label{eq:exit-total}
 \int_\Lambda\sup_{r\in I_{\mathfrak a}}
       |X(r,a)-X^0(a)|\,\dd\lambda(a)
 \le S_*+C_dH F(q_*).
\end{equation}
In continuous time the supremum defining $h_*$ is essential.
The constants depend only on $d$. For $H=0$ the left side is zero.
\end{theorem}
\begin{proof}
For each index $v\in I_{\mathfrak a}$, let
\[
 G(v)=\{a\in G_0:\sup_{w\le v}|X(w,a)-X^0(a)|<g_0/4\},
 \qquad q(v)=\lambda(G(v)^c),
\]
and put
\[
 S(v)=\int_{[0,v)}\int_{G(w)}|b_{h(w),\mu_w}(X(w,a))|
            \,\dd\lambda(a)\dd\vartheta_{\mathfrak a}(w).
\]
The step at which a label first leaves $G(v)$ is included in its
contribution to $S(v)$ in discrete time. In continuous time the
length up to its first exit is included, since a single time has
Lebesgue measure zero. By Tonelli's theorem and the fact that the
length of a trajectory is at least its displacement, in both cases
\[
 q(v)\le q_0+4S(v)/g_0.
\]
For $a,b\in G(v)$, either their initial positions agree, in which
case their current positions agree by uniqueness of characteristics,
or $|X(v,a)-X(v,b)|\ge g_0/2$. Write
\[
 L_v(a,b)=\frac{|X(v,b)-X(v,a)|K_{h(v)}(X(v,a)-X(v,b))}
                     {Z_{h(v),\mu_v}(X(v,a))}.
\]
By \eqref{eq:columnkey}, for each $b\in G(v)$ the integral of
$L_v(a,b)$ over $a\in G(v)$ is bounded by
$C_d h(v)e^{-g_0^2/(32h(v)^2)}$: pairs starting at the same point
contribute zero, and all remaining pairs have distance at least
$g_0/2$. For $b\in G(v)^c$ this integral is at most $C_dh(v)$.
Consequently,
\begin{align*}
 \int_{G(v)}|b_{h(v),\mu_v}(X(v,a))|\,\dd\lambda(a)
 &\le\int_\Lambda\int_{G(v)} L_v(a,b)\,\dd\lambda(a)\dd\lambda(b)\\
 &\le C_dh(v)(E_*+q(v)).
\end{align*}
In continuous time $S$ is absolutely continuous and hence satisfies
$S'(t)\le C_dh(t)(E_*+q_0+4S(t)/g_0)$ almost everywhere.
In discrete time the same bound holds for
$(S(k+1)-S(k))/\eta_k$. Since $S(0)=0$, Gronwall's inequality
in continuous time and iteration in discrete time yield, with
an enlarged dimensional constant,
\[
 S(v)\le C_d H(v)(E_*+q_0)e^{C_dH(v)/g_0}\le S_*.
\]
For example, the discrete iteration uses
$\prod_{j<k}(1+4C_d\eta_jh_j/g_0)\le e^{4C_dH_k/g_0}$.
Finally $\lambda(G(\mathrm{end})^c)\le q_*$, and all labels in
$G(\mathrm{end})$ contribute their entire path lengths to $S(\mathrm{end})$.
By \eqref{eq:travel} and monotonicity of $F$,
\[
 \int_\Lambda D_X\,\dd\lambda
 \le S({\rm end})+\int_{G(\mathrm{end})^c}\mathcal L\,\dd\lambda
 \le S_*+C_d H F(q_*).
\]
This proves \eqref{eq:exit-total} in both models.
\end{proof}

\begin{remark}\label{rem:exit-sampling}\label{rem:sep-chaos}
Suppose the i.i.d.\ initial law is carried, except for mass $q_0$,
by a prescribed set of points with pairwise distances at least $g_0$.
Let $\widehat q_0$ be the empirical fraction outside that set,
so $\E\widehat q_0=q_0$. Write $S_*(q)=a(E_*+q)$, where $a=C_dH e^{C_dH/g_0}$. Concavity and monotonicity of $F$ give
\[
 \E[S_*(\widehat q_0)+C_dH F(\min(1,\widehat q_0+4S_*(\widehat q_0)/g_0))]
 \le S_*(q_0)+C_dH F(\min(1,q_0+4S_*(q_0)/g_0)).
\]
Thus the bound in \eqref{eq:exit-total} also holds in expectation
for the empirical displacement.

The couplings with the respective initial laws give
\begin{equation}\label{eq:sep-triangle}
 E_{\mathfrak a,N}\le W_1(\mu_0^N,\rho_0)+\frac1N\sum_i\sup_r|X_i^N(r)-X_i^0|+\int\sup_r|Y(r,x)-x|\dd\rho_0(x).
\end{equation}
For uniformly separated initial positions the last two terms are
bounded independently of the masses by Theorem~\ref{thm:exit}.
\end{remark}

\begin{proof}[Proof of Theorem~\ref{cor:sep}]
Apply Theorem~\ref{thm:exit} with $q_0=0$. At constant bandwidth, $H\le\kappa/h$ and $E_*=\exp(-cg_0^2/h^2)$. Thus for sufficiently small $h$,
\[
 S_*\le C_{d,\kappa}h^{-1}\exp\left(-cg_0^2/h^2+C_d\kappa/(hg_0)\right)\le C_{d,\kappa,g_0}e^{-cg_0^2/(2h^2)}.
\]
Since $F(q)\le C\sqrt q$ for $0\le q\le1$, \eqref{eq:exit-total} and $q_*\le4S_*/g_0$ imply
\[
 \int\sup_r|X(r)-X^0|\dd\lambda\le S_*+C_dH\sqrt{4S_*/g_0}\le C_{d,\kappa,g_0}e^{-c_d g_0^2/h^2}.
\]
For variable bandwidth with $h_*\to0$, $Hh_*^2\to0$ gives
$C_dH/g_0=o(h_*^{-2})$ and $H=O(h_*^{-2})$.
The preceding estimates with $h_*$ in the exponent still vanish.
For $H\le c_{d,g_0}h^{-2}$ the same conclusion holds if
$C_dc_{d,g_0}/g_0<cg_0^2/2$.
The two displacement terms in \eqref{eq:sep-triangle} therefore
vanish deterministically and uniformly in the masses of the atoms. Its initial term vanishes in mean and almost surely
by the empirical $W_1$ law.
In particular at constant bandwidth and bounded rescaled terminal time,
\[
 \mathcal E_{\mathfrak a,N}\le\E W_1(\mu_0^N,\rho_0)+C_{d,\kappa,g_0}e^{-c_dg_0^2\beta_N}.
\]
The same two displacement bounds, using the common initial values, give $\mathcal D_{\mathfrak a,N}\le C_{d,\kappa,g_0}e^{-c_dg_0^2\beta_N}$ by exchangeability.
\end{proof}

\subsection{Countable atomic supports and approximation by finite subsets}
For a countably infinite set of atoms, we first compare the minimum
pairwise distance among a finite subset with the mass of its complement.
\begin{theorem}\label{thm:hierarchy}
Let $\rho_0=\sum_{j\ge1}p_j\delta_{a_j}\in\Pone(\R^d)$, with
 distinct $a_j$ and nonincreasing positive masses $p_j$. Put
$g_j=\min(1,\min_{i<k\le j}|a_i-a_k|)$, with $g_1=1$, and assume
for all sufficiently large $j$ that
\begin{equation}\label{eq:hierarchy-assumptions}
 p_{j+1}\le p_j^8,\qquad g_j\ge p_j^{1/4}.
\end{equation}
Fix $\kappa>0$. At constant bandwidth $h\downarrow0$ and
$s_{\mathfrak a}\le\kappa$, the mean-field system satisfies
\[
 \int_\Lambda\sup_{r\in I_{\mathfrak a}}|X_r-X^0|\,\dd\lambda
 \longrightarrow0.
\]
For i.i.d.\ initialization and every deterministic sequence of such
schedules with $h=h_N\to0$,
\[
 \frac1N\sum_{i=1}^N\sup_{r\in I_{\mathfrak a}}
 |X_{\mathfrak a,i}^N(r)-X_i^0|\longrightarrow0
 \quad\text{in }L^1\text{ and almost surely}.
\]
Consequently $E_{\mathfrak a,N}\to0$ in $L^1$ and almost surely,
and $\mathcal D_{\mathfrak a,N}\to0$. Every prescribed countably infinite
set of distinct points admits positive weights satisfying
\eqref{eq:hierarchy-assumptions} and the first-moment condition.
For a nonempty finite set, the same convergence conclusions hold
for any positive weights of sum one by Theorem~\ref{cor:sep}.
\end{theorem}
\begin{proof}
We first record a bound valid in both time models. Fix $j$ and
write $g=g_j$. Suppose each of the first $j$ points carrying
positive initial mass has mass at least $w>0$, and denote the
initial mass outside these points by $q$. Up to the first time
or discrete index at which one of their displacements reaches
$g/4$, the distances between distinct such trajectories are at
least $g/2$ (in discrete time, at indices strictly before the exit).
The denominator at each of these trajectories is at least $w$,
since labels with the same initial position remain coincident.
The norm of the numerator of the drift is bounded by
\[
 \sup_{u\ge g/2}u e^{-u^2/(2h^2)}
 +q\sup_{u\ge0}u e^{-u^2/(2h^2)}
 \le Ch(e^{-g^2/(16h^2)}+q).
\]
Integration in time or summation of the increments, including the
increment reaching a possible first exit, bounds the displacements by
\begin{equation}\label{eq:hierarchy-bound}
 E_h(q,w)=\frac{C_\kappa}{hw}(e^{-g^2/(16h^2)}+q).
\end{equation}
If $E_h(q,w)<g/4$, the first exit cannot occur. By
\eqref{eq:travel}, the average maximum displacement of labels
initially outside these points is at most $C_{d,\kappa}h^{-1}F(q)$.
The argument also applies when none of the first $j$ points is occupied,
with the assertion about their displacements then vacuous.
For a sample, if $\delta=\min(g/8,\varepsilon/4)$ and
$E_h(0,w)<\delta$, this argument, Markov's inequality and
concavity of $F$ give the general probability bound
\[
 \PP(D_N>\varepsilon)\le
 \PP(\mathcal A(w)^c)+\frac{C_\kappa q_j}{hw\delta}
 +\frac{2C_{d,\kappa}F(q_j)}{\varepsilon h},
\]
where $D_N$ is the empirical average maximum displacement,
$\widehat q_{j,N}$ is the empirical mass outside the first $j$ points,
$q_j=\sum_{i>j}p_i$, and $\mathcal A(w)$ is the event that every
occupied point among the first $j$ has empirical mass at least $w$.
Indeed, on $\mathcal A(w)$ and $C_\kappa\widehat q_{j,N}/(hw)\le\delta$,
no exit occurs and the selected labels contribute at most $\varepsilon/2$;
the remaining labels contribute at most $C_{d,\kappa}F(\widehat q_{j,N})/h$.
For example, if $p_{j+1}<h^2\le p_j$ and $w=p_j/j^2$, then
$\PP(\mathcal A(w)^c)\le j e^{-j^2/8}$ for large $j$:
when $Np_j\le j^2$ the event holds deterministically, and otherwise
it follows from the binomial lower-tail bound. With this choice,
$E_h(0,w)/g\le C_\kappa j^2p_j^{-7/4}e^{-1/(16\sqrt{p_j})}$,
$q_j/(hwg)\le2j^2p_j^{11/4}$, and
$h^{-1}F(q_j)\le2\sqrt{p_{j+1}}\sqrt{\log(e/(2p_{j+1}))}$.
These estimates already yield convergence in probability.

For the stronger conclusions, for sufficiently small $h$, choose $j=j(h)$ so that
$p_{j+1}<h^3\le p_j$. Such an index exists and $j(h)\to\infty$.
Set
\[
 q_j=\sum_{i>j}p_i,\qquad w=p_j^2,\qquad u_j=p_{j+1}^{5/8}.
\]
By \eqref{eq:hierarchy-assumptions}, $q_j\le2p_{j+1}\le u_j$
for large $j$. We claim that $E_h(u_j,w)/g\to0$ and
$h^{-1}F(u_j)\to0$. Indeed, using $g\ge p_j^{1/4}$,
$h\le p_j^{1/3}$, and the monotonicity of
$h^{-1}e^{-p_j^{1/2}/(16h^2)}$ on this interval for small $p_j$, we obtain
\begin{align*}
 \frac{e^{-g^2/(16h^2)}}{hwg}
 &\le p_j^{-31/12}e^{-1/(16p_j^{1/6})}\longrightarrow0,\\
 \frac{u_j}{hwg}
 &\le \frac{p_{j+1}^{7/24}}{p_j^{9/4}}
 \le p_j^{1/12}\longrightarrow0,\\
 h^{-1}F(u_j)
 &\le p_{j+1}^{7/24}\sqrt{\log(e/p_{j+1}^{5/8})}
 \longrightarrow0.
\end{align*}
For the mean-field law the selected masses are at least $p_j\ge w$
and the omitted mass is $q_j\le u_j$. Hence the first exit is
excluded, and the total average maximum displacement is bounded by
\[
 d_h:=E_h(u_j,w)+C_{d,\kappa}h^{-1}F(u_j)\longrightarrow0.
\]

For the empirical law write $\widehat q_{j,N}=N^{-1}\sum_{i=1}^N
\one_{\{X_i^0\notin\{a_1,\ldots,a_j\}\}}$.
Let $\mathcal A_{j,N}$ be the event that every occupied point
among $a_1,\ldots,a_j$ has empirical mass at least $w$.
If $Np_j^2\le1$, this event holds deterministically. Otherwise,
$Np_j>\sqrt N$ and $j\le1/p_j<\sqrt N$. For large $j$ we have
$w\le p_j/2$. Conditional on any single observation, the remaining
$N-1$ observations are independent, and the binomial lower-tail bound
therefore gives, for a numerical $c>0$ and sufficiently large $N$,
\[
 \PP(\mathcal A_{j,N}^c\mid X_i^0)\le j e^{-cNp_j}
 \le\sqrt N e^{-c\sqrt N}\quad\text{almost surely},
 \qquad 1\le i\le N.
\]
In fact, for $N\ge4$, $Np_k/2\le2(N-1)p_k/3$ for each
$k\le j$, so the estimate follows by applying the lower-tail
bound to the number of the other observations at $a_k$ and summing.
The same bound holds unconditionally and is summable in $N$.
On $\mathcal A_{j,N}\cap\{\widehat q_{j,N}\le u_j\}$, the
first-exit estimate gives an average maximum displacement at most $d_h$.
On $\{\widehat q_{j,N}>u_j\}$ we use the universal bound
$C_{d,\kappa}/h$ from \eqref{eq:drift-path-moments}.
On $\mathcal A_{j,N}^c$ we instead use convex-hull invariance,
which bounds the average maximum displacement by $2\sum_i|X_i^0|$.
Thus, with $D_N=N^{-1}\sum_i\sup_r|X_i^N(r)-X_i^0|$, we have
\begin{align*}
 \E D_N
 &\le d_h+\frac{C_{d,\kappa}q_j}{hu_j}
        +2m_1(\rho_0)N^{3/2}e^{-c\sqrt N}\\
 &\le d_h+C_{d,\kappa}p_{j+1}^{1/24}
        +2m_1(\rho_0)N^{3/2}e^{-c\sqrt N}\longrightarrow0.
\end{align*}
Here we used Markov's inequality and $h>p_{j+1}^{1/3}$.
In particular, for every $\varepsilon>0$ and small enough $h$
that $d_h<\varepsilon$,
\begin{equation}\label{eq:hierarchy-prob}
 \PP(D_N>\varepsilon)
 \le\sqrt N e^{-c\sqrt N}+q_j/u_j.
\end{equation}

To prove almost-sure convergence without a restriction on the
rate at which $j(h_N)$ increases, fix $j$ and consider the
empirical frequencies $\widehat q_{j,n}$ for all $n\ge1$ from
one infinite sample. They form a nonnegative reverse martingale
with respect to the decreasing filtration generated by the sum of
 the first $n$ indicators and the indicators after index $n$.
Indeed, conditional exchangeability gives
$\E[\widehat q_{j,n}\mid\mathcal F_{n+1}]=\widehat q_{j,n+1}$.
Applying the nonnegative martingale maximal inequality to the
reversed finite sequence $n=K,K-1,\ldots,1$ and letting $K\to\infty$ gives
\[
 \PP\left(\sup_{n\ge1}\widehat q_{j,n}>u_j\right)
 \le q_j/u_j\le2p_{j+1}^{3/8}.
\]
The series of the last bounds converges by
$p_{j+1}\le p_j^8$ for sufficiently large $j$ and $p_j\le1/j$.
By Borel--Cantelli, almost surely, for all sufficiently large $j$,
$\widehat q_{j,n}\le u_j$ for every $n$. The summable bound for
$\mathcal A_{j(h_N),N}^c$ likewise excludes these events for all
sufficiently large $N$. Thus $D_N\le d_{h_N}$ eventually almost
surely. Equation~\eqref{eq:sep-triangle} and the empirical $W_1$
law give the asserted convergence of $E_{\mathfrak a,N}$.
The triangle inequality for the two trajectories with the same
initial position and exchangeability give $\mathcal D_{\mathfrak a,N}\to0$.

Finally, given distinct points $a_j$, recursively choose positive
numbers $v_j\le g_j^4$ for $j\ge2$, with
$v_j(1+|a_j|)\le2^{-j-2}$ and $v_{j+1}\le v_j^8$.
Set $p_j=v_j$ for $j\ge2$ and $p_1=1-\sum_{j\ge2}v_j$.
These weights have the required ordering, sum one, have finite first
moment and satisfy \eqref{eq:hierarchy-assumptions} for $j\ge2$.
\end{proof}

The next criterion controls the mass outside a finite subset inside
a bounded spatial region. Unlike the preceding theorem, it does not
impose a prescribed ordering on the atom masses.
Write \(L_h=\log(e/h)\) for \(0<h<1\), and use \(+\infty\) for the
minimum over an empty set of pairwise distances.
\begin{theorem}\label{thm:finite-sites}
Let $\rho_0\in\Pone(\R^d)$ and, for each sufficiently small $h$, let $S_h$ be finite, of cardinality $M_h$ and minimum distance truncated at one $g_h=\min(1,\min_{a\ne b\in S_h}|a-b|)$. Let $R_h>0$ and suppose $hR_h/\sqrt{L_h}\to\infty$. Assume one of the following two sets of conditions.
\begin{enumerate}[label=(\roman*)]
\item $d=1$, $S_h\subset[-2R_h,2R_h]$, and $\epsilon_h=\rho_0([-2R_h,2R_h]\setminus S_h)$.
\item $S_h\subset\overline B(0,R_h)$, $\Delta_h>0$, $\epsilon_h=\rho_0(B(0,R_h+\Delta_h)\setminus S_h)$, and $h^2\Delta_h^2/((M_h+1)L_h)\to\infty$.
\end{enumerate}
In both cases put
\begin{equation}\label{eq:finite-sites-B}
 B_h=\min\{g_h^2/(64h^2),\tfrac12\log(1/\epsilon_h)\},\qquad B_h/((M_h+1)L_h)\to\infty,
\end{equation}
where $\log(1/0)=+\infty$. Then, for each fixed $\kappa>0$, at constant bandwidth and
$s_{\mathfrak a}\le\kappa$,
\[
 \int_\Lambda\sup_r|X_h(r)-X^0|\,\dd\lambda\longrightarrow0,\qquad
 \E\frac1N\sum_{i=1}^N\sup_r
       |X_{\mathfrak a,i}^{N}(r)-X_i^0|\longrightarrow0
       \quad(h=h_N\to0).
\]
The empirical initialization is i.i.d.\ from $\rho_0$.
Consequently $\mathcal E_{\mathfrak a,N}+\mathcal D_{\mathfrak a,N}\to0$.
\end{theorem}
\begin{proof}
We use a first-exit argument in both time models. In case (ii) replace \(B_h\) by
\(\min\{B_h,\sqrt{(M_h+1)L_h h^2\Delta_h^2}\}\).
Both terms divided by \((M_h+1)L_h\) tend to infinity, and the
new \(B_h\) satisfies \(B_h/(h^2\Delta_h^2)\to0\).
Suppress the subscript \(h\). Let \(\widehat\epsilon\) be the
initial mass outside $S$ in $[-2R,2R]$ in case (i) and in
$B(0,R+\Delta)$ in case (ii), equal
to \(\epsilon\) for the mean-field system and of mean \(\epsilon\)
for the sample. Since \(\epsilon\le e^{-2B}\), Markov's inequality gives
\begin{equation}\label{eq:finite-sites-event}
 \PP(\widehat\epsilon>e^{-3B/2})\le e^{-B/2}.
\end{equation}
On $\{\widehat\epsilon\le e^{-3B/2}\}$, denote the initial mass at each
$a\in S$ by $p(a)$. The numbers $-\log p(a)$ belonging to $[5L_h,B]$ for $p(a)>0$,
together with its endpoints, partition that interval into at most
$M+1$ subintervals. The middle half of a longest such interval, $[b_-,b_+]$, has length at least $\ell=(B-5L_h)/(2(M+1))$. Put $w=e^{-b_-}$. Set $S^+=\{a\in S:p(a)\ge w\}$. Since $b_->5L_h$,
all points of $S$ with mass at least $h^5$ belong to $S^+$.
The interval $[b_-,b_+]$ contains no value $-\log p(a)$,
so each point of $S\setminus S^+$ has mass at most $we^{-\ell}$. The initial mass outside $S^+$ in the respective region is at most $Mwe^{-\ell}+\widehat\epsilon$.

In case (ii), consider the evolution before the first time or
index at which a trajectory starting in $S^+$ moves by $g/4$
or more. At each of these trajectories the denominator is at
least $w$, and trajectories starting at distinct points of $S^+$
are at distance at least $g/2$. The initial mass in
$B(0,R+\Delta)\setminus S^+$ is at most $Mwe^{-\ell}+\widehat\epsilon$. Exterior labels which approach within $\Delta/2$ of any site of $S^+$ have maximum path length at least $\Delta/2-g/4\ge \Delta/3$ for small $h$ (because $h\Delta/\sqrt{(M+1)L_h}\to\infty$). By \eqref{eq:travel} their total mass is at most $C e^{-c_\kappa h^2\Delta^2}$. Before the first exit, the remaining trajectories starting outside $B(0,R+\Delta)$ stay at distance at least $\Delta/2$ from the trajectories starting in $S^+$. Using $rK_h(r)\le Ch e^{-r^2/(4h^2)}$ in the numerator gives the accumulated displacement estimate through a first exit,
\begin{align}\label{eq:annular-margin}
 E_h^{(ii)}\le\frac{C_\kappa}{h}\big[&e^{B-g^2/(16h^2)}+Me^{-\ell}+e^{-B/2}\notag\\
 &+e^B(e^{-c_\kappa h^2\Delta^2}+e^{-\Delta^2/(16h^2)})\big].
\end{align}
The bound applies through the first exit by integrating the speed in
continuous time or summing the increments, including the increment
reaching the exit, in discrete time. The bound on the mass of these exterior labels uses their full
path lengths, so it does not require the displacement bound
for trajectories starting in $S^+$ to hold after the first exit. Since $B/L_h,\ell/L_h\to\infty$,
$B\le g^2/(64h^2)\le1/(64h^2)$, and
$B/((M+1)L_h)\to\infty$, we have $M=O(h^{-2})$.
Also $B/(h^2\Delta^2)\to0$, so every term on the right of
\eqref{eq:annular-margin} is $o(h^m)$ for every fixed $m>0$.
As $g\ge8h\sqrt B$, this bound is less than $g/4$ for small $h$,
excluding the first exit.

In case (i) fix \(a\in S\cap[-R,R]\) with \(p(a)\ge h^5\).
For \(\sigma\in\{-1,1\}\) let \(b_\sigma\) be the closest site of
\(S^+\) strictly in direction \(\sigma\) from \(a\), if there is one.
Write $X(r,c)$ for the trajectory starting at an occupied point $c$.
Stop at the first time or discrete index at which either
\[
 |X(r,a)-a|\ge g/4
 \quad\text{or}\quad
 \sigma\big(b_\sigma-X(r,b_\sigma)\big)\ge g/4
\]
for a present neighbor. Before that index, order preservation
and the two bounds give
\(\sigma(X(r,b_\sigma)-X(r,a))\ge g/2\).
At $x=X(r,a)$, a point $y$ contributes positively to
the displacement in direction $\sigma$ only if $\sigma(y-x)>0$.
Positions at or beyond \(X(r,b_\sigma)\) on that side are separated by
\(g/2\). The intervening points started strictly between the two
sites, by order preservation, and have total mass at most
\(Mwe^{-\ell}+\widehat\epsilon\).
At the neighbor use direction \(-\sigma\): points at or beyond
\(X(r,a)\) are separated by the same distance, and the same
intervening mass is the only possible contribution at smaller
distances. In either case the denominator is at least
\(w\ge e^{-B}\). Thus, for the corresponding pair
\((x,\omega)=(X(r,a),\sigma)\) or
\((X(r,b_\sigma),-\sigma)\),
\[
 (\omega b_{h,\mu_r}(x))_+
 \le \frac1w\int(\omega(y-x))_+ K_h(x-y)\,\dd\mu_r(y)
 \le Ch[e^{B-g^2/(16h^2)}+Me^{-\ell}+e^{-B/2}].
\]
This bounds the positive part of the corresponding signed velocity,
and in discrete time the positive part of the increment after
multiplication by $\eta_k$, including the increment reaching the exit.

If $b_\sigma$ does not exist, every initial point of
$[-2R,2R]$ strictly on that side of $a$ lies outside $S^+$. Any exterior
label within \(R/2\) of the target while it remains within
\(g/4\) of \(a\) has traveled at least \(R/2-g/4\ge R/3\)
for small \(h\). By \eqref{eq:travel} those labels have mass
at most \(Ce^{-c_\kappa h^2R^2}\); the remaining trajectories starting outside $[-2R,2R]$
contribute at most \(Ch e^{-R^2/(16h^2)}\) to the numerator.
For these two exterior terms use the lower bound for the denominator \(h^5\)
at $X(r,a)$.
Since $T_{\mathfrak a}\le\kappa h^{-2}$, integration or summation
of these signed bounds gives
\begin{equation}\label{eq:line-sites-margin}
 E_h^{(i)}\le C_\kappa h^{-1}
 [e^{B-g^2/(16h^2)}+Me^{-\ell}+e^{-B/2}]
 +C_\kappa h^{-6}
 [e^{-c_\kappa h^2R^2}+e^{-R^2/(16h^2)}].
\end{equation}
This is $o(h^m)$ for each fixed $m>0$. Since $g\ge8h\sqrt B$,
the stopping condition is never reached.

In either case let \(e_h\) be the upper bound from
\eqref{eq:line-sites-margin} or \eqref{eq:annular-margin},
as applicable. It bounds the maximum displacement of each trajectory starting at a point of $S\cap[-R,R]$ of mass at least $h^5$ (in case (ii), every trajectory starting in $S^+$).
On \(\{\widehat\epsilon\le e^{-3B/2}\}\) the remaining mass \(q\) is at most
\(Mh^5+\widehat\epsilon+\lambda\{|X^0|\ge R\}\).
Equation~\eqref{eq:travel} bounds the integral of the maximum displacement over these remaining labels by \(C_\kappa h^{-1}F(q)\).
For the sample, let \(\widetilde q=q\) on \(\{\widehat\epsilon\le e^{-3B/2}\}\) and \(\widetilde q=0\) otherwise.
Since \(F(0)=0\), Jensen's inequality gives
\(\E F(\widetilde q)\le F(\E\widetilde q)\). The expected interior omitted mass is
\(\epsilon\), and the expected exterior mass is at most \(m_1/R\),
where \(m_1=m_1(\rho_0)\). On \(\{\widehat\epsilon>e^{-3B/2}\}\) the average
maximum displacement is at most \(C_\kappa/h\). Thus the following bound
holds for the sample and, without the expectation and last term,
for the mean-field system:
\begin{equation}\label{eq:finite-sites-final}
 \E\int\sup_r|X(r)-X^0|\,\dd\lambda
 \le e_h+C_\kappa h^{-1}F(\min(1,Mh^5+\epsilon+m_1/R))
                  +C_\kappa h^{-1}e^{-B/2}.
\end{equation}
Here \(Mh^5=O(h^3)\) and \(\epsilon\le e^{-2B}\).
If \(m_1>0\), write \(R=A_h\sqrt{L_h}/h\) with \(A_h\to\infty\).
Then for small \(h\)
\[
 h^{-1}F(m_1/R)
 =\frac{m_1}{A_h\sqrt{L_h}}
        \sqrt{\log\!\left(e A_h\sqrt{L_h}/(m_1h)\right)}
 \longrightarrow0,
\]
using \(\log A_h/A_h^2\to0\). The exterior term is zero when
\(m_1=0\). The other terms tend to zero by
\(e_h=o(h^m)\) for every \(m>0\), \(B/L_h\to\infty\), and the
subadditivity of the increasing concave function \(F\).
Equation~\eqref{eq:sep-triangle} proves convergence in mean.
The same displacement estimates applied to trajectories with the same
initial value, together with exchangeability, give
$\mathcal D_{\mathfrak a,N}\to0$.
\end{proof}

\begin{remark}\label{rem:finite-sites-examples}
On the line let \(\nu\in\Pone(\R)\) be supported on \(\mathbb Z\).
Enumerate the dyadic points in \([-k,k]\) of mesh \(2^{-k}\),
successively for \(k=1,2,\ldots\), omitting integer points and
repetitions. Give the resulting sequence \(b_j\) normalized
weights proportional to \(\exp(-e^j)\), and call the law \(\zeta\).
For \(0<p<1\), the law \((1-p)\nu+p\zeta\) has full support.
If the first \(m\) sites reach stage \(k\), their mutual distances
and distances from \(\mathbb Z\) are at least \(2^{-k}\ge c/(1+m)\):
for \(k\ge2\), the preceding stage contains at least \(c2^{k-1}\)
sites, and \(k=1\) is covered by decreasing \(c\).
Their radii are at most \(C\log(e+m)\).
Set \(m=\lceil3L_h\rceil\), \(R=h^{-1}L_h\), and let \(S_h\)
contain these sites and the integers in \([-2R,2R]\). Then
\begin{gather*}
 \epsilon_h\le Ce^{-e^m},\qquad g_h\ge c/(1+m),\qquad
 M_h\le Ch^{-1}L_h,\qquad B_h\ge ch^{-2}L_h^{-2},\\
 \frac{B_h}{(M_h+1)L_h}\ge ch^{-1}L_h^{-4}\longrightarrow\infty.
\end{gather*}
Thus Theorem~\ref{thm:finite-sites}(i) applies.

For \(d\ge2\), instead let \(\nu\in\Pone(\R^d)\) be carried by
the original sites \(a_j=j^P u_j\), where \(P\ge3\) is an integer
and each \(u_j\) is a coordinate unit vector, with arbitrary
first-moment weights. Enumerate the dyadic grids in \([-k,k]^d\),
omitting integer lattice points and repetitions, and give them
the same added weights to form \(\zeta\). Use the mixture
\((1-p)\nu+p\zeta\). Choose \(2/(2P-3)<\alpha<2\), and put
\[
 n=\lfloor h^{-\alpha}\rfloor,\qquad R=n^P,\qquad
 \Delta=((n+1)^P-n^P)/2.
\]
Let \(S\) consist of the first \(n\) original sites and first
\(m=\lceil3L_h\rceil\) added sites. No omitted point of the original support belongs to
$B(0,R+\Delta)$, \(g\ge c/L_h\), \(M=O(h^{-\alpha}+L_h)\), and
\[
 \frac{B}{(M+1)L_h}\ge ch^{\alpha-2}L_h^{-3}\longrightarrow\infty,
 \qquad
 \frac{h^2\Delta^2}{(M+1)L_h}
 \ge\frac{ch^{2-\alpha(2P-3)}}{L_h}\longrightarrow\infty.
\]
Theorem~\ref{thm:finite-sites}(ii) therefore applies. The added
law has finite first moment, since its \(j\)-th radius is
\(O(\log(e+j))\), and the resulting support is \(\R^d\).
In both constructions the weights on the original discrete support
are arbitrary, subject only to the finite first-moment condition.
\end{remark}

\begin{remark}\label{rem:atomic-core}
The conclusion of Theorem~\ref{thm:finite-sites}(i) remains valid
if, for a fixed interval $[a,b]$, $a<b$, the restriction
$\rho_0|_{[a,b]}$ is purely atomic with positive masses at
both endpoints, $S_h\cap[a,b]=\{a,b\}$, and
\[
 \epsilon_h=\rho_0([-2R_h,2R_h]\setminus(S_h\cup[a,b])).
\]
All other hypotheses are unchanged.

Fix $\delta>0$ and choose a finite set $J$ of atoms in
$[a,b]$, containing $a,b$, such that
\[
 \rho_0([a,b]\setminus J)\le\delta,
 \qquad
 p_*:=\min_{z\in J}\rho_0\{z\}>0.
\]
Let
\[
 \mathcal A_N=
 \bigcap_{z\in J}
 \left\{\mu_0^N\{z\}\ge\tfrac12\rho_0\{z\}\right\}.
\]
Conditioning on any one observation and applying the binomial
lower-tail bound to the remaining $N-1$ observations gives,
for sufficiently large $N$,
\[
 \sup_{x\in\R}
 \PP(\mathcal A_N^c\mid X_i^0=x)\le C_J e^{-c_JN}.
\]
By convex-hull invariance,
\begin{align*}
 \E\left[\one_{\mathcal A_N^c}
          \frac1N\sum_i D_{X_i^N}\right]
 &\le 2\sum_i\E\left[
          |X_i^0|\one_{\mathcal A_N^c}\right]\\
 &\le C_JNe^{-c_JN}m_1(\rho_0).
\end{align*}

We first consider trajectories starting outside $[a,b]$.
Use the notation of the proof of
Theorem~\ref{thm:finite-sites}(i), with $\widehat\epsilon$
defined using the modified omitted set.
On $\mathcal A_N\cap\{\widehat\epsilon\le e^{-3B/2}\}$,
both endpoints belong to $S^+$ for sufficiently small $h$.

Let $x_0\in S^+\cap[-R,R]$ lie outside $[a,b]$ and have
initial mass at least $h^5$. If $b_\sigma$ is its nearest
retained neighbor in direction $\sigma\in\{-1,1\}$, then
the open interval between $x_0$ and $b_\sigma$ is disjoint
from $[a,b]$. Hence the initial mass strictly between
these sites is at most
\[
 Mw e^{-\ell}+\widehat\epsilon.
\]
By order preservation, before the joint stopping time
in the proof of Theorem~\ref{thm:finite-sites}(i),
all positively contributing points outside this intervening
group are at distance at least $g_h/2$ from the corresponding
target. If no retained neighbor exists in direction $\sigma$,
then $[a,b]$ lies on the opposite side of $x_0$.

Thus the signed drift estimates in that proof remain valid,
and \eqref{eq:line-sites-margin} excludes the first exit.
Applying the discarded-label estimate only to labels
starting outside $[a,b]$, we obtain
\begin{align*}
 &\E\left[\one_{\mathcal A_N}
       \frac1N\sum_{i:X_i^0\notin[a,b]}D_{X_i^N}\right]\\
 &\quad\le e_h+
 C_\kappa h^{-1}
 F\left(\min\{1,M_hh^5+\epsilon_h+m_1(\rho_0)/R_h\}\right)
 +C_\kappa h^{-1}e^{-B_h/2},
\end{align*}
where $e_h$ is the bound in \eqref{eq:line-sites-margin}.
The right-hand side tends to zero by the argument following
\eqref{eq:finite-sites-final}.

For labels starting in $[a,b]$, order preservation and
Lemma~\ref{lem:pin} give, on $\mathcal A_N$,
\[
 X_i^N(r)\in[a-Ch^{1/4},b+Ch^{1/4}]
 \qquad(X_i^0\in[a,b],\ r\in I_{\mathfrak a}),
\]
where $C$ depends on $\kappa$ and the original endpoint
masses. In particular, their maximum displacements are
uniformly bounded. Moreover, for $X_i^0\in J$,
Lemma~\ref{lem:pin} gives
\[
 D_{X_i^N}\le C_\kappa(p_*/2)^{-3}h^{1/4}.
\]
Consequently,
\begin{align*}
 &\E\left[\one_{\mathcal A_N}
       \frac1N\sum_{i:X_i^0\in[a,b]}D_{X_i^N}\right]\\
 &\quad\le C_\kappa(p_*/2)^{-3}h^{1/4}
       +C\E\mu_0^N([a,b]\setminus J)\\
 &\quad\le C_\kappa(p_*/2)^{-3}h^{1/4}+C\delta.
\end{align*}
Combining the estimates and letting $N\to\infty$ with
$h=h_N\to0$, we obtain
\[
 \limsup_{N\to\infty}\E\frac1N\sum_i D_{X_i^N}
 \le C\delta.
\]
Since $\delta>0$ is arbitrary and $C$ is independent of
$\delta$, the expected average displacement tends to zero.

For the mean-field system the same estimates apply with
the original atomic masses and $\widehat\epsilon=\epsilon_h$.
The deterministic average displacement therefore also tends
to zero. Equation~\eqref{eq:sep-triangle} and exchangeability
give
\[
 \mathcal E_{\mathfrak a,N}+\mathcal D_{\mathfrak a,N}
 \longrightarrow0.
\]

For example, $\rho_0$ may be any purely atomic probability
measure carried by $[0,1]\cup\mathbb Z$, with finite first
moment and positive masses at $0$ and $1$. Indeed, taking
$R_h=h^{-1}L_h$ and
$S_h=\mathbb Z\cap[-2R_h,2R_h]$, we have
\[
 \epsilon_h=0,\qquad g_h=1,\qquad
 M_h=O(h^{-1}L_h),\qquad B_h=\frac1{64h^2},
\]
and hence
\[
 \frac{B_h}{(M_h+1)L_h}
 \ge \frac{c}{hL_h^2}\longrightarrow\infty.
\]
\end{remark}

\subsection{Confinement of interval components and atoms}
A probability measure on $\R$ has \emph{separated partitions} if, for every
$\delta>0$, it is carried by finitely many disjoint closed intervals of
positive mass, maximum diameter $D\le\delta$ and mutual distances
strictly greater than $D$. For example, the level-$n$ intervals of an
equal-ratio Cantor construction with ratio $a<1/3$ have diameter $a^n$
and minimum gap $(1-2a)a^{n-1}>a^n$.

Let $J\subset\Lambda$ have positive mass, let $u$ be a unit vector, and
suppose $M_J(u)=\operatorname*{ess\,sup}_{a\in J}u\cdot X(a)<\infty$.
For the discrete update $x^+=x+\eta b_{h,\mu}(x)$, $x=X(a)$,
$a\in J$, we have almost everywhere
\begin{align*}
 u\cdot x^+-M_J(u)
 &=(1-\eta)(u\cdot x-M_J(u))\\
 &\quad+\frac{\eta}{Z_{h,\mu}(x)}
 \int_\Lambda (u\cdot X(b)-M_J(u))K_h(x-X(b))\,\dd\lambda(b).
\end{align*}
The first term and the integral over $J$ are nonpositive. Thus
\begin{equation}\label{eq:group-extremum}
 u\cdot x^+-M_J(u)\le\frac{\eta}{Z_{h,\mu}(x)}
 \int_{J^c}(u\cdot X(b)-M_J(u))_+K_h(x-X(b))\,\dd\lambda(b).
\end{equation}
Let $M_J^+(u)$ be the essential supremum after the update.
If the positive contributions on the right occur only at distances
$|X(b)-x|\ge D_0\ge h$ and $Z_{h,\mu}(x)\ge w>0$ throughout $J$, then
\[
 M_J^+(u)-M_J(u)\le \eta w^{-1}D_0e^{-D_0^2/(2h^2)},
\]
since $v\mapsto ve^{-v^2/(2h^2)}$ is decreasing on $[h,\infty)$.
Replacing $u$ by $-u$ gives the corresponding minimum estimate.

On the line, the same bound holds for the outward velocities of the
extrema of a bounded initial group in continuous time, without $\eta$.
Indeed, for a fixed law curve the characteristic flow is continuous
and order-preserving, by the local Lipschitz estimates in the proof of
Theorem~\ref{thm:euler}. The linear growth estimate
$|b_{h,\mu}(x)|\le |x|+m_1(\mu)$ (see the proof of
Corollary~\ref{cor:local-drift}) ensures that the characteristics
starting at the initial essential extrema exist on the finite interval.
Their values equal the evolving essential extrema, by continuity and
order preservation. At either extremum $x$, with outward sign
$\sigma\in\{-1,1\}$,
\[
 (\sigma b_{h,\mu}(x))_+
 \le \frac{1}{Z_{h,\mu}(x)}
 \int_{\R}(\sigma(y-x))_+K_h(x-y)\,\dd\mu_{J^c}(y),
 \qquad \mu_{J^c}=X_\#(\lambda|_{J^c}).
\]
Here and below a first-exit estimate is integrated up to the hitting
time in continuous time, and summed over all steps before the exit
index in discrete time (including the step reaching that index).

\begin{theorem}\label{thm:guarded}
Let $\rho_0\in\Pone(\R)$ be of the form
\[
 \rho_0=\sum_{j\in\mathbb Z}(q_j\delta_{4j}+m_j\nu_j),
 \qquad q_j,m_j>0,
\]
where $\nu_j$ are Borel probability measures with
$\supp\nu_j\subset[4j+3/2,4j+5/2]$ and $\sum_j(q_j+m_j)=1$. Put
\[
 \ell_j=\log\frac{1}{\min(q_{j-1},m_{j-1},q_j,m_j,q_{j+1})}.
\]
Suppose
\begin{equation}\label{eq:guarded-summability}
 \sum_j(q_j+m_j)(1+\ell_j)^\theta<\infty\qquad\text{for some }\theta>1/2,
\end{equation}
and each $\nu_j$ is purely atomic or has separated partitions. Then at constant bandwidth $h\downarrow0$ with
$s_{\mathfrak a}\le\kappa$, the mean-field system satisfies
$\int_\Lambda\sup_{r\in I_{\mathfrak a}}|X_r-X^0|\,\dd\lambda\to0$.
For i.i.d.\ initialization and every deterministic sequence of such
schedules with $h=h_N\to0$,
\[
 \frac1N\sum_{i=1}^N\sup_{r\in I_{\mathfrak a}}|X_i^N(r)-X_i^0|
 \longrightarrow0\quad\text{in }L^1\text{ and almost surely}.
\]
Consequently $E_{\mathfrak a,N}\to0$ in $L^1$ and almost surely,
and $\mathcal D_{\mathfrak a,N}\to0$, in both models. The same conclusion holds for
\begin{equation}\label{eq:core-tail-guarded}
 \rho_0=p_0\nu+\sum_{j\ge3}p_j\delta_j,\qquad \supp\nu\subset[0,1],\quad p_0>0,\quad p_j\asymp j^{-q},\quad q>2,
\end{equation}
where $\nu$ is a probability measure, $p_0+\sum_{j\ge3}p_j=1$,
and $\nu$ is purely atomic or has separated partitions.
\end{theorem}
\begin{proof}
Write $\beta=h^{-2}$ and fix $a_0=1/16$. We first establish confinement
of the initial interval and singleton groups, then estimate the motion
within them. Throughout the proof $D_X=\sup_r|X(r)-X^0|$.

\smallskip
\noindent\textit{Confinement of groups.}
If a group of mass at least $w$ and initial diameter at most $D$
remains in its $a_0$-enlargement, then at its positions
\[
 Z_{h,\mu}(x)\ge w e^{-(D+2a_0)^2/(2h^2)}.
\]
If all exterior contributions to an outward extremum are at distance
at least $d_1>D+2a_0$, the preceding extremum estimate gives the
accumulated outward bound
\[
 \kappa\beta d_1 w^{-1}
 e^{-[d_1^2-(D+2a_0)^2]\beta/2}.
\]
For a singleton group one may replace $D+2a_0$ by zero in this bound.

For the first family put $b_j=4j$, $I_j=[4j+3/2,4j+5/2]$ and $g=3/2$.
For a fixed $j$, stop at the first outward excursion of size $a_0$
of either endpoint of $I_{j-1}$ or $I_j$, of $b_j$, of $b_{j-1}$
to the right, or of $b_{j+1}$ to the left. Order preservation implies
that the exterior points contributing to each of these excursions
lie at or beyond the facing extremum of the adjacent group. Before
the stop the relevant distances are at least $g-2a_0$. Since
$g-2a_0>1+2a_0$, if all five groups have mass at least $w$, every
specified excursion is bounded through the stop by
\begin{equation}\label{eq:guarded-margin}
 E_h(w)=C_\kappa\beta w^{-1}e^{-c_0\beta},
 \qquad c_0=\tfrac12[(g-2a_0)^2-(1+2a_0)^2]>0.
\end{equation}
If $E_h(w)<a_0$, the stop cannot occur. In particular, the labels in
$I_j$ have $D_X\le1+E_h(w)$ and remain separated from all other initial
groups by at least $g-2a_0$; the atom at $b_j$ has $D_X\le E_h(w)$.

For \eqref{eq:core-tail-guarded}, use the right extremum of the core
$[0,1]$, both excursions of site $3$, and the left excursion of site $4$.
The left extremum of the core cannot decrease, by order preservation
and convex-hull invariance. The two relevant gaps before the stop
are at least $2-2a_0$ and $1-2a_0$. For each site $j\ge4$ use both
its excursions and the facing excursions of its two neighbors.
Consequently \eqref{eq:guarded-margin} holds also for this family,
after decreasing $c_0$ to be at most
\[
 \tfrac12[(2-2a_0)^2-(1+2a_0)^2],\qquad (1-2a_0)^2/2.
\]

\smallskip
\noindent\textit{Choice of groups and empirical masses.}
Fix $B>32$ and $0<a<\min(c_0/2,1/(4B))$.
In the first family retain $b_j,I_j$ for $j\in J_h:=\{j:\ell_j\le a\beta\}$.
Every group required in their confinement estimates has mass at least
$e^{-a\beta}$, and the omitted mass satisfies
\begin{equation}\label{eq:guarded-tail}
 Q_h=\sum_{j\notin J_h}(q_j+m_j)
 \le (a\beta)^{-\theta}\sum_j(q_j+m_j)(1+\ell_j)^\theta
 \le Ch^{2\theta}.
\end{equation}
For the second family retain the core and the sites $3\le j\le
J=\lfloor e^{a\beta/q}\rfloor$. Including the site $J+1$, all required
masses are at least $ce^{-a\beta}$, while $Q_h\le CJ^{1-q}$.
Thus in either family, with $w_h=ce^{-a\beta}$ for a suitable fixed $c>0$,
\[
 E_h(w_h/2)=o(1),\qquad h^{-1}F(Q_h)=o(1).
\]
The second limit follows from $\theta>1/2$ in the first family and
exponential decay of $Q_h$ in $\beta$ in the second. By \eqref{eq:travel},
the omitted mean-field labels contribute at most $C_\kappa h^{-1}F(Q_h)$
to the average displacement.

For the sample, first suppose $\beta\le B\log N$. Let $\mathcal H_N$
be the event that every required group has empirical mass at least
half its true mass. There are at most $w_h^{-1}$ such groups, so
\[
 \PP(\mathcal H_N^c)\le w_h^{-1}e^{-Nw_h/8}
 \le CN^{1/4}e^{-cN^{3/4}}.
\]
On $\mathcal H_N$ the retained groups satisfy the confinement bounds
with $w_h/2$. If $\widehat Q_h$ is the empirical omitted mass, then
\begin{align*}
 \E[h^{-1}F(\widehat Q_h)]&\le h^{-1}F(Q_h)=o(1),\\
 \PP(\widehat Q_h>Q_h+N^{-1/4})&\le e^{-2\sqrt N}.
\end{align*}
On $\{\widehat Q_h\le Q_h+N^{-1/4}\}$, \eqref{eq:F-subadditivity} gives
\[
 h^{-1}F(\widehat Q_h)
 \le h^{-1}F(Q_h)+\sqrt{B\log N}F(N^{-1/4})=o(1).
\]
On $\mathcal H_N^c$ the full average displacement contributes at most
$C_\kappa\sqrt{B\log N}\,\PP(\mathcal H_N^c)=o(1)$ in expectation,
by \eqref{eq:travel}. Both exceptional probabilities are summable.

If $\beta>B\log N$, retain all occupied empirical groups. Before
any exit from their $1/4$-enlargements, the distance between distinct
groups is at least $1/2$ and $Z_{h,\mu}\ge1/N$ at particle positions.
The accumulated outward excursion is bounded by
\[
 \delta_{h,N}=C_\kappa N\beta e^{-\beta/8}
 \le C_\kappa N^{1-B/16}=o(1).
\]
This excludes an exit for large $N$. In this range there is no omitted
mass or exceptional event. The retained intervals in all cases have
$D_X\le1+o(1)$ and are at distance at least $1-2a_0$ from the exterior
for sufficiently small $h$ and large $N$.

\smallskip
\noindent\textit{Motion within the intervals.}
Let $S$ be the closure of the atoms of $\rho_0$. On the retained labels
with $X^0\in S$, the displacement satisfies $D_X\le2\min(1,D_X)$
for sufficiently small $h$. Proposition~\ref{thm:rankgaps} therefore
makes their average displacement tend to zero, deterministically in
the mean-field system and in mean and almost surely on the confinement
events for the sample. This includes the singleton groups and all
purely atomic interval components.

Fix $0<\varepsilon<1/4$. Select finitely many of the interval components
that are not purely atomic (and hence have separated partitions), with
remaining total mass at most $\varepsilon$. In the second family only
the core can be such a component. If the selection is nonempty, all
selected components are retained for sufficiently small $h$ (and
large $N$ on the confinement events). In each selected component
choose a separated partition with maximum diameter $D\le\varepsilon$
and gap $g'>D$, and choose $a'>0$ such that
\[
 d_*:=\min(g'-2a',1-2a_0-a')>D+2a'.
\]
Until the first exit from the $a'$-enlargements, the subgroups are
separated by at least $g'-2a'$ and their distances to points from other
initial interval or singleton groups are at least $1-2a_0-a'$.
If $p'>0$ is the minimum mass of the finitely many partition groups,
the extremum estimate bounds each excursion by
\[
 C\kappa\beta(p'/2)^{-1}
 e^{-[d_*^2-(D+2a')^2]\beta/2}=o(1).
\]
For the mean-field system this holds directly, and for the sample it
holds provided each partition group has empirical mass at least half
its true mass. The failure probability is $O(e^{-c_\varepsilon N})$.
The bound excludes an exit and gives $D_X\le\varepsilon+o(1)$ on
these selected components. On the confinement events, the contribution
of the frequency failure to the expected displacement is
$O(e^{-c_\varepsilon N})$, since $D_X\le2$ there. The other retained components not covered by $S$ or the selected
partitions contribute at most twice the mass of the remaining
non-purely atomic components. If the selection is empty, the latter
estimate alone suffices.

Combining these estimates with the omitted-group bounds gives
\[
 \limsup_{h\downarrow0}\int D_X\,\dd\lambda\le3\varepsilon,
 \qquad
 \limsup_{N\to\infty}\E\frac1N\sum_i D_{X_i^N}\le3\varepsilon.
\]
For a fixed choice of components and partitions, Borel--Cantelli
ensures eventual validity of all empirical mass bounds almost surely.
The strong law gives convergence of the empirical mass of the
remaining fixed components to its true mass. The same estimates yield
$\limsup_N N^{-1}\sum_i D_{X_i^N}\le3\varepsilon$ almost surely.
Taking $\varepsilon=1/n$, $n\ge5$, and then $n\to\infty$ proves all
three displacement limits. The Wasserstein and coupled trajectory
assertions follow from \eqref{eq:sep-triangle} and exchangeability.
An affine line in higher dimension is invariant by
Theorem~\ref{thm:euler}.
\end{proof}
\begin{remark}
For the first family take $q_j,m_j\asymp(1+|j|)^{-p}$ with $p>2$. Then $\ell_j=O(\log(e+|j|))$, so \eqref{eq:guarded-summability} holds for every fixed $\theta>1/2$. The laws $\nu_j$ may be arbitrary countable atomic laws dense in their interval, or the separated Cantor measures described above. This gives noncompact examples with nonisolated atomic support and singular continuous components of positive mass.
\end{remark}

\begin{proof}[Proof of Theorem~\ref{cor:accumulating-intro}(ii)]
Theorem~\ref{thm:hierarchy} proves the first assertion, with convergence
in $L^1$ and almost surely.
For the second, Remark~\ref{rem:finite-sites-examples} gives
a probability measure with full support, constructed using arbitrary weights of finite first moment on
$\mathbb Z$ in dimension one, or on $j^pe_1$ in higher dimension;
Theorem~\ref{thm:finite-sites} gives convergence in mean.
For the third, the first family of Theorem~\ref{thm:guarded}
with $q_j,m_j\asymp(1+|j|)^{-p}$, $p>2$, and equal-weight
Cantor factors of ratio $a<1/3$ satisfies
$\ell_j=O(\log(e+|j|))$ and \eqref{eq:guarded-summability}.
\end{proof}

\begin{theorem}\label{thm:groups}
Let $X^0\in L^1(\lambda;\R)$ on a probability space
$(\Lambda,\lambda)$, with law $\rho_0$.
Let \(J_j\) be a finite or countable family of disjoint label sets,
of masses \(m_j>0\), whose initial positions lie in compact intervals
\(I_j=[a_j^0,b_j^0]\) with mutual distances at least \(g_0>0\).
In \(J_j\) each endpoint has label mass at least \(\alpha m_j\), where
\(\alpha>0\); a singleton interval has just one endpoint mass.
Set \(q_0=1-\sum_j m_j\), and let \(a_j(r),b_j(r)\) be the
endpoint trajectories. Let \(\tau_j\) be the first attained
step or time at which \(a_j\le a_j^0-g_0/4\) or \(b_j\ge b_j^0+g_0/4\),
with \(\inf\varnothing=+\infty\).
Define the stopped accumulated outward motion by
\[
 S(r)=\sum_jm_j\int_{[0,r)\cap[0,\tau_j)}
 \big[(-b_{h,\mu}(a_j))_++(b_{h,\mu}(b_j))_+\big]\,
    \dd\vartheta_{\mathfrak a}.
\]
The bandwidth and law in the integrand are taken at the integration
variable. In the discrete model the integral is the sum of positive
outward increments, including the step that reaches \(\tau_j\).
At terminal \(r_*=L\) or \(T\), with \(H=H_{\mathfrak a}\) and
\(E_*=\exp(-cg_0^2/h_*^2)\), one has
\[
 S(r_*)\le S_*:=C_\alpha H(E_*+q_0)e^{C_\alpha H/g_0},\qquad
 q_0+\sum_{\tau_j\le r_*}m_j\le\min\{1,q_0+4S_*/g_0\},
\]
where \(C_\alpha=C/\alpha\) and \(c,C>0\) are absolute.

Suppose \(q_0=0\) and the bandwidth is constant with
\(s_{\mathfrak a}\le\kappa\). Define
\(A_h=\sup_r|X_h(r)|\) and \(A_{N,i}=\sup_r|X_i^N(r)|\).
For the mean-field system and for any \(h_N\to0\) in the i.i.d.
sample,
\[
 \lim_{R\to\infty}\limsup_{h\downarrow0}\int A_h\one_{\{A_h>R\}}\dd\lambda=0,
 \qquad
 \lim_{R\to\infty}\limsup_{N\to\infty}
    \E\frac1N\sum_i A_{N,i}\one_{\{A_{N,i}>R\}}=0.
\]
For every fixed deterministic sequence of such schedules, one also
has almost surely
\[
 \lim_{R\to\infty}\limsup_{N\to\infty}
 \frac1N\sum_i A_{N,i}\one_{\{A_{N,i}>R\}}=0.
\]
If the initial law is carried by the closure of its atoms, then
$\int D_{X_h}\dd\lambda\to0$ and
$N^{-1}\sum_i D_{X_i^N}\to0$ in $L^1$ and almost surely. Consequently
$E_{\mathfrak a,N}\to0$ in $L^1$ and almost surely, and
$\mathcal D_{\mathfrak a,N}\to0$.
\end{theorem}
\begin{proof}
At time or step $u$, put $G(u)=\bigcup_{u<\tau_j}J_j$ and
$q(u)=1-\lambda(G(u))$. Order preservation confines each group between
its endpoint trajectories. Each exited group has accumulated at least
$g_0/4$ of outward motion at one of its endpoints. Thus, including the
exit step in discrete time,
\[
 \frac{g_0}{4}\sum_{\tau_j\le u}m_j\le S(u),
 \qquad q(u)=q_0+\sum_{\tau_j\le u}m_j
 \le\min\{1,q_0+4S(u)/g_0\}.
\]
Define the endpoint measure
\[
 \xi_u=\sum_{u<\tau_j}m_j(\delta_{a_j(u)}+\delta_{b_j(u)}).
\]
The endpoint mass hypothesis gives $\xi_u\le2\mu_u/\alpha$.
The factor two accounts for singleton groups. Internal points of each
group contribute nonpositively to its own outward motion, and points
of distinct groups in $G(u)$ are separated by at least $g_0/2$.
Write $h=h(u)$ and
\[
 L_u(x,y)=\frac{|x-y|K_h(x-y)}{Z_{h,\mu_u}(x)}.
\]
By Tonelli's theorem and \eqref{eq:columnkey},
\begin{align*}
 \dot S(u)
 &\le \int_{G(u)}\int_{|x-X_u(b)|\ge g_0/2}
       L_u(x,X_u(b))\,\dd\xi_u(x)\,\dd\lambda(b)\\
 &\quad+\int_{G(u)^c}\int L_u(x,X_u(b))\,\dd\xi_u(x)\,\dd\lambda(b)\\
 &\le \frac{C}{\alpha}h(u)
       \left[e^{-g_0^2/(32h(u)^2)}+q(u)\right]\\
 &\le C_\alpha h(u)\left(E_*+q_0+4S(u)/g_0\right).
\end{align*}
Here $\dot S$ denotes the a.e. derivative in continuous time or
$(S(k+1)-S(k))/\eta_k$ in discrete time; $c\le1/32$ in $E_*$.
The endpoint measure domination and \eqref{eq:drift-path-moments}
justify integrability of the stopped sum. Since $S(0)=0$, Gronwall's
inequality, or the discrete product bound
$\prod_k(1+C_\alpha\eta_k h_k/g_0)\le e^{C_\alpha H/g_0}$
(with an enlarged constant), proves the stated bounds for $S(r_*)$
and $q(r_*)$.

\smallskip
\noindent\textit{Mean-field tail bound.}
Suppose now $q_0=0$. Set $R_j=1+\max(|a_j^0|,|b_j^0|)$ and note that
\[
 \sum_jm_jR_j\le1+\alpha^{-1}m_1(\rho_0)<\infty.
\]
Write $A=\sup_r|X(r)|$ and $D_X=\sup_r|X(r)-X^0|$. Let $B$ be the
union of groups that exit by $r_*$. On $B^c\cap J_j$,
$A\le R_j+g_0/4$, whereas \eqref{eq:travel} gives
\[
 \int_B D_X\,\dd\lambda\le CH F(q(r_*)),\qquad
 q(r_*)\le Ch^{-1}e^{-cg_0^2/h^2+C/h}.
\]
Since $H\le\kappa/h$, this contribution tends to zero. For any
measurable set $B$ and $R>0$, $A\le |X^0|+D_X$ implies
\[
 \int_B A\one_{\{A>R\}}\,\dd\lambda
 \le2M_{\rho_0}(R/2)+2\int_B D_X\,\dd\lambda.
\]
Indeed, on $\{|X^0|\le R/2,A>R\}$ we have $A\le2D_X$.
Consequently,
\[
 \int A\one_{\{A>R\}}\,\dd\lambda
 \le\sum_j m_j(R_j+g_0/4)\one_{\{R_j+g_0/4>R\}}
 +2M_{\rho_0}(R/2)+2\int_B D_X\,\dd\lambda.
\]
Taking the upper limit as $h\downarrow0$, then $R\to\infty$, proves
the first tail assertion.

\smallskip
\noindent\textit{Empirical tail bounds.}
For the sample we use the induced group labels (sample the pairs
consisting of the initial position and group index). Since the initial
intervals are disjoint and $q_0=0$, the group is determined by the position.
Put $\beta=h^{-2}$. If $\beta\ge B_0\log N$ for sufficiently large
$B_0=B_0(g_0)$, the outward extremum estimate with $w=1/N$ gives,
up to a first exit from the $g_0/4$-enlargements of the occupied groups,
\[
 C_\kappa Nh^{-1}e^{-cg_0^2/h^2}=o(1).
\]
This excludes an exit; hence $A_{N,i}\le R_{J(i)}+g_0/4$ for every
label, where $J(i)$ is its initial group index.

If $\beta<B_0\log N$, retain the intervals of true mass $m_j\ge N^{-1/4}$.
Let $\mathcal H_N$ be the event that each retained endpoint has at least
half its true mass and each retained interval has at most twice its
true mass. The number of retained intervals is at most $N^{1/4}$, so
\[
 \PP(\mathcal H_N^c)\le CN^{1/4}e^{-c_\alpha N^{3/4}}.
\]
On this event the retained empirical endpoint fractions are at least
$\alpha/4$. The omitted true mass $q_N^0$ satisfies
\[
 q_N^0\le C_{g_0}(1+N^{1/8})N^{-1/4}
 +N^{-1/8}\sum_jm_jR_j=O(N^{-1/8}),
\]
by separating the intervals meeting $[-N^{1/8},N^{1/8}]$ from the
others. For the omitted empirical mass $\widehat q_N^0$,
\[
 \E\widehat q_N^0=q_N^0,\qquad
 \PP(\widehat q_N^0>q_N^0+N^{-1/4})\le e^{-2\sqrt N}.
\]
Let $B_N$ contain the omitted labels and the labels of retained groups
that exit by $r_*$ on $\mathcal H_N$, and all labels on
$\mathcal H_N^c$. Write $q=\#B_N/N$.
The stopped estimate with $\alpha/4$ gives
\[
 q\le C h^{-1}e^{-cg_0^2/h^2+C/h}
       +(1+Ch^{-1}e^{C/h})\widehat q_N^0.
\]
Since $h^{-1}\le\sqrt{B_0\log N}$, the expectation of the second term
is $N^{-1/8+o(1)}$, and it has the same bound on
$\{\widehat q_N^0\le q_N^0+N^{-1/4}\}$. By concavity, monotonicity and
\eqref{eq:F-subadditivity},
\begin{align*}
 H\E[\one_{\mathcal H_N} F(q)]
 &\le H F(\E[\one_{\mathcal H_N}q])\\
 &\le C h^{-1} F(Ch^{-1}e^{-cg_0^2/h^2+C/h})
       +C\sqrt{\log N}F(N^{-1/8+o(1)})=o(1).
\end{align*}
The same upper bound holds for $HF(q)$ on the two good events.
These are eventually satisfied almost surely by Borel--Cantelli.
By \eqref{eq:travel}, the contribution on $\mathcal H_N^c$ is at most
$CH\PP(\mathcal H_N^c)=o(1)$ in expectation. We conclude that
\[
 \frac1N\sum_{i\in B_N}D_{X_i^N}\longrightarrow0
 \quad\text{in }L^1\text{ and almost surely},
\]
taking $B_N=\varnothing$ in the large-$\beta$ range for large $N$.

For $i\notin B_N$ we have $A_{N,i}\le R_{J(i)}+g_0/4$ in either
range. The pathwise tail inequality used for the mean-field system
therefore gives
\begin{align*}
 \frac1N\sum_i A_{N,i}\one_{\{A_{N,i}>R\}}
 &\le \frac1N\sum_i (R_{J(i)}+g_0/4)
             \one_{\{R_{J(i)}+g_0/4>R\}}\\
 &\quad+\frac2N\sum_i |X_i^0|\one_{\{|X_i^0|>R/2\}}
       +\frac2N\sum_{i\in B_N}D_{X_i^N}.
\end{align*}
The first two empirical averages have integrable summands independent
of the schedule. Taking expectations, or applying the strong law for
each integer $R\ge1$, followed by the upper limit in $N$ and
$R\to\infty$, proves the other two tail assertions.

Finally, $D_X\le |X^0|+A$ implies
\[
 D_X\one_{\{D_X>R\}}
 \le 2|X^0|\one_{\{|X^0|>R/2\}}+2A\one_{\{A>R/2\}}.
\]
The preceding tail bounds and the strong law for the initial first
moment therefore give the corresponding tail bounds for $D_X$ in
all three senses.
If $\rho_0$ is carried by the closure of its atoms,
Proposition~\ref{thm:rankgaps} gives convergence of the average truncated
displacement in all three senses. Using
\[
 D_X\le R\min(1,D_X)+D_X\one_{\{D_X>R\}},\qquad R\ge1,
\]
first take the respective upper limits with $R$ fixed and then let
$R\to\infty$. This proves the displacement limits. Equation~\eqref{eq:sep-triangle}
and exchangeability yield the two propagation-of-chaos conclusions.
\end{proof}

\begin{theorem}\label{thm:bridges}
Let
\[
 \rho_0=\sum_{j\in\mathbb Z}p_j\rho_j+q\zeta,\qquad
 \sum_jp_j+q=1,\quad q\ge0,
\]
where $p_j>0$, and $\rho_j$ and $\zeta$ are Borel probability measures, with $\rho_j$ supported on $[3j,3j+1]$ and
$\sum_jp_j(1+|j|)<\infty$. Suppose that, for some $P>1$ and $c>0$,
\begin{equation}\label{eq:bridge-endpoints}
 p_j\rho_j\{3j\},\ p_j\rho_j\{3j+1\}\ge c(1+|j|)^{-P}.
\end{equation}
If $q>0$, assume that $\int_{|x|>R}(1+|x|)\dd\zeta(x)\le C e^{-c'R^\alpha}$ for some $C,c',\alpha>0$. Suppose also that $\rho_0$ is carried by the closure of its atoms. At constant bandwidth $h\downarrow0$, on $s_{\mathfrak a}\le\kappa$, one has $\int\sup_r|X_h(r)-X^0|\dd\lambda\to0$. For i.i.d.\ initialization and every $h_N\to0$,
\[
 \frac1N\sum_{i=1}^N\sup_r|X_i^N(r)-X_i^0|\to0\quad\text{in }L^1\text{ and almost surely}.
\]
In particular $E_{\mathfrak a,N}\to0$ in $L^1$ and almost surely, and $\mathcal D_{\mathfrak a,N}\to0$, in both models.
\end{theorem}
\begin{proof}
Represent the initial law on a marked label space, with
$M\in\mathbb Z\cup\{*\}$ and
\[
 \lambda(M=j,X^0\in\dd x)=p_j\rho_j(\dd x),\qquad
 \lambda(M=*,X^0\in\dd x)=q\zeta(\dd x).
\]
For the empirical system take an i.i.d.\ sample of the marked pairs.
Write $a_j=3j$, $b_j=3j+1$, $B_J=[a_{-J},b_J]$ and
\[
 d(a)=\sup_{r\in I_{\mathfrak a}}|X_r(a)-X^0(a)|,
 \qquad C_h^*=\int_\Lambda\min(1,d)\,\dd\lambda.
\]
Proposition~\ref{thm:rankgaps} gives $C_h^*\to0$ for the mean-field
system and in mean and almost surely for the sample. It remains to
control the displacement on labels where it may exceed a fixed constant.

\smallskip
\noindent\textit{Confinement near the origin.}
Choose
\[
 0<\gamma<1/(12P),\qquad K>P+3,\qquad
 0<a_0<\min\{1/(4K),1/8\},\qquad a_0\gamma<\gamma'<1/(2P).
\]
For the mean-field system and for $h\ge N^{-a_0}$ set
$J=\lfloor h^{-\gamma}\rfloor$; for $h<N^{-a_0}$ set
$J=\min(\lfloor h^{-\gamma}\rfloor,\lfloor N^{\gamma'}\rfloor)$.
If every endpoint of the components with $|j|\le J$ has at least
half its prescribed mass in the empirical law, Lemma~\ref{lem:pin}
and \eqref{eq:bridge-endpoints} imply
\begin{equation}\label{eq:bridge-pins}
 \max_{|j|\le J}\sup_r
 \bigl(|X_r(a_j)-a_j|\vee|X_r(b_j)-b_j|\bigr)
 \le C(1+J)^{3P}h^{1/4}=: \delta_h=o(1).
\end{equation}
The same estimate holds directly for the mean-field system. Since
consecutive endpoints in $B_J$ are at distance at most two,
order preservation gives
\[
 X^0\in B_J\quad\Longrightarrow\quad
 d\le2+\delta_h,
 \qquad X_r\in[a_{-J}-\delta_h,b_J+\delta_h].
\]
Here $X_r(a_j)$ and $X_r(b_j)$ are the endpoint atom trajectories.

\smallskip
\noindent\textit{Mean-field system and sample with $h\ge N^{-a_0}$.}
Set $U=\lceil h^{-1}\log(e/h)\rceil$. For small $h$ we have $U>J+1$.
Let $q_J=q\zeta(B_J^c)$, and denote its empirical analogue, counting
only marks $M=*$, by $q_{J,N}$. The tail assumption gives
$q_J\le Ce^{-c_1J^\alpha}=o(h^K)$.
For the sample let $\mathcal H_N$ require that all endpoints with
$|j|\le U$ have at least half their prescribed mass (counting their
own mixture component), and that $q_{J,N}\le h^K$. The binomial
bounds give
\begin{align}
 \PP(\text{some endpoint count is below half its mean})
 &\le C(1+U)e^{-c_2N(1+U)^{-P}},\label{eq:bridge-freq}\\
 \PP(q_{J,N}>h^K)&\le e^{-c_3Nh^K}.\label{eq:bridge-tail-count}
\end{align}
For the second estimate use
$\E e^{Nq_{J,N}}\le\exp((e-1)Nq_J)$ and $q_J=o(h^K)$.
Since $U\le Ch^{-1}\log(e/h)$ and $a_0K,a_0P<1/4$, both right-hand
sides are $O(e^{-N^\epsilon})$ for some $\epsilon>0$ in this range.
By \eqref{eq:travel},
\[
 \E\left[\one_{\mathcal H_N^c}\int d\,\dd\lambda\right]
 \le C_\kappa h^{-1}\PP(\mathcal H_N^c)=o(1).
\]

Put $l_j(r)=X_r(a_j)$ and $u_j(r)=X_r(b_j)$. Stop at the first
contact with or crossing of a boundary in the inequalities
\begin{equation}\label{eq:bridge-trial}
 \begin{gathered}
 l_j(r)\ge a_j-\tfrac14,\quad u_j(r)\le b_j+\tfrac14
 \qquad(J<|j|<U),\\
 l_U(r)\ge a_U-\tfrac14,\qquad u_{-U}(r)\le b_{-U}+\tfrac14.
 \end{gathered}
\end{equation}
For the outward direction at any of these endpoints, the only
possibly contributing labels, apart from $\{M=*,X^0\notin B_J\}$,
are separated from that endpoint by at least
\[
 \min\{2-1/2,\,2-1/4-\delta_h\}\ge1.
\]
Indeed, order preservation places the labels of the adjacent base
component beyond its facing endpoint; on the side of $B_J$ use
\eqref{eq:bridge-pins}. At $l_U$ and $u_{-U}$ only the inward-facing
constraints in \eqref{eq:bridge-trial} are required. Labels within the
endpoint's own group contribute nonpositively to outward motion.
The exceptional labels have mass at most $h^K$, both for the mean-field
system and on $\mathcal H_N$.

Let $x$ be such an endpoint and $\sigma=-1$ or $1$ its outward sign.
The endpoint atom has mass $p_x\ge c(1+U)^{-P}$. Using
$vK_h(v)\le Ch$ for all $v\ge0$ and
$vK_h(v)\le Ch e^{-1/(4h^2)}$ for $v\ge1$, we obtain
\begin{equation}\label{eq:bridge-speed}
 \begin{aligned}
 (\sigma b_{h,\mu_r}(x))_+
 &\le p_x^{-1}\int(\sigma(y-x))_+K_h(x-y)\,\dd\mu_r(y)\\
 &\le Ch(1+U)^P(e^{-1/(4h^2)}+h^K).
 \end{aligned}
\end{equation}
Thus the accumulated outward motion through the stop is at most
\[
 C\kappa h^{-1}(1+U)^P(e^{-1/(4h^2)}+h^K)
 \le C\kappa h^{-P-1}\log^P(e/h)(e^{-1/(4h^2)}+h^K)=o(1).
\]
This excludes the stop for small $h$. In particular, $d\le5/4$ for
base labels with $J<|M|<U$.

Let $A_{J,U}=\{X^0\in B_J\}\cup\{M\in\mathbb Z,\ J<|M|<U\}$.
Then $d\le3$ on $A_{J,U}$, and the complementary true mass $q_U^*$
and empirical mass $q_{U,N}^*$ satisfy
\[
 q_U^*\le U^{-1}\sum_j|j|p_j+q_J\le C/U,
 \qquad \E q_{U,N}^*=q_U^*.
\]
By \eqref{eq:travel}, the mean-field contribution of the complement is
bounded by
\begin{equation}\label{eq:bridge-unprotected}
 C_\kappa h^{-1}F(q_U^*)
 \le C\frac{\sqrt{\log(eU)}}{\log(e/h)}=o(1).
\end{equation}
The same bound holds in expectation for the sample by Jensen's
inequality. Furthermore,
\[
 \PP(q_{U,N}^*>q_U^*+N^{-1/4})\le e^{-2\sqrt N},
\]
and on the complementary event, by \eqref{eq:F-subadditivity},
\[
 h^{-1}F(q_{U,N}^*)
 \le h^{-1}F(q_U^*)+N^{a_0}F(N^{-1/4})=o(1).
\]
All three failure probabilities are summable. Since $d\le3\min(1,d)$
on $A_{J,U}$, the full average displacement on the good events is
bounded by $3C_h^*+C_\kappa h^{-1}F(q_U^*)$ in the mean-field system
and by $3C_h^*+C_\kappa h^{-1}F(q_{U,N}^*)$ in the sample.
We conclude that the average displacement tends to zero
for the mean-field system and in mean and almost surely for the sample
in this bandwidth range.

\smallskip
\noindent\textit{Sample with $h<N^{-a_0}$.}
Now $cN^{a_0\gamma}\le J\le N^{\gamma'}$ for large $N$. Let $E$ be
the failure of the endpoint mass requirement for $|j|\le J$.
Conditional on any one marked observation, the other $N-1$ observations
are i.i.d.\ and the count threshold $Np/2$ for an endpoint of mass $p$
is at most $2(N-1)p/3$ for $N\ge4$. Hence the conditional failure
probability satisfies, uniformly in that observation,
\begin{equation}\label{eq:bridge-conditional}
 \PP(E\mid M_i,X_i^0)
 \le C(1+J)e^{-c_5(N-1)(1+J)^{-P}}
 \le Ce^{-N^\epsilon}.
\end{equation}
Let $B$ be the event that at least one label with $M=*$ starts outside
$B_J$. Then $\PP(B)\le Nq_J\le CN e^{-c_1J^\alpha}$.
Both failure probabilities are summable.

On $(E\cup B)^c$ use the empirical extrema of every occupied base
interval outside $B_J$, and the already controlled central labels.
Before exit from the $1/4$-enlargements of these intervals, the
exterior distance in the outward direction is at least one.
At particle positions the denominator is at least $1/N$, so the
accumulated outward motion is at most
\[
 C\kappa Nh^{-1}e^{-1/(4h^2)}=o(1)
\]
uniformly for $h<N^{-a_0}$. This excludes an exit and yields $d\le3$
on the entire empirical label space. On $(E\cup B)^c$ the average
displacement is therefore at most $3C_h^*$.

To bound the expectation on $E\cup B$ independently of $h$, use
convex-hull invariance, which gives $d\le2\sum_i|X_i^0|$. By
\eqref{eq:bridge-conditional} and independence, respectively,
\begin{align*}
 \E\left[\one_E\sum_i|X_i^0|\right]
 &\le CNm_1(\rho_0)e^{-N^\epsilon}=o(1),\\
 \E\left[\one_B\sum_i|X_i^0|\right]
 &\le Nq\int_{B_J^c}|x|\,\dd\zeta(x)
       +N(N-1)m_1(\rho_0)q_J\\
 &\le CN^2e^{-c_6J^\alpha}=o(1).
\end{align*}
Together with $C_h^*\to0$ in mean and almost surely and
Borel--Cantelli for $E\cup B$, this proves the remaining displacement
limits. The sample law of the positions is $\rho_0^{\otimes N}$,
and the limits depend only on these positions. Equation~\eqref{eq:sep-triangle}
and exchangeability give the claimed propagation-of-chaos assertions.
\end{proof}

\begin{remark}\label{rem:bridge-example}
Theorem~\ref{thm:bridges} gives full-support laws on the line with
positive absolutely continuous mass and finite first moment but no
higher finite moment. Take $0<q<1$ and
\[
 p_j\asymp(1+|j|)^{-2}\log^{-2}(e+|j|),\qquad \sum_jp_j=1-q.
\]
Let each $\rho_j$ have fixed positive endpoint fractions and a uniform
component on $[3j,3j+1]$. Take $\zeta$ to be a mixture, with positive
weights, of a standard Gaussian and the probability measure on an
enumeration $(z_n)$ of the rationals with masses proportional to
$2^{-n}e^{-z_n^2}$. The latter has dense atoms and satisfies the
required exponential first-moment tail, since
$(1+|z|)e^{-z^2}\le Ce^{-z^2/2}$. Thus the atom closure is $\R$, and
\eqref{eq:bridge-endpoints} holds for every fixed $P>2$ after changing
$c$. The moment assertions follow from
\[
 \sum_{j\ge2}\frac1{j\log^2j}<\infty,\qquad
 \sum_{j\ge2}\frac{j^{p-2}}{\log^2j}=\infty\quad(p>1).
\]
\end{remark}

\begin{example}
\label{ex:cantor}
There is an atom-free compactly supported probability
\(\rho_0\) on the line with
\[
 \lim_{\epsilon\downarrow0}
 \frac{\log\rho_0(B(x,\epsilon))}{\log\epsilon}=1
 \qquad (x\in\supp\rho_0)
\]
such that, at constant \(h\downarrow0\) and
\(s_{\mathfrak a}\le\kappa\),
\(\int\sup_r|X_h(r)-X^0|\,\dd\lambda\to0\).
For i.i.d.\ initialization and every sequence of constant
bandwidths \(h_N\to0\) with the same duration bound,
\(N^{-1}\sum_i\sup_r|X_i^N(r)-X_i^0|\to0\) in \(L^1\)
and almost surely, and therefore so does $E_{\mathfrak a,N}$;
also $\mathcal D_{\mathfrak a,N}\to0$.
After embedding the line in a plane, a circle in that plane
gives a second example of local dimension one. Its mean-field
moves a positive distance on any fixed positive rescaled
interval in the small-bandwidth limit. Both statements hold
in discrete and continuous time.
\end{example}
\begin{proof}
Starting from $[0,1]$, at stage $n$ retain the two endpoint intervals
of relative length $r_n<1/2$ in each parent and divide its mass equally.
Put $L_n=\prod_{m\le n}r_m$. Take disjoint blocks ending at $n_k=2^k$,
of lengths $m_k=\lceil3\log_2 n_k\rceil$, starting at sufficiently
large $k$. Set $r_n=1/4$ within these blocks and
$r_n=(1-(n+1)^{-2})/2$ otherwise. The number of exceptional indices
up to $n$ is $O(\log^2(e+n))$, so
\[
 -\log L_n=n\log 2+O(\log^2(e+n)),\qquad 2^nL_n\to0.
\]
The resulting law is nonatomic and its support has Lebesgue measure
zero. For $x$ in the support and $L_n\le r<L_{n-1}$, $B(x,r)$
contains the level-$n$ cylinder of $x$ up to endpoints of zero mass,
and meets at most four level-$(n-1)$ intervals. Hence
\[
 2^{-n}\le\rho_0(B(x,r))\le 4\cdot2^{-(n-1)}.
\]
Together with $-\log r=n\log 2+O(\log^2(e+n))$, this proves the
local dimension assertion.

At the end $n_k$ of a block, gaps created within the block have length
at least $2L_{n_k}$. The earlier gaps have length at least
$(n_k+1)^{-2}L_{n_k-m_k}$, and
\[
 \frac{(n_k+1)^{-2}L_{n_k-m_k}}{L_{n_k}}
 =\frac{4^{m_k}}{(n_k+1)^2}\longrightarrow\infty.
\]
The level-$n_k$ intervals thus give separated partitions of diameter
tending to zero.

Fix one such partition of maximum diameter $D$, gap $g>D$ and
minimum mass $p_*>0$. Choose $a>0$ with $g-2a>D+2a$.
Before exit from the $a$-enlargements, the denominator within each
group is at least $p_*e^{-(D+2a)^2/(2h^2)}$ and the exterior
distance is at least $g-2a$. By \eqref{eq:group-extremum} and its
continuous counterpart, every outward excursion through the stop is
bounded by
\[
 \delta_h=C\kappa h^{-2}p_*^{-1}
 e^{-[(g-2a)^2-(D+2a)^2]/(2h^2)}=o(1).
\]
The estimate excludes exit for small $h$ and gives $D_X\le D+\delta_h$.
For a sample with $J$ partition groups, use $p_*/2$ instead of $p_*$
except on an event of probability at most $Je^{-Np_*/8}$. By
convex-hull invariance $D_{X_i^N}\le1$ on the exceptional event.
Thus
\[
 \E\frac1N\sum_iD_{X_i^N}\le D+2\delta_h+Je^{-Np_*/8}.
\]
Borel--Cantelli gives the corresponding upper limit $D$ almost surely.
First take $h\downarrow0$ (or $N\to\infty$ with $h=h_N$), then take
the countable sequence of partitions with $D\downarrow0$. The
propagation-of-chaos conclusions follow from \eqref{eq:sep-triangle}
and exchangeability.

For the circle of radius $R$, Proposition~\ref{prop:sphere-limit}
with $k=1$ gives, at attained rescaled times $0\le s\le s_0<R^2$,
\[
 \sup_{s\le s_0}|R_h(s)^2-(R^2-s)|
 \le C_Rh^2\log(e/h).
\]
For each fixed $0<s_0<R^2$, along attained rescaled times tending
to $s_0$ the displacement converges to $R-\sqrt{R^2-s_0}>0$, since
each trajectory keeps its angle.
\end{proof}

\subsection{Particle displacement at low temperatures}
We give conditions on the inverse temperature $\beta_N$ under which
particle displacement tends to zero, even when the mean-field laws
do not converge to the initial law. We first estimate projected
displacements using intervals containing no projected initial sample
points.

For a nonempty finite group $J$ of particle indices and a unit vector
$u$, write $M_J(r,u)=\max_{i\in J}u\cdot X_i^N(r)$.
In discrete time, \eqref{eq:group-extremum} bounds the outward
increment of $M_J$. In continuous time, $M_J(\cdot,u)$ is
absolutely continuous, and almost everywhere its derivative is the
projected velocity of a particle attaining the maximum. For such a
particle the internal contributions to the projected velocity are
nonpositive. Thus, in either model, if all exterior particles
contributing to outward motion are at distance at least $D\ge h(r)$,
the outward rate (or increment divided by $\eta_k$) is at most
$ND e^{-D^2/(2h(r)^2)}$, by the empirical self-interaction bound.
This estimate also applies in direction $-u$.

Fix a unit vector $u$ and partition the projected initial sample
into consecutive groups separated by gaps of length at least $r_N$.
Let $0<a\le1/4$. As long as the projected positions remain in the
$ar_N$-enlargements of their respective initial intervals, the distance
between particles in distinct groups is at least $D_N'=(1-2a)r_N$.
If $D_N'\ge h_*$, the accumulated outward displacement of each
projected extremum, through any first exit, is bounded by
\[
 \epsilon_N=ND_N'\int_{I_{\mathfrak a}}
 e^{-(D_N')^2/(2h(r)^2)}\,\dd\vartheta_{\mathfrak a}(r).
\]
If $\epsilon_N<ar_N$, this excludes a first exit. In discrete time
the estimate includes the step reaching a possible first exit;
in continuous time it includes the first exit time by continuity.
At constant $h=\beta^{-1/2}$, a sufficient asymptotic condition is
\begin{equation}\label{eq:sparsegap}
 NT_{\mathfrak a}\exp(-\beta(1-2a)^2r_N^2/2)\longrightarrow0 .
\end{equation}
Then $\epsilon_N=o(r_N)$ and the maximum projected displacement of
any particle is at most its group's initial projected diameter plus
$\epsilon_N$.

A second way to construct separated groups in $\R^d$ is to merge
their initial convex hulls whenever the distance between two hulls is less
than a prescribed \(r>0\). Starting with singleton groups,
every hull obtained with \(k\) labels satisfies
\begin{equation}\label{eq:merge-hulls}
 \diam H\le(k-1)r .
\end{equation}
Indeed, a merge of hulls with \(a,b\) labels has diameter
at most \((a-1)r+r+(b-1)r\): for a cross pair, use the
triangle inequality through a pair of points realizing the
hull distance. The diameter of a convex hull is the diameter
of its generators. The final hulls have distance at least
\(r\) from one another. If a first hull of size at least
\(m\ge2\) appears, it contains at most \(2m-2\) labels
and lies in a ball of radius \(2mr\) about any of its labels.
\begin{lemma}[Empty intervals]\label{lem:occupancy}
Let $\lambda$ be a probability measure on $\R$ and let $\mathcal B$
be a finite or countable family of pairwise disjoint intervals.
Let $m_N\ge4$ be an integer and suppose that each $B\in\mathcal B$
contains at least $m_N$ pairwise disjoint open subintervals of
$\lambda$-mass at most $a_N$.
If, for fixed $\varepsilon,\gamma>0$,
\[
 m_N e^{-(1+\varepsilon)Na_N}\ge N^\gamma,
\]
then, with probability at least $1-Ce^{-N^{\gamma'}}$, every
$B\in\mathcal B$ contains one of these subintervals with no points
of an i.i.d.\ sample of size $N$ from $\lambda$. Here any
$0<\gamma'<\min\{\gamma,1\}$ is allowed and the bound holds for
all sufficiently large $N$. The same probability bound holds
conditional on any one observation, uniformly in its value.
\end{lemma}
\begin{proof}\label{proof:lem:occupancy}
In each $B\in\mathcal B$, choose exactly $m_N$ of the open
subintervals in the hypothesis. Condition on the value $z$ of one
observation, and discard the subinterval containing $z$, if any. Extend the remaining \(N-1\) observations by independent
draws. Let \(M\sim\operatorname{Poi}((1+\varepsilon)N)\) be
independent of this sequence, and use its first \(M\) observations.
The exponential Markov
bound gives \(\PP(M<N-1)\le e^{-c_\varepsilon N}\).
In each $B$, choose one of the remaining subintervals $J_B$.
There are at least $m_N-2$ other remaining subintervals.
The counts in these disjoint subintervals are independent Poisson
variables with means
\((1+\varepsilon)N\lambda(J)\). Thus the probability that all
remaining subintervals in $B$ contain a sample point is at most
\begin{align*}
 (1-e^{-(1+\varepsilon)N\lambda(J_B)})\prod_{J\ne J_B}(1-e^{-(1+\varepsilon)N\lambda(J)})
 &\le (1+\varepsilon)N\lambda(J_B)\exp[-(m_N-2)e^{-(1+\varepsilon)Na_N}]\\
 &\le (1+\varepsilon)N\lambda(B)e^{-N^\gamma/2}.
\end{align*}
Since the intervals in $\mathcal B$ are disjoint, $\sum_B\lambda(B)\le1$; hence
\[
 \sup_z\PP(\text{some $B$ has no empty chosen subinterval}\mid X_i=z)
 \le (1+\varepsilon)N e^{-N^\gamma/2}
       +e^{-c_\varepsilon N}
 \le Ce^{-N^{\gamma'}}
\]
for any fixed $0<\gamma'<\min(\gamma,1)$ and large $N$.
On $\{M\ge N-1\}$, a remaining subinterval containing no point of the Poisson
sample contains none of the original observations: it also excludes
the conditioned observation $z$. Integration over $z$ gives
the unconditional bound.
\end{proof}

\begin{theorem}
\label{thm:sparse}
Fix a unit vector $u\in\R^d$. Let $\rho_0\in\mathcal P_1(\R^d)$
be fixed, and suppose the restriction of $(x\mapsto u\cdot x)_\#\rho_0$
to an open interval $I$ is absolutely continuous with density bounded
by $M$.
For each \(N\), use the constant bandwidth \(h_N=\beta_N^{-1/2}\)
throughout the evolution, with \(T_{\mathfrak a}\le\kappa\beta_N\)
for a fixed \(\kappa>0\), and suppose
\begin{equation}\label{eq:sparsecrit}
 \liminf_N \frac{\beta_N\log N}{N^2}>6M^2 .
\end{equation}
Extend each \(f\in C_c(I)\) by zero to \(\R\). In either
model, for \(P_u(x)=u\cdot x\),
\[
 \E\sup_{r\in I_{\mathfrak a}}\left|\int f\circ P_u\,\dd(\mu^N_{\mathfrak a,r}-\mu_0^N)\right|\longrightarrow0\qquad(f\in C_c(I)).
\]
The conclusion also holds for Lipschitz $f:\R\to\R$ of at most
linear growth whose support is contained in $I$ and has positive
distance from $\R\setminus I$ when $I\ne\R$. If $I=\R$, then
\[
 \E\max_{1\le i\le N}\sup_{r\in I_{\mathfrak a}}|P_u(X_i^N(r)-X_i^0)|\longrightarrow0.
\]
The random suprema inside the expectations also tend to zero almost
surely along a shared i.i.d.\ sequence. If instead of
$T_{\mathfrak a}\le\kappa\beta_N$ one assumes
$T_{\mathfrak a}\le N^{\tau+o(1)}$, $\tau\ge0$, then
$2(1+\tau)M^2$ may replace $6M^2$ in \eqref{eq:sparsecrit}.
\end{theorem}
\begin{proof}
In the first case choose $c$ with $6M^2<c<\liminf_N\beta_N\log N/N^2$ and put $q=3$. In the alternative case $T_{\mathfrak a}\le N^{\tau+o(1)}$, choose $2(1+\tau)M^2<c<\liminf_N\beta_N\log N/N^2$ and put $q=1+\tau$. Choose $b>0$ and $0<a<1/4$ such that
\[
 bM<1,\qquad c(1-2a)^2b^2/2>q.
\]
These inequalities are compatible by $c>2qM^2$ (when $M=0$ there is no upper constraint on $b$). Set $r_N=b\log N/N$, $D_N=(1-2a)^2r_N^2/2$ and $h=\beta_N^{-1/2}$. For all sufficiently large $N$, $\beta_N\ge cN^2/\log N$ and $(1-2a)r_N\ge h$. Since $\beta\mapsto\beta e^{-\beta D_N}$ is decreasing on $[cN^2/\log N,\infty)$ for large $N$, the first case gives
\[
 NT_{\mathfrak a}e^{-\beta_N D_N}\le C N^3(\log N)^{-1}N^{-c(1-2a)^2b^2/2}\longrightarrow0.
\]
In the second case,
\[
 NT_{\mathfrak a}e^{-\beta_N D_N}\le N^{1+\tau-c(1-2a)^2b^2/2+o(1)}\longrightarrow0.
\]
Thus the constant-bandwidth condition \eqref{eq:sparsegap}
holds in both cases.

Partition the line into intervals of length $\Delta_N=N^{-\gamma}$.
Retain those contained in $I$, leaving at most two intervals
intersecting its boundary. Each retained interval contains
$m_N=\lfloor\Delta_N/r_N\rfloor-1$ disjoint open subintervals of
length $r_N$, each of projected initial mass at most $Mr_N$. Choose $\gamma,\epsilon>0$ so $1-\gamma-(1+\epsilon)bM>0$. Then
\[
 m_N e^{-(1+\epsilon)NM r_N}\ge \frac{c N^{1-\gamma-(1+\epsilon)bM}}{\log N}\ge N^{\gamma_1}
\]
for some $\gamma_1>0$. Lemma~\ref{lem:occupancy} gives a common event $E_N$, with $\sup_z\PP(E_N^c\mid u\cdot X_i^0=z)\le C e^{-N^{\gamma_2}}$ for each $i$.

On $E_N$, choose one empty subinterval in each retained bin.
The interval between the right endpoint of one cut and the left
endpoint of the next has length at most $2\Delta_N$, even if it
contains no sample points. The nonempty groups between cuts are
separated by gaps of length at least $r_N$. By
\eqref{eq:sparsegap} their labels move by at most
$2\Delta_N+o(r_N)$. At each finite endpoint of $I$, the interval of
labels beyond the nearest cut remains on its side of that cut up
to an $o(r_N)$ enlargement. Any such labels stay outside the
support of a fixed test at positive distance from the endpoint
for all sufficiently large $N$.

For a compactly supported continuous test, uniform continuity now bounds the supremum of the empirical test difference on $E_N$ by its modulus of continuity at $2\Delta_N+o(r_N)$. For a Lipschitz test vanishing near the endpoints the bound is $\operatorname{Lip}(f)(2\Delta_N+o(r_N))$, even with unbounded support. On $E_N^c$, by convex hull invariance any maximum projected displacement is at most $2\sum_i|u\cdot X_i^0|$. The conditional estimate gives
\[
 \E\left[\one_{E_N^c}\sum_i|u\cdot X_i^0|\right]
 \le CN e^{-N^{\gamma_2}}\int|u\cdot x|\dd\rho_0(x)=o(1).
\]
The same bound, with an additional constant term bounded by $C\PP(E_N^c)$, applies to tests of at most linear growth. If $I=\R$ every group lies between cuts, so the maximum projected displacement tends to zero in mean. The exceptional probabilities are summable; on a shared i.i.d.\ sequence the estimates hold eventually almost surely. Initial empirical integrals converge by the strong law and in mean by integrability. The common projected confinement argument proves the assertions directly in both time models.
\end{proof}

\begin{proof}[Proof of Theorem~\ref{cor:gaussfail}(i)]
Write $\rho_0=\mathcal N(m,\Sigma_0)$ and choose a unit eigenvector
$u$ with positive eigenvalue $v_0$. Put $m_u=u\cdot m$. Choose
a bounded open tail interval $I$ outside $[m_u-\sqrt{v_0},m_u+\sqrt{v_0}]$
on which the initial projected density is sufficiently small for
\eqref{eq:sparsecrit} to hold. Fix $0<s_0<\liminf_N s_{\mathfrak a}$.
By Proposition~\ref{thm:cov}, the terminal projected variance differs
by $o(1)$ from a value in $[0,(v_0-2s_0)_+]$.
For $|x-m_u|>\sqrt{v_0}$, the density $g_v$ of
$\mathcal N(m_u,v)$ satisfies
\[
 \partial_v g_v(x)=g_v(x)\frac{|x-m_u|^2-v}{2v^2}>0\quad(0<v\le v_0).
\]
Choose a nonnegative, nonzero Lipschitz function $\phi$ with compact
support in $I$. The preceding inequality and continuity in $v$,
including $v=0$, imply
\[
 \delta_0:=\int\phi\,\dd\mathcal N(m_u,v_0)
 -\max_{0\le v\le(v_0-2s_0)_+}\int\phi\,\dd\mathcal N(m_u,v)>0.
\]
Theorem~\ref{thm:sparse} and the initial empirical law of large numbers
give convergence of the terminal empirical integral of $\phi\circ P_u$
to its initial mean-field integral in $L^1$ and almost surely. The
covariance estimate and continuity of Gaussian integrals give
\eqref{eq:projected-discrepancy} with, for instance,
$\delta=\delta_0/2$ and $\psi(z)=\phi(z+m_u)$. The Wasserstein
lower bounds follow from the Lipschitz seminorm of $f$ and Fatou's lemma.
To bound the displacement in all coordinates, take an orthonormal eigenbasis of $\Sigma_0$. For a positive eigenvalue $\lambda_j$, the corresponding projected density bound is $M_j=(2\pi\lambda_j)^{-1/2}$. The stricter threshold in the theorem implies \eqref{eq:sparsecrit} for all these finitely many projections. Zero-variance coordinates are constant by convex averaging. Summing the coordinate bounds gives $\E\sup_r W_1(\mu_r^N,\mu_0^N)\to0$. At any rescaled time $s$ attained by the evolution, let $\gamma_s=\mathcal N(m,(\Sigma_0-2sI)_+)$. The triangle inequality yields
\begin{align*}
 |W_1(\mu_r^N,\rho_r)-W_1(\rho_0,\gamma_s)|
 &\le W_1(\mu_r^N,\mu_0^N)+W_1(\mu_0^N,\rho_0)+W_1(\rho_r,\gamma_s).
\end{align*}
The first two terms tend to zero in $L^1$ and almost surely,
uniformly over $r\in I_{\mathfrak a}$, by Theorem~\ref{thm:sparse}
and the initial empirical $W_1$ law. Coupling the two Gaussians
by the same standard normal in the initial eigenbasis gives
\[
 W_1(\rho_r,\gamma_s)^2
 \le\sum_j\left|\sqrt{V_j(r)}-
                    \sqrt{(\lambda_j-2s)_+}\right|^2
 \le\sum_j|V_j(r)-(\lambda_j-2s)_+|\longrightarrow0
\]
uniformly by Proposition~\ref{thm:cov}.
This proves \eqref{eq:sparse-profile} in both modes.
For $\operatorname{rank}\Sigma_0>0$, $W_1(\rho_0,\gamma_s)=0$ exactly when $s=0$;
continuity and compactness of the bounded rescaled interval
give the asserted equivalence.
\end{proof}

For an initial orthogonal product, the mean-field dynamics
preserve the product because \(K_h\) factors in the orthogonal
coordinates. A nondegenerate one-dimensional Gaussian factor
therefore gives the positive lower bound in \eqref{eq:projected-discrepancy} of
Theorem~\ref{cor:gaussfail}(i), under its bandwidth and
duration conditions.
For \(P\in\Pone\) and \(\tau>0\), consider a sequence of
constant-bandwidth schedules with bounded rescaled terminal times
and \(\liminf_N\beta_N\log N/N^2>0\). Suppose the exact
terminal mean-field laws from \(G_{\sqrt\tau}*P\)
converge to \(P\) in \(W_1\).
For a unit \(u\), the projected initial density is a convolution
of a probability with a one-dimensional Gaussian. It tends to zero
at infinity by dominated convergence. Thus for any positive lower
bound for $\liminf_N\beta_N\log N/N^2$ we may choose \(R\) so
that the threshold holds on an interval containing \([R,\infty)\)
in its interior. The test \(f(z)=(z-R)_+\) is covered by
Theorem~\ref{thm:sparse}. If \(Z=u\cdot U\) for \(U\sim P\) and
\(B=\sqrt\tau G\) is independent with \(G\sim\mathcal N(0,1)\), then
\[
 \E[(z+B-R)_+]-(z-R)_+
 =\begin{cases}
   \E[(R-z-B)_+],&z\ge R,\\
   \E[(z+B-R)_+],&z<R .
  \end{cases}
\]
Each term is positive by the full support of \(G\).
Integration in \(Z\) is finite and gives a strict gap between the mean-field integrals.
Theorem~\ref{thm:sparse} and the initial law of large numbers then
give a positive limiting difference of the test integrals.

\begin{proof}[Proof of Theorem~\ref{thm:extremesparse}]
Put
\[
 r_N=8\sqrt{\log(N+\beta_N)/\beta_N},\qquad
 \Delta_N=32Nr_N/\log N.
\]
The assumed scaling implies $Nr_N/\log N\to0$. Indeed, if
$\beta_N\le N^3$, then $\log(N+\beta_N)\le4\log N$ for large $N$;
if $\beta_N>N^3$, use the monotonicity of
$\log(N+\beta)/\beta$ in $\beta>0$ to bound its value by that at $N^3$.
Thus $\Delta_N\to0$ and $r_N=o(\log N/N)$.
In a grid on the entire line with bin width $\Delta_N$, each bin
contains $m=\lfloor\Delta_N/r_N\rfloor-1$ pairwise disjoint open
subintervals of length $r_N$. At least $\lfloor m/2\rfloor$ have
mass at most $2/m$, because their total mass is at most one.
Since $m\sim32N/\log N$, we have, for all sufficiently large $N$,
\[
 \lfloor m/2\rfloor e^{-4N/m}\ge N^{1/2}.
\]
Apply Lemma~\ref{lem:occupancy} with $\varepsilon=1$,
$m_N=\lfloor m/2\rfloor$, $a_N=2/m$, and $\gamma=1/2$ to each
coordinate projection. Since $r_N/2\ge h$ for large $N$,
we may take $a=1/4$ in the projected confinement estimate.
The quantity in \eqref{eq:sparsegap} satisfies
\[
 NT_{\mathfrak a} e^{-\beta_N r_N^2/8}\le\kappa N\beta_N(N+\beta_N)^{-8}=o(1).
\]
Let $\mathcal G_N$ be the intersection of the occupancy events for the $d$ coordinate projections. The estimate in the proof of Theorem~\ref{thm:sparse} gives $A_N\le\sqrt d(2\Delta_N+o(r_N))$ on $\mathcal G_N$. Its conditional failure bound is
$\sup_z\PP(\mathcal G_N^c\mid X_i^0=z)\le Ce^{-N^c}$,
also after the union over coordinates. Hence
\[
 \E\left[2\sum_i|X_i^0|\mathbf1_{\mathcal G_N^c}\right]
 \le 2CNm_1(\rho_0)e^{-N^c}\to0.
\]
Since $A_N\le2\sum_i|X_i^0|$ on $\mathcal G_N^c$, the preceding inequalities imply
\[
 \E A_N\le C_d\frac{N}{\log N}
 \sqrt{\frac{\log(N+\beta_N)}{\beta_N}}
 +C_d N m_1(\rho_0)e^{-N^c}\longrightarrow0.
\]
The sum of the failure probabilities is finite, so $A_N\to0$ almost surely by Borel--Cantelli. In particular $\E\sup_r W_1(\mu_r^N,\mu_0^N)\to0$, and the same holds almost surely. The triangle inequality gives
\[
 \left|\sup_r W_1(\mu_r^N,\rho_r)-\sup_r W_1(\rho_0,\rho_r)\right|
 \le\sup_r W_1(\mu_r^N,\mu_0^N)+W_1(\mu_0^N,\rho_0).
\]
The right side tends to zero in $L^1$ and almost surely, proving the stated difference estimate. Since $F_N$ is deterministic, convergence of $E_{\mathfrak a,N}$ to zero in probability also implies $F_N\to0$. On the same probability-one event, for all sufficiently large $N$,
$A_N\le C_dN r_N/\log N$. The projected confinement estimate used
above holds in both time models.
\end{proof}

\begin{proposition}\label{prop:smallball}
Let \(\rho_0\in\Pone(\R^d)\) and suppose
\(\sup_x\rho_0(B(x,r))\le C r^\alpha\) for \(0<r\le1\), where
\(\alpha>0\). At constant bandwidth \(h_N=\beta_N^{-1/2}\),
with \(s_{\mathfrak a}\le\kappa\) for fixed \(\kappa>0\), there
is \(C_*=C_*(C,\alpha)>0\) such that
\begin{equation}\label{eq:intrinsic}
 \beta_N\ge C_*N^{2/\alpha}(\log N)^{3-2/\alpha}
\end{equation}
implies
\[
 \E\max_{i\le N}\sup_{r\in I_{\mathfrak a}}|X_i^N(r)-X_i^0|\longrightarrow0,
\]
and the random maximum converges to zero almost surely along a shared i.i.d.\ sequence.
More precisely, with $r_N=8\sqrt{\log(N+\beta_N)/\beta_N}$ and $k_N=\lceil4\log N\rceil$, for all sufficiently large $N$,
\[
 \E\max_{i\le N}\sup_r|X_i^N(r)-X_i^0|\le(k_N-1)r_N+\frac\kappa2 N\beta_N r_N(N+\beta_N)^{-8}+2N^{-9}m_1(\rho_0).
\]
\end{proposition}
\begin{proof}
Set \(r_N=8\sqrt{\log(N+\beta_N)/\beta_N}\) and
\(k_0=\lceil4\log N\rceil\). Apply the merging procedure
of \eqref{eq:merge-hulls} with \(r=r_N\). Let \(F_N\)
be the event that a sample-centered ball of radius \(2k_0r_N\)
contains at least \(k_0\) labels. On \(F_N^c\) all final
groups have fewer than \(k_0\) labels.

Write $\beta_0=C_*N^{2/\alpha}(\log N)^{3-2/\alpha}$.
By monotonicity of $\log(N+\beta)/\beta$ and
$\log(N+\beta_0)\le C_\alpha\log N$ for large $N$ at fixed $C_*$,
we have $2k_0r_N\le C_\alpha C_*^{-1/2}(\log N/N)^{1/\alpha}$.
In particular $2k_0r_N\le1$ for large $N$, and the small-ball
assumption gives
\[
 \sup_x\rho_0(B(x,2k_0r_N))\le C(2k_0r_N)^\alpha\le C_1 C_*^{-\alpha/2}\frac{\log N}{N}=:p_N.
\]
Condition on $X_i^0=z$ and consider each possible center. By
conditioning also on that center, we fix at most two labels.
The event $F_N$ then requires at least $k_0-2$ successes among
the remaining independent draws. Therefore
\[
 \sup_z\PP(F_N\mid X_i^0=z)
 \le N\binom N{k_0-2}p_N^{k_0-2}
 \le N\left(\frac{eNp_N}{k_0-2}\right)^{k_0-2}
 \le N^{-10}
\]
for sufficiently large $C_*$. On $F_N^c$, every final group
has diameter at most $(k_0-1)r_N$ and distinct hulls have
distance at least $r_N$.

Let \(H_j\) be the final initial hulls. While the groups remain
in \(H_j+\overline B(0,r_N/4)\), every point from outside the group is at
distance at least \(r_N/2\). The common extremum estimate at the beginning of this subsection
gives, for all unit vectors \(u\), an outward rate (or increment divided by $\eta_k$) at most
$N(r_N/2)e^{-r_N^2/(8h^2)}$.
The accumulated outward displacement through any first exit is at most
\[
 E_N'=\frac{\kappa}{2}N\beta_N r_N(N+\beta_N)^{-8}=o(r_N).
\]
For large $N$, $E_N'<r_N/4$. The inequalities $M_j(r,u)\le M_j(0,u)+E_N'$ for every unit $u$
therefore give $X_i^N(r)\in H_j+\overline B_{E_N'}$ for every
$i\in j$ and $r\in I_{\mathfrak a}$, excluding a first exit.
On $F_N^c$ the maximum path displacement is at most
$(k_0-1)r_N+E_N'\to0$. On $F_N$, convex hull invariance bounds it by $2\sum_i|X_i^0|$. Hence
\[
 \E\left[\one_{F_N}\max_i\sup_r|X_i^N(r)-X_i^0|\right]
 \le2\sum_i\int |z|\PP(F_N\mid X_i^0=z)\dd\rho_0(z)
 \le2N^{-9}m_1(\rho_0)\to0.
\]
Summability of $\PP(F_N)$ gives the almost-sure assertion by Borel--Cantelli. In particular the finite-$N$ estimate in both models is
\begin{equation}\label{eq:smallball-rate}
 \E\max_i\sup_r|X_i^N(r)-X_i^0|\le(k_0-1)r_N+E_N'+2N^{-9}m_1(\rho_0).
\end{equation}
The bounds hold directly in both models and are independent of the discrete step sizes.
\end{proof}
\begin{remark}\label{rem:gauss-intrinsic}
For a Gaussian with $d_*=\operatorname{rank}\Sigma_0>0$, integration of its bounded density on its affine support gives $\sup_x\rho_0(B(x,r))\le C r^{d_*}$. Thus \eqref{eq:intrinsic} holds for $\beta_N=N^b$ with $b>2/d_*$. If $s_{\mathfrak a}\to s>0$, put $\gamma_s=\mathcal N(m,(\Sigma_0-2sI)_+)$. Proposition~\ref{thm:cov} gives $W_1(\rho_{\mathfrak a,\mathrm{end}},\gamma_s)\to0$, while Proposition~\ref{prop:smallball} and the initial empirical law of large numbers give $\E W_1(\mu^N_{\mathfrak a,\mathrm{end}},\rho_0)\to0$. Since $W_1(\rho_0,\gamma_s)>0$, propagation of chaos fails at the terminal time.
\end{remark}
\begin{proof}[Proof of Theorem~\ref{thm:rank-intro}(ii)]
On the $r$-dimensional affine support the Gaussian density is
bounded by $(2\pi)^{-r/2}(\det\Sigma_0|_{\operatorname{Ran}\Sigma_0})^{-1/2}$.
Thus $\rho_0(B(x,t))\le C_{\Sigma_0,r}t^r$, and
Proposition~\ref{prop:smallball} applies with $\alpha=r$.
\begin{align*}
 &\left|W_1(\mu^N_{\mathfrak a,\mathrm{end}},\rho_{\mathfrak a,\mathrm{end}})-W_1(\rho_0,\gamma_s)\right|\\
 &\quad\le N^{-1}\sum_i\sup_u|X_i^N(u)-X_i^0|+W_1(\mu_0^N,\rho_0)+W_1(\rho_{\mathfrak a,\mathrm{end}},\gamma_s)
\end{align*}
with $\gamma_s=\mathcal N(m,(\Sigma_0-2sI)_+)$ proves the assertion: the first term converges in mean and almost surely by the proposition, the second in both modes by the empirical law of large numbers, and the third by Proposition~\ref{thm:cov} and continuity of the square root of each covariance eigenvalue. For a unit eigenvector $u$ of $\Sigma_0$ with eigenvalue $\lambda>0$, the $1$-Lipschitz function $x\mapsto|u\cdot(x-m)|$ gives the explicit lower bound
\begin{equation}\label{eq:rank-discrepancy}
 W_1(\rho_0,\gamma_s)\ge \sqrt{2/\pi}\,[\sqrt\lambda-\sqrt{(\lambda-2s)_+}]>0.
\end{equation}
More precisely, writing $h=h_N$ and $s_N=s_{\mathfrak a}$, Proposition~\ref{thm:cov}
and the common-normal coupling of the two Gaussians give
\[
 W_1(\rho_{\mathfrak a,\mathrm{end}},\gamma_s)
 \le C_\Sigma\bigl[h\sqrt{\log(e/h)}+|s_N-s|^{1/2}\bigr].
\]
The first term in the preceding comparison is bounded by
\eqref{eq:smallball-rate}. For the second, identify the $r$-dimensional
affine support of $\rho_0$ isometrically with $\R^r$.
All Gaussian moments are finite, so \cite[Theorem~1]{FG}
gives the bound $C_{\rho_0,\alpha}N^{-\alpha}$
for $0<\alpha<1/\max(r,2)$.
These bounds give an explicit finite-$N$ error for the limiting
discrepancy. The assertion for $\beta_N=N^b$ follows from
$N^{b-2/r}/(\log N)^{3-2/r}\to\infty$.
\end{proof}

\begin{theorem}
\label{thm:markedsparse}
Let \(\rho_0=\nu_0\) be the mixture \eqref{eq:parallel}, and assume
the hypotheses on the mean-field law of Theorem~\ref{thm:parallel} with
duration bound \(\kappa\). Fix a component \(j\) of weight \(p>0\)
and tangential covariance rank \(r_0\ge1\). Let \(e\) be a unit
eigenvector of \(\Sigma_j\) with eigenvalue \(v>0\). Use constant
bandwidth \(h_N=\beta_N^{-1/2}\) and suppose
\(s_{\mathfrak a}\le\kappa\) and \(s_{\mathfrak a}\to s\in(0,\kappa]\).
There is \(C_*>0\), depending on the Gaussian law of component $j$
and the dimensions, such that
\[
 \beta_N\ge C_*(pN)^{2/r_0}(\log N)^{3-2/r_0}
\]
implies, for the test \(f\) in \eqref{eq:parallel-test},
\[
 \int f\,\dd(\mu^N_{\mathfrak a,\mathrm{end}}-\rho_{\mathfrak a,\mathrm{end}})
 \longrightarrow
 p\,\E\left[
   \frac{\sqrt v|G|}{1+\sqrt v|G|}
   -\frac{\sqrt{(v-2s)_+}|G|}{1+\sqrt{(v-2s)_+}|G|}
 \right]>0,\qquad G\sim\mathcal N(0,1).
\]
The convergence holds in \(L^1\) and almost surely along a shared
i.i.d.\ sample in both time models, with arbitrary admissible
discrete step sizes.
\end{theorem}
\begin{proof}
Conditional on the component membership indicators, the \(n\)
marked positions are i.i.d.\ with the conditional Gaussian law of component $j$.
Since \(n\sim\operatorname{Bin}(N,p)\),
\(\PP(n>2pN)\le e^{-pN/3}\) by the binomial exponential bound.
Write \(r_N=8h\sqrt{\log(N+\beta_N)}\) and
\(k_0=\lceil4\log N\rceil\). Apply \eqref{eq:merge-hulls}
to the marked positions with distance \(r_N\).
A first group with at least \(k_0\) labels forces a ball of
radius \(2k_0r_N\), centered at a marked observation, to
contain at least \(k_0\) marked labels.

Let \(\beta_0=C_*(pN)^{2/r_0}(\log N)^{3-2/r_0}\).
The function \(\beta\mapsto\log(N+\beta)/\beta\) decreases, and
\(\log(N+\beta_0)\le C_{r_0}\log N\) for large \(N\) at fixed \(C_*\).
Thus \(2k_0r_N\le
C_{r_0}C_*^{-1/2}(\log N/(pN))^{1/r_0}\).
The marked law has bounded density on its \(r_0\)-dimensional
affine support, so each such ball has probability at most
\(c_*\log N/(pN)\), with \(c_*\le C C_*^{-r_0/2}\) for a
constant of the unit-mass law. Conditional also on a possible center,
the other \(n-1\) marked observations are independent of that center.
For \(n\le2pN\), the union probability over marked centers is bounded by
\[
 n\binom{n-1}{k_0-1}
     \left(\frac{c_*\log N}{pN}\right)^{k_0-1}
 \le N\left(\frac{2 e c_*\log N}{k_0-1}\right)^{k_0-1}
 \le N^{-4}
\]
by increasing \(C_*\). The event is empty when \(n<k_0\).
Outside the two failure events, the final marked hulls have
diameters at most \((k_0-1)r_N=o(1)\) and mutual distances at
least \(r_N\).

Consider the evolution up to the first exit from the \(g/8\)-enlargements
of the unmarked planes in the orthogonal complement and the
\(r_N/4\)-enlargements of the full hulls of the marked groups.
Apply the common extremum estimate in directions in the orthogonal
complement for an unmarked plane and in all unit directions for a
marked group. The self-interaction bound is at least \(1/N\).
Other planes are at distance at least \(g/2\), and distinct marked
groups at distance at least \(r_N/2\). Over \(T_{\mathfrak a}\le\kappa h^{-2}\),
their respective contributions to outward motion are bounded by
\begin{align*}
 E_1&=C\kappa Nh^{-1}e^{-g^2/(16h^2)},\\
 E_2&=E_1+C\kappa Nh^{-2}r_N e^{-r_N^2/(8h^2)}.
\end{align*}
Since $r_N=8h\sqrt{\log(N+\beta_N)}$, the second term in $E_2/r_N$ is bounded by $C\kappa N\beta_N(N+\beta_N)^{-8}\to0$. Also $E_1/r_N\to0$ by the lower bound on $\beta_N$ in the theorem. Hence $E_1<g/8$ and $E_2<r_N/4$ for all sufficiently large $N$. These bounds apply through the first possible exit, including the exit
step in discrete time, and exclude that exit by the common extremum
argument. Consequently
\[
 \max_{i\in\mathcal I_j}\sup_{r\in I_{\mathfrak a}}|X_i^N(r)-X_i^0|
     \le(k_0-1)r_N+E_2\longrightarrow0,\qquad
 |(X_i^N(r))_\perp-a_j|\ge7g/8\quad(i\notin\mathcal I_j).
\]
Here \(\mathcal I_j\) is the set of marked observations, and
the maximum over an empty marked sample is zero.

Use \(f\) from \eqref{eq:parallel-test} for the marked component.
It vanishes for \(|x_\perp-a_j|\ge g/2\). By the transverse
bound, the unmarked labels therefore contribute zero on the
confinement event. Let \(\epsilon_N=(k_0-1)r_N+E_2\).
On that event,
\[
 \left|\int f\dd\mu^N_{\mathfrak a,\mathrm{end}}
            -\frac1N\sum_{i\in\mathcal I_j}f(X_i^0)\right|
 \le\operatorname{Lip}(f)\epsilon_N\to0.
\]
The probabilities of failure are summable. Since \(0\le f\le1\),
the same estimate gives convergence in mean to the limit of
the marked sample average, which exists in mean and almost
surely by the law of large numbers. It is
\(p\,\E[\sqrt v|G|/(1+\sqrt v|G|)]\).
The deterministic comparison estimate in Theorem~\ref{thm:parallel}
applies at the attained durations, and Proposition~\ref{thm:cov} gives convergence of the reference variance
in direction $e$ to $(v-2s)_+$. The bounded continuous test therefore
has mean-field limit
\(p\,\E[\sqrt{(v-2s)_+}|G|/(1+\sqrt{(v-2s)_+}|G|)]\).
It is strictly smaller than the initial integral because
$(v-2s)_+<v$ and $\PP(|G|>0)=1$.
\end{proof}

\begin{remark}\label{rem:marked-example}
Fix $r_0\ge2$, $V>2\kappa$, $0<p_0<1$, and set
\[
 \rho_0=p_0\delta_0+\sum_{j\ge1}p_j\bigl(\mathcal N(0,VI_{r_0})\otimes\delta_{jg e_1}\bigr),\qquad
 p_j=\frac{c_0}{(1+j)^2\log^2(e+j)},\quad \sum_{j\ge1}p_j=1-p_0.
\]
The first moment is finite because \(\sum_j j p_j<\infty\)
and the tangential first moments are bounded. For every \(q>1\),
\(\int|x|^q\,\dd\rho_0\ge g^q\sum_jj^qp_j=\infty\).
The mean-field estimate in Theorem~\ref{thm:parallel} applies
for \(s_{\mathfrak a}\le\kappa+1\) if \(g\) is chosen using
that bound: there are only the zero and the common Gaussian
spectra, so \(s_{\rm int}\le r_0\sqrt V\) on that larger
interval. Choose \(g\) this way. For each fixed \(c>0\),
there is an index \(j\) with \(C_*p_j^{2/r_0}\le c\), since
the tangential laws are identical and \(p_j\downarrow0\).
For \(s_{\mathfrak a}\to s\in(0,\kappa]\), we have
\(s_{\mathfrak a}\le\kappa+1\) eventually and \(2s<V\).
Theorem~\ref{thm:markedsparse} on the larger interval gives
failure at \(\beta_N=cN^{2/r_0}(\log N)^{3-2/r_0}\).
The law is independent of \(c\) and \(N\). Its atom at zero gives
\(\sup_x\rho_0(B(x,r))\ge p_0\) for every \(r>0\).
\end{remark}

\subsection{Spherical mean-field dynamics and failure of propagation of chaos}

We establish the analogue of Proposition~\ref{thm:cov} for uniform
measures on spheres and combine it with the displacement estimates
of the preceding subsection.

\begin{proposition}\label{prop:sphere-limit}
Let $\sigma_R$ be the uniform probability measure on the $k$-sphere
of radius $R>0$ centered at zero in $\R^{k+1}$, where $k\ge1$.
Under any admissible schedule with $h(r)\le h_*\le1$, the
mean-field law in either model is uniform on a sphere of radius
$R_h(s)$, where $s=s(r)$ is the attained rescaled time. Then
\begin{equation}\label{eq:sphere-limit}
 \sup_s|R_h(s)^2-(R^2-ks)_+|
 \le C_{R,k}h_*^2\log(e/h_*),
\end{equation}
where the supremum is over all attained rescaled times. For every
$s_0<R^2/k$ with $s_0\ge0$, the error at attained times $s\le s_0$
is at most $C_{R,k,s_0}h_*^2$.
The spherical marginal of the mean-field evolution of the orthogonal
product $\sigma_R\otimes\nu$, for any $\nu\in\Pone$ on an
orthogonal subspace, satisfies the same estimates.
\end{proposition}

\begin{proof}
Write $V(r)=R_h(s(r))^2$, $m_k(a)=f_{k+1}(a)$, where $f_{k+1}$
is defined in Lemma~\ref{lem:sphere-moments}, and $a=V/h^2$.
The radius equations and the factorization of the evolution for
orthogonal products were established in the proof of
Theorem~\ref{thm:heavy}. In particular, $V$ is nonnegative
and nonincreasing, and
\[
 V_{\ell+1}=V_\ell[1-\eta_\ell(1-m_k(a_\ell))]^2,
 \qquad
 \dot V(t)=-2V(t)(1-m_k(a(t))),
\]
where $a_\ell=V_\ell/h_\ell^2$ and $a(t)=V(t)/h(t)^2$.
By Lemma~\ref{lem:sphere-moments}, for $a\ge1$,
\[
 \left|a(1-m_k(a))-\frac{k}{2}\right|\le C_k/a,
 \qquad
 0<c_k\le a(1-m_k(a))\le C_k.
\]
Also $m_k$ is nondecreasing and $m_k(1)>0$, since its derivative
is the variance of the first coordinate under the tilted spherical
law, which is strictly positive.

In discrete time put $d_\ell=\eta_\ell h_\ell^2$.
Whenever $V_\ell\ge h_*^2$, we have $a_\ell\ge1$ and
\begin{align}
 \frac{V_\ell-V_{\ell+1}}{d_\ell}
 &=2a_\ell(1-m_k(a_\ell))
 -\eta_\ell a_\ell(1-m_k(a_\ell))^2,\notag\\
 V_\ell-V_{\ell+1}&\ge c_k d_\ell,\qquad
 |V_{\ell+1}-V_\ell+kd_\ell|
 \le C_k d_\ell h_*^2/V_\ell.\label{eq:sphere-defect}
\end{align}
Here the lower bound uses $0\le\eta_\ell(1-m_k(a_\ell))\le1$,
and the upper bound uses
$a_\ell(1-m_k(a_\ell))^2\le C_k/a_\ell$.
Moreover $V_{\ell+1}\ge m_k(1)^2V_\ell$ at these steps.
Assume first that $R\ge h_*$. For any index $j$ up to and including
the first index with $V_j<h_*^2$, if there is one, we have
$V_j\ge m_k(1)^2 h_*^2$. Summation gives
\begin{align*}
 \sum_{\ell<j}\frac{d_\ell}{V_\ell}
 &\le c_k^{-1}\sum_{\ell<j}
             \frac{V_\ell-V_{\ell+1}}{V_\ell}
 \le c_k^{-1}\log\frac{R^2}{V_j},\\
 |V_j-R^2+ks_j|
 &\le C_kh_*^2\log\frac{R^2}{V_j}
 \le C_{R,k}h_*^2\log(e/h_*).
\end{align*}
Since $V_j\ge0$, the last inequality also bounds
$|V_j-(R^2-ks_j)_+|$.
At the first index with $V_j<h_*^2$, both $V_j$ and
$(R^2-ks_j)_+$ are at most $h_*^2+C_{R,k}h_*^2\log(e/h_*)$.
Both are nonincreasing thereafter, giving the required bound at
all subsequent indices.

In continuous time, while $V(t)\ge h_*^2$, we have
\[
 -\dot V(t)\ge2c_k h(t)^2,\qquad
 |\dot V(t)+kh(t)^2|\le C_k h(t)^2h_*^2/V(t).
\]
Consequently,
\[
 |V(t)-R^2+ks(t)|
 \le C_kh_*^2\int_0^t\frac{h(u)^2}{V(u)}\,\dd u
 \le C_k' h_*^2\log\frac{R^2}{V(t)}.
\]
This proves the same estimate up to the first time with
$V(t)=h_*^2$, and the preceding monotonicity argument applies
after that time. In either model, if $R<h_*$, both squared
radii are at most $h_*^2$ throughout. This proves
\eqref{eq:sphere-limit}.

Finally, put $v_0=R^2-ks_0>0$. By \eqref{eq:sphere-limit},
for sufficiently small $h_*$ we have $V(r)\ge v_0/2>h_*^2$
throughout the attained times $s(r)\le s_0$. The logarithmic
bounds before the first crossing are then bounded by
$C_k h_*^2\log(2R^2/v_0)$. For the remaining $h_*$ bounded away
from zero, increasing the constant suffices since both squared
radii are at most $R^2$. This proves the improved estimate.
\end{proof}

\begin{remark}\label{rem:sphere-failure}
More generally, let $\rho_0$ be the orthogonal product of
$m\ge1$ uniform spherical laws $\sigma_{R_j}$ on spheres of
intrinsic dimensions $k_j\ge1$ and radii $R_j>0$, centered at
zero in their respective subspaces, and a probability measure
$\nu\in\Pone$ on the remaining orthogonal subspace.
Put $K=\sum_{j=1}^m k_j$ and let $\pi$ denote the orthogonal
projection onto the sum of the spherical subspaces. For $0<r\le1$,
\[
 \sup_x\rho_0(B(x,r))\le Cr^K.
\]
Indeed, for small $r$ the intersection of each sphere with a ball
centered on the sphere is contained in a tangent graph with bounded
surface Jacobian over a ball of radius $Cr$. An intersection with
an off-center ball is contained in a ball of twice its radius
centered on the sphere. Increasing the constant covers the
remaining $r\le1$. A ball in the product space projects into a
ball of the same radius in each spherical subspace, so independence
gives the asserted estimate.

Consider deterministic schedules at constant bandwidth
$h_N=\beta_N^{-1/2}$ with bounded rescaled terminal times. Under either
\[
 \beta_N\ge C_*N^{2/K}(\log N)^{3-2/K},
 \qquad\text{or}\qquad \beta_N\log N/N^2\longrightarrow\infty,
\]
where $C_*$ is sufficiently large, Proposition~\ref{prop:smallball}
or Theorem~\ref{thm:extremesparse}, respectively, gives
$A_N\to0$ in $L^1$ and almost surely, with $A_N$ as in
\eqref{eq:vanishing-displacement}.
Define $r_j(s)=\sqrt{(R_j^2-k_js)_+}$ and
\[
 D(s)=\left(\sum_{j=1}^m(R_j-r_j(s))^2\right)^{1/2}.
\]
Writing $\sigma=\pi_\#\rho_0$ and $\sigma(s)$ for the product
of the uniform laws of radii $r_j(s)$ (a Dirac measure when
$r_j(s)=0$), we have
\[
 W_1(\sigma,\sigma(s))=D(s).
\]
The coupling preserving the direction in each spherical factor
has constant transportation distance $D(s)$. Conversely the map
$x\mapsto (|x_1|,\ldots,|x_m|)$, where $x_j$ denotes the
$j$th spherical coordinate, is $1$-Lipschitz and sends these two
laws to Dirac measures at their respective vectors of radii.
This proves equality. The same direction-preserving coupling and
\eqref{eq:sphere-limit} give
\[
 \sup_r W_1(\pi_\#\rho_{\mathfrak a,r},\sigma(s(r)))
 \le C h_N\sqrt{\log(e/h_N)}.
\]
The triangle inequality therefore yields
\begin{align*}
 &\sup_r\left|
 W_1(\pi_\#\mu^N_{\mathfrak a,r},\pi_\#\rho_{\mathfrak a,r})
 -D(s(r))\right|\\
 &\qquad\le A_N+W_1(\mu_0^N,\rho_0)
             +C h_N\sqrt{\log(e/h_N)}\longrightarrow0
\end{align*}
in $L^1$ and almost surely. If there is no additional factor,
$\pi$ can be taken to be the identity on the support, and the same convergence holds for $W_1(\mu^N_{\mathfrak a,r},\rho_{\mathfrak a,r})$. In particular,
if $s_{\mathfrak a}\to\kappa>0$, then the terminal projected
Wasserstein discrepancy tends to $D(\kappa)>0$ in both modes of
convergence, and the full Wasserstein discrepancy has at least
this limiting lower bound. Thus propagation of chaos fails.

For a single sphere, the fixed $1$-Lipschitz observable
$f(x,y)=|x|$ already gives the discrepancy
\[
 \int f\,\dd(\mu^N_{\mathfrak a,\mathrm{end}}-
             \rho_{\mathfrak a,\mathrm{end}})
 \longrightarrow R-\sqrt{(R^2-k\kappa)_+}>0
\]
in mean and almost surely, since its initial value is $R$,
its empirical change is bounded by $A_N$, and the mean-field
radius has the indicated limit. The conclusions allow any
first-moment orthogonal factor $\nu$, including noncompact ones.
They apply, for example, at $\beta_N=\sqrt N$ whenever $K\ge5$.
\end{remark}

\section{Gaussian reconstruction}\label{sec:bayes}

For the continuous mean-field evolution at constant bandwidth,
\cite[Lemma~E.11]{base} proves Gaussian prior reconstruction in
$W_1$ as $h\downarrow0$ with $h^2T=\tau/2$.
We estimate the covariance bias in both time models and obtain
quantitative reconstruction and excess-risk bounds at deterministic
and data-dependent terminal times.

Let $(U_i,G_i)_{i\ge1}$ be i.i.d.\ with law
$P\otimes\mathcal N(0,I_d)$, let $\tau>0$ be known, and initialize
at $O_i=U_i+\sqrt\tau G_i$.
Let $\Xi$ be independent of the entire sequence and put
$\mathcal H_N=\sigma(O_1,\ldots,O_N,\Xi)$.
The reconstructed law $\nu_N$ is $\mathcal H_N$-measurable.
We evaluate the posterior mean $m_{\nu_N,\tau}$ defined in
\eqref{eq:decoder} for either of the following choices:
\begin{itemize}
\item $(U,G)$ has law $P\otimes\mathcal N(0,I_d)$ independently of
  $\mathcal H_N$, and $Y=U+\sqrt\tau G$.
\item $(U,Y)=(U_j,O_j)$ for a deterministic $j\in\{1,\ldots,N\}$.
\end{itemize}
For $P\in\Pone$, Bayes' formula gives
$m_{P,\tau}(Y)=\E[U\mid Y]$ almost surely. In either case,
\[
 \E[U\mid\mathcal F_N^Y]=m_{P,\tau}(Y),
 \qquad \mathcal F_N^Y=\mathcal H_N\vee\sigma(Y).
\]
Indeed, in the first case $(U,Y)$ is independent of $\mathcal H_N$;
in the second case $(U_j,O_j)$ is independent of
$\sigma((O_i)_{i\ne j,\,i\le N},\Xi)$.
Thus conditioning on the additional information does not change
$\E[U\mid Y]$.

Write $m_Y=m_{P,\tau}(Y)$ and $\widehat m_Y=m_{\nu_N,\tau}(Y)$.
If $U$ and $\widehat m_Y$ are square-integrable, then
$\widehat m_Y-m_Y$ is $\mathcal F_N^Y$-measurable and
\[
 \E\langle\widehat m_Y-m_Y,m_Y-U\rangle
 =\E\langle\widehat m_Y-m_Y,m_Y-\E[U\mid\mathcal F_N^Y]\rangle
 =0.
\]
Expanding the squared error gives
\begin{equation}\label{eq:risk-identity}
 \mathcal R_N:=\E|m_{\nu_N,\tau}(Y)-U|^2-\E|m_{P,\tau}(Y)-U|^2
 =\E|m_{\nu_N,\tau}(Y)-m_{P,\tau}(Y)|^2.
\end{equation}
For Gaussian $P$, all reconstructed measures considered below are
supported in $\operatorname{conv}\{O_1,\ldots,O_N\}$ by the convex
hull invariance of Theorem~\ref{thm:euler}. In particular,
$|m_{\nu_N,\tau}(Y)|\le\max_i|O_i|$, so the squared errors
are integrable. The estimates are uniform in the deterministic
choice of $j$.

Local $W_1$-continuity of the Gaussian posterior mean was established
in \cite[Proposition~E.1]{base}. For comparison with a Gaussian
measure, we give an explicit bound in terms of $|y-m|$.
Let $\Gamma=\mathcal N(m,S)$ with $0\preceq S\preceq C_0I_d$ and
write $D=W_1(\nu,\Gamma)$ for $\nu\in\Pone(\R^d)$.
Completing the square in each positive-variance coordinate, as in
Section~\ref{sec:gaussian}, gives
\[
 Z_{\sqrt\tau,\Gamma}(y)
 =\det(I_d+S/\tau)^{-1/2}
   e^{-\frac12(y-m)^\top(S+\tau I_d)^{-1}(y-m)}
 \ge c\,e^{-|y-m|^2/(2\tau)},
\]
where $c=(1+C_0/\tau)^{-d/2}$. The formula also holds in the
zero-variance coordinates. The proof of
Corollary~\ref{cor:local-drift}, applied after translation by $m$,
gives
\[
 Z_{\sqrt\tau,\Gamma}(y)
 |b_{\sqrt\tau,\nu}(y)-b_{\sqrt\tau,\Gamma}(y)|
 \le C(1+|y-m|)D,
\]
since $\int|x-m|\,\dd\Gamma(x)\le\sqrt{dC_0}$.
As $m_{\nu,\tau}(y)=y+b_{\sqrt\tau,\nu}(y)$, it follows that
\begin{equation}\label{eq:decodercore}
 \sup_{|y-m|\le R}|m_{\nu,\tau}(y)-m_{\Gamma,\tau}(y)|
 \le C(1+R)e^{R^2/(2\tau)}W_1(\nu,\Gamma).
\end{equation}
Here and below the constants in this comparison depend only on
$d,\tau,C_0$.

The growth bound in the proof of Corollary~\ref{cor:local-drift}
also gives
\[
 |m_{\nu,\tau}(y)-m|
 \le 2|y-m|+\int|x-m|\,\dd\nu(x)
 \le 2|y-m|+\sqrt{dC_0}+D.
\]
Consequently, if $D\le1$, then
$|m_{\nu,\tau}(y)-m|\le C(1+|y-m|)$.

For $S\succeq0$, put $A(S)=I_d-\tau(S+\tau I_d)^{-1}$.
By \eqref{eq:gaussian-posterior},
$m_{\mathcal N(m,S),\tau}(y)=m+A(S)(y-m)$ and $\|A(S)\|\le1$.
The resolvent identity yields, for $S,S'\succeq0$,
\[
 \|A(S)-A(S')\|
 \le\tau\|(S+\tau I_d)^{-1}\|\,\|S-S'\|
         \|(S'+\tau I_d)^{-1}\|
 \le\tau^{-1}\|S-S'\|.
\]
In particular,
\[
 |m_{\mathcal N(m,S),\tau}(y)-m_{\mathcal N(m,S'),\tau}(y)|
 \le\tau^{-1}\|S-S'\|\,|y-m|.
\]

\begin{lemma}\label{lem:risk}
Let $P=\mathcal N(m,\Sigma_P)$, $\Sigma_P\succeq0$, and let
$\Lambda_0=\|\Sigma_P+\tau I_d\|$.
Use the Gaussian observation model above and either of the
specified choices of $(U,Y)$. Let $\nu_N$ be a random probability
measure supported in $\operatorname{conv}\{O_1,\ldots,O_N\}$
almost surely, and let $\Gamma_N=\mathcal N(m,\Sigma_N)$ with
random covariance $0\preceq\Sigma_N\preceq C_0 I_d$ almost surely.
If $\E W_1(\nu_N,\Gamma_N)\le C_0N^{-b}$ for some $b>0$, then
for every $0<b'<b\tau/(\tau+\Lambda_0)$,
\begin{equation}\label{eq:risk}
 \E|m_{\nu_N,\tau}(Y)-m_{P,\tau}(Y)|^2
 \le C N^{-b'}+
 C\E[\|\Sigma_N-\Sigma_P\|^2|Y-m|^2].
\end{equation}
The constants depend only on $d,\Sigma_P,\tau,C_0,b,b'$.
For $\mathcal H_N$-measurable $\nu_N$, the left-hand side is
$\mathcal R_N$.
\end{lemma}
\begin{proof}
Put $D_N=W_1(\nu_N,\Gamma_N)$, $r=|Y-m|$ and
$\Delta_N=|m_{\nu_N,\tau}(Y)-m_{\Gamma_N,\tau}(Y)|$.
Let $\alpha=b'/b\in(0,\tau/(\tau+\Lambda_0))$.
On $\{D_N\le1\}$, \eqref{eq:decodercore} and the growth
bound above imply
\begin{align*}
 \Delta_N^2
 &\le C(1+r)^2\min\{1,D_N^2e^{r^2/\tau}\}\\
 &\le C(1+r)^2D_N^\alpha e^{\alpha r^2/(2\tau)}.
\end{align*}
Since $Y\sim\mathcal N(m,\Sigma_P+\tau I_d)$, the inequality
$\alpha/[\tau(1-\alpha)]<1/\Lambda_0$ ensures that
\[
 \E\left[(1+r)^{2/(1-\alpha)}
       e^{\alpha r^2/(2\tau(1-\alpha))}\right]<\infty.
\]
H\"older's inequality with exponents $1/\alpha$ and
$1/(1-\alpha)$ therefore gives
\[
 \E[\Delta_N^2\one_{\{D_N\le1\}}]
 \le C(\E D_N)^\alpha\le CN^{-b'}.
\]
No independence between $Y$ and the random measures is needed.

On $\{D_N>1\}$, the hull condition and the Gaussian formula give
$\Delta_N\le M_N+r$, where $M_N=\max_{i\le N}|O_i-m|$.
The Gaussian tail estimate and the union bound give
$\PP(M_N>u)\le\min\{1,CNe^{-cu^2}\}$ for $u\ge0$.
Integrating this bound against $2p u^{2p-1}\dd u$, with the
integral split at $C'\sqrt{\log(e+N)}$ for sufficiently large
$C'$, yields
$\E M_N^{2p}\le C_p[\log(e+N)]^p$ for every $p>1$.
Choose $p>1/(1-\alpha)$. By H\"older's and Markov's inequalities,
\begin{align*}
 \E[\Delta_N^2\one_{\{D_N>1\}}]
 &\le (\E(M_N+r)^{2p})^{1/p}\PP(D_N>1)^{1-1/p}\\
 &\le C_p\log(e+N)N^{-b(1-1/p)}\le C N^{-b'}.
\end{align*}
Thus $\E\Delta_N^2\le C N^{-b'}$. Finally, the Gaussian
posterior-mean comparison above, with $S=\Sigma_N$ and
$S'=\Sigma_P$, gives \eqref{eq:risk} by the triangle inequality
and $(a+b)^2\le2a^2+2b^2$.
\end{proof}

\begin{proof}[Proof of Theorem~\ref{thm:bayes}]
The initial law is $\rho_0=\mathcal N(m,\Sigma_P+\tau I_d)$.
Let $\lambda_i\ge0$ be the eigenvalues of $\Sigma_P$ and
write $S_N$ for the covariance of $\rho_{\mathfrak a,\mathrm{end}}$.
In the initial eigenbasis its eigenvalues $V_i$ are given by
\eqref{eq:gaussianrec} or \eqref{eq:gaussianode}, with initial
values $\lambda_i+\tau$. Put $s=s_{\mathfrak a}$. By
Proposition~\ref{thm:cov} and the $1$-Lipschitz property of
the positive part,
\[
 |V_i-\lambda_i|
 \le C h_*^2\log(e/h_*)+2|s-\tau/2|.
\]
In the constant-bandwidth case $h_*=h_N$ for positive total time.
If $\lambda_i>0$, then for sufficiently large $N$ we have
$s\le\tau/2+\lambda_i/4<(\tau+\lambda_i)/2$. The sharper
estimate in Proposition~\ref{thm:cov} therefore gives
$|V_i-\lambda_i|\le C h_*^2+2|s-\tau/2|$.
For $\lambda_i=0$ the same proposition gives the one-sided bound
\[
 0\le V_i\le C h_*^2\log(e/h_*)+(\tau-2s)_+.
\]

Write
\[
 B_N=\begin{cases}
 h_*^2+|s-\tau/2|,&\Sigma_P\succ0,\\
 h_*^2\log(e/h_*)+|s-\tau/2|,&\text{otherwise}.
 \end{cases}
\]
The preceding estimates give $\|S_N-\Sigma_P\|\le C B_N$.
Coupling the two Gaussians by the same standard normal vector
and using Cauchy--Schwarz gives
\[
 W_1(\rho_{\mathfrak a,\mathrm{end}},P)
 \le\left(\sum_i|\sqrt{V_i}-\sqrt{\lambda_i}|^2\right)^{1/2}.
\]
For $\lambda_i>0$ we use
$|\sqrt{V_i}-\sqrt{\lambda_i}|\le |V_i-\lambda_i|/\sqrt{\lambda_i}$;
for $\lambda_i=0$ the squared difference is $V_i$.
Thus the Gaussian bias is bounded by $CB_N^{1/2}$ in general
and by $CB_N$ when $\Sigma_P\succ0$ (for $N$ sufficiently large
that $B_N\le1$).
The triangle inequality and Theorem~\ref{thm:gauss} give
\eqref{eq:reconstruction} and its positive-definite refinement.
The almost-sure rate in Theorem~\ref{thm:gauss} and the same
deterministic Gaussian bias give the corresponding almost-sure
bounds for $W_1(\nu_N,P)$.

For the posterior mean, put $\Gamma_N=\rho_{\mathfrak a,\mathrm{end}}$,
so $0\preceq S_N\preceq\Sigma_P+\tau I_d$. By \eqref{eq:decodercore}
and the Gaussian posterior-mean comparison, for every fixed $R>0$,
\[
 Q_{N,R}\le C_R\big[W_1(\nu_N,\Gamma_N)+B_N\big].
\]
Theorem~\ref{thm:gauss} gives the claimed bound in expectation and
the almost-sure bound. The latter holds simultaneously for all
integer $R\ge1$ because the same Wasserstein estimate works for
every $R$.

Finally, Lemma~\ref{lem:risk} and
$\E W_1(\nu_N,\Gamma_N)\le CN^{-b}$ give
\[
 \mathcal R_N\le CN^{-b'}+CB_N^2,
 \qquad 0<b'<\frac{b\tau}{\tau+\|\Sigma_P+\tau I_d\|},
\]
using $\E|Y-m|^2=\operatorname{tr}(\Sigma_P+\tau I_d)$.
This is the claimed risk estimate, including the improved bias
for positive-definite $\Sigma_P$.
\end{proof}

\subsection{Covariance bias in continuous time}

We use the rescaled time $s=s(t)$ of Section~\ref{sec:time}.
On a positive finite time interval this change of variable is
bi-Lipschitz; in this subsection $h(s)$ denotes the bandwidth
composed with its inverse. By \eqref{eq:gaussianode}, a positive
covariance eigenvalue satisfies
\[
 \frac{\dd V}{\dd s}=-\frac{2V}{V+h(s)^2}.
\]
At constant bandwidth the separated integral also appears in
\cite[Theorem~F.1]{base}, whose denoising time is our rescaled time
$s=h^2t$.

\begin{theorem}\label{thm:bias}
Let $V(0)=V_0>0$, and put $a(s)=h(s)^2$.
\textup{(i)} Fix $0<\epsilon<V_0/2$. For $0<S\le V_0/2-\epsilon$,
write $M(s)=V_0-2s$, $h_*=\operatorname*{ess\,sup}_{0\le s\le S}h(s)$,
and define
\[
 A(s)=2\int_0^s\frac{a(u)}{M(u)}\,\dd u.
\]
Uniformly over $0\le s\le S$, as $h_*\downarrow0$,
\[
 V(s)=M(s)+A(s)-2\int_0^s
 \frac{a(u)(A(u)+a(u))}{M(u)^2}\,\dd u
 +O_{V_0,\epsilon}(h_*^6).
\]
In particular, $0\le A(s)-(V(s)-M(s))\le C_{V_0,\epsilon}h_*^4$.
At constant bandwidth, with $\ell(s)=\log(V_0/M(s))$, this gives
\[
 V(s)=M(s)+h^2\ell(s)-\frac{h^4\ell(s)}{M(s)}
 +O_{V_0,\epsilon}(h^6).
\]
At $S=0$ these expansions are exact with zero remainder.

\textup{(ii)} At constant bandwidth the rescaled time at which the
variance first attains $v\in(0,V_0]$ is
\begin{equation}\label{eq:scalar-hit-continuous}
 S(v;V_0)=\tfrac12\big[V_0-v+h^2\log(V_0/v)\big].
\end{equation}
For $h^2\le V_0$, in particular,
\[
 S(h^2;V_0)-V_0/2
 =\tfrac{h^2}{2}\big[\log(V_0/h^2)-1\big].
\]
More generally, for any attained rescaled time $s$, put
\[
 z=\frac{2s-V_0}{h^2}-\log(V_0/h^2).
\]
Then $V(s)/h^2$ is exactly the unique positive solution $w$ of
$w+\log w=-z$. At $s=V_0/2$, writing $\ell=\log(V_0/h^2)$,
we have, as $h\downarrow0$,
\[
 V(V_0/2)=h^2\left[\ell-\log\ell
             +O\left(\frac{\log\ell}{\ell}\right)\right].
\]
The error bound is uniform in the following sense: if
$s=V_0/2+h^2\xi$ with $|\xi|\le C_0$, then
\[
 \frac{V(s)}{h^2}=\ell-\log\ell-2\xi
              +O_{C_0}\left(\frac{\log\ell}{\ell}\right).
\]
\end{theorem}
\label{proof:thm:bias}
\begin{proof}
\textup{(i)} Put $B=V-M$. On $[0,S]$ we have $M\ge2\epsilon$ and
\[
 B(0)=0,\qquad B'=\frac{2a}{M+B+a},\qquad 0\le B\le A
 \le C_{V_0,\epsilon}h_*^2.
\]
In particular, almost everywhere,
\[
 0\le A'-B'=\frac{2a(B+a)}{M(M+B+a)}
 \le C_{V_0,\epsilon}h_*^4.
\]
Integration gives the first-order expansion and its one-sided
remainder estimate. For the next term use the exact identity
\[
 B'=\frac{2a}{M}-\frac{2a(B+a)}{M^2}
       +\frac{2a(B+a)^2}{M^2(M+B+a)}.
\]
The last term is $O_{V_0,\epsilon}(h_*^6)$, and replacing $B$ by
$A$ in the second term incurs an error of the same order.
Integration proves the expansion, since $S\le V_0/2$.
At constant bandwidth, $A(s)=h^2\ell(s)$ and
\[
 \frac{\dd}{\dd s}\frac{\ell(s)}{M(s)}
 =\frac{2(1+\ell(s))}{M(s)^2}.
\]
Substitution gives the stated constant-bandwidth formula.

\textup{(ii)} At constant $h$, separation of variables yields
\[
 2S(v;V_0)=\int_v^{V_0}(1+h^2/u)\,\dd u
 =V_0-v+h^2\log(V_0/v).
\]
The hitting time is finite for every positive $v$, and the variance
remains positive at all finite times. Substituting $v=h^2w$ and
$s=S(v;V_0)$ gives $w+\log w=-z$. The function
$w\mapsto w+\log w$ is strictly increasing from $-\infty$ to $\infty$
on $(0,\infty)$, which proves the exact description.
For $s=V_0/2+h^2\xi$ let $L=\ell-2\xi$. For $L>2$, the solution of
$w+\log w=L$ satisfies
\[
 L-\log L\le w\le L,
 \qquad
 w-(L-\log L)=\log(L/w)
 \le-\log(1-\log L/L).
\]
The last expression is $O(\log L/L)$. For bounded $\xi$,
$\log L=\log\ell+O_{C_0}(1/\ell)$, proving both trace estimates.
\end{proof}

For variable bandwidths, the same differential equation gives the
identity
\[
 2s=V_0-V(s)+\int_0^s a(u)
                  \left(-\frac{\dd}{\dd u}\log V(u)\right)\dd u.
\]
If $0<\underline h\le h(u)\le\overline h$ almost everywhere on the
interval, then
\[
 V_0-V(s)+\underline h^2\log\frac{V_0}{V(s)}
 \le 2s\le
 V_0-V(s)+\overline h^2\log\frac{V_0}{V(s)}.
\]
Since $v\mapsto V_0-v+h^2\log(V_0/v)$ is strictly decreasing,
$V_{\underline h}(s)\le V(s)\le V_{\overline h}(s)$, where $V_h$
denotes the solution at constant bandwidth $h$ with the same initial
variance. These bounds hold on the entire rescaled interval, including
near and after $V_0/2$, and are attained for the respective constant
bandwidths.

\subsection{Covariance bias in discrete time}

The quadratic term in the covariance recursion \eqref{eq:gaussianrec}
contributes to the leading bias when the step sizes do not tend to zero.
At the next order, a shortened final step must also be taken into account.

\begin{proposition}\label{prop:variable-bias}
Let $V_0>0$, $0<\epsilon<V_0/2$, $a_k=h_k^2$,
$d_k=\eta_k a_k$, and $s_k=\sum_{j<k}d_j$. Suppose that
$s_L\le V_0/2-\epsilon$, and put
\[
 M_k=V_0-2s_k,\qquad J_k=\sum_{j<k}d_j a_j,\qquad
 A_k=\sum_{j<k}\frac{(2+\eta_j)d_j a_j}{M_j}.
\]
Uniformly over the bandwidths and step sizes, as $h_*\downarrow0$,
\begin{equation}\label{eq:variable-prebias}
 V_L=M_L+A_L+O_{V_0,\epsilon}(h_*^4).
\end{equation}
More precisely,
$0\le A_L-(V_L-M_L)\le C_{V_0,\epsilon}h_*^2J_L$, and
\[
 V_L=M_L+A_L-
 \sum_{k<L}\frac{d_k a_k}{M_k^2}
 \big[(2+\eta_k)A_k+(2+2\eta_k)a_k\big]
 +O_{V_0,\epsilon}(h_*^4J_L).
\]
In particular, the last remainder is $O_{V_0,\epsilon}(h_*^6)$.

For constant $h$ and step size $\eta\in(0,1]$, allowing a single
shorter final step, set $a=h^2$, $c_\eta=1+\eta/2$,
$b_\eta=\eta+\eta^2/4$, and $\ell_L=\log(V_0/M_L)$.
Write $s_L/a=n\eta+\theta$, where $n$ is a nonnegative integer
and $0\le\theta<\eta$ (with $\theta=0$ when all steps are full).
Then
\begin{equation}\label{eq:prebias}
 V_L=M_L+c_\eta h^2\ell_L+O_{V_0,\epsilon}(h^4).
\end{equation}
The expansion to the next order is
\[
 \begin{aligned}
 V_L={}&M_L+c_\eta a\ell_L\\
 &-a^2\left[\frac{c_\eta^2\ell_L+\theta(\eta-\theta)}{M_L}
       +b_\eta\left(\frac1{M_L}-\frac1{V_0}\right)\right]
 +O_{V_0,\epsilon}(a^3).
 \end{aligned}
\]
The constants are uniform also in $0<\eta\le1$. For $L=0$
all expansions are exact with zero remainder.
\end{proposition}
\begin{proof}
Put $D_k=V_k-M_k$. Expanding the square in
\eqref{eq:gaussianrec} gives
\begin{equation}\label{eq:exact-covariance-defect}
 D_{k+1}-D_k=d_k a_k\left(\frac{2}{V_k+a_k}
                 +\frac{\eta_k V_k}{(V_k+a_k)^2}\right).
\end{equation}
Since $D_0=0$, this identity gives $D_k\ge0$, and hence
$V_k\ge M_k\ge2\epsilon$. Both fractions in parentheses
are bounded above by the corresponding fractions with denominator
$M_k$ and numerator $2$ or $\eta_k$. Consequently,
\[
 0\le D_k\le A_k\le \frac{3}{2\epsilon}J_k
 \le C_{V_0,\epsilon}h_*^2.
\]
Writing $V_k=M_k+D_k$, the expression in parentheses in
\eqref{eq:exact-covariance-defect} equals
\[
 \frac{2+\eta_k}{M_k}
 -\frac{(2+\eta_k)D_k+(2+2\eta_k)a_k}{M_k^2}
 +O_{V_0,\epsilon}(h_*^4).
\]
Indeed, use $V_k/(V_k+a_k)^2=(V_k+a_k)^{-1}
-a_k(V_k+a_k)^{-2}$ and Taylor-expand the reciprocals at $M_k$.
The bound $D_k+a_k\le C h_*^2$ and $M_k\ge2\epsilon$
ensure uniformity of the remainder. Summing the difference
between the leading term and the exact increment gives
\[
 0\le A_j-D_j\le C_{V_0,\epsilon}h_*^2J_j,
 \qquad 0\le j\le L.
\]
Since $J_j\le s_Lh_*^2$, replacing $D_k$ by $A_k$ in the
second-order term costs at most $C_{V_0,\epsilon}h_*^4$
in the expression in parentheses. Multiplication by $d_k a_k$
and summation prove both variable-bandwidth expansions.

Now let $a_k=a=h^2$, and let all steps except a possible last
step have size $\eta$. Write $M(s)=V_0-2s$, $f(s)=1/M(s)$,
and $\ell(s)=\log(V_0/M(s))$. Taylor's formula on each interval
$[s_k,s_{k+1}]$ gives
\[
 \int_0^{s_L} f(s)\,\dd s
 =\sum_{k<L}d_k f(s_k)+\frac12\sum_{k<L}d_k^2f'(s_k)
 +O_{V_0,\epsilon}(a^2),
\]
where $\sum d_k^3\le a^2s_L$. Since $d_k=\eta a$ except
possibly for the final interval of length $\theta a$,
\[
 \sum_{k<L}d_k^2 f'(s_k)
 =\eta a\int_0^{s_L} f'(s)\,\dd s+O_{V_0,\epsilon}(a^2).
\]
Here the difference due to the shortened interval is $O(a^2)$,
and the left Riemann sum for $f'$ has error $O(a)$.
The contribution to $A_L$ from replacing $2+\eta$ by $2+\theta$
on the shortened interval is
$-a^2\theta(\eta-\theta)f(s_L)+O_{V_0,\epsilon}(a^3)$.
Using $\int_0^{s_L} f(s)\,\dd s=\ell_L/2$, we obtain
\[
 A_L=c_\eta a\ell_L-a^2\left[
 c_\eta\eta\left(\frac1{M_L}-\frac1{V_0}\right)
 +\frac{\theta(\eta-\theta)}{M_L}\right]
 +O_{V_0,\epsilon}(a^3).
\]
In particular, $A_k=c_\eta a\ell(s_k)+O(a^2)$ for all
$k\le L$. In the second-order sum of the variable-bandwidth
expansion we may use this approximation, replace the last
coefficient by its full-step value, and pass to the integral,
with total error $O(a^3)$. Thus
\[
 \begin{aligned}
 &\sum_{k<L}\frac{d_k a}{M_k^2}
       [(2+\eta_k)A_k+(2+2\eta_k)a]\\
 &\quad=a^2\int_0^{s_L}
 \frac{2c_\eta^2\ell(s)+2(1+\eta)}{M(s)^2}\,\dd s+O(a^3)\\
 &\quad=a^2\left[\frac{c_\eta^2\ell_L}{M_L}
 +(1+\eta-c_\eta^2)\left(\frac1{M_L}-\frac1{V_0}\right)\right]
 +O(a^3).
 \end{aligned}
\]
The last equality follows from $M'=-2$ and $\ell'=2/M$.
Combining the two formulas, and using
$c_\eta\eta+1+\eta-c_\eta^2=b_\eta$, proves the assertion.
All estimates used only $d_k\le a$ and $0<\eta\le1$.
\end{proof}

\begin{remark}\label{rem:bias-correction}
For a positive scalar target $v<V_0$, take $s_*=(V_0-v)/2$,
$a=h^2$ and $\ell_* =\log(V_0/v)$. At constant bandwidth and
fixed step size $\eta$, with a possible shorter final step,
the corrected rescaled duration
\[
 s_1=s_*+\tfrac12 c_\eta a\ell_*
\]
gives $V(s_1)-v=O(h^4)$ by \eqref{eq:prebias}.
Here $V(s)$ denotes the variance after $\lfloor s/(\eta a)\rfloor$
full steps and, if necessary, one shorter step. The next-order
expansion of Proposition~\ref{prop:variable-bias} gives
\[
 V(s_1)-v=-a^2\left[b_\eta\left(\frac1v-\frac1{V_0}\right)
                   +\frac{\theta_1(\eta-\theta_1)}v\right]+O(a^3),
\]
where $\theta_1=s_1/a-\eta\lfloor s_1/(\eta a)\rfloor$.
Indeed, $M(s_1)=v-c_\eta a\ell_*$ and
$\ell(s_1)=\ell_*+c_\eta a\ell_*/v+O(a^2)$, so the
terms involving $c_\eta^2a^2\ell_*/v$ cancel. Define
\[
 s_2=s_1-\frac{a^2}{2}\left[b_\eta\left(\frac1v-\frac1{V_0}\right)
                         +\frac{\theta_1(\eta-\theta_1)}v\right].
\]
The function $t\mapsto\theta(\eta-\theta)$, with
$\theta=t-\eta\lfloor t/\eta\rfloor$, is continuous and
$\eta$-Lipschitz on $\R$. Since $(s_2-s_1)/a=O(a)$,
its change between the two durations contributes only $O(a^3)$
to the variance. The remaining terms of the expansion change
by $-2(s_2-s_1)+O(a^3)$. Hence
\[
 V(s_2)-v=O(h^6).
\]
For fixed $v>0$ the corresponding Gaussian $W_1$ bias is also
$O(h^6)$, by coupling with the same standard Gaussian vector.
In continuous time the duration $S(v;V_0)$ in
Theorem~\ref{thm:bias} gives the exact scalar stop.

For distinct positive prior covariance eigenvalues $0<v_1<v_2$
with initial values $v_i+\tau$, where $\tau>0$, a common
terminal time cannot remove the leading bias in both directions.
In fact, for a common discrete schedule with $h_*\to0$ and
$s_L$ in a fixed sufficiently small neighbourhood of $\tau/2$,
put $B_i=V_{i,L}-v_i$ and
$M_{i,k}=v_i+\tau-2s_k$. The first part of
Proposition~\ref{prop:variable-bias} gives
\[
 B_1-B_2=(v_2-v_1)\sum_{k<L}
 \frac{(2+\eta_k)d_k a_k}{M_{1,k}M_{2,k}}
 +O_{v_1,v_2,\tau}(h_*^2 J_L).
\]
In this neighbourhood the $M_{i,k}$ are bounded below by a
positive constant and above by $v_i+\tau$. Thus, for sufficiently
small $h_*$,
\[
 \max_i|B_i|\ge\tfrac12|B_1-B_2|\ge c_{v_1,v_2,\tau}J_L.
\]
In particular, at constant bandwidth, $J_L=h^2s_L$, and
$\max_i|B_i|\ge c h^2$ for arbitrary step sizes. This lower
bound holds for all common terminal durations: choose
$0<\delta<\min\{\tau/4,v_1/4\}$. For durations below
$\tau/2-\delta$, $V_{i,L}\ge v_i+\tau-2s_L\ge v_i+2\delta$.
For durations above $\tau/2+\delta$, the first attained time
above $\tau/2+\delta/2$ lies within $h^2$ of that time.
By \eqref{eq:variable-prebias} applied to this prefix, its
variance in direction $i$ is at most $v_i-\delta+O(h^2)$.
Monotonicity gives the same upper bound at the terminal time.
The intermediate durations are covered by the estimate for
$J_L$. In continuous time the analogous argument follows from
Theorem~\ref{thm:bias}, with
$J=\int_0^s h(u)^2\,\dd u$: the first-order remainder is
bounded by $Ch_*^2J$ upon integrating $A'-B'$ in its proof.

At constant bandwidth the sharp leading minimax error for these
two directions can also be identified. In continuous time set
$c_\eta=1$ for the following formula; in discrete time fix
$\eta\in(0,1]$ with a possible shorter final step. Write
$\ell_i=\log((v_i+\tau)/v_i)$. Then
\[
 \inf_{s\ge0}\max_{i=1,2}|V_i(s)-v_i|
 =\tfrac12c_\eta h^2(\ell_1-\ell_2)+O(h^4).
\]
Indeed, the duration $s=\tau/2+\tfrac14 c_\eta h^2(\ell_1+\ell_2)$
gives the upper bound by \eqref{eq:prebias} or Theorem~\ref{thm:bias}.
For the lower bound it suffices to consider durations whose maximum
error is at most $C h^2$, with a fixed $C$ larger than the leading
coefficient of this upper bound. The preceding monotonicity argument
places such durations in the indicated neighbourhood of $\tau/2$.
The first-order expansions then give $s=\tau/2+O(h^2)$ and
\[
 B_i=-2(s-\tau/2)+c_\eta h^2\ell_i+O(h^4).
\]
Subtracting and using $\max_i|B_i|\ge|B_1-B_2|/2$ proves
the lower bound. Since $\ell_1>\ell_2$, the minimax error is
strictly positive to order $h^2$.
\end{remark}

\subsection{Covariance estimates near vanishing limiting variance}

\begin{theorem}\label{thm:collapse-sharp}
Fix $V_0>0$. At constant bandwidth $h\downarrow0$, use step
size $0<\eta\le1$, allowing a single shortened final step.
Put $w_0=V_0/h^2$, $a_\eta=1+\eta/2$,
$b_\eta=\eta+\eta^2/4$, and $\ell_0=\log w_0$.
Let $L_\times$ denote the first full-step index at which
$V_{L_\times}\le h^2$. Then
\begin{align}
 s_{L_\times}&=V_0/2+(a_\eta/2)h^2\log w_0+O(h^2),
                    \label{eq:sharp-cross}\\
 \frac{V(s)}{h^2}&=a_\eta(\ell_0-\log\ell_0-\log a_\eta)-2\xi
       +O_{C_0}\left(\frac{\log\ell_0}{\ell_0}\right),
                    \label{eq:sharp-trace}
\end{align}
where the second estimate holds at every attained time
$s=V_0/2+h^2\xi$ with $|\xi|\le C_0$.
Both estimates are uniform in $0<\eta\le1$.
More precisely, at such a time, write
$s/h^2=n\eta+\theta$ with $0\le\theta<\eta$, and put
$X=a_\eta\ell_0-2\xi$ and $b=b_\eta+\theta(\eta-\theta)$.
Then
\[
 \frac{V(s)}{h^2}=X-a_\eta\log X+
 \frac{a_\eta^2\log X-b}{X}
 +O_{C_0}\left(\frac{(\log X)^2}{X^2}\right).
\]
\end{theorem}
\begin{proof}
Write $w_k=V_k/h^2$ for the full-step iterates and
$q=\eta/(1+w_k)$. By \eqref{eq:gaussianrec}, as long as $w_k\ge1$,
\[
 w_k-w_{k+1}=w_kq(2-q)\in[\eta/2,2\eta],
 \qquad w_{k+1}\ge w_k/4.
\]
In particular the crossing exists and $w_{L_\times}\in[1/4,1]$.
For $w=w_k\ge1$ and $w'=w_{k+1}$, expansion of the exact recursion
and of $-2\log(1-q)$ gives
\begin{align*}
 w'-w+2\eta
 &=\frac{2\eta+\eta^2}{w}-\frac{2\eta+2\eta^2}{w^2}
       +O(\eta/w^3),\\
 \log(w/w')&=\frac{2\eta}{w}+\frac{\eta^2-2\eta}{w^2}
       +O(\eta/w^3),\\
 (w')^{-1}-w^{-1}&=\frac{2\eta}{w^2}+O(\eta/w^3).
\end{align*}
The errors are uniform in $\eta$: for the logarithm and reciprocal
we expand at $q=0$ using $q\le1/2$, and for the rational terms
we use $(1+w)^{-1}=w^{-1}-w^{-2}+O(w^{-3})$.
Since
\[
 -(2\eta+2\eta^2)-a_\eta(\eta^2-2\eta)=-2\eta b_\eta,
\]
the function $H_\eta(w)=w+a_\eta\log w+b_\eta/w$ satisfies
\[
 H_\eta(w')-H_\eta(w)+2\eta=O(\eta/w^3).
\]
For every $j\le L_\times$,
\[
 \sum_{k<j}\frac{\eta}{w_k^3}
 \le 2\sum_{k<j}\int_{w_{k+1}}^{w_k}u^{-3}\,\dd u
 \le w_j^{-2}.
\]
Consequently,
\begin{equation}\label{eq:collapse-invariant}
 H_\eta(w_j)=H_\eta(w_0)-2s_j/h^2+O(w_j^{-2}),
 \qquad j\le L_\times.
\end{equation}
At $j=L_\times$ the crossing bounds give \eqref{eq:sharp-cross}.
In particular, any full-step index at rescaled time $V_0/2+O(h^2)$
precedes the crossing for sufficiently small $h$, uniformly in $\eta$.
At such an index the invariant implies
\[
 w_j+a_\eta\log w_j=a_\eta\ell_0+O_{C_0}(1).
\]
As $w_j\ge1$, this first gives $w_j\le a_\eta\ell_0+C$,
and then $w_j=a_\eta\ell_0+O_{C_0}(\log\ell_0)$.

To account for a shortened step, let $w=w_n$ be the preceding
full-step value and $\widetilde w=w(1-\theta/(1+w))^2$ the value after the shortened step.
The preceding full-step value $w_n$ is attained at rescaled time
$V_0/2+O(h^2)$.
The same expansions, now for the step size $\theta$, yield
\[
 H_\eta(\widetilde w)-H_\eta(w)+2\theta
 =\frac{\theta(\theta-\eta)}{w}+O(\theta/w^2).
\]
Since $|w-\widetilde w|\le2\theta$, and $w\asymp\ell_0$,
we may replace $w$ by $\widetilde w$ in the reciprocal, at a cost
$O(\widetilde w^{-2})$. Combining with
\eqref{eq:collapse-invariant}, including the case $\theta=0$, gives
\[
 \widetilde w+a_\eta\log\widetilde w+\frac{b}{\widetilde w}
 =X+O_{C_0}(X^{-2}),
\]
where the initial term $b_\eta/w_0$ is absorbed into the error.
For
\[
 y=X-a_\eta\log X+\frac{a_\eta^2\log X-b}{X},
\]
Taylor expansion shows that
$y+a_\eta\log y+b/y=X+O((\log X)^2/X^2)$.
Both $y$ and $\widetilde w$ are comparable to $X$, and the
derivative of $u+a_\eta\log u+b/u$ is at least $1/2$
on the interval between them for large $X$. The mean-value theorem
proves the more precise expansion. Finally,
$\log X=\log\ell_0+\log a_\eta+O_{C_0}(\ell_0^{-1})$ gives
\eqref{eq:sharp-trace}.
\end{proof}

The Gaussian covariance recursion \eqref{eq:gaussianrec} applies
with the actual step size at every update. For the stopping rules
below we estimate the rescaled time required to attain a prescribed
positive variance at constant bandwidth with variable step sizes.

\begin{lemma}\label{lem:scalar-hit}
At constant bandwidth $h>0$, suppose a discrete Gaussian
variance started at $W_0>0$ attains $v\in(0,W_0)$ at rescaled
duration $s$. The step sizes may be arbitrary in $(0,1]$.
Then
\begin{equation}\label{eq:scalar-hit-bound}
 0\le2s-(W_0-v)\le\tfrac32 h^2\log(W_0/v).
\end{equation}
If the variance at the beginning of each step is at least $2h^2$,
then also
\[
 2s-(W_0-v)\ge h^2\log(W_0/v).
\]
In continuous time the latter inequality is an equality, without
any restriction on the variance, by \eqref{eq:scalar-hit-continuous}.
\end{lemma}
\begin{proof}
With $q_k=\eta_kh^2/(W_k+h^2)$, \eqref{eq:covdefect} gives
\[
 0\le2\eta_kh^2-(W_k-W_{k+1})\le3h^2q_k.
\]
Sum to the attained value $v$ and use
$2\sum_kq_k\le\log(W_0/v)$ from \eqref{eq:covlog}.
If $w_k=W_k/h^2\ge2$, then $q_k\le1/3$ and
\begin{align*}
 \log(w_k/w_{k+1})&=-2\log(1-q_k)\\
 &\le2q_k+\frac{q_k^2}{1-q_k}
 \le2q_k+w_kq_k^2=w_{k+1}-w_k+2\eta_k.
\end{align*}
The first inequality follows from the logarithmic series,
and the second from $(1-q_k)^{-1}\le3/2\le w_k$.
Summation proves the lower bound, including the step that
first takes the variance below $2h^2$.
\end{proof}

\begin{remark}\label{rem:bias-bayes}
For a positive isotropic prior variance $v$, the first corrected
rescaled duration $s_1$ of Remark~\ref{rem:bias-correction} has
mean-field $W_1$ bias $O(h^4)$, and the second duration $s_2$
improves this to $O(h^6)$. In continuous time the exact scalar
stopping rule has zero bias.

Suppose now that $\Sigma_P$ is singular, with eigenvalues
$v_1,\ldots,v_d$. Let $V_i$ denote the terminal variance
corresponding to the initial variance $v_i+\tau$.
For sufficiently small $h$, choose the terminal time so that
$V_i=h^4$ whenever $v_i=0$. In discrete time, for any fixed
step size $\eta\in(0,1]$, the recursion \eqref{eq:gaussianrec}
decreases to its only nonnegative fixed point, zero.
Continuity with respect to the last step size permits the
exact attainment of $h^4$. In continuous time, the existence
of such a terminal time follows from
\eqref{eq:scalar-hit-continuous}.

By \eqref{eq:scalar-hit-continuous} and
\eqref{eq:scalar-hit-bound}, in either model,
\[
 0\le 2s_{\mathfrak a}-\tau+h^4
 \le\tfrac32 h^2\log(\tau/h^4).
\]
Hence $s_{\mathfrak a}=\tau/2+O(h^2\log(e/h))$.
For each $v_i>0$, we have, for sufficiently small $h$,
\[
 v_i+\tau-2s_{\mathfrak a}\ge v_i/2>0.
\]
Proposition~\ref{thm:cov} therefore gives
\[
 0\le V_i-(v_i+\tau-2s_{\mathfrak a})\le C_i h^2,
\]
and consequently
\[
 |\sqrt{V_i}-\sqrt{v_i}|
 \le\frac{|V_i-v_i|}{\sqrt{v_i}}
 \le C_i h^2\log(e/h).
\]
For $v_i=0$, we have $\sqrt{V_i}=h^2$.
Coupling the Gaussians by the same standard normal vector yields
\[
 W_1(\rho_{\mathrm{end}},P)
 \le\sum_i\E|G_i|\,|\sqrt{V_i}-\sqrt{v_i}|
 \le C h^2\log(e/h).
\]

In contrast, at any attained time $s=\tau/2+O(h^2)$,
the variance $V$ in a direction of zero prior variance satisfies
$V\ge c h^2\log(1/h)$ for arbitrary discrete step sizes.
Indeed, put $w=V/h^2$, $w_0=\tau/h^2$ and $\ell_0=\log w_0$.
The lower bound of Lemma~\ref{lem:scalar-hit}, applied at or
before the first attained value with $w\le2$, gives
\[
 w+\log w\ge w_0-2s/h^2+\log w_0.
\]
Such a crossing must therefore occur at a rescaled time at least
$\tau/2+(h^2/2)\ell_0-Ch^2$. In particular, the stated nominal
stopping times precede it for sufficiently small $h$. At those
stops the inequality above gives $w+\log w\ge\ell_0-C$,
while \eqref{eq:scalar-hit-bound} gives
$w+\tfrac32\log w\le\tfrac32\ell_0+C$.
Inverting these increasing functions, or substituting the bounds
$w\asymp\ell_0$ back into their logarithms, gives
\[
 \ell_0-\log\ell_0-C\le w
 \le\tfrac32(\ell_0-\log\ell_0)+C.
\]
In continuous time the same lower bound follows directly from
Theorem~\ref{thm:bias}. Testing with the $1$-Lipschitz function
$x\mapsto|u\cdot(x-m)|$, where $u$ is a unit eigenvector of
$\Sigma_P$ with zero eigenvalue, yields
$W_1(\rho_{\mathrm{end}},P)\ge c h\sqrt{\log(1/h)}$.

If $0<\operatorname{rank}\Sigma_P<d$, the order of the delayed
reconstruction bound is optimal among common scalar stopping
times at constant bandwidth, even with arbitrary discrete step
sizes. More precisely, in either time model every terminal time
satisfies, for sufficiently small $h$,
\[
 \max_i|V_i-v_i|\ge c h^2\log(e/h),\qquad
 W_1(\rho_{\mathrm{end}},P)\ge c h^2\log(e/h).
\]
To prove this, put $s_c=\tau/2+(h^2/4)\ell_0$. If $s\le s_c$,
the covariance eigenvalue corresponding to a zero prior eigenvalue
has not yet reached $2h^2$,
and the lower hitting-time estimate gives
$w+\log w\ge\ell_0/2$, hence $w\ge\ell_0/4$ for large
$\ell_0$. Thus this direction alone gives a covariance error
at least $h^2\ell_0/4$ and a Wasserstein error at least
$c h\sqrt{\ell_0}$. If $s>s_c$, take the first attained time
at or above $s_c$ (exactly $s_c$ in continuous time).
In discrete time it exceeds $s_c$ by at most $h^2$.
For any positive prior eigenvalue $v_i$, the first attained time at or above $s_c$ is at most $(v_i+\tau)/2-v_i/4$ for small $h$, so
Proposition~\ref{thm:cov} and monotonicity give
\[
 V_i\le v_i+\tau-2s_c+Ch^2
       \le v_i-\tfrac14h^2\ell_0
\]
for all sufficiently small $h$. For any eigenvector $u_i$,
testing $|u_i\cdot(x-m)|$ gives the lower bound
$\sqrt{2/\pi}|\sqrt{V_i}-\sqrt{v_i}|$ for $W_1$.
Since $V_i\le v_i+\tau$, this proves the assertion in the
second case as well. The delayed stop above achieves the same
order of covariance and Wasserstein error. The lower bound
is not asserted when $\Sigma_P=0$, since in that case all
variances can be made arbitrarily small by stopping later.

For the deterministic Gaussian mean-field prior $\Gamma$
with terminal variances $V_i$, the Gaussian posterior-mean
formula gives the exact squared discrepancy
\[
 \E|m_{\Gamma,\tau}(Y)-m_{P,\tau}(Y)|^2
 =\tau^2\sum_i\frac{(V_i-v_i)^2}{(V_i+\tau)^2(v_i+\tau)}.
\]
Since $0\le V_i\le v_i+\tau$, this is comparable, with constants
depending only on $\Sigma_P,\tau$, to $\max_i|V_i-v_i|^2$.
Thus for a prior of rank strictly between zero and $d$, the
optimal mean-field squared posterior-mean discrepancy among
common scalar stopping times is of order $h^4\log^2(e/h)$.

In the logarithmic inverse-temperature range of
Theorem~\ref{thm:gauss}, the empirical error $CN^{-b}$ adds to
the Wasserstein bounds for the mean-field laws at these
deterministic terminal times, whose rescaled values are bounded. The covariance errors
are $O(h^4)$ at the first corrected duration $s_1$ for a positive isotropic prior,
$O(h^6)$ at $s_2$, and $O(h^2\log(e/h))$ at the delayed duration
for a singular prior.
Equation~\eqref{eq:risk} therefore gives the respective excess-risk
upper bounds
\[
 C(N^{-b'}+h^8),\qquad C(N^{-b'}+h^{12}),\qquad
 C(N^{-b'}+h^4\log^2(e/h)).
\]
These bounds hold for both choices of $(U,Y)$ specified at the beginning of Section~\ref{sec:bayes}.
\end{remark}

\subsection{Adaptive stopping}\label{sec:scalar-stop}
We now choose the terminal duration from the observations, using
only their sample covariance and the known noise variance $\tau$.
Write $\bar O$ and $\widehat\Sigma$ for the sample mean and
sample covariance with divisor $N$, and $\widehat V$ for
the average eigenvalue of the sample covariance matrix:
\[
 \bar O=N^{-1}\sum_iO_i,\qquad
 \widehat\Sigma=N^{-1}\sum_i(O_i-\bar O)(O_i-\bar O)^{\mathsf T},
 \qquad \widehat V=d^{-1}\operatorname{tr}\widehat\Sigma.
\]
For $t=k+\eta$, $k=\lfloor t\rfloor$ and $0\le\eta<1$, let
\begin{equation}\label{eq:fractional-output}
 \mu_{\mathrm D}^N[t]
 =(\operatorname{Id}+\eta b_{h,\mu_{\mathrm D,k}^N})_\#
       \mu_{\mathrm D,k}^N,
 \qquad \mu_{\mathrm C}^N[t]=\mu_{\mathrm C,t}^N,
\end{equation}
where the discrete path before $k$ has unit step sizes.
The mean-field law $\rho_{\mathfrak a}[t]$ is defined in the same way.
For $P=\mathcal N(m,v_*I_d)$ and $P_0>1$, put
$\widehat v_*=\max(\widehat V-\tau,h^{2P_0})$.
If $\widehat V\le\widehat v_*$, define $t^{\rm hit}=0$.
Otherwise, in discrete time let $w_0=\widehat V$,
$w_{k+1}=w_k(1-h^2/(w_k+h^2))^2$, and
\[
 k_* =\min\{k:w_{k+1}\le\widehat v_*\},\qquad
 \eta_*=(w_{k_*}+h^2)h^{-2}
                      (1-\sqrt{\widehat v_*/w_{k_*}}),
 \qquad t^{\rm hit}=k_*+\eta_*.
\]
Here $0<\eta_*\le1$; $k_*$ is finite since $\widehat v_*>0$.
In continuous time define
$t^{\rm hit}=h^{-2}S(\widehat v_*;\widehat V)$ when
$\widehat V>\widehat v_*$.
With $C_\tau=\tau+1$, set
\begin{equation}\label{eq:adaptive-rule}
 T_N=\begin{cases}
       \lceil C_\tau h^{-2}\rceil,&\mathfrak a=\mathrm D,\\
       C_\tau h^{-2},&\mathfrak a=\mathrm C,
     \end{cases}
 \qquad t_N=\min(t^{\rm hit},T_N),\qquad
 \mu_{\rm stop}^N=\mu_{\mathfrak a}^N[t_N].
\end{equation}
The first threshold index is measurable since its level sets
are finite intersections of Borel conditions on \(\widehat V\).
The fractional step size is Borel on each such set; the continuous
formula is continuous where \(\widehat V>\widehat v_*\).
Thus the truncated terminal time and the measure $\mu_{\rm stop}^N$ are \(\mathcal H_N\)-measurable.
By convex-hull invariance, $\mu_{\rm stop}^N$ is supported in $\operatorname{conv}\{O_1,\ldots,O_N\}$.
\begin{lemma}
\label{lem:covlip}
For \(h>0,\ 0\le\eta\le1\) the scalar covariance update
\[
 F_{h,\eta}(V)=V\left(1-\frac{\eta h^2}{V+h^2}\right)^2
\]
is increasing and \(1\)-Lipschitz on \([0,\infty)\).
Consequently, two scalar covariance sequences with different initial
values and the same sequence of step sizes differ by at most the
absolute difference of their initial values. This applies pathwise
when the common step sizes depend on an estimated initial variance. The continuous covariance map under any common realized schedule is also $1$-Lipschitz in the initial variance.
\end{lemma}
\label{proof:lem:covlip}
\begin{proof}
Write \(a=\eta h^2/(V+h^2)\). For \(V>0\) the derivative is
\((1-a)^2+2(1-a)a V/(V+h^2)\), between zero and
\((1-a)^2+2(1-a)a=1-a^2\le1\).
Continuity includes $V=0$. Thus, for a common realized sequence,
\[
 |V_k-W_k|\le|V_0-W_0|.
\]
In continuous time $f_h'(V)=-2h^4/(V+h^2)^2\le0$, so
\[
 \frac{d}{dt}|V-W|^2
 =2(V-W)(f_{h(t)}(V)-f_{h(t)}(W))\le0
\]
almost everywhere, proving the same bound.
\end{proof}

\begin{lemma}\label{lem:fractional-comparison}
Let the initial observations be i.i.d.\ with law $\mathcal N(m,\Sigma_0)$.
Fix $0\le C_0<\infty$. If $h=h_N\le1$ and
$1\le\beta_N=h_N^{-2}\le c\log N$, with
$c=c(C_0,d,\Sigma_0)>0$ sufficiently small, then in either model
there are $b,C_1>0$ such that
\[
 \E\sup_{0\le t\le C_0h^{-2}}
 W_1(\mu_{\mathfrak a}^N[t],\rho_{\mathfrak a}[t])
 \le C_1N^{-b}.
\]
Moreover, for the deterministic sequence of bandwidths,
\[
 \sup_{0\le t\le C_0h^{-2}}
 W_1(\mu_{\mathfrak a}^N[t],\rho_{\mathfrak a}[t])
 =O(N^{-b})\quad\text{almost surely},
\]
possibly with a smaller $b>0$. Both bounds hold at any measurable
choice $t_N\in[0,C_0h^{-2}]$, with no independence assumption on
$t_N$.
\end{lemma}
\begin{proof}
First consider the deterministic continuous interval or the
unit-step discrete grid ending at $\lceil C_0h^{-2}\rceil$.
In either case the rescaled duration is at most $C_0+1$.
Let $D_N$ denote the supremum of the Wasserstein error over
this deterministic index set. By Theorem~\ref{thm:gauss},
$\E D_N\le C N^{-b_0}$ and $D_N=O(N^{-b_0})$ almost surely
for some $b_0>0$. This proves the desired bounds in continuous time.

For the discrete extension, an optimal coupling and \eqref{eq:capped} give,
for all final step sizes \(0\le\eta\le1\) with
\(k+\eta\le C_0h^{-2}\),
\begin{equation}\label{eq:random-stop-transfer}
 W_1(\mu_{\mathrm D}^N[k+\eta],\rho_{\mathrm D}[k+\eta])
 \le D_N+C_dh\Omega(\min(1,D_N/h)).
\end{equation}
The bound is valid simultaneously for all such pairs.
The function $u\mapsto h\Omega(\min(1,u/h))$ is concave and
nondecreasing. For $h\le1$ and $0<u\le1$ it is bounded by
$u\log(e/u)$: this follows directly by considering $u\le h$
and $u>h$ separately. Jensen's inequality and the mean bound
on $D_N$ therefore give an upper bound $CN^{-b_0/2}$ for the
expectation of the right-hand side of \eqref{eq:random-stop-transfer}.
The almost-sure grid estimate gives $O(N^{-b_0/2})$ almost surely
by the same inequality. Thus one may use $b=b_0/2$ in either model.
\end{proof}

\begin{theorem}\label{thm:adaptive}\label{cor:adaptive}
Let $P=\mathcal N(m,v_*I_d)$, $v_*\ge0$, in the observation
model of \eqref{eq:risk-identity}, and fix $P_0>1$.
Use the sample-variance rule \eqref{eq:adaptive-rule} and the
extension to fractional step sizes in \eqref{eq:fractional-output}.
For $\beta_N\to\infty$ and $\beta_N\le c\log N$, with
$c=c(d,v_*,\tau,P_0)>0$ sufficiently small, there are
$b>0$ and $C<\infty$ depending only on these fixed parameters
such that $h^2t_N\to\tau/2$ almost surely and, if $v_*>0$,
\[
 \E W_1(\mu_{\rm stop}^N,P)\le CN^{-b},\qquad
 \mathcal R_N\le CN^{-b}.
\]
If $v_*=0$, the corresponding bounds are
\[
 \E W_1(\mu_{\rm stop}^N,P)\le C(N^{-b}+h^{P_0}),\qquad
 \mathcal R_N\le C(N^{-b}+h^{4P_0}).
\]
With $p_h=0$ for $v_*>0$ and $p_h=h^{P_0}$ for $v_*=0$, we also have
\[
 W_1(\mu_{\rm stop}^N,P)=O(N^{-b}+p_h)
 \quad\text{almost surely},
\]
and, for every fixed $R>0$, writing
$Q_{N,R}=\sup_{|y-m|\le R}|m_{\mu_{\rm stop}^N,\tau}(y)-m_{P,\tau}(y)|$,
\[
 \E Q_{N,R}\le C_R(N^{-b}+p_h^2),\qquad
 Q_{N,R}=O(N^{-b}+p_h^2)\quad\text{almost surely}.
\]
Here $\nu_N=\mu_{\rm stop}^N$ in \eqref{eq:risk-identity}, and
either choice of $(U,Y)$ is allowed.
\end{theorem}
\begin{proof}
Set \(V_*=v_*+\tau\) and \(m_0=d(N-1)\). After projecting
each standardized coordinate of the observation array onto the
orthogonal complement of the all-ones vector,
\(Z=Nd\widehat V/V_*\sim\chi^2_{m_0}\).
By \cite[Section~2.4, pp.~28--29]{BLM2013}, the centered
\(\chi^2_{m_0}\) law has sub-gamma parameters \((2m_0,2)\) on both
sides. With \(x=c\sqrt N\), for sufficiently small \(c>0\),
\(2\sqrt{m_0 x}+2x\le NdN^{-1/4}/V_*-d\) for all large \(N\).
The term \(d\) accounts for \(Nd-m_0=d\). Hence
\begin{equation}\label{eq:variance-concentration}
 \PP(|\widehat V-V_*|>N^{-1/4})\le 2 e^{-c\sqrt N}.
\end{equation}
Let $E_N=\{|\widehat V-V_*|\le N^{-1/4}\}$.
On $E_N$, $\widehat V\ge\tau/2$ for all sufficiently large $N$.
If $v_*>0$, eventually
$\widehat v_*=\widehat V-\tau\ge v_*/2$.
If $v_*=0$, the logarithmic bandwidth condition gives
$N^{-1/4}<h^{2P_0}/2$, so $\widehat v_*=h^{2P_0}$.
In both cases $0<\widehat v_*<\widehat V$ and
\[
 \widehat V-\widehat v_*=
 \tau+O(N^{-1/4}+h^{2P_0}),\qquad
 h^2\log(\widehat V/\widehat v_*)=O(h^2\log(e/h)).
\]
Equations \eqref{eq:scalar-hit-bound} and
\eqref{eq:scalar-hit-continuous} imply
\[
 h^2t^{\rm hit}=\tau/2+
 O(N^{-1/4}+h^{2P_0}+h^2\log(e/h)).
\]
Thus the cap is inactive on $E_N$ for large $N$.
By \eqref{eq:variance-concentration} and Borel--Cantelli,
$E_N$ occurs eventually almost surely. The preceding estimate
therefore proves the almost-sure convergence of $h^2t_N$.
The Gaussian reference has variance \(v_N\) with
\[
 |v_N-\widehat v_*|\le|\widehat V-V_*|
\]
by Lemma~\ref{lem:covlip}. Hence its error from the target
variance is \(O(N^{-1/4})\) or \(O(N^{-1/4}+h^{2P_0})\).
With $G\sim\mathcal N(0,I_d)$, the coupling $(m+\sqrt{v_N}G,m+\sqrt{v_*}G)$ gives
\[
 W_1(\mathcal N(m,v_N I_d),\mathcal N(m,v_* I_d))
 \le \E|G|\,|\sqrt{v_N}-\sqrt{v_*}|
 \le C\begin{cases}N^{-1/4},&v_*>0,\\ N^{-1/8}+h^{P_0},&v_*=0.\end{cases}
\]
Here the first case uses $\sqrt{v_N}+\sqrt{v_*}\ge\sqrt{v_*}$ and the second uses $\sqrt{a+b}\le\sqrt a+\sqrt b$.

Let $\Gamma_N=\mathcal N(m,v_N I_d)$ be the Gaussian mean-field law
at the selected duration. The cap in \eqref{eq:adaptive-rule}
places all selected durations in \([0,(\tau+2)h^{-2}]\) for \(h\le1\).
Lemma~\ref{lem:fractional-comparison} gives
\(\E W_1(\mu_{\rm stop}^N,\Gamma_N)\le CN^{-b_1}\).
Since \(0\le v_N\le V_*\),
\(\E[\one_{E_N^c}W_1(\Gamma_N,P)]\le C\PP(E_N^c)\).
Combined with the coupling on \(E_N\), this gives the stated
mean reconstruction error.

On \(E_N\) the squared covariance error is bounded by
\(C(N^{-1/2}+h^{4P_0}\one_{\{v_*=0\}})\). On \(E_N^c\) it is
bounded by a constant. Therefore
\[
 \E[|v_N-v_*|^2|Y-m|^2]\le
 C(N^{-1/2}+h^{4P_0}\one_{\{v_*=0\}})\E|Y-m|^2+
 C(\E|Y-m|^4)^{1/2}\PP(E_N^c)^{1/2}.
\]
The last term is exponentially small by
\eqref{eq:variance-concentration}. If \(b_{\rm risk}\) is
the exponent \(b'\) from Lemma~\ref{lem:risk} applied with
\(b_1\), both claimed bounds hold with
\(b=\min\{b_1,b_{\rm risk},1/8\}\).
The almost-sure estimate of Lemma~\ref{lem:fractional-comparison}
and the Gaussian coupling on the eventual events $E_N$ give
$W_1(\mu_{\rm stop}^N,P)=O(N^{-b}+p_h)$ almost surely.
Moreover, \eqref{eq:decodercore} and the Gaussian posterior-mean
comparison preceding Lemma~\ref{lem:risk} yield
\[
 Q_{N,R}\le C_R\big[W_1(\mu_{\rm stop}^N,\Gamma_N)+|v_N-v_*|\big].
\]
The covariance error is at most $C(N^{-1/4}+p_h^2)$ on $E_N$
and is bounded uniformly on its complement. The mean and
almost-sure estimates of Lemma~\ref{lem:fractional-comparison}
now give the stated bounds on $Q_{N,R}$.
\end{proof}

For a general Gaussian prior, we use all the sample covariance
eigenvalues. Write $\widehat\lambda_1\ge\cdots\ge\widehat\lambda_d\ge0$
for the eigenvalues of $\widehat\Sigma$ and let $\widehat V_j(t)$
be the scalar covariance started at $\widehat\lambda_j$, using
the continuous evolution or the unit-step evolution with the
fractional extension \eqref{eq:fractional-output}.
For $0<h\le1$, fix $P_0\ge2$ and
$K_\tau>1+\tfrac34(|\log\tau|+2P_0)$, and set
\[
 J_N=\{t\ge0:|h^2t-\tau/2|\le K_\tau h^2\log(e/h)\},
 \qquad
 \widehat L_N(t)=\max_j
 \big|\sqrt{\widehat V_j(t)}-\sqrt{(\widehat\lambda_j-\tau)_+}\big|.
\]
A countable selection uses a fixed dense sequence $(q_n)$ in $J_N$
containing its endpoints. Set $I_N=\inf_n\widehat L_N(q_n)$ and
take $t_N=q_{n_N}$, where
\[
 n_N=\min\{n:\widehat L_N(q_n)\le I_N+N^{-1/4}\}.
\]
A finite selection uses a deterministic grid in $J_N$ containing
the endpoints, with successive spacings at most $2N^{-1/4}/h$,
and takes the smallest grid point that minimizes $\widehat L_N$.

\begin{theorem}\label{cor:matrix-adaptive}
Let $P=\mathcal N(m,\Sigma_P)$ with $\Sigma_P\succeq0$ and use the
Gaussian observation model of \eqref{eq:risk-identity}.
Suppose $\beta_N=h^{-2}\to\infty$ with $\beta_N\le c\log N$ for
sufficiently small $c=c(d,\Sigma_P,\tau)>0$. Either selection above
gives an $\mathcal H_N$-measurable duration $t_N$.
For $\mu_{\rm stop}^N=\mu_{\mathfrak a}^N[t_N]$, write
\[
 r_h=\begin{cases}
  h^2,&\Sigma_P\succ0,\\
  h^2\log(e/h),&\Sigma_P\text{ singular},
 \end{cases}
 \qquad
 p_h=\begin{cases}
  0,&\Sigma_P=v_*I_d,\ v_*>0,\\
  h^{P_0},&\Sigma_P=0,\\
  r_h,&\text{otherwise}.
 \end{cases}
\]
Put $q_h=p_h$ if $\Sigma_P\ne0$, and $q_h=h^{2P_0}$ otherwise.
There is $b>0$ such that
\begin{align*}
 \E W_1(\mu_{\rm stop}^N,P)&\le C(N^{-b}+p_h),&
 \mathcal R_N&\le C(N^{-b}+q_h^2).
\end{align*}
Here the risk uses $\nu_N=\mu_{\rm stop}^N$ and either observation
pair in \eqref{eq:risk-identity}. Also
$W_1(\mu_{\rm stop}^N,P)=O(N^{-b}+p_h)$ almost surely.
For every fixed $R>0$, the local posterior-mean error
$Q_{N,R}=\sup_{|y-m|\le R}|m_{\mu_{\rm stop}^N,\tau}(y)-m_{P,\tau}(y)|$
satisfies
\[
 \E Q_{N,R}\le C_R(N^{-b}+q_h),\qquad
 Q_{N,R}=O(N^{-b}+q_h)\quad\text{almost surely}.
\]
The respective mean Wasserstein and risk bounds also hold with
$p_h$ and $q_h$ replaced by $r_h$. The selection uses the sample
covariance and $\tau$ for all ranks and spectra. The error constants
may depend on $d,\Sigma_P,\tau,P_0,K_\tau$ and, where applicable,
on $R$. The bandwidth constant $c$ can be chosen independently of
$P_0,K_\tau$, since $J_N\subset[0,(\tau+1)h^{-2}]$ for sufficiently
small $h$.
\end{theorem}
\begin{proof}
The discrete fractional extension agrees at each integer endpoint,
so \(\widehat L_N\) is continuous on the nonempty compact interval
\(J_N\) in either model. Each value \(\widehat L_N(q_n)\) is
\(\mathcal H_N\)-measurable. The countable infimum \(I_N\) and
the least index \(n_N\) are therefore measurable. By density,
\begin{equation}\label{eq:matrix-objective}
 \widehat L_N(t_N)\le\inf_{t\in J_N}\widehat L_N(t)+N^{-1/4}.
\end{equation}
The finite-grid rule is also measurable by finite comparison.
In continuous time a positive standard deviation $\sigma=\sqrt V$
satisfies $\dot\sigma=-h^2\sigma/(\sigma^2+h^2)$; in the
piecewise affine interpolation of the standard deviation the slope on each unit interval
is $-h^2\sigma_k/(\sigma_k^2+h^2)$, where $\sigma_k$ is the
standard deviation at the left endpoint. Zero standard deviations
remain zero. Both slopes have absolute value at most $h/2$.
Consequently each $\sqrt{\widehat V_j(t)}$, and hence
$\widehat L_N(t)$, is $h/2$-Lipschitz on $J_N$.
The grid spacing therefore ensures \eqref{eq:matrix-objective}
for the finite-grid rule as well. A grid with
$O(1+hN^{1/4}\log(e/h))$ points suffices, since the length of
$J_N$ is at most $2K_\tau\log(e/h)$.
Write $\Sigma_0=\Sigma_P+\tau I_d$, with ordered eigenvalues
$\lambda_j\ge\tau$, and put $B=\widehat\Sigma-\Sigma_0$.
For $u_{ij}=(e_i+e_j)/\sqrt2$,
\[
 B_{ij}=u_{ij}^{\mathsf T}Bu_{ij}
            -\tfrac12(B_{ii}+B_{jj}),\qquad
 \|B\|_{\rm op}\le d\max_{i,j}|B_{ij}|.
\]
Equation~\eqref{eq:variance-concentration}, applied with dimension
one to each of the $d(d+1)/2$ directions $e_i,u_{ij}$, gives
\[
 \PP(E_N^c)\le Ce^{-c_1\sqrt N},\qquad
 E_N=\{\|B\|_{\rm op}\le2dN^{-1/4}\}.
\]
The min--max principle gives
$\max_j|\widehat\lambda_j-\lambda_j|\le2dN^{-1/4}$ on $E_N$.
Lemma~\ref{lem:covlip} therefore bounds
$|\widehat V_j(t)-V_j(t)|$ by the same quantity for every
candidate duration. The true objective
\[
 L(t)=\max_j|\sqrt{V_j(t)}-\sqrt{\lambda_j-\tau}|
\]
satisfies, by $|\sqrt a-\sqrt b|\le\sqrt{|a-b|}$ and
the Lipschitz property of the positive part,
$\sup_{t\in J_N}|\widehat L_N(t)-L(t)|\le CN^{-1/8}$ on $E_N$.
For every deterministic $t_*\in J_N$, \eqref{eq:matrix-objective}
therefore gives
\begin{equation}\label{eq:matrix-select}
 L(t_N)\le L(t_*)+2CN^{-1/8}+N^{-1/4}\quad\text{on }E_N.
\end{equation}
If $\Sigma_P=v_*I_d$ with $v_*>0$, take $t_*$ to be the
exact hitting duration of $v_*$ from $v_*+\tau$ (with a
shortened last step if necessary). Lemma~\ref{lem:scalar-hit}
and \eqref{eq:scalar-hit-continuous} give
$0\le h^2t_*-\tau/2\le Ch^2$, so $t_*\in J_N$ for sufficiently
small $h$ and $L(t_*)=0$. If $\Sigma_P=0$, use the hitting
duration of $h^{2P_0}$ from $\tau$. The same estimates give
\[
 -h^{2P_0}/2\le h^2t_*-\tau/2
 \le\tfrac34 h^2\log(\tau/h^{2P_0}),
\]
which places $t_*$ in $J_N$ by the choice of $K_\tau$ and yields
$L(t_*)=h^{P_0}$. In the remaining positive-definite case,
choose $h^2t_*=\tau/2$.
Proposition~\ref{thm:cov} gives
\(0\le V_j(t_*)-(\lambda_j-\tau)\le Ch^2\), so
division by \(\sqrt{V_j(t_*)}+\sqrt{\lambda_j-\tau}\)
gives $L(t_*)\le Ch^2$. If the prior has both zero and positive
variances,
let \(t_*\) be the deterministic total time at which the
variance started at \(\tau\) reaches \(h^4\), using a shortened
final step if necessary. By \eqref{eq:scalar-hit-bound}
and \eqref{eq:scalar-hit-continuous}, in both models
\[
 -h^4/2\le h^2t_*-\tau/2\le \tfrac34 h^2\log(\tau/h^4)
\]
for small $h$. Hence $t_*\in J_N$ and
$\sqrt{V_j(t_*)}=h^2$ whenever $\lambda_j=\tau$.
For every $\lambda_j>\tau$, fix $s_{0,j}\in(\tau/2,\lambda_j/2)$.
Then $h^2t_*\le s_{0,j}$ for small $h$, and Proposition~\ref{thm:cov} gives
\[
 |V_j(t_*)-(\lambda_j-\tau)|
 \le Ch^2+2|h^2t_*-\tau/2|
 \le Ch^2\log(e/h).
\]
Dividing this bound by $\sqrt{V_j(t_*)}+\sqrt{\lambda_j-\tau}$
in the positive-variance directions gives $L(t_*)\le Cr_h$,
since the other standard deviations equal $h^2$.
In all cases $L(t_*)\le C p_h$. Substitution in
\eqref{eq:matrix-select} gives $L(t_N)\le C(p_h+N^{-1/8})$
on $E_N$.

For each realization of $t_N$, take
$\Gamma_N=\rho_{\mathfrak a}[t_N]=\mathcal N(m,S_N)$ on the
deterministic reference curve. Its covariance $S_N$ has eigenvalues
$V_j(t_N)$ in the eigenbasis of $\Sigma_0$, and
$0\preceq S_N\preceq\Sigma_0$. Coupling these reference measures
with $P$ by the same standard normal vector gives, pathwise,
\[
 W_1(\Gamma_N,P)\le \sqrt d L(t_N),\qquad
 \|S_N-\Sigma_P\|\le 2\sqrt{\|\Sigma_0\|}L(t_N).
\]
If $\Sigma_P=0$, the second estimate improves to
$\|S_N\|=L(t_N)^2$. Thus on $E_N$,
\[
 W_1(\Gamma_N,P)\le C(p_h+N^{-1/8}),\qquad
 \|S_N-\Sigma_P\|\le C(q_h+N^{-1/8}).
\]
Both left-hand sides are bounded uniformly on $E_N^c$.
The mean-field contribution to the mean reconstruction error is
therefore $O(p_h+N^{-1/8})$, while
\begin{align*}
 \E[\|S_N-\Sigma_P\|^2|Y-m|^2]
 &\le C(q_h^2+N^{-1/4})\E|Y-m|^2
   + C(\E|Y-m|^4)^{1/2}\PP(E_N^c)^{1/2}\\
 &\le C(q_h^2+N^{-1/4}).
\end{align*}
For small \(h\), \(J_N\subset[0,(\tau+1)h^{-2}]\).
By Lemma~\ref{lem:fractional-comparison},
\(\E W_1(\mu_{\rm stop}^N,\Gamma_N)\le CN^{-b_1}\).
The triangle inequality, the preceding mean-field comparison and
Lemma~\ref{lem:risk} now give
\[
 \E W_1(\mu_{\rm stop}^N,P)\le C(N^{-b}+p_h),\qquad
 \mathcal R_N\le C(N^{-b}+q_h^2),
\]
where $b=\min\{b_1,b_{\rm risk},1/8\}$ is admissible and
$b_{\rm risk}$ is any admissible risk exponent from
Lemma~\ref{lem:risk} applied with $b_1$. Since $\sum_N\PP(E_N^c)<\infty$,
the bounds on $E_N$ hold eventually almost surely. Combining them
with the almost-sure bound of Lemma~\ref{lem:fractional-comparison}
proves the almost-sure Wasserstein estimate. Finally,
\eqref{eq:decodercore} and the Gaussian posterior-mean comparison
imply
\[
 Q_{N,R}\le C_R\big[W_1(\mu_{\rm stop}^N,\Gamma_N)
                              +\|S_N-\Sigma_P\|\big].
\]
The preceding mean and almost-sure bounds prove the assertions
for $Q_{N,R}$ (simultaneously for all compact sets, by taking
integer radii). The original bounds with $r_h$ follow since
$p_h,q_h\le r_h$ for $h\le1$.
\end{proof}

\begin{proposition}[Lower bounds for common scalar terminal durations]
\label{prop:scalar-stop-lower}
Suppose that $\Sigma_P\succ0$ has at least two distinct eigenvalues,
or that $0<\operatorname{rank}\Sigma_P<d$. Set $r_h=h^2$ in the
first case and $r_h=h^2\log(e/h)$ in the second. Fix
$0\le C_0<\infty$ and suppose $h=h_N\to0$ with
$h^{-2}\le c\log N$ for sufficiently small $c=c(d,\Sigma_P,\tau,C_0)>0$.
Let $t_N$ be any $\mathcal H_N$-measurable duration in
$[0,C_0h^{-2}]$, with the extension \eqref{eq:fractional-output}
in discrete time, and put
$\nu_N=\mu_{\mathfrak a}^N[t_N]$. Then for sufficiently large $N$,
\[
 \E W_1(\nu_N,P)\ge c_1r_h,\qquad
 W_1(\nu_N,P)\ge c_1r_h\quad\text{eventually almost surely},
 \qquad \mathcal R_N\ge c_2 r_h^2.
\]
The risk bounds hold for either observation pair in
\eqref{eq:risk-identity}. The optimization is over these empirical
evolutions with a common scalar duration, not arbitrary estimators
of the prior.
If $C_0>\tau/2$, the matrix selection attains the matching orders for
sufficiently small $h$. At $C_0=\tau/2$, the deterministic nominal
duration attains both orders in the positive-definite case. For
intermediate rank at $C_0=\tau/2$, the optimal mean Wasserstein order
is $h\sqrt{\log(e/h)}$ and the optimal risk order is $r_h^2$.
For $0\le C_0<\tau/2$, the optimal orders are constant in both cases.
\end{proposition}
\begin{proof}
Put $\Gamma_N=\rho_{\mathfrak a}[t_N]$ and write $V_i(t_N)$
for its covariance eigenvalues in a fixed eigenbasis of $\Sigma_P$,
whose eigenvalues are $v_i$. The deterministic bounds in
Remarks~\ref{rem:bias-correction} and \ref{rem:bias-bayes} hold at
every duration and give, pathwise,
\[
 \max_i|V_i(t_N)-v_i|\ge c r_h,
 \qquad W_1(\Gamma_N,P)\ge c' r_h.
\]
For the positive-definite case the Wasserstein bound follows from
$W_1(\Gamma_N,P)\ge\sqrt{2/\pi}|\sqrt{V_i(t_N)}-\sqrt{v_i}|$
and $V_i(t_N)\le v_i+\tau$.
Subtracting the uniform approximation error in
Lemma~\ref{lem:fractional-comparison} proves both Wasserstein
bounds, because $N^{-b}=o(r_h)$ when $h^{-2}\le c\log N$.

For the risk, let $Y_i'=u_i\cdot(Y-m)$ in the same eigenbasis.
The Gaussian posterior-mean formula gives pointwise
\[
 |m_{\Gamma_N,\tau}(Y)-m_{P,\tau}(Y)|^2
 =\tau^2\sum_i\frac{(V_i(t_N)-v_i)^2(Y_i')^2}
                       {(V_i(t_N)+\tau)^2(v_i+\tau)^2}.
\]
Since $Y\sim\mathcal N(m,\Sigma_P+\tau I_d)$ is nondegenerate,
$A=\{\min_i|Y_i'|\ge1\}$ has positive probability independent of $N$ and $t_N$.
On $A$ the right-hand side is at least $c r_h^2$ for every $t_N\in[0,C_0h^{-2}]$, both when $(U,Y)$ is independent of $\mathcal H_N$ and when $(U,Y)=(U_j,O_j)$. Hence its expectation is at
least $c r_h^2\PP(A)$. By the proof of Lemma~\ref{lem:risk},
applied with the uniformly bounded random Gaussian covariance
of $\Gamma_N$ and Lemma~\ref{lem:fractional-comparison},
\[
 \E|m_{\nu_N,\tau}(Y)-m_{\Gamma_N,\tau}(Y)|^2\le CN^{-b'}
\]
for some $b'>0$. Using $|a+b|^2\ge\tfrac12|a|^2-|b|^2$
and \eqref{eq:risk-identity} proves
$\mathcal R_N\ge c_2r_h^2$ for large $N$, since $N^{-b'}=o(r_h^2)$.
The matrix rule of Theorem~\ref{cor:matrix-adaptive} has
$h^2t_N=\tau/2+O(h^2\log(e/h))$. It attains the matching orders
on any interval $0\le h^2t_N\le C_0$ with fixed $C_0>\tau/2$
for sufficiently small $h$ (and may be capped at $C_0h^{-2}$
for the remaining finitely many $N$).

The shorter intervals have the following bounds. If $C_0=\tau/2$,
use the deterministic duration $h^2t=\tau/2$, with the fractional
extension \eqref{eq:fractional-output} in discrete time.
Theorem~\ref{thm:bayes} gives mean Wasserstein error and excess risk
of orders at most $h^2$ and $h^4$ for the positive-definite prior.
For the prior of intermediate rank it gives upper bounds of orders
$h\sqrt{\log(e/h)}$ and $h^4\log^2(e/h)$. The risk lower bounds above
still apply. In a direction of zero prior variance, the variance lower
bound of Remark~\ref{rem:bias-bayes} gives variance at least
$c h^2\log(e/h)$ at $h^2t=\tau/2$, and by monotonicity also at
every earlier time. Testing with $|u\cdot(x-m)|$ gives the matching
Gaussian Wasserstein lower bound in this direction. The uniform
approximation in Lemma~\ref{lem:fractional-comparison} transfers it
to the empirical law in mean and eventually almost surely.

If $0\le C_0<\tau/2$, then $V_i(t_N)-v_i\ge\tau-2C_0>0$
for every direction, by Proposition~\ref{thm:cov}. Since
$V_i(t_N)\le v_i+\tau$, the same Gaussian test and the posterior-mean
formula on $A$ give positive constant lower bounds, after subtracting
the approximation errors. Stopping at zero gives bounded mean
Wasserstein error by $W_1(\mu_0^N,P)\le m_1(\mu_0^N)+m_1(P)$
and bounded excess risk by Lemma~\ref{lem:risk}
with $\Gamma_N=\mathcal N(m,\Sigma_P+\tau I_d)$.
All these risk conclusions hold for both observation models.
\end{proof}


\section*{Acknowledgements}


\section*{Declaration of AI use}

The authors used ChatGPT (OpenAI) to assist with manuscript
preparation, including language editing, mathematical exposition,
literature searches, and the review of mathematical
arguments. The authors reviewed and verified the resulting
content and take full responsibility for the final manuscript.

\bibliographystyle{amsplain}
\bibliography{Gaussian_Attention_v25}
\end{document}